\documentclass[11pt,twoside]{article}
\usepackage{amsmath,amssymb,amsthm,mathtools,esint,needspace}
\usepackage[margin=1.15in]{geometry}
\usepackage{xcolor,tikz}
\usepackage[colorlinks=true,citecolor=blue,linkcolor=blue,urlcolor=blue]{hyperref}
\hypersetup{pdftitle={A theory for p-c-harmonic conjugates on the standard Sierpinski carpet},
  pdfauthor={Qiao Wang, Yepei Wen, Yuan Zhou}}

\newtheorem{theorem}{Theorem}[section]
\newtheorem{proposition}[theorem]{Proposition}
\newtheorem{lemma}[theorem]{Lemma}
\newtheorem{corollary}[theorem]{Corollary}
\newtheorem{definition}[theorem]{Definition}
\theoremstyle{remark}
\newtheorem{remark}[theorem]{Remark}
\numberwithin{equation}{section}

\newcommand{\arc}{\dim_{\mathrm{ARC}}}
\newcommand{\osc}{\operatorname{osc}}
\newcommand{\diam}{\operatorname{diam}}
\newcommand{\Lip}{\operatorname{Lip}}
\newcommand{\supp}{\operatorname{supp}}
\newcommand{\R}{\mathbb R}
\newcommand{\Leb}{\mathcal L}
\newcommand{\E}{\mathcal E}
\newcommand{\F}{\mathcal F}
\newcommand{\ita}{\eta}
\newcommand{\dist}{\operatorname{dist}}
\allowdisplaybreaks[1]
\title{A theory for $p_c$-harmonic conjugates\\
on the standard Sierpi\'nski carpet}
\author{Qiao Wang \and Yepei Wen \and Yuan Zhou}
\date{}

\begin{document}
\maketitle

\begin{abstract}
Let $p_c$ be the Ahlfors regular conformal dimension of the standard
Sierpi\'nski carpet $\mathbf K$. Let $H$ minimize the self-similar
$p_c$-energy $\E$ among continuous functions of finite energy
with values $0$ and $1$ on the
left and right sides of the unit square. We construct a continuous
conjugate $\psi_H$ such that $\Phi=(H,\psi_H)$ maps $\mathbf K$
onto a rectangle of width $1$ and height $\E(H)$. For every Borel
set $A\subseteq\mathbf K$, the area of $\Phi(A)$ equals the energy
measure $\Gamma[H](A)$. Almost every point of the rectangle has a
unique preimage in $\mathbf K$. Extending both coordinates
harmonically across the holes gives a map with connected fibers.

For continuous functions of finite energy that are $p_c$-harmonic
in $\mathbf K\cap(0,1)^2$, we construct conjugates from
fluxes across cell sides. We prove a local Brouwer degree formula
for the first variation of the energy measure and a maximum
principle for differences of conjugates.
\end{abstract}



\clearpage
\pdfbookmark[1]{Contents}{paper-contents}
\tableofcontents
\clearpage

\section{Introduction}

Let $\mathbf K$ be the standard Sierpi\'nski carpet in
$\mathbf Q=[0,1]^2$, and let $p_c$ be its Ahlfors regular conformal
dimension. We study the self-similar $p_c$-energy $(\E,\F)$ of
Murugan and Shimizu~\cite{MS}. For $h\in\F$, write $\Gamma[h]$
for its energy measure.

Let $H$ minimize $\E$ among functions in $\F\cap C(\mathbf K)$
with boundary values $0$ and $1$ on the left and right sides of
$\mathbf Q$, respectively. By Yang~\cite[Corollary~2.8]{Y1},
$\Gamma[H]$ is singular with respect to the uniform self-similar
probability measure $m$ on $\mathbf K$. We construct a continuous
second coordinate $\psi_H$ for which the area of the image of
every Borel set $A\subseteq\mathbf K$ under $(H,\psi_H)$ is
exactly $\Gamma[H](A)$.

Theorems~\ref{lem:conjugate-continuity} and~\ref{thm:equilibrium}
determine $\psi_H$ up to an additive constant. Normalize
$\psi_H(0,0)=0$ and set $\Phi=(H,\psi_H)$ and
$\mathbf R=[0,1]\times[0,\E(H)]$. On each hole boundary $\psi_H$
is constant. We extend $\psi_H$ by this constant and $H$ harmonically
to the hole, obtaining $\widetilde\Phi=(\widetilde H,\widetilde\psi_H)$
on $\mathbf Q$.
We use the notation of Section~\ref{sec:carpet-geometry} for
the cell squares $\mathbf Q_w$, $w\in\mathcal W_*$, including
$\mathbf Q_\emptyset=\mathbf Q$.

\begin{theorem}\label{thm:equilibrium-fibers}
    We have $\Phi(\mathbf K)=\widetilde\Phi(\mathbf Q)=\mathbf R$.
    \begin{enumerate}
    \setlength{\itemsep}{0pt}
    \item[\textup{(i)}] For every $y\in \mathbf R$, the fiber
    $\widetilde\Phi^{-1}(y)$ is connected.

    \item[\textup{(ii)}] Almost every point of $\mathbf R$ has a unique
    preimage under $\Phi$. More precisely, let
    \[
    \mathcal N=\bigcup_{w\in\mathcal W_*}\Phi(\partial\mathbf Q_w).
    \]
    Then $\Leb^2(\mathcal N)=0$ and the restriction
    $\Phi\colon\mathbf K\setminus\Phi^{-1}(\mathcal N)\to \mathbf R\setminus \mathcal N$
    is a homeomorphism.

    \item[\textup{(iii)}] For every Borel set $A\subseteq\mathbf K$,
    the set $\Phi(A)$ is Lebesgue measurable and
    \[
    \Leb^2(\Phi(A))=\Gamma[H](A).
    \]
    \end{enumerate}
\end{theorem}

\smallskip
\noindent\emph{Remark.}
For $p=2$, a harmonic function and its conjugate form the real
and imaginary parts of an analytic function. On a rectangle, let
$u$ minimize the $p$-energy with the same boundary data as $H$.
For $1<p<\infty$, $u$ and its conjugate $v$ give an affine
homeomorphism $F=(u,v)$. Since $\det DF=|\nabla u|^p$, the area formula in
part~\textup{(iii)} holds there with $|\nabla u|^p\,dx$ in place of
$\Gamma[H]$. See the \hyperref[app:planar]{Appendix}. On the carpet, $\Phi$
maps each hole boundary onto a horizontal segment or a point.
Yet by part~\textup{(ii)}, almost every point of $\mathbf R$ has a unique preimage.

Ntalampekos~\cite[Chapters~2--3]{Ntalampekos2020} also uses a
minimizer and its conjugate as coordinates. For the same boundary
data, he minimizes the sum of the squared oscillations over the
hole boundaries. Each term is the area of the square bounded by
the image of the corresponding hole boundary. These squares have
total area equal to that of the target rectangle, while the image
of $\mathbf K$ has area zero. Here $\Phi(\mathbf K)=\mathbf R$, and
$\Leb^2(\Phi(A))=\Gamma[H](A)$ for each Borel $A\subseteq\mathbf K$.

In the plane, the increment of the conjugate along an oriented
side of a square equals the flux across that side. Green's formula
expresses this flux as a limit of first variations of the energy.
We use this limit to define the flux on $\mathbf K$.

Let $h\in\F\cap C(\mathbf K)$ be $p_c$-harmonic in
$\mathbf Q^\circ\cap\mathbf K$. Let $F_w$ be the similarity in Section~\ref{sec:carpet-geometry}
with $\mathbf Q_w=F_w(\mathbf Q)\Subset\mathbf Q^\circ$,
and put $\mathbf K_w=F_w(\mathbf K)$.
For a side $e=[x,y]$ oriented counterclockwise along
$\partial\mathbf Q_w$, we define the flux of $h$ across $e$ by
\[
\mathcal I_{\mathbf K_w}(h;\overrightarrow{xy})
=\lim_{k\to\infty}\frac1{p_c}\left.\frac{d}{dt}
  \E\bigl((h+t\eta^w_{e,k})\circ F_w\bigr)\right|_{t=0}.
\]
The cutoffs in Lemma~\ref{lem:edge-cutoff} equal $1$ on $e$
at distance at least $3^{-k}|e|$ from the endpoints and $0$
on the other sides. Proposition~\ref{lem:edge-flux-well-defined}
gives existence of the limit and independence of these cutoffs.
Reversing the orientation changes the sign.

We call $\psi_h\in C(\mathbf Q^\circ\cap\mathbf K)$ a
\emph{conjugate} of $h$ if
\begin{equation}\label{eq:current}
    \psi_h(y)-\psi_h(x)
    =\mathcal I_{\mathbf K_w}(h;\overrightarrow{xy})
\end{equation}
for every oriented side $\overrightarrow{xy}$ of every cell square
$\mathbf Q_w\Subset\mathbf Q^\circ$.

By Lemma~\ref{cor:flux-path-independence}, the sum of the fluxes
along a grid path depends only on its endpoints. The oscillation
estimate below allows us to extend the resulting vertex values
continuously to $\mathbf Q^\circ\cap\mathbf K$.

\Needspace{12\baselineskip}
\begin{theorem}\label{lem:conjugate-continuity}
    Let $h\in\F\cap C(\mathbf K)$ be $p_c$-harmonic in
    $\mathbf Q^\circ\cap\mathbf K$. Fix an interior grid vertex $v_*$.
    \begin{enumerate}
    \setlength{\itemsep}{0pt}
    \item[\textup{(i)}]
    There is a unique conjugate $\psi_h$ of $h$ with $\psi_h(v_*)=0$.

    \item[\textup{(ii)}]
    There are constants $C>0$ and $\Lambda>1$, independent of $h$,
    such that
    \begin{equation}\label{eq:currentbound}
        \osc_{B(z,r)}\psi_h
        \le C\,\Gamma[h]\bigl(B(z,\Lambda r)\bigr)^{(p_c-1)/p_c}
    \end{equation}
    whenever $B(z,\Lambda r)\Subset\mathbf Q^\circ\cap\mathbf K$.

    \item[\textup{(iii)}]
    The function $\psi_h$ is constant on the boundary of each hole.
    Extending $\psi_h$ to each hole by its boundary value gives
    $\widetilde\psi_h\in C(\mathbf Q^\circ)$.
    \end{enumerate}
\end{theorem}

To obtain the analogue of the planar degree formula
\eqref{eq:planar-degree}, we allow the first coordinate to vary.
For $h,f\in\F$ and a Borel set $A\subseteq\mathbf K$, put
\[
\Gamma(h;f)(A)
=\frac1{p_c}\left.\frac{d}{dt}\Gamma[h+tf](A)\right|_{t=0}.
\]
This signed measure plays the role of $\det D(f,\psi_h)\,dx$.
Taking $f=h$ gives $\Gamma(h;h)=\Gamma[h]$.

Let $\widetilde f$ denote the classical harmonic extension of
$f\in\F\cap C(\mathbf K)$ to the holes and put
$\widetilde T_{h,f}=(\widetilde f,\widetilde\psi_h)$.
A grid domain is a domain in $\mathbf Q^\circ$ bounded by a
simple closed path along cell sides.

\begin{theorem}\label{thm:degree-pushforward}
    Let $\widetilde G\subseteq\mathbf Q^\circ$ be open and set
    $G=\widetilde G\cap\mathbf K$. Let $h\in\F\cap C(\mathbf K)$ be
    $p_c$-harmonic in $G$. Suppose that $\psi_h\in C(G)$ satisfies
    \eqref{eq:current} on every oriented side of each cell square
    $\mathbf Q_w\Subset\widetilde G$ and has a continuous extension
    $\widetilde\psi_h$ to $\widetilde G$ that is constant on each
    nonempty intersection of $\widetilde G$ with a hole.
    Let $\widetilde D\Subset\widetilde G$ be a grid domain and set
    $D=\widetilde D\cap\mathbf K$. For every $f\in\F\cap C(\mathbf K)$,
    \begin{equation}\label{eq:push}
    (\widetilde T_{h,f})_*(\Gamma(h;f)|_D)
    =\deg(\widetilde T_{h,f},\widetilde D,\cdot)\,\Leb^2
    \quad\text{on }\R^2\setminus\widetilde T_{h,f}(\partial\widetilde D).
    \end{equation}
\end{theorem}

Let $h_1,h_2$ satisfy the hypotheses on $h$ in
Theorem~\ref{thm:degree-pushforward}. For the pair
$(h_2-h_1,\psi_{h_2}-\psi_{h_1})$, the corresponding measure is
\[
\sigma=\Gamma(h_2;h_2-h_1)-\Gamma(h_1;h_2-h_1).
\]
By Lemma~\ref{lem:energy-measure-monotonicity}, $\sigma\ge0$ and
$\Gamma[h_2-h_1]\ll\sigma$. Together with the degree formula for
the difference map in Lemma~\ref{lem:comparison-degree}, these
properties yield the following maximum principle.

\begin{theorem}\label{lem:conjugate-maximum-principle}\label{lem:escape}
    Let $\widetilde G$ and $G$ be as in
    Theorem~\ref{thm:degree-pushforward}, and let $h_1,h_2$ satisfy
    its hypotheses on $h$ in $G$. Let $\widetilde D\subset\widetilde G$
    be a bounded domain. Suppose that $\widetilde\psi_{h_2}-
    \widetilde\psi_{h_1}$ extends continuously to $\overline{\widetilde D}$.
    \begin{enumerate}
    \setlength{\itemsep}{0pt}
    \item[\textup{(i)}] If $\widetilde D$ is an open rectangle, then
    for every $x\in\overline{\widetilde D}$,
    \[
    \min_{\partial\widetilde D}(\widetilde\psi_{h_2}-\widetilde\psi_{h_1})
    \le (\widetilde\psi_{h_2}-\widetilde\psi_{h_1})(x)
    \le \max_{\partial\widetilde D}(\widetilde\psi_{h_2}-\widetilde\psi_{h_1}).
    \]
    \item[\textup{(ii)}] Suppose $\mathbf K\setminus\widetilde D\ne\varnothing$
    and $\widetilde\psi_{h_2}-\widetilde\psi_{h_1}\ge0$ on
    $\overline{\widetilde D}$.
    If $z\in\widetilde D\cap\mathbf K$ and $\psi_{h_2}(z)=\psi_{h_1}(z)$,
    there is a compact connected set $C\subseteq\overline{\widetilde D}$
    containing $z$ and meeting $\partial\widetilde D$ such that, on $C$,
    \[
    \widetilde\psi_{h_2}-\widetilde\psi_{h_1}=0,
    \qquad
    \widetilde h_2-\widetilde h_1=h_2(z)-h_1(z).
    \]
    \end{enumerate}
\end{theorem}

We return to $H$. Write
$\mathbf K_L=\{0\}\times[0,1]$ and $\mathbf K_R=\{1\}\times[0,1]$. Set
\[
\mathcal A_0=\{f\in\F\cap C(\mathbf K): f|_{\mathbf K_L}=0,\ f|_{\mathbf K_R}=1\},
\qquad \mathcal A=\overline{\mathcal A_0}^{\,\F}.
\]
By reflecting $H$ across the sides of $\mathbf Q$, we extend
$\psi_H$ continuously to $\partial\mathbf Q$. The boundary values
determine the height of the rectangle and give degree one in its
interior. We then apply \eqref{eq:push} with $f=h=H$ on grid
domains increasing to $\mathbf Q^\circ$.

\Needspace{15\baselineskip}
\begin{theorem}\label{thm:equilibrium}\label{lem:equilibrium-hole-monotonicity}\label{lem:equilibrium-conjugate-extension}
    \begin{enumerate}
    \setlength{\itemsep}{0pt}
    \item[\textup{(i)}] There is a unique $H\in\mathcal A_0$ such that
    \begin{equation}\label{eq:equilibrium}
        \E(H)=\min_{g\in\mathcal A_0}\E(g)=\min_{g\in\mathcal A}\E(g).
    \end{equation}
    Moreover, $0<\E(H)<\infty$, and $H$ is $p_c$-harmonic with
    $0<H<1$ on $\mathbf K\setminus(\mathbf K_L\cup\mathbf K_R)$.
    \item[\textup{(ii)}] On the boundary of each hole, $H$ is
    nondecreasing along both arcs from a minimum point to a maximum point.
    \item[\textup{(iii)}] The conjugate $\widetilde\psi_H$ extends
    continuously to $\mathbf Q$.
    \item[\textup{(iv)}] Write $\psi_H=\widetilde\psi_H|_{\mathbf K}$.
    For any choice of the additive constant,
    $\psi_H(0,1)-\psi_H(0,0)=\E(H)$ and
    \[
    (H,\psi_H)_*\Gamma[H]
    =\Leb^2\big|_{[0,1]\times[\psi_H(0,0),\,\psi_H(0,1)]}.
    \]
    \end{enumerate}
\end{theorem}

Part~\textup{(iv)} determines the energy of preimages.
To obtain the area of $\Phi(A)$ in
Theorem~\ref{thm:equilibrium-fibers}\textup{(iii)}, we must
account for points of $\mathbf K\setminus A$ with the same image
as points of $A$. We use the degree formula to prove that each
fiber of $\widetilde\Phi$ is connected. For $y\in\mathbf R\setminus
\mathcal N$, the fiber meets no closed hole or cell side.
It therefore lies in one cell at each level and consists of a
single point. The estimates \eqref{eq:currentbound} and
\eqref{eq:crit-local} give $\Leb^2(\mathcal N)=0$.

\smallskip
\noindent\emph{Organization of the paper.}
Sections~\ref{sec:prelim} and~\ref{sec:critical-energy} recall
the geometry of the carpet, the critical exponent and the first
variations of the energy and its measures.
In Sections~\ref{sec:local-cutoffs} and~\ref{sec:regular} we construct
cutoffs and prove local H\"older and energy decay estimates.
These estimates give the flux across a cell side in
Section~\ref{sec:current} and the continuous conjugate in
Section~\ref{sec:conjugate-functions}.

In Section~\ref{sec:jacobian-and-degree} we approximate $\Gamma(h;f)$
by Jacobian measures of piecewise affine maps to prove
Theorem~\ref{thm:degree-pushforward}.
Section~\ref{sec:contact} applies the degree formula for differences
of conjugate pairs to prove Theorem~\ref{lem:conjugate-maximum-principle}.
In Section~\ref{sec:equilibrium-proof} we determine the boundary
values of $\psi_H$ and prove Theorem~\ref{thm:equilibrium}.
Section~\ref{sec:fibers} proves Theorem~\ref{thm:equilibrium-fibers}.
The \hyperref[app:planar]{Appendix} derives the planar flux and area formulas
starting from the Cauchy--Riemann equations.

\newpage
\section{The Sierpi\'nski carpet and the critical exponent}\label{sec:prelim}
	
	\subsection{Geometry of the carpet}\label{sec:carpet-geometry}
Recall the definition of the standard Sierpi\'nski carpet. 	
Let ${\bf Q} =[0,1]^2$. 
Set $\mathcal S =\{0,1,2\}^2\setminus\{(1,1)\}$.
For each $ i\in \mathcal S$, define
$F_i:\mathbb R^2\to\mathbb R^2$ by
$F_i(x)=(x+i)/3$.
The standard Sierpi\'nski carpet ${\bf K}$ is the unique
nonempty compact set satisfying
\[
{\bf K}=\bigcup_{i\in \mathcal S}F_i({\bf K}).
\]
	
	\subparagraph{Cells, holes, squares and vertices.}   
	
Set $\mathcal W_*=\bigcup_{n\ge0}\mathcal W_n$, where $\mathcal W_n=\mathcal S^n$ and  $\mathcal W_0=\mathcal S^0=\{\emptyset\}$. For $ w=w_1\cdots w_n\in \mathcal W_n$, put
$|w|=n$ and $F_w=F_{w_1}\circ\cdots\circ F_{w_n}$, with
$F_\emptyset=\mathrm{id}$ and $|\emptyset|=0$. 
For $w\in \mathcal W_n$, write 
$$ {\bf Q}_w=F_w({\bf Q})\ \text{and}\  {\bf K}_w=F_w({\bf K})={\bf K}\cap {\bf Q}_w.$$
The square ${\bf Q}_w$ has side length $3^{-n}$. 
We call $\mathbf K_w$ a level-$n$ cell, or an $n$-cell for short.

Let $\mathbf O=(1/3,2/3)^2$ be the central open subsquare of $\mathbf Q$.
For $w\in\mathcal W_*$, set $\mathbf O_w=F_w(\mathbf O)$.
Then $\partial\mathbf O_w\Subset\mathbf Q_w$.
The sets $\mathbf O_w$ are the connected components of
$\mathbf Q\setminus\mathbf K$. We call them the holes of $\mathbf K$.

For $n\ge0$, the level-$n$ squares, or $n$-squares, are
\[
\{[k3^{-n},(k+1)3^{-n}]\times [j3^{-n},(j+1)3^{-n}]:
   k,j\in\mathbb Z,\ 0\le k,j<3^n\}.
\]
For $w\in\mathcal W_n$, $\mathbf Q_w$ is an $n$-square and
$\overline{\mathbf O_w}$ is an $(n+1)$-square.

For a square $S$, write $V(S)=\{v_0,v_1,v_2,v_3\}$ for its vertices,
listed counterclockwise from the lower left corner. The four sides of
$S$ are $[v_i,v_{i+1}]$ for $0\le i\le3$, where $v_4=v_0$.
For distinct $v,v^\prime\in\R^2$, write
\[
[v,v^\prime]=\{tv+(1-t)v^\prime:t\in[0,1]\}=[v^\prime,v].
\]
We write $\overrightarrow{vv^\prime}$ for this segment oriented from
$v$ to $v^\prime$. We use $e$ for a side and $\vec e$ for an oriented side.

In particular, $V(\mathbf Q)=\{(0,0),(1,0),(1,1),(0,1)\}$.
We write $V(\mathbf Q_w)=F_w(V(\mathbf Q))$ and
$\mathbf V_\ast=\bigcup_{w\in\mathcal W_\ast}V(\mathbf Q_w)$.

\subparagraph{Distance and volume.}
Equip $\mathbf K$ with the Euclidean metric $|\cdot|$.
For $x\in\R^2$ and $r>0$, put
$\widetilde B(x,r)=\{z\in\R^2:|x-z|<r\}$.
For $x\in\mathbf K$, write $B(x,r)=\mathbf K\cap\widetilde B(x,r)$.

An open subset $G$ of $\mathbf K$ has the form
$G=\mathbf K\cap\widetilde G$ for some open set
$\widetilde G\subset\R^2$. If $G$ is connected, then
$\widetilde G$ can be chosen to be connected. Moreover, since
$\mathbf K$ is locally path connected, $G$ is then path connected.

Denote by $m$   the uniform self-similar
probability measure on ${\bf K}$, characterized by
$$
m=\frac18\sum_{i\in\mathcal S}m\circ F_i^{-1}.
$$
The Hausdorff dimension of $({\bf K},|\cdot|)$ is
$
d_f=\frac{\log8}{\log3}.$ The corresponding normalized 
$d_f$-Hausdorff measure coincides with $m$. 
Note that $m({\bf K}_w)=8^{-n}$ for each $n$-cell ${\bf K}_w$.

	\subparagraph{Reflections.}
	For $v=(s,t)\in\R^2$, the reflections across $x=s$ and $y=t$
	are given by
	\begin{equation}\label{eq:coordinate-reflections}
		\mathcal R_{1,v}(x,y)=(2s-x,y),\qquad
		\mathcal R_{2,v}(x,y)=(x,2t-y).
	\end{equation}
	
		\subparagraph{Grid paths and grid domains.}
A grid path is a continuous curve $\gamma:[a,b]\to\mathbf K$ that
traverses finitely many consecutive sides $[v_{i-1},v_i]$ of cell
squares $\mathbf Q_{w_i}$, $1\le i\le M$, in this order.
We require $\gamma$ to be simple, except that the endpoints may coincide.
We say that $\gamma$ joins $v_0=\gamma(a)$ to $v_M=\gamma(b)$.
It is closed if $v_M=v_0$. We denote the bounded planar domain enclosed
by a closed grid path $\gamma$ by $D_\gamma$.
A domain $\widetilde D\subset(0,1)^2$ is a grid domain if its
boundary is a closed grid path.

For any relatively open set $G\subseteq\mathbf K$, let
	\begin{equation}\label{eq:interior-words}
	\mathcal W_*^\circ(G)=\{w\in\mathcal W_*:{\bf K}_w\Subset G\},
	\qquad
	{\mathbf V}_*^\circ(G)=\bigcup_{w\in\mathcal W_*^\circ(G)}V({\bf Q}_w),
	\end{equation}
	where   $V({\bf Q}_w)$ is the set of its four
	vertices.
	
	\subparagraph{Orientation and relative sign.}
We take the counterclockwise orientation as positive on the boundary
of a square $S$ and on each closed grid path $\gamma$.
For a side $[v,v^\prime]$ of $S$, we set
$\operatorname{sgn}(\overrightarrow{vv^\prime},\partial S)=1$
if $\overrightarrow{vv^\prime}$ follows the positive orientation
of $\partial S$ and $-1$ otherwise. We define
$\operatorname{sgn}(\overrightarrow{vv^\prime},\gamma)$ in the
same way whenever $[v,v^\prime]\subset\gamma$.

\begin{lemma}\label{lem:preliminary-path-existence}
	Let $G$ be a connected and  open subset of  ${\bf K}$.  For any two vertices $v ,v^\prime \in {\mathbf V}_\ast^\circ(G)$,   there always exists
	a grid-path contained in $G$ joining $v ,v^\prime$.
\end{lemma}

	\begin{proof}
Since $G$ is a connected and open subset of ${\bf K}$, there exists
a connected open set $\widetilde G\subset\R^2$ such that
$G={\bf K}\cap\widetilde G$.	
We claim that $v$ and $v^\prime$ can be joined by a grid path in $G$.

Indeed, since $G$ is path-connected, there is a curve
$\gamma\subset G$ joining $v$ to $v^\prime$. Choose $j$ sufficiently
large that $v,v^\prime$ are level-$j$ vertices and
$3^{-j+2}\le \dist(\gamma,\partial\widetilde G)$.
Denote by $\{S_i\}_{i=1}^k$ the level-$j$ cell squares meeting
$\gamma$, indexed so that $v\in\partial S_1$ and
$v^\prime\in\partial S_k$. Since these squares cover the connected
curve $\gamma$ and intersect only along their boundaries,
$\bigcup_{i=1}^k\partial S_i$ contains a grid path joining
$v$ to $v^\prime$. Write this path as $\bigcup_{\ell=1}^m e_\ell$,
where each $e_\ell$ is an edge of some
$\mathbf Q_{w_\ell}\Subset\widetilde G$ with $w_\ell\in \mathcal W_j$.
\end{proof}

	\subparagraph{Conventions.} 
	We write $u\lesssim v$ if $u\le Cv$ with $C$ independent of
	the indices and scales under consideration, and $u\asymp v$ if
	$u\lesssim v$ and $v\lesssim u$. We write $\nu\ll\mu$ for
	absolute continuity and $d\nu/d\mu$ for the Radon--Nikodym density.
	Write \(a_+=a\vee0\), with \(\vee,\wedge\) denoting maximum and minimum.
	We write $\Leb^k$ for Lebesgue measure on $\mathbb R^k$ and $\mathcal H^1$
	for one-dimensional Hausdorff measure.

	\subsection{The critical exponent \texorpdfstring{$p_c$}{p-c}}\label{sec:carpet-notation}

	Given  two distances $\theta$ and $d$ on the  carpet ${\bf K}$,
we write $\theta\sim_{\mathrm{qs}}d$ and say that they are quasisymmetric if
there exists a homeomorphism
$\ita:[0,\infty)\to[0,\infty)$ such that
\[
\frac{\theta(x,y)}{\theta(x,z)}
\le
\ita\left(\frac{d(x,y)}{d(x,z)}\right)
\]
for all distinct $x,y,z\in {\bf K}$.
	
	The following standard estimate follows from
	\cite[Proposition~10.8]{Heinonen2001}.  We write 
	$\diam_\theta A$ as the diameter of the set $A$ with respect to $\theta$.

	\begin{lemma}
	\label{lem:qs-distortion}
	If  $\theta\sim_{\mathrm{qs}}d$, then
	for any $A\subset B\subset {\bf K}$ with
	$0<\diam_d A\le\diam_d B<\infty$,
	\[
	\frac{1}{2\ita\left(\frac{\diam_d B}{\diam_d A}\right)}
	\le
	\frac{\diam_\theta A}{\diam_\theta B}
	\le
	\ita\left(
	\frac{2\diam_d A}{\diam_d B}
	\right).
	\]
\end{lemma}
	
	The following standard consequence of
	quasisymmetry can be found in
	\cite[Chapter~14]{Heinonen2001}.    	
\begin{lemma}
	\label{lem:qs-ball-comparison}
    Assume that $d$ induces the Euclidean topology on $\mathbf K$
    and that $\theta\sim_{\mathrm{qs}}d$. Then there exist constants
	$c,C>0$, depending only on $\ita$, such that for every
	$x\in{\bf K}$ and $0<r\le\diam_d{\bf K}$, one can choose
	$y\in{\bf K}$ with $d(x,y)=r/2$ satisfying
	\[
	B_\theta(x,c\,\theta(x,y))
	\subset B_d(x,r)
	\subset B_d(x,2r)
	\subset B_\theta(x,C\,\theta(x,y)).
	\]
\end{lemma}

\begin{proof}
    Since $(\mathbf K,d)$ is compact and connected,
    \[
    \{d(x,z):z\in\mathbf K\}
    =[0,\max_{z\in\mathbf K}d(x,z)]
    \supseteq[0,\tfrac12\diam_d\mathbf K].
    \]
    Choose $y\in\mathbf K$ with $d(x,y)=r/2$. By quasisymmetry,
    \[
    \begin{aligned}
    d(x,z)\ge r
    &\ \Longrightarrow\ \theta(x,y)\le\ita(1/2)\,\theta(x,z),\\
    0<d(x,z)<2r,\quad z\ne y
    &\ \Longrightarrow\ \theta(x,z)\le\ita(4)\,\theta(x,y).
    \end{aligned}
    \]
    Take $c=1/\ita(1/2)$ and $C=1+\ita(4)$.
\end{proof}
	
	Given a  Borel regular measure
$\mu$ on ${\bf K}$, we say that $\mu$ is doubling on $({\bf K},d)$
if there exists a constant $C \ge 1$ such that
\[
0<\mu(B_d(x,2r))
\le C \,\mu(B_d(x,r))<\infty \quad\forall x\in {\bf K}, r>0.
\]
Consequently, if $\theta\sim_{\mathrm{qs}}d$ and $\mu$ is
doubling on $({\bf K},d)$,
then $\mu$ is also doubling on $({\bf K},\theta)$.
	
	Moreover,  we say $\mu$    is  Ahlfors  $s$-regular  on $({\bf K},d)$   for some $s>0$
if  there exists a constant $C \ge 1$ such that
$$ C^{-1} r^s \le  \mu(B_d(x, r))
\le  C r^s \quad\forall x\in {\bf K}, 0<r\le \diam_d {\bf K}. $$
In this case, $\mu$ is comparable to the $s$-dimensional Hausdorff measure $\mathcal H^s_d$ with respect to $d$ on ${\bf K}$.  In particular, we call that $({\bf K},d)$ is Ahlfors  $s$-regular if
$\mathcal H^s_d$ is  Ahlfors  $s$-regular with respect to $d$.

The critical exponent $p_c$ is the Ahlfors regular conformal dimension
of $(\mathbf K,|\cdot|)$, given by
\[
p_c=\arc(\mathbf K,|\cdot|)
=\inf\left\{s>0\mid
\exists\,d\sim_{\mathrm{qs}}|\cdot|
\text{ such that }(\mathbf K,d)\text{ is Ahlfors }s\text{-regular}
\right\}.
\]
It is well known that
\[
\frac{\log 5}{\log 3}
< p_c<d_f=\frac{\log 8}{\log 3};
\]
see \cite[Theorem~1.1]{Kwapisz2020} for sharper bounds.
See also \cite{Tyson2000} and \cite[Corollary~1.0.5]{KeithLaakso2004}.
Note that $({\bf K},|\cdot|)$ is Ahlfors $d_f$-regular.

Let $L=\{0\}\times[0,1]$ and $R=\{1\}\times[0,1]$.
For $n\ge1$, define the combinatorial $p_c$-modulus
between $L$ and $R$ by
\[
\operatorname{Mod}_{p_c,n}(L,R)
=\inf_{\varrho}\sum_{w\in\mathcal W_n}\varrho(w)^{p_c},
\]
where the infimum is taken over all functions
$\varrho:\mathcal W_n\to[0,\infty)$ satisfying
\[
\sum_{\substack{w\in\mathcal W_n\\ {\bf K}_w\cap\gamma\ne\varnothing}}
\varrho(w)\ge1
\]
for every curve $\gamma$ in ${\bf K}$ joining $L$ and $R$;
see \cite[Section~2.1]{BourdonKleiner2013}.

The standard Sierpi\'nski carpet satisfies the combinatorial
$p_c$-Loewner property; see
\cite[Definition~2.4, Corollary~3.7 and Theorem~4.1]
{BourdonKleiner2013}.
Since
\[
\Delta(L,R)=\operatorname{dist}(L,R)/
\min\{\diam L,\diam R\}=1,
\]
the combinatorial $p_c$-Loewner property gives
\[
\phi(1)\le \operatorname{Mod}_{p_c,n}(L,R)\le\psi(1),
\qquad n\ge1,
\]
where $\phi,\psi$ are the positive functions in the
combinatorial Loewner property.
On the other hand, by
\cite[Lemma~2.12, Theorem~8.5 and Remark~8.6]{MS},
\[
\operatorname{Mod}_{p_c,n}(L,R)
\asymp\rho(p_c)^{-n},\qquad n\ge1,
\]
with constants independent of $n$.
Consequently, $\rho(p_c)=1$.

    \newpage
	
	\section{Self-similar \texorpdfstring{$p_c$}{p-c}-energy on the carpet}\label{sec:critical-energy}

For each $n\ge1$, let $G_n=(\mathcal W_n,E_n)$ be the graph with
$
E_n=\{\{v,w\}:v,w\in\mathcal W_n,\ v\ne w,\
{\bf K}_v\cap{\bf K}_w\ne\emptyset\}.
$
For $f\in L^{p_c}({\bf K},m)$, define
\[
(M_nf)(w):=\frac{1}{m({\bf K}_w)}\int_{{\bf K}_w}f\,dm,
\qquad w\in\mathcal W_n,
\]
and the discrete $p_c$-energy by
\[
\E_{p_c}^{G_n}(M_nf)
:=\sum_{\{v,w\}\in E_n}
|(M_nf)(v)-(M_nf)(w)|^{p_c}.
\]
	
Since $\rho(p_c)=1$, the Sobolev space constructed
by Murugan and Shimizu \cite[Theorem~6.22]{MS} is given by
\[
\F:=\left\{
f\in L^{p_c}({\bf K},m):
\sup_{n\ge1}\E_{p_c}^{G_n}(M_nf)<\infty
\right\}.
\]
There exists a subsequence
$\{n_k\}_{k\ge1}$ such that
\[
\E^\Gamma
:=\mathop{\Gamma\text{-}\lim}_{k\to\infty}
\E_{p_c}^{G_{n_k}}\circ M_{n_k},
\]
where the $\Gamma$-limit is taken with respect to
the strong topology of $L^{p_c}({\bf K},m)$.

There exists a subsequence $\{N_k\}_{k\ge1}$
such that
\[
\E(f)
=\lim_{k\to\infty}\frac{1}{N_k}
\sum_{j=0}^{N_k-1}\sum_{w\in\mathcal W_j}
\E^\Gamma(f\circ F_w)\qquad\text{ for every $f\in\F$;}
\]
see \cite[Proof of Theorem~1.1, (8.14)]{MS}.
In particular,
\[
\E(f)\asymp\sup_{j\ge1}\E_{p_c}^{G_j}(M_jf)
\quad\text{and}\quad
\E(f)=\sum_{w\in\mathcal W_n}\E(f\circ F_w),
\qquad f\in\F,\ n\ge1.
\]
For $p>p_c$, Shimizu~\cite{Shimizu2024} had previously constructed
self-similar $p$-energies on the carpet.
At $p=p_c$, the self-similar energy is unique up to
multiplication by a positive constant
\cite{Yang2026}.

\begin{definition}\label{SSE}\rm
	A pair $(\E,\F)$, where
	$\F\subset L^{p_c}({\bf K},m)$ is a linear space and
	$\E:\F\to[0,\infty)$, is called a
	self-similar $p_c$-energy if the following
	conditions hold.
	
	\begin{enumerate}
		\item[\textup{(a)}]
		For every $f\in\F$ and $a\in\mathbb R$,
		$
		\E(f)=0
		\iff f\text{ is constant }m\text{-a.e.},
		$
		and
		$
		\E(f+a)=\E(f),\ 
		\E(af)=|a|^{p_c}\E(f).
		$
		
		\item[\textup{(b)}]
		The functional $\E^{1/p_c}$ is a seminorm
		on $\F$, and
		$
		\|f\|_{\F}
		=\bigl(\|f\|_{L^{p_c}({\bf K},m)}^{p_c}+\E(f)\bigr)^{1/p_c}
		$
		makes $\F$ a uniformly convex Banach space.
		
		\item[\textup{(c)}]
		The space $\F\cap C({\bf K})$ is dense in $C({\bf K})$
		with respect to $\|\cdot\|_{C({\bf K})}$
		and also dense in $\F$ with respect to $\|\cdot\|_{\F}$.
		Denote by $C({\bf K})$ the space of
		continuous functions on ${\bf K}$.
		
		\item[\textup{(d)}]
		Let $\psi$ be a rotation or reflection with $\psi({\bf Q})={\bf Q}$.
		Then $\psi({\bf K})={\bf K}$ and $\psi$ preserves $m$. For every $f\in\F$,
		$f\circ\psi\in\F$ and $\E(f\circ\psi)=\E(f)$.
		
		\item[\textup{(e)}]
		For every $f\in\F$ and $i\in\mathcal S$, we have
		$f\circ F_i\in\F$ and
		$
		\E(f)=\sum_{i\in\mathcal S}\E(f\circ F_i).
		$
		Moreover,
		$\F\cap C({\bf K})
		=\{f\in C({\bf K}):f\circ F_i\in\F,\ i\in\mathcal S\}$.
		
		\item[\textup{(f)}]
		For every $f\in\F$,
		$(f\vee0)\wedge1\in\F$ and
		$\E((f\vee0)\wedge1)\le\E(f)$.
	\end{enumerate}
\end{definition}

The coordinate function $u(x_1,x_2)=x_1$ does not belong to $\F$.
Indeed, $u\circ F_{(i,k)}=(u+i)/3$. If $u\in\F$, then
Definition~\ref{SSE}\textup{(a), (e)} gives
$0<\E(u)=8\cdot3^{-p_c}\E(u)<\infty$, contrary to
$p_c<\log 8/\log 3$ from Section~\ref{sec:carpet-notation}.

The following properties can be found in \cite{MS}.
For any $g\in\F$, denote by $\Gamma[g]$ the Borel $p_c$-energy measure on ${\bf K}$
determined by
\[
\Gamma[g]({\bf K}_w)=\E(g\circ F_w),
\qquad \forall w\in\mathcal W_*.
\]

Let $\mathcal M({\bf K})$ be the space of finite signed Borel measures
on ${\bf K}$, equipped with the total variation norm
\[
\|\nu\|_{\mathcal M({\bf K})}
=|\nu|({\bf K})
=\sup_{\mathcal P}\sum_{A\in\mathcal P}|\nu(A)|,
\]
where $\mathcal P$ ranges over the finite Borel partitions of ${\bf K}$.

For a finite signed Borel measure $\nu$ on $X$, a Borel set $A\subset X$,
and a Borel map $T:X\to Y$, write
\begin{equation}\label{pushforward}
	(\nu|_A)(E)=\nu(E\cap A),
	\qquad
	(T_*\nu)(E)=\nu(T^{-1}(E)),
\end{equation}
where $E$ is a Borel set in $X$ and $Y$, respectively.

\begin{theorem}\label{thm:energy-properties}
	The following properties hold.
	
	\begin{enumerate}
		\item[\textup{(i)}]
		For every $f\in\F$ and Lipschitz function
		$\phi:\mathbb R\to\mathbb R$,
		\[
		\E(\phi\circ f)\le\Lip(\phi)^{p_c}\E(f),
		\qquad
		\left\|f-\int_{{\bf K}} f\,dm\right\|_{L^{p_c}(m)}^{p_c}
		\lesssim\E(f).
		\]
		
		\item[\textup{(ii)}]
		For every $f\in\F$, $w\in \mathcal W_*$, and
		Borel set $A\subset {\bf K}$,
		\begin{equation}\label{eq:restriction}
			\Gamma[f](F_wA)
			=\Gamma[f\circ F_w](A),\qquad
			\Gamma[f]({\bf K}\cap\partial {\bf Q}_w)=0.
		\end{equation}
		
		\item[\textup{(iii)}]
		For every Borel set $A\subset {\bf K}$, the map
		$f\mapsto\Gamma[f](A)^{1/p_c}$ is a seminorm
		on $\F$. In particular, for $f,g\in\F$ and $a\in\mathbb R$,
		\begin{equation}\label{eq:energy-measure-seminorm}
			\begin{gathered}
				\Gamma[f+g](A)^{1/p_c}
				\le\Gamma[f](A)^{1/p_c}+\Gamma[g](A)^{1/p_c},\qquad
				\Gamma[af](A)^{1/p_c}
				=|a|\Gamma[f](A)^{1/p_c}.
			\end{gathered}
		\end{equation}
		
		\item[\textup{(iv)}]
		For every $f,g\in\F$ and Borel set $A\subset {\bf K}$,
		the localized Clarkson inequality gives
		\[
		\Gamma[f+g](A)+\Gamma[f-g](A)
		\ge
		2\left(
		\Gamma[f](A)^{1/(p_c-1)}
		+\Gamma[g](A)^{1/(p_c-1)}
		\right)^{p_c-1}.
		\]
		
		\item[\textup{(v)}]
		If $f,g\in\F\cap L^\infty({\bf K},m)$, then $fg\in\F$ and
		\[
		\E(fg)^{1/p_c}
		\le
		\|f\|_{L^\infty({\bf K},m)}\E(g)^{1/p_c}
		+\|g\|_{L^\infty({\bf K},m)}\E(f)^{1/p_c}.
		\]
		
		\item[\textup{(vi)}]
		Suppose that $f,g\in\F\cap C({\bf K})$ and that $f-g$
		is constant on a Borel set $A\subset {\bf K}$.
		Then $\Gamma[f-g](A)=0$.
		In particular, $\Gamma[f](\{f=c\})=0$
		for every $c\in\mathbb R$.
		
		\item[\textup{(vii)}]
		For every $f,g\in\F$, we have
		\begin{equation}\label{eq:tv-energy}
			\|\Gamma[f]-\Gamma[g]\|_{\mathcal M({\bf K})}
			\le p_c\left(
			\E(f)^{(p_c-1)/p_c}
			+\E(g)^{(p_c-1)/p_c}
			\right)\E(f-g)^{1/p_c}.
		\end{equation}
	\end{enumerate}
\end{theorem}

\begin{proof}
	\noindent\textup{(i)}
	The first inequality follows from
	\cite[Theorem~1.2(iii)]{MS}.
	The Poincar\'e inequality follows from
	\cite[Theorem~1.5]{MS} by taking a ball containing ${\bf K}$.
	
	\smallskip
	\noindent\textup{(ii)}
	By \cite[Remark~8.23]{MS}, we have
	$\Gamma[g]({\bf K}\cap\partial {\bf Q})=0$ for every $g\in\F$.
	Since $\rho(p_c)=1$, the self-similarity of energy
	measures in \cite[Theorem~1.2(iv)]{MS} gives
	\[
	\Gamma[f]
	=\sum_{v\in \mathcal W_n}(F_v)_*\Gamma[f\circ F_v],
	\qquad n\ge1.
	\]
	Fix $w\in \mathcal W_n$.
	For every $v\in \mathcal W_n\setminus\{w\}$, we have
	\[
	F_v^{-1}({\bf K}_v\cap {\bf K}_w)\subset {\bf K}\cap\partial {\bf Q}.
	\]
	Consequently,
	\[
	\Gamma[f\circ F_v]
	\bigl(F_v^{-1}(F_w(A))\bigr)=0.
	\]
	It follows that
	\[
	\begin{aligned}
		\Gamma[f](F_w(A))
		=\sum_{v\in \mathcal W_n}\Gamma[f\circ F_v]
		\bigl(F_v^{-1}(F_w(A))\bigr)
		=\Gamma[f\circ F_w](A).
	\end{aligned}
	\]
	Taking $A={\bf K}\cap\partial {\bf Q}$, we obtain
	\[
	\Gamma[f]({\bf K}\cap\partial {\bf Q}_w)
	=\Gamma[f\circ F_w]({\bf K}\cap\partial {\bf Q})=0.
	\]
	The case $w=\emptyset$ follows directly from
	$F_\emptyset=\mathrm{id}$ and
	\cite[Remark~8.23]{MS}.
	
	\smallskip
	\noindent\textup{(iii)}
	This follows directly from \cite[Theorem~1.2(ii)]{MS}.
	
	\smallskip
	\noindent\textup{(iv)}
	By the remark following \cite[Theorem~1.2]{MS},
	for every Borel set $A\subset {\bf K}$, the $p_c$-energy
	form $(\Gamma[\cdot](A),\F)$ satisfies the
	generalized $p_c$-contraction property.
	Since $1<p_c<2$, the desired inequality follows
	from the $p_c$-Clarkson inequality in \cite[Section~2]{KS}.
	
	\smallskip
	\noindent\textup{(v)}
	By the remark following \cite[Theorem~1.1]{MS},
	the energy form $(\E,\F)$ satisfies the generalized
	$p_c$-contraction property.
	The desired estimate follows from
	\cite[Proposition~2.3(d)]{KS}.
	
	\smallskip
	\noindent\textup{(vi)}
	Since $f-g$ is constant on $A$, the strong locality
	in \cite[Theorem~1.2(vi)]{MS}, applied to $f-g$
	and the zero function, gives
	\[
	\Gamma[f-g](A)=\Gamma[0](A)=0.
	\]
	Taking $g=0$ and $A=\{f=c\}$ gives
	$\Gamma[f](\{f=c\})=0$.
	
	\smallskip
	\noindent\textup{(vii)}
	By \textup{(iii)}, for every Borel set $A\subset {\bf K}$,
	\[
	\left|\Gamma[f](A)^{1/p_c}
	-\Gamma[g](A)^{1/p_c}\right|
	\le\Gamma[f-g](A)^{1/p_c}.
	\]
	Using $|a^{p_c}-b^{p_c}|
	\le p_c(a^{p_c-1}+b^{p_c-1})|a-b|$
	for $a,b\ge0$, we obtain
	\[
	\begin{aligned}
		|\Gamma[f](A)-\Gamma[g](A)|
		&\le p_c\left(
		\Gamma[f](A)^{(p_c-1)/p_c}
		+\Gamma[g](A)^{(p_c-1)/p_c}
		\right)\times\Gamma[f-g](A)^{1/p_c}.
	\end{aligned}
	\]
	Let $\mathcal P$ be a finite Borel partition of ${\bf K}$.
	Summing the above inequality over $A\in\mathcal P$
	and applying H\"older's inequality, we obtain
	\[
	\begin{aligned}
		\sum_{A\in\mathcal P}
		|\Gamma[f](A)-\Gamma[g](A)|
		&\le p_c\left[
		\left(\sum_{A\in\mathcal P}\Gamma[f](A)\right)^{(p_c-1)/p_c}
		+\left(\sum_{A\in\mathcal P}\Gamma[g](A)\right)^{(p_c-1)/p_c}
		\right]\\
		&\qquad\quad\times
		\left(\sum_{A\in\mathcal P}\Gamma[f-g](A)\right)^{1/p_c}\\
		&\quad=p_c\left(
		\E(f)^{(p_c-1)/p_c}
		+\E(g)^{(p_c-1)/p_c}
		\right)\E(f-g)^{1/p_c}.
	\end{aligned}
	\]
	Taking the supremum over all finite Borel
	partitions $\mathcal P$ of ${\bf K}$ gives
	\eqref{eq:tv-energy}.
\end{proof}

Given any $w\in \mathcal W_n$, define
\[
\F({\bf K}_w)
=\{g\in L^{p_c}({\bf K}_w,m):g\circ F_w\in\F\},
\qquad
\E_{{\bf K}_w}(g)=\E(g\circ F_w).
\]
In particular,
$
\Gamma[f]({\bf K}_w)=\E_{{\bf K}_w}(f|_{{\bf K}_w}).
$
For $\mathcal W_n'\subset \mathcal W_n$, let $P=\bigcup_{w\in\mathcal W_n'}{\bf Q}_w$. For a function $g$ on $P\cap {\bf K}$,
write $g\in\F(P\cap {\bf K})$ if $g|_{{\bf K}_w}\in\F({\bf K}_w)$ for every $w\in\mathcal W_n'$.
Set
\begin{equation}\label{eq:cell-union-energy}
	\E_P(g)=\sum_{w\in\mathcal W_n'}\E_{{\bf K}_w}(g|_{{\bf K}_w}).
\end{equation}

For $g\in\F({\bf K}_w)$, define the local energy measure
$\Gamma_{{\bf K}_w}[g]$ by
\[
\Gamma_{{\bf K}_w}[g](A)
:=\Gamma[g\circ F_w](F_w^{-1}(A)),
\qquad A\subset {\bf K}_w\ \text{Borel}.
\]

This follows from \cite[Proposition~2.3(c) and Remark~8.20]{KS}.
\begin{lemma}\label{lem:energy-max}
	Let $w\in \mathcal W_*$ and let $f,g\in\F({\bf K}_w)\cap C({\bf K}_w)$.
	Then $f\vee g,f\wedge g\in\F({\bf K}_w)\cap C({\bf K}_w)$ and
	\[
	\E_{{\bf K}_w}(f\vee g)+\E_{{\bf K}_w}(f\wedge g)
	\le \E_{{\bf K}_w}(f)+\E_{{\bf K}_w}(g).
	\]
\end{lemma}

\subsection{First variations of self-similar \texorpdfstring{$p_c$}{p-c}-energy}\label{sec:energy-variation}

For the following existence of   the first variations
of $p_c$-energy measures, we refer to
\cite[Definition~4.4 and Theorems~4.5--4.6]{KS}.

\begin{definition}\label{def:energy-variation}\rm
	Let $h,f\in\F$.
	The first variation of the $p_c$-energy measure
	at $h$ in the direction $f$ is the finite
	signed Borel measure $\Gamma(h;f)$ on ${\bf K}$
	defined by
	\[
	\Gamma(h;f)(A)
	=
	\left.\frac1{p_c}\frac{d}{dt}\right|_{t=0}
	\Gamma[h+tf](A)\quad\text{for every Borel set $A\subset {\bf K}$.}
	\]
	We further set $\E(h;f)=\Gamma(h;f)({\bf K})$.

	Given $w\in \mathcal W_*$ and  $g\in\F({\bf K}_w)\cap C({\bf K}_w)$,
	set $$\E_{{\bf K}_w}(h;g)=\E(h\circ F_w;g\circ F_w)
	=\left.\frac{1}{p_c}\frac{d}{dt}\E((h+tg)\circ F_w)\right|_{t=0}.$$
\end{definition}

Observe that
$\Gamma(h;h)=\Gamma[h]$ and
$\E(h;h)=\E(h)$ for any $h\in\mathcal F$.
For a Borel set $A\subset\R^2$, we use $\Gamma[h](A)$ and
$\Gamma(h;f)(A)$ for the values on $A\cap {\bf K}$.

\begin{lemma}\label{lem:energy-calculus}
	Let $h,f,g\in\F$, and let $A\subset {\bf K}$ be Borel.
	
	\begin{enumerate}
		\item[\textup{(i)}]
		The map $\Gamma(h;\cdot)$ is linear. For $t\in\mathbb R$,
		we have $\Gamma(th;f)=J_{p_c}(t)\Gamma(h;f)$, where
		\[
		J_{p_c}(t)=|t|^{p_c-2}t \quad\text{for }t\ne0,
		\qquad J_{p_c}(0)=0.
		\]
		For every $w\in \mathcal W_*$, the first variation satisfies
		\begin{equation}\label{eq:mixed-restriction}
			\Gamma(h;g)(F_w(A))
			=\Gamma(h\circ F_w;g\circ F_w)(A).
		\end{equation}
		Moreover, $|\Gamma(h;g)|({\bf K}\cap\partial {\bf Q}_w)=0$.
		
		\item[\textup{(ii)}]
		If $h,f,g\in\F\cap C({\bf K})$, then the product rule gives
		\[
		\Gamma(h;fg)=f\,\Gamma(h;g)+g\,\Gamma(h;f).
		\]
		For $\phi\in C^1(\mathbb R)$, the chain rules give
		\[
		\Gamma(h;\phi\circ f)=(\phi'\circ f)\Gamma(h;f)
		\quad\text{and}\quad
		\Gamma(\phi\circ h;f)=J_{p_c}(\phi'\circ h)\Gamma(h;f).
		\]
		
		\item[\textup{(iii)}]
		For every bounded nonnegative Borel function $\varphi$ on ${\bf K}$,
		the weighted H\"older inequality gives
		\[
		\int_{{\bf K}}\varphi\,d|\Gamma(f;g)|
		\le
		\left(\int_{{\bf K}}\varphi\,d\Gamma[f]\right)^{(p_c-1)/p_c}
		\left(\int_{{\bf K}}\varphi\,d\Gamma[g]\right)^{1/p_c}.
		\]
		In particular,
		\[
		|\Gamma(h;f)|(A)
		\le\Gamma[h](A)^{(p_c-1)/p_c}\Gamma[f](A)^{1/p_c}.
		\]
		
		\item[\textup{(iv)}]
		Suppose that $h,g\in\F\cap C({\bf K})$ and that $h-g$ is constant
		on $A$. Then
		\[
		\Gamma(h;f)|_A=\Gamma(g;f)|_A
		\quad\text{and}\quad
		\Gamma(f;h)|_A=\Gamma(f;g)|_A.
		\]
		
		\item[\textup{(v)}]
		We have
		\[
		\|\Gamma(f;h)-\Gamma(g;h)\|_{\mathcal M({\bf K})}
		\lesssim
		\E(f-g)^{(p_c-1)/p_c}\E(h)^{1/p_c}.
		\]
	\end{enumerate}
\end{lemma}

\begin{proof}
	\noindent\textup{(i)}
	The linearity and homogeneity follow from
	\cite[Theorems~4.5--4.6]{KS}.
	Since $\rho(p_c)=1$, applying \eqref{eq:restriction} to $h+sg$
	gives
	\[
	\Gamma[h+sg](F_w(A))
	=\Gamma[h\circ F_w+s(g\circ F_w)](A).
	\]
	Differentiating at $s=0$ and dividing by $p_c$ gives
	\eqref{eq:mixed-restriction}. For every Borel set
	$B\subset {\bf K}\cap\partial {\bf Q}_w$, \eqref{eq:restriction} also gives
	$\Gamma[h+sg](B)=0$ for every $s\in\mathbb R$.
	Differentiating at $s=0$ gives $\Gamma(h;g)(B)=0$.
	Since this holds for every such $B$, we have
	$|\Gamma(h;g)|({\bf K}\cap\partial {\bf Q}_w)=0$.
	
	\smallskip
	\noindent\textup{(ii)}
	The product rule follows from \cite[Theorem~4.15(b)]{KS},
	and the chain rules follow from \cite[Theorem~5.12]{KS}.
	
	\smallskip
	\noindent\textup{(iii)}
	Apply \cite[Proposition~4.8, (4.13)]{KS} with weights
	$\varphi^{(p_c-1)/p_c}$ and $\varphi^{1/p_c}$.
	The estimate on $A$ follows by taking $\varphi=\mathbf1_A$.
	
	\smallskip
	\noindent\textup{(iv)}
	By Theorem~\ref{thm:energy-properties}(vi),
	$\Gamma[h-g](A)=0$.
	For every Borel set $B\subset A$, we have $\Gamma[h-g](B)=0$.
	By the seminorm property in
	Theorem~\ref{thm:energy-properties}(iii), for $s\in\mathbb R$,
	\[
	\Gamma[h+sf](B)=\Gamma[g+sf](B)
	\quad\text{and}\quad
	\Gamma[f+sh](B)=\Gamma[f+sg](B).
	\]
	Differentiating these identities at $s=0$ gives the two
	restriction identities.
	
	\smallskip
	\noindent\textup{(v)}
	By the definition of the total variation norm and H\"older's
	inequality, it suffices to prove, for every Borel set $A\subset {\bf K}$,
	\begin{equation}\label{eq:mixed-pointwise-difference}
		|(\Gamma(f;h)-\Gamma(g;h))(A)|
		\lesssim \Gamma[f-g](A)^{(p_c-1)/p_c}\Gamma[h](A)^{1/p_c}.
	\end{equation}
	
	Fix a Borel set $A\subset\mathbf K$. Since $1<p_c<2$,
by Jensen's inequality and Theorem~\ref{thm:energy-properties}
\textup{(iv)} applied to $(u+v)/2$ and $(u-v)/2$, we have
\[
\begin{aligned}
\frac{\Gamma[u+v](A)+\Gamma[u-v](A)}{2}
&\le
\left(
\frac{\Gamma[u+v](A)^{1/(p_c-1)}
     +\Gamma[u-v](A)^{1/(p_c-1)}}{2}
\right)^{p_c-1}\\
&\le \Gamma[u](A)+\Gamma[v](A),
\end{aligned}
\]
where we used \eqref{eq:energy-measure-seminorm} in the
last inequality. Thus
\begin{equation}\label{eq:mixed-clarkson-upper}
    \Gamma[u+v](A)+\Gamma[u-v](A)
    \le 2\Gamma[u](A)+2\Gamma[v](A),
    \qquad u,v\in\F.
\end{equation}

By \eqref{eq:energy-measure-seminorm}, the map
$u\mapsto\Gamma[u](A)$ is convex. Hence, for every $t>0$,
Definition~\ref{def:energy-variation} and \textup{(i)} give
\[
\begin{aligned}
 p_ct\,\Gamma(f;h)(A)
 \le \Gamma[f+th](A)-\Gamma[f](A),\quad
-p_ct\,\Gamma(g;h)(A)
 \le \Gamma[g-th](A)-\Gamma[g](A).
\end{aligned}
\]
Adding the above two inequalities and using
\eqref{eq:mixed-clarkson-upper}, we obtain
\[
\begin{aligned}
&p_ct\bigl(\Gamma(f;h)-\Gamma(g;h)\bigr)(A)\\
&\quad\le \Gamma[f+th](A)+\Gamma[g-th](A)
          -\Gamma[f](A)-\Gamma[g](A)\\
&\quad\le 2\Gamma\left[\frac{f+g}{2}\right](A)
         +2\Gamma\left[\frac{f-g}{2}+th\right](A)
         -\Gamma[f](A)-\Gamma[g](A)\\
&\quad\le 2\Gamma\left[\frac{f-g}{2}+th\right](A),
\end{aligned}
\]
where the last inequality follows from convexity.

Replacing $h$ by $-h$ and using
\eqref{eq:energy-measure-seminorm}, we have
\[
p_ct\bigl|(\Gamma(f;h)-\Gamma(g;h))(A)\bigr|
\le 2\left(
\frac12\Gamma[f-g](A)^{1/p_c}
+t\Gamma[h](A)^{1/p_c}
\right)^{p_c}.
\]
If $\Gamma[h](A)=0$, then
$\Gamma(f;h)(A)=\Gamma(g;h)(A)=0$ by \textup{(iii)}.
If $\Gamma[f-g](A)=0$, dividing both sides by $t$
and letting $t\downarrow0$ gives the desired estimate.

Otherwise, taking
\[
t=\frac{\Gamma[f-g](A)^{1/p_c}}
       {2\Gamma[h](A)^{1/p_c}},
\]
we obtain
\[
\bigl|(\Gamma(f;h)-\Gamma(g;h))(A)\bigr|
\le \frac4{p_c}
\Gamma[f-g](A)^{(p_c-1)/p_c}\Gamma[h](A)^{1/p_c}.
\]
This proves \eqref{eq:mixed-pointwise-difference}.
	
	For any finite Borel partition $\mathcal P$ of ${\bf K}$,
	\eqref{eq:mixed-pointwise-difference} and H\"older's inequality give
	\[
	\begin{aligned}
		\sum_{A\in\mathcal P}|(\Gamma(f;h)-\Gamma(g;h))(A)|
		&\lesssim
		\left(\sum_{A\in\mathcal P}\Gamma[f-g](A)\right)^{(p_c-1)/p_c}
		\left(\sum_{A\in\mathcal P}\Gamma[h](A)\right)^{1/p_c}\\
		&=\E(f-g)^{(p_c-1)/p_c}\E(h)^{1/p_c}.
	\end{aligned}
	\]
	Take the supremum over $\mathcal P$.
\end{proof}

\begin{lemma}\label{lem:energy-measure-monotonicity}
	Let $f,g\in\F$. The measure
	$\Gamma(f;f-g)-\Gamma(g;f-g)$ is nonnegative. Moreover, for every Borel set $D\subset{\bf K}$,
\[
\Gamma[f-g](D)
\lesssim
[\E(f)+\E(g)]^{2-p_c}
\bigl[\Gamma(f;f-g)(D)-\Gamma(g;f-g)(D)\bigr]^{p_c-1}.
\]
\end{lemma}

\begin{proof}
    Let $D\subset{\bf K}$ be a Borel set.
    By \eqref{eq:energy-measure-seminorm}, the map
    $u\mapsto\Gamma[u](D)$ is convex.
    Hence, by Definition~\ref{def:energy-variation},
    $$
    \Gamma\left[\frac{f+g}{2}\right](D)-\Gamma[f](D)
    \ge -\frac{p_c}{2}\Gamma(f;f-g)(D)$$ and $$
    \Gamma\left[\frac{f+g}{2}\right](D)-\Gamma[g](D)
    \ge \frac{p_c}{2}\Gamma(g;f-g)(D).
    $$
    Adding the above two inequalities and using convexity again,
    we obtain
    \begin{equation}\label{eq:convexity-gap}
        0\le
        \frac{\Gamma[f](D)+\Gamma[g](D)}{2}
        -\Gamma\left[\frac{f+g}{2}\right](D)
        \le\frac{p_c}{4}
        \bigl(\Gamma(f;f-g)-\Gamma(g;f-g)\bigr)(D).
    \end{equation}
    In particular,
    $\Gamma(f;f-g)-\Gamma(g;f-g)\ge0$.
	
	For the energy bound, apply Theorem~\ref{thm:energy-properties}(iv)
	to $(f+g)/2$ and $(f-g)/2$. The mean value theorem then gives
	\[
	\begin{aligned}
		\Gamma[(f-g)/2](D)^{1/(p_c-1)}
		&\le \left(\frac{\Gamma[f](D)+\Gamma[g](D)}2\right)^{1/(p_c-1)}
		-\Gamma[(f+g)/2](D)^{1/(p_c-1)}\\
		&\le \frac{[\E(f)+\E(g)]^{(2-p_c)/(p_c-1)}}{p_c-1}
		\left(\frac{\Gamma[f](D)+\Gamma[g](D)}2-\Gamma[(f+g)/2](D)\right).
	\end{aligned}
	\]
	By \eqref{eq:convexity-gap} and homogeneity in
	\eqref{eq:energy-measure-seminorm},
	\[
	\Gamma[f-g](D)
	\lesssim [\E(f)+\E(g)]^{2-p_c}
	\bigl[(\Gamma(f;f-g)-\Gamma(g;f-g))(D)\bigr]^{p_c-1}.
	\]
\end{proof}

	\newpage \section{A local Poincar\'e inequality and cutoff functions}\label{sec:local-cutoffs}
For a Borel set $E\subseteq\mathbf K$ with $m(E)>0$, write
$h_E=\fint_E h\,dm$. We shall need the local Poincar\'e inequality
with dilation factor $2$.
	\begin{lemma}\label{lem:local-poincare}
		We have
		\begin{equation}\label{eq:local}
			\fint_{B(z,r)}|h-h_{B(z,r)}|^{p_c}\,dm
			\lesssim
			\Gamma[h](B(z,2r))
		\end{equation}
		for every $h\in\F$ and any ball $B(z,r)\subset \mathbf K$.
	\end{lemma}
\begin{proof}
    For $r>\diam\mathbf K$, the assertion follows from
    Theorem~\ref{thm:energy-properties}\textup{(i)}, since
    $B(z,r)=\mathbf K$. Let $0<r\le\diam\mathbf K$.
    Since $\rho(p_c)=1$, \cite[Theorem~1.4]{MS} gives
    $d_{\mathrm w}(p_c)=\log(8\rho(p_c))/\log 3=d_f$.
    By \cite[Theorem~8.21]{MS} and the $d_f$-regularity of $m$,
    there is a fixed $A\ge1$ such that
    \[
    \fint_{B(x,t)}|h-h_{B(x,t)}|^{p_c}\,dm
    \lesssim\Gamma[h](B(x,At)),\qquad 0<t\le\diam\mathbf K.
    \]
    Put $s=r/(8A)$. For $x\in B(z,r)$, replace each chord of a hole
    in $[z,x]$ by a shorter arc of its boundary. The resulting path
    $\gamma$ in $\mathbf K$ has length at most $2|x-z|$. For $a\in\gamma$,
    \[
    2|a-z|\le |a-z|+|a-x|+|x-z|\le3|x-z|<3r.
    \]
    Thus $B(a,2As)\subset B(z,2r)$. If $a,b\in\gamma$ and
    $|a-b|<s$, then $B(b,s)\subset B(a,2s)$. By doubling and
    the Poincar\'e inequality at radius $2s$,
    \[
    |h_{B(a,s)}-h_{B(b,s)}|^{p_c}
    \lesssim\fint_{B(a,2s)}|h-h_{B(a,2s)}|^{p_c}\,dm
    \lesssim\Gamma[h](B(z,2r)).
    \]
    Divide $\gamma$ into at most $1+\lceil 2r/s\rceil$ arcs of
    length less than $s$. Summing the differences of the averages
    and applying the Poincar\'e inequality on $B(x,s)$ gives
    \[
    \fint_{B(x,s)}|h-h_{B(z,s)}|^{p_c}\,dm
    \lesssim\Gamma[h](B(z,2r)).
    \]
    By doubling, a bounded number of these balls cover $B(z,r)$.
    Summing and using Jensen's inequality, we obtain
    \[
    \fint_{B(z,r)}|h-h_{B(z,r)}|^{p_c}\,dm
    \lesssim\fint_{B(z,r)}|h-h_{B(z,s)}|^{p_c}\,dm
    \lesssim\Gamma[h](B(z,2r)).
    \qedhere
    \]
\end{proof}
	\begin{lemma}\label{lem:zero-boundary-poincare}
		Let $z\in \mathbf K$ and $0<r\le1/8$. If $f\in\F$ and $f=0$ $m$-a.e.\
		on $\mathbf K\setminus B(z,r)$, then
		\[
		\int_{B(z,r)}|f|^{p_c}\,dm\lesssim r^{d_f}\E(f).
		\]
	\end{lemma}
	
	\begin{proof}
	Since $\mathbf K$ is connected and $8r\le\diam \mathbf K$, choose $x\in \mathbf K$
	with $|x-z|=4r$. Then
	$B(x,r)\subset B(z,8r)\setminus B(z,r)$, so
	$f=0$ $m$-a.e.\ on $B(x,r)$.
	Hence the integrand $|f-f_{B(z,8r)}|^{p_c}$ equals the constant
	$|f_{B(z,8r)}|^{p_c}$ $m$-a.e.\ on $B(x,r)$.
	By $d_f$-regularity, $m(B(z,8r))\lesssim m(B(x,r))$, and thus
	\[
	m(B(z,8r))\,|f_{B(z,8r)}|^{p_c}
	\lesssim m(B(x,r))\,|f_{B(z,8r)}|^{p_c}
	=\int_{B(x,r)} |f-f_{B(z,8r)}|^{p_c}\,dm.
	\]
	It follows that
	\[
	\begin{aligned}
		\int_{B(z,r)} |f|^{p_c}\,dm
		&\lesssim \int_{B(z,r)} |f-f_{B(z,8r)}|^{p_c}\,dm
		+m(B(z,r))\,|f_{B(z,8r)}|^{p_c}\\
		&\lesssim \int_{B(z,8r)} |f-f_{B(z,8r)}|^{p_c}\,dm.
	\end{aligned}
	\]
	By \eqref{eq:local} and $\Gamma[f](\mathbf K)=\E(f)$,
	\[
	\int_{B(z,8r)} |f-f_{B(z,8r)}|^{p_c}\,dm
	\lesssim m(B(z,8r))\,\E(f)
	\lesssim r^{d_f}\E(f).
	\]
\end{proof}

	\begin{definition}\label{def:cutoff}\rm
		Let $A\subset G\subset \mathbf K$, where $A$ is compact
		and $G$ is relatively open in $\mathbf K$.
		A function $\varphi\in\F\cap C(\mathbf K)$ is called
		an $(A,G)$-\emph{cutoff function} if
		\[
		0\le\varphi\le1,\qquad
		\varphi|_A=1,\qquad
		\supp\varphi\Subset G.
		\]
	\end{definition}
	
	The Euclidean cutoff estimate follows from the capacity upper bound
in \cite[Theorem~1.5]{MS}. The corresponding estimate for a
quasisymmetric metric follows by a covering argument.

\begin{lemma}\label{lem:cutoff}
	\textup{(i)} For every $z\in \mathbf K$ and $0<r<R\le1$, there exists
	a $(\overline{B(z,r)},B(z,R))$-cutoff function
	$\varphi\in\F\cap C(\mathbf K)$ satisfying $\E(\varphi)\lesssim1$,
	where the implicit constant depends only on $R/r$.

	\textup{(ii)} If $d$ is a distance on $\mathbf K$ that is quasisymmetric to
	$|\cdot|$ with distortion $\eta$, then for every $z\in \mathbf K$
	and $0<r<R\le\diam_d \mathbf K$, there exists a
	$(\overline{B_d(z,r)},B_d(z,R))$-cutoff function
	$\varphi\in\F\cap C(\mathbf K)$ satisfying $\E(\varphi)\lesssim1$,
	where the implicit constant depends only on $\eta$ and $R/r$.
\end{lemma}

\begin{proof}
	\noindent\textup{(i)}
	Set $a=(R-r)/4$. By Euclidean doubling, there are
	$z_1,\ldots,z_M\in\overline{B(z,r)}$ such that
	\[
	\overline{B(z,r)}\subset\bigcup_{i=1}^M B(z_i,a),
	\qquad
	M\lesssim (1+r/a)^2.
	\]
	Since $d_{\mathrm w}(p_c)=d_f$, the capacity upper bound in
	\cite[Theorem~1.5]{MS} gives $\varphi_i\in\F\cap C(\mathbf K)$ with
	\[
	0\le\varphi_i\le1,\qquad
	\varphi_i|_{B(z_i,a)}=1,\qquad
	\supp\varphi_i\subset B(z_i,2a)\subset B(z,R),
	\qquad
	\E(\varphi_i)\lesssim1.
	\]
	Thus $\varphi=\max_{1\le i\le M}\varphi_i$ is a
	$(\overline{B(z,r)},B(z,R))$-cutoff. By
	Lemma~\ref{lem:energy-max},
	\[
	\E(\varphi)\le\sum_{i=1}^M\E(\varphi_i)\lesssim M,
	\]
	where $M$ is bounded in terms of $R/r$ alone.

	\medskip
	\noindent\textup{(ii)}
If $B_d(z,R)=\mathbf K$, take $\varphi\equiv1$. Otherwise, set
\[
\delta=\operatorname{dist}_{|\cdot|}
\bigl(\overline{B_d(z,r)},\mathbf K\setminus B_d(z,R)\bigr)>0.
\]
By \textup{(i)} and Lemma~\ref{lem:energy-max}, it suffices to find
$z_1,\ldots,z_M\in\overline{B_d(z,r)}$ such that
\[
\overline{B_d(z,r)}\subset\bigcup_{i=1}^M B(z_i,\delta/4),
\qquad
B(z_i,\delta/2)\subset B_d(z,R),
\qquad
M\lesssim1,
\]
where the implicit constant depends only on $\eta$ and $R/r$.

Choose a maximal $\delta/4$-separated set
$\{z_1,\ldots,z_M\}\subset\overline{B_d(z,r)}$.
By maximality,
\[
\min_{1\le i\le M}|u-z_i|<\delta/4
\qquad\text{for every }u\in\overline{B_d(z,r)}.
\]
This gives the first inclusion. The second follows from
\[
\operatorname{dist}_{|\cdot|}(z_i,\mathbf K\setminus B_d(z,R))
\ge\delta>\delta/2.
\]

To bound $M$, choose $x\in\overline{B_d(z,r)}$ and
$y\in \mathbf K\setminus B_d(z,R)$ with $|x-y|=\delta$.
For $z_i\ne x$, quasisymmetry gives
\[
\frac{R-r}{2r}
\le \frac{d(x,y)}{d(x,z_i)}
\le \eta\!\left(\frac{\delta}{|x-z_i|}\right).
\]
Thus, for every $i$,
\[
|x-z_i|\le\frac{\delta}{\eta^{-1}\!\left((R-r)/(2r)\right)}.
\]
The open Euclidean disks of radius $\delta/8$ centered at the $z_i$
are pairwise disjoint. Comparing their areas with that of the disk
centered at $x$ gives
\[
M\pi(\delta/8)^2
\le
\pi\left(
\frac{\delta}{\eta^{-1}\!\left((R-r)/(2r)\right)}
+\frac{\delta}{8}
\right)^2,
\qquad
M\le
\left(1+\frac{8}{\eta^{-1}\!\left((R-r)/(2r)\right)}\right)^2.
\]

Since $\delta/2\le\operatorname{diam}_{|\cdot|}\mathbf K/2<1$,
\textup{(i)} gives a
$(\overline{B(z_i,\delta/4)},B(z_i,\delta/2))$-cutoff
$\varphi_i\in\F\cap C(\mathbf K)$ with $\E(\varphi_i)\lesssim1$.
Then $\varphi=\max_{1\le i\le M}\varphi_i$ is a
$(\overline{B_d(z,r)},B_d(z,R))$-cutoff. By
Lemma~\ref{lem:energy-max},
\[
\E(\varphi)\le\sum_{i=1}^M\E(\varphi_i)\lesssim M\lesssim1.
\]
\end{proof}

	 Let $r>0$. A set $V\subset \mathbf K$ is $r$-separated if
$|u-v|\ge r$ for all distinct $u,v\in V$.
We call $V$ a maximal $r$-net if it is $r$-separated and
no point of $\mathbf K\setminus V$ can be added while keeping this property.
Thus every point of $\mathbf K$ is less than $r$ away from some point of $V$.
In particular,
\[
\mathbf K=\bigcup_{u\in V}B(u,r).
\]
The following partition of unity with controlled energy
	follows from \cite[Lemma~6.26]{MS}, where $\rho(p_c)=1$.
	
	\begin{lemma}\label{lem:partition-of-unity}
		Let $0<r<1$ and let $V$ be a maximal $r$-net
		of $(\mathbf K,|\cdot|)$. Then there exists a family
		$\{\chi_v\}_{v\in V}\subset\F\cap C(\mathbf K)$ satisfying
		$0\le\chi_v\le1$,
		$\chi_v|_{B(v,r/4)}=1$, and
		$\supp\chi_v\subset B(v,5r/4)$.
		Moreover,
		\[
		\sum_{v\in V}\chi_v=1,
		\qquad \E(\chi_v)\lesssim1,
		\]
		where the implicit constant is independent of $r$ and $v$.
	\end{lemma}

	\begin{lemma}\label{lem:continuous-energy-approximation}
	For each $j\ge1$, let $V_j$ be a maximal $3^{-j}$-net of
	$(\mathbf K,|\cdot|)$ and let $\{\chi_{j,u}\}_{u\in V_j}$ be a
	partition of unity as in Lemma~\ref{lem:partition-of-unity}.
	For $f\in\F$, set
	\[
	f_j=\sum_{u\in V_j} f_{B(u,3^{-j})}\chi_{j,u}.
	\]
	Then $f_j\in\F\cap C(\mathbf K)$ and $f_j\rightharpoonup f$ in $\F$.
	Moreover, for every $w\in \mathcal W_j$ and every vertex $v$ of $\mathbf Q_w$,
	\[
	\E_{\mathbf K_w}(f_j)^{1/p_c}
	+\|f_j-f_{B(v,3^{-j})}\|_{C(\mathbf K_w)}
	\lesssim
	\Gamma[f]\bigl(B(v,8\cdot3^{-j})\bigr)^{1/p_c},
	\]
	where the implicit constant is independent of $j,w,v,f$.
\end{lemma}

\begin{proof}
	By Lemma~\ref{lem:partition-of-unity}, $f_j\in\F\cap C(\mathbf K)$.
	For the weak convergence in $\F$, it suffices to prove
	\[
	\E(f_j)\lesssim\E(f),
	\qquad
	\|f_j-f\|_{L^{p_c}(m)}^{p_c}\lesssim 3^{-jd_f}\E(f).
	\]
	We first prove the estimate on $\mathbf K_w$.

	Fix $w\in \mathcal W_j$ and a vertex $v$ of $\mathbf Q_w$. Since
	$\sum_{u\in V_j}\chi_{j,u}=1$,
	\[
	f_j-f_{B(v,3^{-j})}
	=
	\sum_{u\in V_j}
	\bigl(f_{B(u,3^{-j})}-f_{B(v,3^{-j})}\bigr)\chi_{j,u}.
	\]
	If $\supp\chi_{j,u}\cap \mathbf K_w\ne\emptyset$, then
	\[
	|u-v|\le(5/4+\sqrt{2})3^{-j}<3^{1-j},
	\qquad
	B(u,3^{-j})\subset B(v,4\cdot3^{-j}).
	\]
	For $a\in\{u,v\}$, H\"older's inequality, $d_f$-regularity,
	and \eqref{eq:local} give
	\[
	\begin{aligned}
	\bigl|f_{B(a,3^{-j})}-f_{B(v,4\cdot3^{-j})}\bigr|
	&\le
	\left(
	\fint_{B(a,3^{-j})}
	|f-f_{B(v,4\cdot3^{-j})}|^{p_c}\,dm
	\right)^{1/p_c}\\
	&\lesssim
	\left(
	\fint_{B(v,4\cdot3^{-j})}
	|f-f_{B(v,4\cdot3^{-j})}|^{p_c}\,dm
	\right)^{1/p_c}\\
	&\lesssim
	\Gamma[f]\bigl(B(v,8\cdot3^{-j})\bigr)^{1/p_c}.
	\end{aligned}
	\]
	By the seminorm property, Lemma~\ref{lem:partition-of-unity},
	and $\#(V_j\cap B(v,3^{1-j}))\lesssim1$,
	\[
	\begin{aligned}
	&\E_{\mathbf K_w}(f_j)^{1/p_c}
	+\|f_j-f_{B(v,3^{-j})}\|_{C(\mathbf K_w)}\\
	&\quad\le
	\sum_{\substack{u\in V_j\\ \supp\chi_{j,u}\cap \mathbf K_w\ne\emptyset}}
	\bigl|f_{B(u,3^{-j})}-f_{B(v,3^{-j})}\bigr|
	\left(
	\E_{\mathbf K_w}(\chi_{j,u})^{1/p_c}
	+\|\chi_{j,u}\|_{C(\mathbf K_w)}
	\right)\\
	&\quad\lesssim
	\Gamma[f]\bigl(B(v,8\cdot3^{-j})\bigr)^{1/p_c}.
	\end{aligned}
	\]

	To estimate $\|f_j-f\|_{L^{p_c}(m)}$, use
	$\mathbf K_w\subset B(v,4\cdot3^{-j})$, \eqref{eq:local},
	and the preceding estimates. Then
	\[
	\begin{aligned}
	\int_{\mathbf K_w}|f_j-f|^{p_c}\,dm
	&\lesssim
	\int_{\mathbf K_w}|f-f_{B(v,3^{-j})}|^{p_c}\,dm
	+m(\mathbf K_w)\|f_j-f_{B(v,3^{-j})}\|_{C(\mathbf K_w)}^{p_c}\\
	&\lesssim
	3^{-jd_f}\Gamma[f]\bigl(B(v,8\cdot3^{-j})\bigr).
	\end{aligned}
	\]
	Choose one vertex $v$ for each $w\in \mathcal W_j$. By the bounded
	overlap of the balls $B(v,8\cdot3^{-j})$ and self-similarity,
	\[
	\E(f_j)=\sum_{w\in \mathcal W_j}\E_{\mathbf K_w}(f_j)\lesssim\E(f),
	\qquad
	\|f_j-f\|_{L^{p_c}(m)}^{p_c}\lesssim3^{-jd_f}\E(f).
	\]
	Thus $(f_j)$ is bounded in $\F$ and $f_j\to f$ in $L^{p_c}(m)$.
	By reflexivity, $f_j\rightharpoonup f$ in $\F$.
\end{proof}

	For set $A\subset \mathbf K$ and $r>0$, 
	denote by $U(A;r)$ as $r$-neighborhood of   $A$ in $\mathbf K$, that is, 
	$$U(A;r)=\cup_{x\in A}B(x,r).$$

	The following cutoff functions will be useful.
	\begin{lemma}\label{lem:edge-cutoff-unit}
	Let $e=[0,1]\times\{0\}$, $e^\circ=(0,1)\times\{0\}$, and
	$\partial e=\{(0,0),(1,0)\}$.
	There exists a sequence of cutoff functions
	$\{\eta_k\}_{k\ge1}\subset\F(\mathbf K)\cap C(\mathbf K)$ such that, for every $k\ge1$,
	\[
	0\le\eta_k\le1,\qquad
	\eta_k\big|_{[3^{-k},1-3^{-k}]\times\{0\}}=1,\qquad
	\supp\eta_k\cap\partial \mathbf Q\subset e^\circ.
	\]
	Moreover, the following hold.
	\begin{enumerate}
		\item[(i)] There exists $r_0>0$, independent of $k$, such that
		\[
		\supp(\eta_{k+1}-\eta_k)\subset U(\partial e;r_0 3^{-k}),
		\qquad
		\E(\eta_{k+1}-\eta_k)\lesssim1.
		\]
		\item[(ii)] $\E(\eta_k)\lesssim k$.
		\item[(iii)] For every $r>0$,
		\[
		\Gamma[\eta_k]\bigl(U(\partial e;r3^{-k})\bigr)
		\lesssim 1+\log(1+r).
		\]
	\end{enumerate}
\end{lemma}

\begin{figure}[htbp]
		\centering
		\begin{tikzpicture}[scale=0.65]
			\fill[black!10] (0,0) rectangle (9,9);
			
			\fill[blue!25]
			(0.5,0) -- (0.5,0.8)
			to[out=90,in=180] (1.3,1.5)
			-- (7.7,1.5)
			to[out=0,in=90] (8.5,0.8)
			-- (8.5,0) -- cycle;
			
			\fill[orange!25,opacity=0.6]
			(0,0) -- (1.8,0)
			arc (0:90:1.8) -- cycle;
			\fill[orange!25,opacity=0.6]
			(9,0) -- (7.2,0)
			arc (180:90:1.8) -- cycle;
			
			\fill[white] (3,3) rectangle (6,6);
			\foreach \a/\b in
			{1/1,4/1,7/1,1/4,7/4,1/7,4/7,7/7}
			{
				\fill[white] (\a,\b) rectangle ++(1,1);
			}
			\draw (0,0) rectangle (9,9);
			
			\draw[orange!80!black,dashed]
			(1.8,0) arc (0:90:1.8);
			\draw[orange!80!black,dashed]
			(7.2,0) arc (180:90:1.8);
			
			\node[anchor=east,orange!80!black,font=\small]
			at (-0.4,2.3)
			{$U(\{(0,0)\};r_0 3^{-k})$};
			\draw[->,orange!80!black]
			(-0.3,2.0) -- (0.6,0.6);
			
			\node[anchor=west,orange!80!black,font=\small]
			at (9.4,2.3)
			{$U(\{(1,0)\};r_0 3^{-k})$};
			\draw[->,orange!80!black]
			(9.3,2.0) -- (8.4,0.6);
			
			\node[blue!70!black] at (4.5,2.5)
			{$\supp\eta_k$};
			\draw[->,blue!70!black]
			(4.5,2.15) -- (4.5,0.65);
			
			\draw[green!50!black,very thick]
			(1,0) -- (8,0);
			\fill[green!50!black] (1,0) circle (2pt);
			\fill[green!50!black] (8,0) circle (2pt);
			\node[below=5pt,green!50!black]
			at (4.5,0) {$\eta_k=1$};
			
			\fill (0,0) circle (2pt);
			\fill (9,0) circle (2pt);
			\node[below left=3pt] at (0,0) {$(0,0)$};
			\node[below right=3pt] at (9,0) {$(1,0)$};
			
			\node[above=4pt] at (4.5,9) {$\eta_k=0$};
			\node[rotate=90,above=4pt] at (0,4.5)
			{$\eta_k=0$};
			\node[rotate=90,below=4pt] at (9,4.5)
			{$\eta_k=0$};
			
			\draw[thin] (0,-0.65) -- (0,-1.5);
			\draw[thin] (1,-0.65) -- (1,-1.5);
			\draw[<->] (0,-1.3) -- (1,-1.3)
			node[midway,below=4pt] {$3^{-k}$};
			
			\draw[thin] (8,-0.65) -- (8,-1.5);
			\draw[thin] (9,-0.65) -- (9,-1.5);
			\draw[<->] (8,-1.3) -- (9,-1.3)
			node[midway,below=4pt] {$3^{-k}$};
		\end{tikzpicture}
		\caption{The cutoff $\eta_k$.}
		\label{fig:edge-cutoff}
	\end{figure}
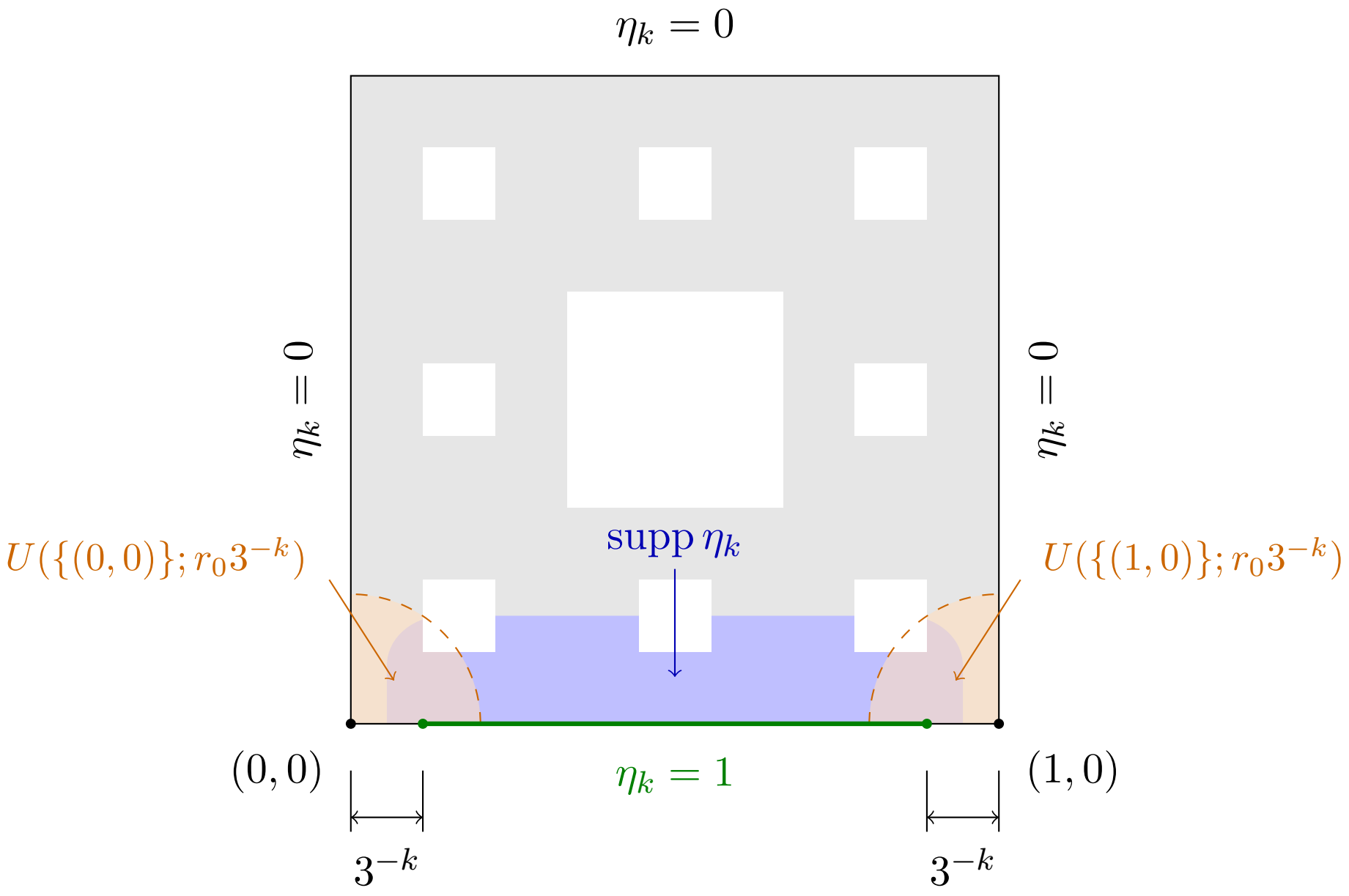

The geometry of the boundary cutoffs is illustrated in
	Figure~\ref{fig:edge-cutoff}.
	
\begin{proof}[Proof of Lemma~\ref{lem:edge-cutoff-unit}]
	By Lemma~\ref{lem:cutoff}(i), a ball $B=B(z,a)$ with $0<a\le1/2$
	admits a $(\overline B,2B)$-cutoff of uniformly bounded energy.
	Set
	\[
	A_0=\emptyset,\qquad
	A_j=[3^{-j},1-3^{-j}]\times\{0\}
	\qquad\text{for }j\ge1.
	\]
	We shall take $\eta_k=\max_{1\le j\le k}\chi_j$.
	It suffices to construct
	$(\overline{A_j\setminus A_{j-1}},(\mathbf K\cap \mathbf Q^\circ)\cup e^\circ)$-cutoffs
	$\chi_j$ with $\E(\chi_j)\lesssim1$ and
	\begin{equation}\label{eq:chi-support-distance}
		\frac34\,3^{-j}\le\operatorname{dist}(x,\partial e)
		\le\frac{13}{4}\,3^{-j}
		\qquad\text{for every }x\in\supp\chi_j.
	\end{equation}

	The set $\overline{A_j\setminus A_{j-1}}$ consists of at most
	two segments, each of length at most $2\cdot3^{-j}$.
	Divide each segment into $16$ equal parts.
	The subdivision points, including the endpoints, give balls
	$ B(z_i,3^{-j}/8)$ with
	\[
	\overline{A_j\setminus A_{j-1}}\subset\bigcup_{i=1}^M B(z_i,3^{-j}/8),
	\qquad M\le34.
	\]
	For each center $z_i$,
	\[
	3^{-j}\le\operatorname{dist}(z_i,\partial e)
	=\operatorname{dist}(z_i,\partial \mathbf Q\setminus e^\circ)
	\le 3^{1-j}.
	\]
	Hence $B(z_i,3^{-j}/4)\cap(\partial \mathbf Q\setminus e^\circ)=\emptyset$.
	Choose a $(\overline{B(z_i,3^{-j}/8)},B(z_i,3^{-j}/4))$-cutoff $\varphi_i$ as above
	and put $\chi_j=\max_{1\le i\le M}\varphi_i$.
	Then $\chi_j=1$ on $\overline{A_j\setminus A_{j-1}}$ and,
	by Lemma~\ref{lem:energy-max},
	\[
	\supp\chi_j\subset\bigcup_{i=1}^M B(z_i,3^{-j}/4),\qquad
	\E(\chi_j)\le\sum_{i=1}^M\E(\varphi_i)\lesssim1.
	\]
	For $x\in B(z_i,3^{-j}/4)$,
	$|\operatorname{dist}(x,\partial e)-\operatorname{dist}(z_i,\partial e)|
	\le |x-z_i|<3^{-j}/4$. This gives \eqref{eq:chi-support-distance}.
	Since $A_k=\bigcup_{j=1}^k\overline{A_j\setminus A_{j-1}}$,
	$\eta_k=\max_{1\le j\le k}\chi_j$ satisfies the cutoff conditions.

	\smallskip
	\smallskip
\noindent\textup{(i)}
For $1\le j\le k-1$, since
$
\frac{13}{4}\,3^{-(k+1)}<\frac34\,3^{-j},
$
by \eqref{eq:chi-support-distance}, we have
\[
\supp\chi_{k+1}\cap\supp\chi_j=\emptyset.
\]
It follows from $\eta_k=\max_{1\le j\le k}\chi_j$ that
$
\eta_k=\chi_k \text{ on }\supp\chi_{k+1}.
$
Since $\chi_{k+1}=0$ on
$\mathbf K\setminus\supp\chi_{k+1}$ and
$\eta_{k+1}=\max\{\eta_k,\chi_{k+1}\}$, we obtain
\[
0\le\eta_{k+1}-\eta_k
=(\chi_{k+1}-\eta_k)_+
=(\chi_{k+1}-\chi_k)_+
\le\chi_{k+1}
\qquad\text{on }\mathbf K.
\]
By \eqref{eq:chi-support-distance} with $j=k+1$,
\[
\begin{aligned}
\supp(\eta_{k+1}-\eta_k)
&\subset\supp\chi_{k+1}\\
&\subset\left\{x\in\mathbf K:
    \operatorname{dist}(x,\partial e)
    \le\frac{13}{12}\,3^{-k}\right\}\\
&\subset U(\partial e;2\cdot3^{-k}).
\end{aligned}
\]
Moreover, by Theorem~\ref{thm:energy-properties}\textup{(i)}
and Definition~\ref{SSE}\textup{(b)},
\[
\begin{aligned}
\E(\eta_{k+1}-\eta_k)^{1/p_c}
&=\E\bigl((\chi_{k+1}-\chi_k)_+\bigr)^{1/p_c}\\
&\le\E(\chi_{k+1}-\chi_k)^{1/p_c}\\
&\le\E(\chi_{k+1})^{1/p_c}
    +\E(\chi_k)^{1/p_c}
\lesssim1.
\end{aligned}
\]
This proves \textup{(i)} with $r_0=2$.

	\smallskip
	\noindent\textup{(ii)}
By construction, $\eta_1=\chi_1$ and
$\eta_j=\max\{\eta_{j-1},\chi_j\}$ for $j\ge2$.
By Lemma~\ref{lem:energy-max},
\[
\E(\eta_j)\le \E(\eta_{j-1})+\E(\chi_j),
\qquad 2\le j\le k.
\]
Iterating this inequality and using $\E(\chi_j)\lesssim1$
uniformly in $j$, we obtain
\[
\E(\eta_k)\le\sum_{j=1}^k\E(\chi_j)
\lesssim\sum_{j=1}^k1=k.
\]

	\smallskip
	\noindent\textup{(iii)}
Fix $r>0$ and let
\[
J=\bigl\{1\le j\le k:
\supp\chi_j\cap U(\partial e;r3^{-k})\ne\emptyset\bigr\}.
\]
If $J=\emptyset$, then $\eta_k=0$ on $U(\partial e;r3^{-k})$.
By Theorem~\ref{thm:energy-properties}(vi),
$\Gamma[\eta_k](U(\partial e;r3^{-k}))=0$.

Suppose that $J\ne\emptyset$. On $U(\partial e;r3^{-k})$,
each $\chi_j$ with $j\notin J$ vanishes. Hence
$
\eta_k=\max_{j\in J}\chi_j
 \text{ on }U(\partial e;r3^{-k}).
$
By Theorem~\ref{thm:energy-properties}(iii), (vi)
and Lemma~\ref{lem:energy-max},
\[
\begin{aligned}
\Gamma[\eta_k]\bigl(U(\partial e;r3^{-k})\bigr)
&=\Gamma\!\left[\max_{j\in J}\chi_j\right]
  \bigl(U(\partial e;r3^{-k})\bigr)\\
&\le \E\!\left(\max_{j\in J}\chi_j\right)
 \le \sum_{j\in J}\E(\chi_j)
 \lesssim \#J.
\end{aligned}
\]

It remains to bound $\#J$. For each $j\in J$, choose
$x\in\supp\chi_j\cap U(\partial e;r3^{-k})$.
By \eqref{eq:chi-support-distance},
\[
\frac34\,3^{-j}\le\operatorname{dist}(x,\partial e)<r3^{-k}.
\]
Thus $3^{k-j}<4r/3$. The integers $k-j$, $j\in J$, are distinct
and satisfy
\[
0\le k-j<\frac{\log(4r/3)}{\log 3}.
\]
Hence
\[
\#J\le 1+\frac{\log(4r/3)}{\log 3}\lesssim 1+\log(1+r).
\]
This proves \textup{(iii)}.
\end{proof}

We transfer the cutoffs of Lemma~\ref{lem:edge-cutoff-unit}
to the sides of the cell squares.
Let $w\in\mathcal W_*$ and let $e=[v_0,v_1]$ be a side of $\mathbf Q_w$.
Write $\partial e=\{v_0,v_1\}$, $e^\circ=e\setminus\partial e$,
and $|e|=|v_1-v_0|$. For $k\ge1$, set
\[
A_{e,k}
=e\setminus U(\partial e;3^{-k}|e|)
=\{(1-t)v_0+tv_1:3^{-k}\le t\le1-3^{-k}\}.
\]

\begin{lemma}\label{lem:edge-cutoff}
	There exists a sequence of cutoff functions
	$\{\eta^w_{e,k}\}_{k\ge1}\subset\F(\mathbf K_w)\cap C(\mathbf K_w)$ such that
	\[
	0\le\eta^w_{e,k}\le1,\qquad
	\eta^w_{e,k}|_{A_{e,k}}=1,\qquad
	\supp\eta^w_{e,k}\cap\partial \mathbf Q_w\subset e^\circ.
	\]
	Moreover, the following hold.
	\begin{enumerate}
		\item[(i)] With $r_0$ as in Lemma~\ref{lem:edge-cutoff-unit}(i),
		\[
		\begin{gathered}
		\supp(\eta^w_{e,k+1}-\eta^w_{e,k})
		\subset \mathbf K_w\cap U(\partial e;r_0 3^{-k}|e|),\
		\E_{\mathbf K_w}(\eta^w_{e,k+1}-\eta^w_{e,k})\lesssim1.
		\end{gathered}
		\]
		\item[(ii)] $\E_{\mathbf K_w}(\eta^w_{e,k})\lesssim k$.
		\item[(iii)] For every $r>0$,
		\[
		\Gamma_{\mathbf K_w}[\eta^w_{e,k}]
		\bigl(\mathbf K_w\cap U(\partial e;r3^{-k}|e|)\bigr)
		\lesssim 1+\log(1+r).
		\]
	\end{enumerate}
	The implicit constants are independent of $w,e,k,r$.
\end{lemma}

\begin{proof}
Let $e_0=[0,1]\times\{0\}$. Lemma~\ref{lem:edge-cutoff-unit}
gives cutoffs $\eta_k$ for $e_0$ satisfying \textup{(i)}--\textup{(iii)} on $\mathbf K$.
To prove the lemma for the side $e$ of $\mathbf Q_w$, it suffices to find a similarity
$T\colon \mathbf Q\to \mathbf Q_w$ of ratio $|e|$ such that $T(e_0)=e$, $T(\mathbf K)=\mathbf K_w$, and
\begin{equation}\label{eq:edge-cutoff-transport}
    \Gamma_{\mathbf K_w}[g\circ T^{-1}](T(A))=\Gamma[g](A)
\end{equation}
for every $g\in\F$ and every Borel set $A\subset \mathbf K$.
We then set $\eta^w_{e,k}=\eta_k\circ T^{-1}$ on $\mathbf K_w$.

To construct $T$, let $v=(1/2,1/2)$ and use the reflections
in \eqref{eq:coordinate-reflections} to set
\[
\mathcal R(x,y)=
\begin{cases}
(x,y), & F_w^{-1}(e)=[0,1]\times\{0\},\\
\mathcal R_{1,v}(y,x), & F_w^{-1}(e)=\{1\}\times[0,1],\\
(\mathcal R_{1,v}\circ\mathcal R_{2,v})(x,y),
    & F_w^{-1}(e)=[0,1]\times\{1\},\\
\mathcal R_{2,v}(y,x), & F_w^{-1}(e)=\{0\}\times[0,1].
\end{cases}
\]
With $F_w$ from Section~\ref{sec:carpet-geometry}, define
\[
T\colon \mathbf Q\to \mathbf Q_w,\qquad T(z):=F_w(\mathcal R(z)).
\]
Then $T(e_0)=e$ and $T$ has ratio $3^{-|w|}=|e|$.
By Definition~\ref{SSE}(d), $\mathcal R(\mathbf K)=\mathbf K$, so
$T(\mathbf K)=F_w(\mathcal R(\mathbf K))=F_w(\mathbf K)=\mathbf K_w$.

To prove \eqref{eq:edge-cutoff-transport}, fix $g\in\F$.
Since $(g\circ T^{-1})\circ F_w=g\circ\mathcal R^{-1}\in\F$
by Definition~\ref{SSE}(d), we have $g\circ T^{-1}\in\F(\mathbf K_w)$.
The rotation $\mathcal R$ permutes the cells of each level.
For each $n\ge0$ and each word $w'\in\mathcal W_n$, choose
the word $w''\in\mathcal W_n$ with
\[
\mathcal R(\mathbf K_{w'})=\mathbf K_{w''},\qquad
F_{w''}=\mathcal R\circ F_{w'}\circ\mathcal R^{-1}.
\]
By the definition of $\Gamma_{\mathbf K_w}$ and the rotation invariance of $\E$,
\[
\begin{aligned}
\Gamma_{\mathbf K_w}[g\circ T^{-1}](T(\mathbf K_{w'}))
&=\Gamma[g\circ\mathcal R^{-1}](\mathbf K_{w''})\\
&=\E(g\circ\mathcal R^{-1}\circ F_{w''})\\
&=\E(g\circ F_{w'}\circ\mathcal R^{-1})\\
&=\E(g\circ F_{w'})=\Gamma[g](\mathbf K_{w'}).
\end{aligned}
\]
The cell masses determine the measure, which proves
\eqref{eq:edge-cutoff-transport}.

Since $T$ is a similarity of ratio $|e|$, we have
\[
T(A_{e_0,k})=A_{e,k},\qquad
T\bigl(U(\partial e_0;t)\bigr)
=\mathbf K_w\cap U(\partial e;|e|t)
\qquad\text{for every }t>0.
\]
Thus $\eta^w_{e,k}=\eta_k\circ T^{-1}\in\F(\mathbf K_w)\cap C(\mathbf K_w)$
satisfies $0\le\eta^w_{e,k}\le1$, $\eta^w_{e,k}|_{A_{e,k}}=1$ and
\[
\supp\eta^w_{e,k}\cap\partial\mathbf Q_w
=T(\supp\eta_k\cap\partial\mathbf Q)
\subset T(e_0^\circ)=e^\circ.
\]

Taking $A=\mathbf K$ in \eqref{eq:edge-cutoff-transport}, we obtain
\[
\E_{\mathbf K_w}(g\circ T^{-1})=\E(g)
\qquad\text{for every }g\in\F.
\]

\smallskip
\noindent\textup{(i)}
By Lemma~\ref{lem:edge-cutoff-unit}\textup{(i)},
\[
\begin{aligned}
\supp(\eta^w_{e,k+1}-\eta^w_{e,k})
&=T\bigl(\supp(\eta_{k+1}-\eta_k)\bigr)\\
&\subset T\bigl(U(\partial e_0;r_0 3^{-k})\bigr)\\
&=\mathbf K_w\cap U(\partial e;r_0 3^{-k}|e|).
\end{aligned}
\]
Taking $g=\eta_{k+1}-\eta_k$, we obtain
\[
\E_{\mathbf K_w}(\eta^w_{e,k+1}-\eta^w_{e,k})
=\E(\eta_{k+1}-\eta_k)\lesssim1.
\]

\smallskip
\noindent\textup{(ii)}
Taking $g=\eta_k$ and applying
Lemma~\ref{lem:edge-cutoff-unit}\textup{(ii)}, we obtain
\[
\E_{\mathbf K_w}(\eta^w_{e,k})=\E(\eta_k)\lesssim k.
\]

\smallskip
\noindent\textup{(iii)}
Fix $r>0$. With $g=\eta_k$ and $A=U(\partial e_0;r3^{-k})$,
\eqref{eq:edge-cutoff-transport} and
Lemma~\ref{lem:edge-cutoff-unit}\textup{(iii)} give
\[
\begin{aligned}
\Gamma_{\mathbf K_w}[\eta^w_{e,k}]
  \bigl(\mathbf K_w\cap U(\partial e;r3^{-k}|e|)\bigr)
&=\Gamma[\eta_k]\bigl(U(\partial e_0;r3^{-k})\bigr)\\
&\lesssim 1+\log(1+r).
\end{aligned}
\]
The implicit constants are those in Lemma~\ref{lem:edge-cutoff-unit}.
\end{proof}

For either orientation $\vec e$ of $e$, we write
$\eta^w_{\vec e,k}=\eta^w_{e,k}$.

	\newpage

	\section{\texorpdfstring{$p_c$}{p-c}-harmonic functions}
	\label{sec:regular}

	For a relatively open set $  G\subset \mathbf K$, define
	$$
	\F_0(  G)
	=
	\overline{
		\{f\in\F\cap C(\mathbf K):\supp f\subset   G\}
	}^{\,\F}.
	$$
	
	Define  $p_c$-harmonic functions as below. 	
	\begin{definition}\label{def:harmonicity}\rm
		A function $h\in\F$ is called
		$p_c$-harmonic in  a relatively open set $  G\subset \mathbf K$ if
		$
		\E(h)\le\E(h+f)
		\text{ for every }f\in\F_0( G).
		$
	\end{definition}
	
	The following characterization follows from the convexity and
	differentiability of $\E$, as in \cite[Proposition~6.11]{KS}.
	
	\begin{lemma}
		A function $h\in\F$ is $p_c$-harmonic in  a relatively open set $  G\subset \mathbf K$ if and only if 
		$
		\E(h;f)=0
		\text{ for every }f\in\F_0( G).
		$
	\end{lemma}

	\subsection{Local regularity}\label{sec:local-estimates}

We prove the following mean value inequality by adapting
the argument of Yang~\cite[Proposition~4.5]{Y1} to the compact
carpet $\mathbf K$.

	\begin{theorem}\label{thm:mean-value}
		Let $B(z,2r)$ be a ball in $\mathbf K$ and
		let $u\in\F$ be nonnegative and bounded in $B(z,2r)$.
		Assume that $\E(u;f)\le0$
		for every nonnegative $f\in\F\cap C(\mathbf K)$ with
		$\supp f\Subset B(z,2r)$.
		Then
		\[
		\operatorname*{ess\,sup}_{B(z,r)}u
		\lesssim
		\left(
		\fint_{B(z,2r)}u^{p_c}\,dm
		\right)^{1/p_c}.
		\]
	\end{theorem}

\begin{proof}
    We first consider the case $2r\le1/8$.
Since $m(B(z,2r))\asymp r^{d_f}$, it suffices to show that
$u\le\lambda$ $m$-a.e.\ on $B(z,r)$ whenever $\lambda>0$ satisfies
\[
\int_{B(z,2r)}u^{p_c}\,dm
\le\varepsilon r^{d_f}\lambda^{p_c},
\]
where $\varepsilon>0$ is independent of $u,z,r$ and $\lambda$.
To this end, we prove that
\[
\int_{B(z,r)}(u-\lambda)_+^{p_c}\,dm=0.
\]

    We first show that
    \[
    \left(\int_{\mathbf K}|f|^{2p_c}\,dm\right)^{1/2}
    \lesssim r^{d_f/2}\E(f)
    \qquad\text{for every }f\in\F_0(B(z,2r)).
    \]
    Choose $n$ such that $3^{-n}\le 2r<3^{1-n}$. Then
    $8^{-n}\asymp r^{d_f}$. Since $f=0$ $m$-a.e.\ on
    $\mathbf K\setminus B(z,2r)$, Lemma~\ref{lem:zero-boundary-poincare} gives
    \[
    8^n\int_{\mathbf K}|f|^{p_c}\,dm
    \lesssim 8^n r^{d_f}\E(f)\lesssim\E(f).
    \]
    Since $d_{\mathrm w}(p_c)=d_f$, we may take $p^*=2p_c$ in
    \cite[(5.38)]{Yang2026}. Applying this inequality to $f\circ F_w$
    and using self-similarity, we obtain
    \[
    \begin{aligned}
    \left(\int_{\mathbf K}|f|^{2p_c}\,dm\right)^{1/2}
    &\le 8^{-n/2}\sum_{w\in\mathcal W_n}
       \left(\int_{\mathbf K}|f\circ F_w|^{2p_c}\,dm\right)^{1/2}\\
    &\lesssim 8^{-n/2}\sum_{w\in\mathcal W_n}
       \left(\E(f\circ F_w)+\int_{\mathbf K}|f\circ F_w|^{p_c}\,dm\right)\\
    &=8^{-n/2}\left(\E(f)+8^n\int_{\mathbf K}|f|^{p_c}\,dm\right)
    \lesssim r^{d_f/2}\E(f).
    \end{aligned}
    \]

    To estimate $(u-\lambda)_+$ on $B(z,r)$, we decrease the radius
    from $2r$ to $r$ and increase the level from $0$ to $\lambda$.
    More precisely, we prove by induction that
    \[
    \int_{B(z,(1+s)r)}(u-(1-s)\lambda)_+^{p_c}\,dm
    \le \varepsilon r^{d_f}\lambda^{p_c}s^{2d_f+p_c}
    \]
    for $s=1,1/2,1/4,\ldots$. For $s=1$ this is the assumption on
    $\lambda$. Suppose that the estimate holds for $s$. We prove it
    for $s/2$.

    Since $\rho(p_c)=1$, \cite[Corollary~2.8]{Y1} gives the cutoff
    Sobolev inequality with $\Psi(R)=R^{d_f}$. The truncation and
    Caccioppoli arguments in \cite[Lemma~4.4 and Proposition~4.2]{Y1}
    apply on these balls. By truncation, $(u-(1-s)\lambda)_+$
    satisfies the same variational inequality as $u$. We apply
    the Caccioppoli inequality to this function on $B(z,(1+s)r)$
    with inner radius $(1+s/2)r$ and level $s\lambda/2$. Since
    \[
    \bigl((u-(1-s)\lambda)_+-s\lambda/2\bigr)_+
    =\bigl(u-(1-s/2)\lambda\bigr)_+,
    \]
    we obtain $f\in\F_0(B(z,(1+s)r))$ such that
    \[
    f=\bigl(u-(1-s/2)\lambda\bigr)_+
    \qquad m\text{-a.e.\ on }B(z,(1+s/2)r)
    \]
    and, by the induction hypothesis,
    \[
    \E(f)\lesssim (sr)^{-d_f}
    \int_{B(z,(1+s)r)}(u-(1-s)\lambda)_+^{p_c}\,dm
    \le \varepsilon\lambda^{p_c}s^{d_f+p_c}.
    \]
    Also, $u-(1-s)\lambda>s\lambda/2$ wherever $u>(1-s/2)\lambda$.
    Hence
    \[
    \begin{aligned}
    m\bigl(B(z,(1+s)r)\cap\{u>(1-s/2)\lambda\}\bigr)
    \le \left(\frac{2}{s\lambda}\right)^{p_c}
    \int_{B(z,(1+s)r)}(u-(1-s)\lambda)_+^{p_c}\,dm\lesssim\varepsilon r^{d_f}s^{2d_f}.
    \end{aligned}
    \]
    Since $f\in\F_0(B(z,2r))$, H\"older's inequality and the
    Sobolev estimate proved above give
    \[
    \begin{aligned}
    &\int_{B(z,(1+s/2)r)}\bigl(u-(1-s/2)\lambda\bigr)_+^{p_c}\,dm\\
    &\qquad\le\left(\int_{\mathbf K}|f|^{2p_c}\,dm\right)^{1/2}
       m\bigl(B(z,(1+s)r)\cap\{u>(1-s/2)\lambda\}\bigr)^{1/2}\\
    &\qquad\le C_1 r^{d_f/2}\E(f)
          \bigl(\varepsilon r^{d_f}s^{2d_f}\bigr)^{1/2}\\
    &\qquad\le C\varepsilon^{3/2}r^{d_f}\lambda^{p_c}s^{2d_f+p_c}.
    \end{aligned}
    \]
    Choose $\varepsilon>0$ so small that
    $C\varepsilon^{1/2}\le 2^{-(2d_f+p_c)}$. The last expression is
    then at most $\varepsilon r^{d_f}\lambda^{p_c}(s/2)^{2d_f+p_c}$.
    This proves the induction step.

    Since $B(z,r)\subset B(z,(1+s)r)$ and $(1-s)\lambda\le\lambda$,
    \[
    0\le\int_{B(z,r)}(u-\lambda)_+^{p_c}\,dm
    \le\varepsilon r^{d_f}\lambda^{p_c}s^{2d_f+p_c}
    \longrightarrow0
    \qquad\text{as }s=2^{-j}\downarrow0.
    \]
    Taking the infimum over all such $\lambda>0$, we obtain
    \[
    \operatorname*{ess\,sup}_{B(z,r)}u
    \le\left(\frac{1}{\varepsilon r^{d_f}}
       \int_{B(z,2r)}u^{p_c}\,dm\right)^{1/p_c}
    \lesssim\left(\fint_{B(z,2r)}u^{p_c}\,dm\right)^{1/p_c}
    \]
    by $d_f$-regularity.

    Finally, if $r>1/16$, cover $B(z,r)$ by finitely many balls
    $B(x,1/32)$ with $x\in B(z,r)$. Since
    $B(x,1/16)\subset B(z,2r)$ and
    $m(B(z,2r))\le1\lesssim m(B(x,1/16))$, the preceding estimate gives
    \[
    \operatorname*{ess\,sup}_{B(x,1/32)}u
    \lesssim\left(\fint_{B(x,1/16)}u^{p_c}\,dm\right)^{1/p_c}
    \lesssim\left(\fint_{B(z,2r)}u^{p_c}\,dm\right)^{1/p_c}.
    \]
    Taking the maximum over this finite cover proves the theorem.
\end{proof}
	
	\begin{corollary}\label{cor:mean-osc}
    Let $h\in\F$ be $p_c$-harmonic in a relatively open set $G\subset \mathbf K$.
    On $G$ we write $h$ for its locally H\"older continuous representative
    given by Theorem~\ref{thm:local-estimates} below.
    Then
    \begin{equation}\label{eq:mean-osc}
        \sup_{B(z,r)} |h-h_{B(z,2r)}|
        \lesssim
        \left(
            \fint_{B(z,2r)} |h-h_{B(z,2r)}|^{p_c}\,dm
        \right)^{1/p_c}
        \qquad \forall B(z,2r)\Subset G.
    \end{equation}
\end{corollary}

\begin{proof}
		Fix $B(z,2r)\Subset G$. The functions $h-h_{B(z,2r)}$ and
		$h_{B(z,2r)}-h$ are $p_c$-harmonic in $G$.
		To prove \eqref{eq:mean-osc}, it suffices to estimate their
		positive parts on $B(z,r)$.

		Both harmonic functions are bounded on $B(z,2r)$ by continuity
		on its compact closure. For every nonnegative $f\in\F\cap C(\mathbf K)$
		with $\supp f\Subset B(z,2r)$, \cite[Lemma~4.4]{Y1} gives
		\[
		\E((h-h_{B(z,2r)})_+;f)\le0,\qquad
		\E((h_{B(z,2r)}-h)_+;f)\le0.
		\]
		By continuity and $\supp m=\mathbf K$, the supremum of each positive
		part on $B(z,r)$ equals its essential supremum. Both positive
		parts are at most $|h-h_{B(z,2r)}|$. Thus Theorem~\ref{thm:mean-value} gives
		\[
		\begin{aligned}
			\sup_{B(z,r)}|h-h_{B(z,2r)}|
			&=\max\left\{
				\sup_{B(z,r)}(h-h_{B(z,2r)})_+,\,
				\sup_{B(z,r)}(h_{B(z,2r)}-h)_+
			\right\}\\
			&\lesssim
			\left(\fint_{B(z,2r)}|h-h_{B(z,2r)}|^{p_c}\,dm\right)^{1/p_c}.
		\end{aligned}
		\]
	\end{proof}

    We use the elliptic Harnack inequality in \cite[Corollary~2.8]{Y1}.
    For the Poincar\'e inequality and the capacity upper bound used there,
    see \cite[Theorem~8.21 and Proposition~6.21]{MS}.
    We also use the existence and comparison arguments in
    \cite[Propositions~3.2 and~3.5]{Y1} on small balls.
    For a real-valued function $u$ on a nonempty set $A$, write
	\begin{align}\label{osc}
		\osc_A u=\sup_A u-\inf_A u.
	\end{align}

	\begin{theorem}\label{thm:local-estimates}
    Assume that $h\in\F$ is $p_c$-harmonic in $G$.
    If $h\ge0$ $m$-a.e.\ in $G$, then
    \begin{equation}\label{eq:harnack}
        \operatorname*{ess\,sup}_{B(z,r)}h
        \lesssim\operatorname*{ess\,inf}_{B(z,r)}h
        \qquad\forall\,B(z,2r)\subset G.
    \end{equation}
    For arbitrary $h$, there exists a locally H\"older continuous
    representative $\widetilde h$ of $h$ in $G$ such that
    \begin{equation}\label{eq:osc}
        \osc_{B(z,t)}\widetilde h
        \lesssim (t/r)^\alpha\osc_{B(z,r)}\widetilde h
        \qquad\forall\,0<t\le r/2,\quad B(z,2r)\subset G,
    \end{equation}
    where $\alpha>0$ is independent of $h$ and $G$.
\end{theorem}

\begin{proof}
    Let $h\ge0$ $m$-a.e.\ in $G$.
    Recall that the elliptic Harnack inequality gives
    \[
    \operatorname*{ess\,sup}_{B(x,s)}h
    \le C_H\operatorname*{ess\,inf}_{B(x,s)}h
    \qquad\forall\,B(x,A_Hs)\subset G
    \]
    for some $A_H,C_H>1$.

    Let $B(z,2r)\subset G$ and let $x,y\in B(z,r)$ be
    Lebesgue points of $h$. By the construction in the proof of
    Lemma~\ref{lem:local-poincare}, we can join $x$ and $y$ to $z$
    by paths in $B(z,3r/2)$ of total length less than $4r$.
    Concatenating them gives a path from $x$ to $y$ through $z$.

    Taking $s=r/(4A_H)$ and dividing this path into
    $N=\lceil16A_H\rceil$ parts of equal length, we obtain
    $x=x_0,\ldots,x_N=y$ with
    \[
    |x_j-x_{j-1}|<s\quad(1\le j\le N),\qquad
    B(x_j,A_Hs)\subset B(z,2r)\quad 0\le j\le N.
    \]
    Since $\supp m=\mathbf K$, we have
    $m(B(x_{j-1},s)\cap B(x_j,s))>0$ for $1\le j\le N$.
    Successive applications of the Harnack inequality give
    \[
    h(x)\le\operatorname*{ess\,sup}_{B(x,s)}h
    \le C_H^{N+1}\operatorname*{ess\,inf}_{B(y,s)}h
    \le C_H^{N+1}h(y),
    \]
    which gives \eqref{eq:harnack}.

    For general $h$, we claim that
    $h\in L^\infty_{\mathrm{loc}}(G,m)$.
    Indeed, let $B(z,2s)\Subset G$ with $2s\le1/8$.
    By Lemma~\ref{lem:zero-boundary-poincare},
    \[
    \|g\|_{L^{p_c}(m)}^{p_c}
    \lesssim s^{d_f}\E(g)
    \qquad\forall\,g\in\F_0(B(z,2s)).
    \]
    Write $B=B(z,2s)$. The preceding estimate and the triangle
    inequality for $\E^{1/p_c}$ show that every minimizing sequence
    in $|h|+\F_0(B)$ is bounded in $\F$. By reflexivity and weak
    lower semicontinuity, $\E$ has a minimizer $v$ in this class.
    If $v'$ is another minimizer, then $(v+v')/2$ is also a minimizer.
    Theorem~\ref{thm:energy-properties}\textup{(iv)}, applied to
    $(v+v')/2$ and $(v-v')/2$ with $A=\mathbf K$, gives
    $\E(v-v')=0$. Since $v-v'\in\F_0(B)$,
    Lemma~\ref{lem:zero-boundary-poincare} gives $v=v'$.

    Let $u=h$ or $u=-h$. We claim that $(u-v)_+\in\F_0(B)$.
    Choose $u_j\in\F\cap C(\mathbf K)$ and $g_j\in\F\cap C_c(B)$
    such that $u_j\to u$ and $g_j\to v-|u|$ in $\F$. Then
    \[
    (u_j-|u_j|-g_j)_+\in\F\cap C_c(B),\qquad
    (u_j-|u_j|-g_j)_+\longrightarrow (u-v)_+
    \quad\text{in }L^{p_c}(m).
    \]
    By Theorem~\ref{thm:energy-properties}\textup{(i)}, this sequence
    is bounded in $\F$. A subsequence therefore converges weakly
    in $\F$ to $(u-v)_+$. This proves the claim since $\F_0(B)$
    is weakly closed.

    It follows that $u\wedge v\in u+\F_0(B)$ and
    $u\vee v\in v+\F_0(B)$. By minimality and
    Lemma~\ref{lem:energy-max} on $\mathbf K$,
    \[
    \E(u)+\E(v)\le \E(u\wedge v)+\E(u\vee v)\le \E(u)+\E(v).
    \]
    For the second inequality, approximate $u$ and $v$ in $\F$
    by continuous functions in $\F$. Their minima and maxima are
    bounded in $\F$ by Lemma~\ref{lem:energy-max} and converge in
    $L^{p_c}(m)$ to $u\wedge v$ and $u\vee v$, respectively.
    The inequality follows by weak lower semicontinuity along a
    weakly convergent subsequence.
    Thus $u\vee v$ also minimizes $\E$ in $v+\F_0(B)$, whence
    $u\vee v=v$. Taking both signs gives $|h|\le v$ $m$-a.e.
    As $v$ is $p_c$-harmonic in $B(z,2s)$, by
    \eqref{eq:harnack},
    \[
    \operatorname*{ess\,sup}_{B(z,s)}|h|
    \le\operatorname*{ess\,sup}_{B(z,s)}v
    \lesssim\operatorname*{ess\,inf}_{B(z,s)}v
    <\infty.
    \]

    To prove \eqref{eq:osc}, fix $B(z,2r)\subset G$.
    Since $\overline{B(z,r)}\subset G$, we have
    \[
    -\infty<\operatorname*{ess\,inf}_{B(z,r)}h
    \le\operatorname*{ess\,sup}_{B(z,r)}h<\infty.
    \]
    For $0<s\le r$, both
    $    h-\operatorname*{ess\,inf}_{B(z,s)}h
     \text{ and }
    \operatorname*{ess\,sup}_{B(z,s)}h-h
    $
    are nonnegative $m$-a.e.\ and $p_c$-harmonic in $B(z,s)$.
    By \eqref{eq:harnack}, for some $C>1$ independent of
    $h,z,s$ and $G$,
    $$
    \operatorname*{ess\,sup}_{B(z,s/2)}h
    -\operatorname*{ess\,inf}_{B(z,s)}h
    \le C\left(
    \operatorname*{ess\,inf}_{B(z,s/2)}h
    -\operatorname*{ess\,inf}_{B(z,s)}h\right)$$ and $$
    \operatorname*{ess\,sup}_{B(z,s)}h
    -\operatorname*{ess\,inf}_{B(z,s/2)}h
    \le C\left(
    \operatorname*{ess\,sup}_{B(z,s)}h
    -\operatorname*{ess\,sup}_{B(z,s/2)}h\right).
    $$
    Adding these inequalities, we obtain
    \[
    \operatorname*{ess\,sup}_{B(z,s/2)}h
    -\operatorname*{ess\,inf}_{B(z,s/2)}h
    \le \frac{C-1}{C+1}
    \left(\operatorname*{ess\,sup}_{B(z,s)}h
         -\operatorname*{ess\,inf}_{B(z,s)}h\right).
    \]

    By monotonicity and local boundedness, the essential supremum and
    infimum of $h$ on $B(z,s)$ have finite limits as $s\downarrow0$.
    Letting $s\downarrow0$ in the last inequality, we see that
    the two limits agree since $(C-1)/(C+1)<1$. As
    \[
    \operatorname*{ess\,inf}_{B(z,s)}h
    \le h_{B(z,s)}\le\operatorname*{ess\,sup}_{B(z,s)}h,
    \]
    we may define $\widetilde h(z)=\lim_{s\downarrow0}h_{B(z,s)}$
    for every $z\in G$. By the Lebesgue differentiation theorem,
    $\widetilde h=h$ $m$-a.e.\ in $G$.

    For $0<s\le r$ and $x\in B(z,s)$, we have
    $B(x,t)\subset B(z,s)$ for all sufficiently small $t>0$. Hence
    \[
    \operatorname*{ess\,inf}_{B(z,s)}h
    \le\widetilde h(x)=\lim_{t\downarrow0}h_{B(x,t)}
    \le\operatorname*{ess\,sup}_{B(z,s)}h.
    \]
    Since $\widetilde h=h$ $m$-a.e., it follows that
    \[
    \osc_{B(z,s)}\widetilde h
    =\operatorname*{ess\,sup}_{B(z,s)}h
     -\operatorname*{ess\,inf}_{B(z,s)}h.
    \]
    Thus, for $0<s\le r$,
    \[
    \osc_{B(z,s/2)}\widetilde h
    \le 2^{-\alpha}\osc_{B(z,s)}\widetilde h,
    \qquad \alpha=\log_2\frac{C+1}{C-1}.
    \]
    For $0<t\le r/2$, choose $j\ge1$ with $2^{-j-1}r<t\le2^{-j}r$.
    Iteration gives
    \[
    \osc_{B(z,t)}\widetilde h
    \le \osc_{B(z,2^{-j}r)}\widetilde h
    \le 2^{-j\alpha}\osc_{B(z,r)}\widetilde h
    \le \left(\frac{2t}{r}\right)^\alpha\osc_{B(z,r)}\widetilde h.
    \]

    To see the local H\"older continuity, fix $B(z,4r)\Subset G$.
    For distinct $x,y\in B(z,r/8)$, we have
    $2|x-y|\le r/2$ and $B(x,2r)\subset G$. By \eqref{eq:osc},
    \[
    |\widetilde h(x)-\widetilde h(y)|
    \le\osc_{B(x,2|x-y|)}\widetilde h
    \lesssim\left(\frac{|x-y|}{r}\right)^\alpha
    \osc_{B(z,2r)}\widetilde h.\qedhere
    \]
\end{proof}

	We use the Caccioppoli inequality from
\cite[Corollary~2.8 and Proposition~4.2]{Y1}.
Since $\rho(p_c)=1$, its scaling exponent is
$\log(8\rho(p_c))/\log 3=d_f$ by \cite[Theorem~1.4]{MS}.

\begin{corollary}\label{cor:critical-local}
    Let $h\in\F\cap C(\mathbf K)$ be $p_c$-harmonic in a relatively open set
    $G\subset \mathbf K$. Then
    \begin{equation}\label{eq:crit-local}
        \Gamma[h](B(z,r/2))^{1/p_c}
        \lesssim \osc_{B(z,r)}h
        \lesssim \Gamma[h](B(z,2r))^{1/p_c}
        \qquad\forall B(z,4r)\Subset G,
    \end{equation}
    and
    \begin{equation}\label{eq:crit-local-decay}
        \Gamma[h](B(z,t))
        \lesssim (t/r)^{p_c\alpha}\Gamma[h](B(z,2r)),
        \qquad 0<t\le r,\quad B(z,4r)\Subset G,
    \end{equation}
    where $\alpha$ is as in Theorem~\ref{thm:local-estimates}.
\end{corollary}

\begin{proof}
    Let $B(z,4r)\Subset G$. Since $h-\inf_{B(z,r)}h$ is
nonnegative and $p_c$-harmonic in $B(z,r)$, by the
Caccioppoli inequality with $\theta=0$,
\[
\Gamma[h](B(z,r/2))
=\Gamma\left[h-\inf_{B(z,r)}h\right](B(z,r/2))
\lesssim r^{-d_f}\int_{B(z,r)}
    \left(h-\inf_{B(z,r)}h\right)^{p_c}\,dm.
\]
On the other hand, for every $x\in B(z,r)$,
\[
0\le h(x)-\inf_{B(z,r)}h\le\osc_{B(z,r)}h.
\]
Hence, by the $d_f$-regularity of $m$,
\[
\Gamma[h](B(z,r/2))
\lesssim r^{-d_f}m(B(z,r))
    \bigl(\osc_{B(z,r)}h\bigr)^{p_c}
\lesssim\bigl(\osc_{B(z,r)}h\bigr)^{p_c}.
\]
This proves the first inequality in \eqref{eq:crit-local}.
    For the second, $$\osc_{B(z,r)}h\le 2\sup_{x\in B(z,r)}|h(x)-h(z)|,$$
    so it suffices to prove
    \[
    |h(x)-h(z)|\lesssim\Gamma[h](B(z,2r))^{1/p_c}
    \qquad\text{for every }x\in B(z,r).
    \]

    For $y\in B(z,3r/2)$, we have $B(y,r/2)\subset B(z,2r)$.
    By \eqref{eq:mean-osc} and~\eqref{eq:local},
    \begin{equation}\label{eq:critical-small-ball}
    \begin{aligned}
        \osc_{B(y,r/8)}h
        &\lesssim
        \left(\fint_{B(y,r/4)}
            |h-h_{B(y,r/4)}|^{p_c}\,dm\right)^{1/p_c}\\
        &\lesssim \Gamma[h](B(y,r/2))^{1/p_c}
        \le \Gamma[h](B(z,2r))^{1/p_c}.
    \end{aligned}
    \end{equation}
    Fix $x\in B(z,r)$. As in the proof of Lemma~\ref{lem:local-poincare},
    join $z$ to $x$ by a path $\gamma\subset B(z,3r/2)$ of length
    at most $2|x-z|$.
    Divide $\gamma$ into $16$ arcs of equal length with endpoints
    $z=x_0,\ldots,x_{16}=x$. Since
    $$|x_{j+1}-x_j|\le 2|x-z|/16<r/8,$$
    \eqref{eq:critical-small-ball} gives
    \[
    |h(x)-h(z)|
    \le\sum_{j=0}^{15}\osc_{B(x_j,r/8)}h
    \lesssim\Gamma[h](B(z,2r))^{1/p_c}.
    \]
    This proves \eqref{eq:crit-local}.

    To prove \eqref{eq:crit-local-decay} for $0<t\le r/4$,
    apply \eqref{eq:crit-local} at radii $2t$ and $r$.
    By \eqref{eq:osc},
    \[
    \begin{aligned}
        \Gamma[h](B(z,t))
        \lesssim \bigl(\osc_{B(z,2t)}h\bigr)^{p_c}\lesssim (t/r)^{p_c\alpha}\bigl(\osc_{B(z,r)}h\bigr)^{p_c}
        \lesssim (t/r)^{p_c\alpha}\Gamma[h](B(z,2r)).
    \end{aligned}
    \]
    For $r/4<t\le r$, monotonicity gives
    \[
    \Gamma[h](B(z,t))\le\Gamma[h](B(z,2r))
    \le 4^{p_c\alpha}(t/r)^{p_c\alpha}\Gamma[h](B(z,2r)).
    \]
    This proves \eqref{eq:crit-local-decay}.
\end{proof}

	\subsection{Harmonic replacement}
	
	\begin{lemma}\label{lem:level-truncation}
    Let $G\subset \mathbf K$ be relatively open and $0\le g\in\F\cap C(\mathbf K)$
    with $\E(g;\varphi)\le0$ for every nonnegative
    $\varphi\in\F\cap C_c(G)$.
    For $u-g\in\F\cap C_c(G)$, set $v=(g\vee u)\wedge\|g\|_\infty$.
    Then $v-g\in\F\cap C_c(G)$, $g\le v\le\|g\|_\infty$, and
    $\E(v)\le\E(u)$.
\end{lemma}

\begin{proof}
    Extend $u-g$ by zero to $\mathbf K$. Then $u=g+(u-g)\in\F\cap C(\mathbf K)$.
    By Lemma~\ref{lem:energy-max} with $w=\emptyset$ and
    Theorem~\ref{thm:energy-properties}(i),
    $g\vee u$, $g\wedge u$, and $v$ belong to $\F\cap C(\mathbf K)$.
    Since $g\le\|g\|_\infty$, the definition of $v$ gives
    \[
    g\le v\le\|g\|_\infty,\qquad
    0\le v-g\le(g\vee u)-g=(u-g)_+\le|u-g|.
    \]
    Thus $v-g\in\F\cap C(\mathbf K)$. Its support is a closed subset of
    the compact set $\supp(u-g)\subset G$. Hence $v-g\in\F\cap C_c(G)$.

    For the energy estimate, the $1$-Lipschitz truncation
    $s\mapsto s\wedge\|g\|_\infty$ and Lemma~\ref{lem:energy-max} give
    \[
    \E(v)\le\E(g\vee u)\le\E(u)+\E(g)-\E(g\wedge u).
    \]
    It suffices to prove $\E(g\wedge u)\ge\E(g)$.

    Set $f=(g-u)_+=g-(g\wedge u)$. Then $f\in\F\cap C(\mathbf K)$ and
    $0\le f\le|u-g|$, so $\supp f\subset\supp(u-g)\Subset G$.
    The hypothesis gives $\E(g;f)\le0$.
    For $0<t<1$, we have $g-tf=(1-t)g+t(g\wedge u)$.
    By convexity of $\E$ from Definition~\ref{SSE}(b),
    \[
    \E(g-tf)\le(1-t)\E(g)+t\E(g\wedge u).
    \]
    Subtracting $\E(g)$, dividing by $t$, and applying
    Definition~\ref{def:energy-variation} give
    \[
    \begin{aligned}
        \E(g\wedge u)-\E(g)
        &\ge \lim_{t\downarrow0}\frac{\E(g-tf)-\E(g)}{t}\\
        &=-\left.\frac{d}{dt}\right|_{t=0}\E(g+tf)
         =-p_c\E(g;f)\ge0.
    \end{aligned}
    \]
    Therefore $\E(v)\le\E(u)$.
\end{proof}
	
	\Needspace{9\baselineskip}
	\begin{lemma}\label{lem:minimizer-above-P}
    Let $G$ and $g$ be as in Lemma~\ref{lem:level-truncation}.
    There exist a minimizer $H$ of $\E$ on $g+\F_0(G)$ and a sequence
    $(H_j)$ such that
    \[
    H_j-g\in\F\cap C_c(G),\qquad
    g\le H_j\le\|g\|_\infty,\qquad
    H_j\rightharpoonup H\quad\text{in }\F.
    \]
    On $G$, the continuous $p_c$-harmonic representative of $H$
    satisfies $H\ge g$.
\end{lemma}

\begin{proof}
    By the density of $\F\cap C_c(G)$ in $\F_0(G)$ and
    the continuity of $\E$, for each $j\ge1$, there exists
    $f_j\in\F$ such that
    \[
    f_j-g\in\F\cap C_c(G),\qquad
    \E(f_j)\le\inf_{g+\F_0(G)}\E+\frac1j.
    \]
    Let $H_j=(g\vee f_j)\wedge\|g\|_\infty$.
    By Lemma~\ref{lem:level-truncation},
    \[
    H_j-g\in\F\cap C_c(G),\qquad
    g\le H_j\le\|g\|_\infty,\qquad
    \E(H_j)\le\E(f_j).
    \]
    Since $m(\mathbf K)=1$, we have
    \[
    \|H_j\|_\F^{p_c}
    =\int_{\mathbf K}|H_j|^{p_c}\,dm+\E(H_j)
    \le\|g\|_\infty^{p_c}+\E(g)+1.
    \]
    By Definition~\ref{SSE}\textup{(b)}, $\F$ is uniformly
    convex and hence reflexive. Passing to a subsequence if
    necessary, we may assume that
    \[
    H_j\rightharpoonup H\qquad\text{in }\F.
    \]
    As $\F_0(G)$ is a closed linear subspace of $\F$,
    $H-g\in\F_0(G)$.

    By the weak lower semicontinuity of $\E$,
    \[
    \inf_{g+\F_0(G)}\E
    \le\E(H)
    \le\liminf_{j\to\infty}\E(H_j)
    \le\lim_{j\to\infty}\E(f_j)
    =\inf_{g+\F_0(G)}\E.
    \]
    Thus $H$ minimizes $\E$ on $g+\F_0(G)$.
    Since $H+\F_0(G)=g+\F_0(G)$, $H$ is $p_c$-harmonic
    in $G$ by Definition~\ref{def:harmonicity}.

    By Theorem~\ref{thm:local-estimates}, we may assume
    that $H$ is continuous in $G$.
    Since $H_j\rightharpoonup H$ in $L^{p_c}(\mathbf K,m)$
    and $H_j\ge g$, for every ball $B\Subset G$,
    \[
    \fint_B H\,dm
    =\lim_{j\to\infty}\fint_B H_j\,dm
    \ge\fint_B g\,dm.
    \]
    Taking $B=B(x,r)$ with $x\in G$ and letting $r\downarrow0$,
    we obtain $H(x)\ge g(x)$ by continuity.
\end{proof}

	\subsection{A compactness result}

	\begin{lemma}\label{lem:difference-estimate}
    Let $f,g\in\F\cap C(\mathbf K)$ be $p_c$-harmonic in a relatively open set
    $G\subset \mathbf K$. Let $G_0\Subset G$ be Borel and let $\varphi$ be a
    cutoff function for $(\overline{G_0},G)$ as in Definition~\ref{def:cutoff}.
    Then
    \begin{equation}\label{eq:difference}
        \Gamma[f-g](G_0)
        \lesssim [\E(f)+\E(g)]^{1/p_c}
        \E(\varphi)^{(p_c-1)/p_c}
        \|f-g\|_{C(\supp\varphi)}^{p_c-1}.
    \end{equation}
\end{lemma}

\begin{proof}
    By Lemma~\ref{lem:energy-measure-monotonicity},
    $\Gamma(f;f-g)-\Gamma(g;f-g)$ is a nonnegative measure.
    To prove \eqref{eq:difference}, it suffices to show
    \begin{equation}\label{eq:second}
        \begin{aligned}
            &\bigl(\Gamma(f;f-g)-\Gamma(g;f-g)\bigr)(G_0)\\
            &\qquad\lesssim [\E(f)+\E(g)]^{(p_c-1)/p_c}
                \E(\varphi)^{1/p_c}\|f-g\|_{C(\supp\varphi)}.
        \end{aligned}
    \end{equation}
    Indeed, raise \eqref{eq:second} to the positive power $p_c-1$
    and substitute the bound into Lemma~\ref{lem:energy-measure-monotonicity}
    with $D=G_0$. This gives
    \[
    \begin{aligned}
        \Gamma[f-g](G_0)
        \lesssim [\E(f)+\E(g)]^{2-p_c+(p_c-1)^2/p_c}
        \times \E(\varphi)^{(p_c-1)/p_c}
            \|f-g\|_{C(\supp\varphi)}^{p_c-1}.
    \end{aligned}
    \]
    Since $2-p_c+(p_c-1)^2/p_c=1/p_c$, this is \eqref{eq:difference}.

    We now prove \eqref{eq:second}. By Theorem~\ref{thm:energy-properties}(v)
    and $\supp(\varphi(f-g))\subset\supp\varphi\Subset G$,
    we have $\varphi(f-g)\in\F\cap C_c(G)\subset\F_0(G)$.
    Testing the harmonicity of $f$ and $g$ gives
    \[
    \E(f;\varphi(f-g))=\E(g;\varphi(f-g))=0.
    \]
    Since $\varphi=1$ on $G_0$ and $\varphi\ge0$ on $\mathbf{K}$,
integration against the nonnegative measure
$\Gamma(f;f-g)-\Gamma(g;f-g)$ gives
\[
\begin{aligned}
    &\bigl(\Gamma(f;f-g)-\Gamma(g;f-g)\bigr)(G_0)\\
    &\quad=\int_{G_0}\varphi\,
        d\bigl(\Gamma(f;f-g)-\Gamma(g;f-g)\bigr)\\
    &\quad\le\int_{\mathbf{K}}\varphi\,d\Gamma(f;f-g)
             -\int_{\mathbf{K}}\varphi\,d\Gamma(g;f-g)\\
    &\quad\le\left|\int_{\mathbf{K}}\varphi\,d\Gamma(f;f-g)\right|
            +\left|\int_{\mathbf{K}}\varphi\,d\Gamma(g;f-g)\right|.
\end{aligned}
\]

It suffices to bound these two absolute values.
Take $h=f$ for the first and $h=g$ for the second.
By the product rule in Lemma~\ref{lem:energy-calculus}(ii),
\[
0=\E(h;\varphi(f-g))
 =\int_{\mathbf{K}}\varphi\,d\Gamma(h;f-g)
  +\int_{\mathbf{K}}(f-g)\,d\Gamma(h;\varphi).
\]
For $h=f,g$, since $\varphi=0$ on
$\mathbf K\setminus\supp\varphi$, by
Lemma~\ref{lem:energy-calculus}\textup{(i), (iv)},
\[
\Gamma(h;\varphi)|_{\mathbf K\setminus\supp\varphi}=0.
\]
Hence, by the product rule in
Lemma~\ref{lem:energy-calculus}\textup{(ii)},
\[
0=\E(h;\varphi(f-g))
=\int_{\mathbf K}\varphi\,d\Gamma(h;f-g)
 +\int_{\supp\varphi}(f-g)\,d\Gamma(h;\varphi).
\]
It follows from Lemma~\ref{lem:energy-calculus}\textup{(iii)}
that
\[
\begin{aligned}
\left|\int_{\mathbf K}\varphi\,d\Gamma(h;f-g)\right|
&\le \|f-g\|_{C(\supp\varphi)}
     |\Gamma(h;\varphi)|(\supp\varphi)\\
&\le \|f-g\|_{C(\supp\varphi)}
     \E(h)^{(p_c-1)/p_c}\E(\varphi)^{1/p_c}.
\end{aligned}
\]

For both choices of $h$, $\E(h)\le\E(f)+\E(g)$.
Adding the two bounds gives
\[
\begin{aligned}
    \bigl(\Gamma(f;f-g)-\Gamma(g;f-g)\bigr)(G_0)\le 2[\E(f)+\E(g)]^{(p_c-1)/p_c}
         \E(\varphi)^{1/p_c}\|f-g\|_{C(\supp\varphi)}.
\end{aligned}
\]
This proves \eqref{eq:second}.
\end{proof}

	\begin{proposition}\label{lem:harmonic-compactness}
    Fix $v\in\mathcal W_*^\circ(\mathbf{K}\setminus\partial\mathbf{Q})$, see \eqref{eq:interior-words}.
    \begin{enumerate}
        \item[\textup{(i)}]
        If $f\in\F\cap C(\mathbf{K})$ is $p_c$-harmonic in
        $\mathbf{K}\setminus\partial\mathbf{Q}$, then $f\circ F_v$
        is $p_c$-harmonic in $\mathbf{K}\setminus\partial\mathbf{Q}$.

        \item[\textup{(ii)}]
        Let $(f_j)_{j\ge1}$ be a sequence in $\F\cap C(\mathbf{K})$.
        Assume that each $f_j$ is $p_c$-harmonic in
        $\mathbf{K}\setminus\partial\mathbf{Q}$ and that
        $\sup_j\|f_j\|_{\F}<\infty$. Then there exist a subsequence
        $(f_{j_k})$ and a function $f\in\F\cap C(\mathbf{K})$ such that
        \[
        \|f_{j_k}\circ F_v-f\|_{\F}
        +\|f_{j_k}\circ F_v-f\|_{C(\mathbf{K})}\longrightarrow0.
        \]
        The limit $f$ is $p_c$-harmonic in
        $\mathbf{K}\setminus\partial\mathbf{Q}$.
    \end{enumerate}
\end{proposition}

\begin{proof}
    \noindent\textup{(i)}
    By Definition~\ref{SSE}(e), $f\circ F_v\in\F\cap C(\mathbf{K})$.
    By Definition~\ref{def:harmonicity}, density of
    $\F\cap C_c(\mathbf{K}\setminus\partial\mathbf{Q})$ in
    $\F_0(\mathbf{K}\setminus\partial\mathbf{Q})$, and continuity of $\E$,
    it suffices to prove
    \[
    \E(f\circ F_v)\le\E(f\circ F_v+\varphi)
    \qquad
    \text{ for }\varphi\in\F\cap C_c(\mathbf{K}\setminus\partial\mathbf{Q}).
    \]
    Extend such a $\varphi$ by zero to $\mathbf{K}$ and set
    \[
    \widetilde\varphi(x)=
    \begin{cases}
        \varphi(F_v^{-1}x),&x\in\mathbf{K}_v,\\
        0,&x\in\mathbf{K}\setminus\mathbf{K}_v.
    \end{cases}
    \]
    Since $\varphi$ vanishes on $\partial\mathbf{Q}$, this extension is
    continuous on $\mathbf{K}$. We have $\widetilde\varphi\circ F_v=\varphi$
    and $\widetilde\varphi\circ F_w=0$ for
    $w\in\mathcal W_{|v|}\setminus\{v\}$.
    Definition~\ref{SSE}(e) at level $|v|$ gives $\widetilde\varphi\in\F$.
    Since $\supp\widetilde\varphi\subset\mathbf{K}_v
    \Subset\mathbf{K}\setminus\partial\mathbf{Q}$,
    $\widetilde\varphi\in\F_0(\mathbf{K}\setminus\partial\mathbf{Q})$.
    By harmonicity of $f$ and self-similarity,
    \[
    \begin{aligned}
        0&\le\E(f+\widetilde\varphi)-\E(f)\\
        &=\sum_{w\in\mathcal W_{|v|}}
            \bigl[\E(f\circ F_w+\widetilde\varphi\circ F_w)
                  -\E(f\circ F_w)\bigr]\\
        &=\E(f\circ F_v+\varphi)-\E(f\circ F_v).
    \end{aligned}
    \]

    \medskip
    \noindent\textup{(ii)}
    Choose a relatively open set $G$ with
    $\mathbf{K}_v\Subset G\Subset\mathbf{K}\setminus\partial\mathbf{Q}$.
    Cover $\mathbf{K}_v$ by finitely many balls whose doubled balls lie in $G$.
    By Lemmas~\ref{lem:cutoff}(i) and~\ref{lem:energy-max}, the maximum of
    the corresponding ball cutoffs is a $(\mathbf{K}_v,G)$-cutoff $\varphi_v$.
    Since $\sup_j\E(f_j)<\infty$, \eqref{eq:restriction} and \eqref{eq:difference} with $G_0=\mathbf{K}_v$ give
    \begin{equation}\label{eq:compactness-cell}
        \E((f_i-f_j)\circ F_v)
        =\Gamma[f_i-f_j](\mathbf{K}_v)
        \lesssim\|f_i-f_j\|_{C(\supp\varphi_v)}^{p_c-1}.
    \end{equation}
    Also, $m(\mathbf{K})=1$ gives
    \[
    \|(f_i-f_j)\circ F_v\|_{L^{p_c}(m)}
    \le\|(f_i-f_j)\circ F_v\|_{C(\mathbf{K})}
    =\|f_i-f_j\|_{C(\mathbf{K}_v)}.
    \]
    Since $\mathbf{K}_v\cup\supp\varphi_v\subset G$, these two estimates
    and Definition~\ref{SSE}(b) show that uniform convergence on $\overline G$
    suffices to make the compositions Cauchy in both norms.

    Choose $0<r_0<1/2$ such that $B(z,2r_0)\Subset
    \mathbf{K}\setminus\partial\mathbf{Q}$ for every $z\in\overline G$.
    By \eqref{eq:mean-osc} and H\"older's inequality,
for every $z\in\overline G$,
\[
\begin{aligned}
\sup_{B(z,r_0)}|f_j|
&\le \sup_{B(z,r_0)}|f_j-(f_j)_{B(z,2r_0)}|
    +|(f_j)_{B(z,2r_0)}|\\
&\lesssim
\left(\fint_{B(z,2r_0)}|f_j|^{p_c}\,dm\right)^{1/p_c}
\lesssim r_0^{-d_f/p_c}\|f_j\|_{\F},
\end{aligned}
\]
where the last inequality follows from the $d_f$-regularity
of $m$. Moreover, for $x,y\in\overline G$ with
$0<|x-y|\le r_0/4$, by \eqref{eq:osc},
\[
|f_j(x)-f_j(y)|
\le\osc_{B(x,2|x-y|)}f_j
\lesssim\left(\frac{|x-y|}{r_0}\right)^\alpha
\osc_{B(x,r_0)}f_j.
\]
Since $\sup_j\|f_j\|_{\F}<\infty$, $(f_j)$ is uniformly
bounded and equicontinuous on $\overline G$.
By the Arzel\`a--Ascoli theorem, there exists a subsequence
$(f_{j_k})$ converging uniformly on $\overline G$.

As observed above, $(f_{j_k}\circ F_v)$ is Cauchy in both
$\F$ and $C(\mathbf K)$. Since both spaces are continuously
embedded in $L^{p_c}(\mathbf K,m)$, their limits agree
$m$-a.e. Hence there exists $f\in\F\cap C(\mathbf K)$ such that
\[
\|f_{j_k}\circ F_v-f\|_{\F}
+\|f_{j_k}\circ F_v-f\|_{C(\mathbf K)}
\longrightarrow0.
\]

For every $\varphi\in\F_0(\mathbf K\setminus\partial\mathbf Q)$,
by \textup{(i)} and the continuity of $\E$,
\[
\E(f)=\lim_{k\to\infty}\E(f_{j_k}\circ F_v)
\le\lim_{k\to\infty}\E(f_{j_k}\circ F_v+\varphi)
=\E(f+\varphi).
\]
Thus $f$ is $p_c$-harmonic in
$\mathbf K\setminus\partial\mathbf Q$.
\end{proof}

	\newpage

\section{Fluxes of \texorpdfstring{$p_c$}{p-c}-harmonic functions across cell sides}\label{sec:current}

Throughout this section, let $G\subset\mathbf{K}\setminus\partial\mathbf{Q}$
be relatively open and let $h\in\F\cap C(\mathbf{K})$ be
$p_c$-harmonic in $G$. We use the notation of
Section~\ref{sec:carpet-geometry}. Fix $w\in\mathcal W_*^\circ(G)$,
that is, $w\in\mathcal W_*$ with $\mathbf{K}_w\Subset G$.

Let $e=[v_0,v_1]$ be a side of $\mathbf{Q}_w$ and let
$\vec e=\overrightarrow{v_0v_1}$. The sign
$\operatorname{sgn}(\vec e,\partial\mathbf{Q}_w)$ is $1$ if
$\vec e$ follows $\partial\mathbf{Q}_w$ counterclockwise and $-1$ otherwise.
For both orientations of $e$, use the same cutoffs
$\eta^w_{e,k}\in\F(\mathbf{K}_w)\cap C(\mathbf{K}_w)$ from
Lemma~\ref{lem:edge-cutoff}. Thus
\[
\eta^w_{\vec e,k}=\eta^w_{-\vec e,k}=\eta^w_{e,k},
\qquad -\vec e=\overrightarrow{v_1v_0}.
\]

\begin{definition}\label{def:oriented-flux}\rm
    The oriented flux of $h$ across $\vec e$ is
    \[
    \mathcal I_{\mathbf{K}_w}(h;\vec e)
    :=\operatorname{sgn}(\vec e,\partial\mathbf{Q}_w)
      \lim_{j\to\infty}\E_{\mathbf{K}_w}(h;\eta^w_{e,j}).
    \]
    Since $\operatorname{sgn}(-\vec e,\partial\mathbf{Q}_w)
    =-\operatorname{sgn}(\vec e,\partial\mathbf{Q}_w)$, we have
    $
    \mathcal I_{\mathbf{K}_w}(h;-\vec e)
    =-\mathcal I_{\mathbf{K}_w}(h;\vec e).
    $
\end{definition}

By linearity in the second argument and telescoping, for every $k\ge1$,
\[
\lim_{n\to\infty}\E_{\mathbf{K}_w}(h;\eta^w_{e,n})
=\E_{\mathbf{K}_w}(h;\eta^w_{e,k})
 +\sum_{j=k}^{\infty}
    \E_{\mathbf{K}_w}(h;\eta^w_{e,j+1}-\eta^w_{e,j}).
\]
By Lemma~\ref{lem:edge-cutoff}(i), there is an $r_0>0$ such that
\[
\supp(\eta^w_{e,k+1}-\eta^w_{e,k})
\subset\mathbf{K}_w\cap U(\partial e;r_0\,3^{-k}|e|)
\qquad k\ge1.
\]
Here we use the notation $U(A;r)$ introduced before
Lemma~\ref{lem:edge-cutoff-unit}, with $A=\partial e=\{v_0,v_1\}$.
Proposition~\ref{lem:edge-flux-well-defined} below shows that the series
converges absolutely and that the flux is independent of the choice of
cutoffs satisfying Lemma~\ref{lem:edge-cutoff}.

\begin{proposition}\label{lem:edge-flux-well-defined}
    Let $r_0$ be as in Lemma~\ref{lem:edge-cutoff}(i).
    For every $k\ge1$ with $8r_0\,3^{-k}|e|<\operatorname{dist}(e,\partial G)$,
    \begin{equation}\label{eq:edge-endpoint-error}
        \sum_{j=k}^{\infty}
        \bigl|\E_{\mathbf{K}_w}(h;\eta^w_{e,j+1}-\eta^w_{e,j})\bigr|
        \lesssim
        \Gamma[h]\bigl(U(\partial e;r_0\,3^{-k}|e|)\bigr)^{(p_c-1)/p_c}.
    \end{equation}
    If $(\widetilde\eta^w_{e,k})_{k\ge1}$ is another family of cutoffs
    satisfying Lemma~\ref{lem:edge-cutoff}, then both limits exist and
    \[
    \lim_{k\to\infty}\E_{\mathbf{K}_w}(h;\eta^w_{e,k})
    =\lim_{k\to\infty}\E_{\mathbf{K}_w}(h;\widetilde\eta^w_{e,k}).
    \]
\end{proposition}

\begin{proof}
    By Lemma~\ref{lem:edge-cutoff}(i), \eqref{eq:restriction}, and
    Lemma~\ref{lem:energy-calculus}(iii), (iv),
    \[
    \begin{aligned}
        &\bigl|\E_{\mathbf{K}_w}(h;\eta^w_{e,j+1}-\eta^w_{e,j})\bigr|\\
        &\quad\le
        \Gamma[h]\bigl(U(\partial e;r_0\,3^{-j}|e|)\bigr)^{(p_c-1)/p_c}
        \E_{\mathbf{K}_w}(\eta^w_{e,j+1}-\eta^w_{e,j})^{1/p_c}\\
        &\quad\lesssim
        \Gamma[h]\bigl(U(\partial e;r_0\,3^{-j}|e|)\bigr)^{(p_c-1)/p_c}.
    \end{aligned}
    \]
    For the exponent $\alpha>0$ in \eqref{eq:crit-local-decay},
    $\sum_{j=k}^{\infty}3^{-(j-k)\alpha(p_c-1)}<\infty$.
    Thus, to prove \eqref{eq:edge-endpoint-error}, it suffices to show that
    \begin{equation}\label{eq:endpoint-energy-decay}
        \Gamma[h]\bigl(U(\partial e;r_0\,3^{-j}|e|)\bigr)
        \lesssim 3^{-(j-k)p_c\alpha}
        \Gamma[h]\bigl(U(\partial e;r_0\,3^{-k}|e|)\bigr),
        \qquad j\ge k.
    \end{equation}

Fix $i\in\{0,1\}$. We claim that
$B(v_i,2r_0\,3^{-k}|e|)\Subset G$.
Otherwise, there exists $x\in\mathbf K\setminus G$ with
$|x-v_i|\le2r_0\,3^{-k}|e|$.
As in the proof of Lemma~\ref{lem:local-poincare},
we may join $v_i$ and $x$ by a path $\gamma\subset\mathbf K$
of length at most $2|x-v_i|$.
Since $\gamma\cap\partial G\ne\emptyset$ and $v_i\in e$,
\[
\operatorname{dist}(e,\partial G)
\le\operatorname{length}(\gamma)
\le2|x-v_i|
\le4r_0\,3^{-k}|e|,
\]
contrary to $8r_0\,3^{-k}|e|<\operatorname{dist}(e,\partial G)$.
     For $j>k$, apply
    \eqref{eq:crit-local-decay} with
    \[
    r=\tfrac12r_0\,3^{-k}|e|,\qquad
    t=r_0\,3^{-j}|e|,\qquad t/r=2\cdot3^{-(j-k)}\le1.
    \]
    Summing over the two endpoints gives
    \[
    \begin{aligned}
        \Gamma[h]\bigl(U(\partial e;r_0\,3^{-j}|e|)\bigr)
        &\le \sum_{i=0}^1\Gamma[h]\bigl(B(v_i,r_0\,3^{-j}|e|)\bigr)\\
        &\lesssim 3^{-(j-k)p_c\alpha}
             \sum_{i=0}^1\Gamma[h]\bigl(B(v_i,r_0\,3^{-k}|e|)\bigr)\\
        &\le 2\cdot3^{-(j-k)p_c\alpha}
             \Gamma[h]\bigl(U(\partial e;r_0\,3^{-k}|e|)\bigr).
    \end{aligned}
    \]
    This proves \eqref{eq:endpoint-energy-decay} for $j>k$.
    The case $j=k$ is immediate. The increment bound now reads
    \begin{equation}\label{eq:edge-increment-error}
        \bigl|\E_{\mathbf{K}_w}(h;\eta^w_{e,j+1}-\eta^w_{e,j})\bigr|
        \lesssim 3^{-(j-k)\alpha(p_c-1)}
        \Gamma[h]\bigl(U(\partial e;r_0\,3^{-k}|e|)\bigr)^{(p_c-1)/p_c}.
    \end{equation}
    Summing in $j$ gives \eqref{eq:edge-endpoint-error}.
    By linearity in the second argument and telescoping,
    $\E_{\mathbf{K}_w}(h;\eta^w_{e,k})$ converges as $k\to\infty$.

    For the second assertion, by linearity it suffices to prove
    \[
    \lim_{k\to\infty}
    \E_{\mathbf{K}_w}(h;\eta^w_{e,k}-\widetilde\eta^w_{e,k})=0.
    \]
    For $i=0,1$, choose a
$(\overline{B(v_i,3^{-k}|e|)},B(v_i,2\cdot3^{-k}|e|))$-cutoff
$\varphi_{v_i,k}\in\F\cap C(\mathbf{K})$ as in Lemma~\ref{lem:cutoff}(i).
Define
\[
\zeta_k(x):=\max\{\varphi_{v_0,k}(x),\varphi_{v_1,k}(x)\},
\qquad x\in\mathbf{K}_w.
\] By Lemma~\ref{lem:energy-max}
    and \eqref{eq:restriction}, we have $0\le\zeta_k\le1,\ \E_{\mathbf{K}_w}(\zeta_k)\lesssim1$ and
    \begin{align}\label{supp}
        \zeta_k=1\ \text{on }\mathbf{K}_w\cap U(\partial e;3^{-k}|e|),
        \qquad
        \supp\zeta_k\subset\mathbf{K}_w\cap U(\partial e;2\cdot3^{-k}|e|).
    \end{align}
    By Lemma~\ref{lem:edge-cutoff},
    \[
    \eta^w_{e,k}=\widetilde\eta^w_{e,k}=1
    \quad\text{on }A_{e,k},\qquad
    \eta^w_{e,k}=\widetilde\eta^w_{e,k}=0
    \quad\text{on }\partial\mathbf Q_w\setminus e^\circ.
    \]
    Hence
    \[
    (1-\zeta_k)(\eta^w_{e,k}-\widetilde\eta^w_{e,k})=0
    \qquad\text{on }\partial\mathbf{Q}_w.
    \]
    Since $\mathbf{K}_w\Subset G$, the zero extension of this product
    belongs to $\F\cap C_c(G)$ by Theorem~\ref{thm:energy-properties}(v)
    and Definition~\ref{SSE}(e). Testing the harmonicity of $h$ gives
    \[
    \E_{\mathbf{K}_w}(h;\eta^w_{e,k}-\widetilde\eta^w_{e,k})
    =\E_{\mathbf{K}_w}\bigl(h;\zeta_k(\eta^w_{e,k}-\widetilde\eta^w_{e,k})\bigr).
    \]

    By \eqref{eq:energy-measure-seminorm} and
    Lemma~\ref{lem:edge-cutoff}(iii) with $r=2$,
    \[
    \begin{aligned}
        &\Gamma_{\mathbf{K}_w}[\eta^w_{e,k}-\widetilde\eta^w_{e,k}]
            (\supp\zeta_k)^{1/p_c}\\
        &\quad\le \Gamma_{\mathbf{K}_w}[\eta^w_{e,k}](\supp\zeta_k)^{1/p_c}
             +\Gamma_{\mathbf{K}_w}[\widetilde\eta^w_{e,k}](\supp\zeta_k)^{1/p_c}
        \lesssim1.
    \end{aligned}
    \]
    Since $|\eta^w_{e,k}-\widetilde\eta^w_{e,k}|\le1$ and $0\le\zeta_k\le1$,
    the product rule, locality, and H\"older's inequality in
    Lemma~\ref{lem:energy-calculus}(ii)--(iv), applied via $F_w$, give
    \[
    \begin{aligned}
        &\bigl|\E_{\mathbf{K}_w}
          \bigl(h;\zeta_k(\eta^w_{e,k}-\widetilde\eta^w_{e,k})\bigr)\bigr|\\
        &\quad\le \Gamma[h](\supp\zeta_k)^{(p_c-1)/p_c}
          \Gamma_{\mathbf{K}_w}[\eta^w_{e,k}-\widetilde\eta^w_{e,k}]
             (\supp\zeta_k)^{1/p_c}\\
        &\qquad{}+\Gamma[h](\supp\zeta_k)^{(p_c-1)/p_c}
             \E_{\mathbf{K}_w}(\zeta_k)^{1/p_c}\\
        &\quad\lesssim\Gamma[h](\supp\zeta_k)^{(p_c-1)/p_c}.
    \end{aligned}
    \]
    Finally, $\partial e\subset\partial\mathbf{Q}_w$,
    \eqref{eq:restriction} and~\eqref{supp} give
    \[
    0\le\Gamma[h](\supp\zeta_k)
    \le\Gamma[h]\bigl(\mathbf{K}_w\cap U(\partial e;2\cdot3^{-k}|e|)\bigr)
    \longrightarrow\Gamma[h](\partial e)=0.
    \]
    This proves the second assertion.
\end{proof}

\begin{lemma}\label{lem:edge-flux}
    Let $\vec e=\overrightarrow{v_0v_1}$ be an oriented side of $\mathbf{Q}_w$.
    For every $t\ge0$,
    \[
    \mathcal I_{\mathbf{K}_w}(th;\vec e)
    =t^{p_c-1}\mathcal I_{\mathbf{K}_w}(h;\vec e).
    \]
    If $3r_0|e|<\tfrac14\operatorname{dist}(e,\partial G)$, then
    \[
    \bigl|\mathcal I_{\mathbf{K}_w}(h;\vec e)\bigr|
    \lesssim \Gamma[h]\bigl(B(v_0,3|e|)\bigr)^{(p_c-1)/p_c}.
    \]
\end{lemma}

\begin{proof}
    For $t\ge0$, Lemma~\ref{lem:energy-calculus}(i) gives
    \[
    \E(th;\varphi)=t^{p_c-1}\E(h;\varphi)=0
    \qquad\text{ for }\varphi\in\F_0(G).
    \]
    Thus $th$ is $p_c$-harmonic in $G$. By the same homogeneity and
    Definition~\ref{def:oriented-flux},
    \[
    \begin{aligned}
        \mathcal I_{\mathbf{K}_w}(th;\vec e)
        &=\operatorname{sgn}(\vec e,\partial\mathbf{Q}_w)
          \lim_{j\to\infty}\E_{\mathbf{K}_w}(th;\eta^w_{e,j})\\
        &=t^{p_c-1}\operatorname{sgn}(\vec e,\partial\mathbf{Q}_w)
          \lim_{j\to\infty}\E_{\mathbf{K}_w}(h;\eta^w_{e,j})\\
        &=t^{p_c-1}\mathcal I_{\mathbf{K}_w}(h;\vec e).
    \end{aligned}
    \]

    For the second assertion, the hypothesis gives
    \[
    8r_0\,3^{-k}|e|<12r_0|e|<\operatorname{dist}(e,\partial G)
    \qquad k\ge1.
    \]
    The telescoping formula following Definition~\ref{def:oriented-flux}
    and the tail bound~\eqref{eq:edge-endpoint-error} give
    \[
    \begin{aligned}
        \bigl|\mathcal I_{\mathbf{K}_w}(h;\vec e)\bigr|
        &\le \bigl|\E_{\mathbf{K}_w}(h;\eta^w_{e,k})\bigr|
          +\sum_{j=k}^{\infty}
           \bigl|\E_{\mathbf{K}_w}(h;\eta^w_{e,j+1}-\eta^w_{e,j})\bigr|\\
        &\lesssim \bigl|\E_{\mathbf{K}_w}(h;\eta^w_{e,k})\bigr|
          +\Gamma[h]\bigl(U(\partial e;r_0\,3^{-k}|e|)\bigr)^{(p_c-1)/p_c}.
    \end{aligned}
    \]
    It suffices to bound the two terms at one level.
    Take the least $k\ge1$ such that $r_0\,3^{-k}\le2$.
    Since $\operatorname{diam}\mathbf{Q}_w=\sqrt{2}\,|e|$ and
    $|v_1-v_0|+r_0\,3^{-k}|e|\le3|e|$,
    \[
    \mathbf{K}_w\cup U(\partial e;r_0\,3^{-k}|e|)
    \subseteq B(v_0,3|e|).
    \]
    For this $k$, Lemma~\ref{lem:edge-cutoff}(ii) gives
    $\E_{\mathbf{K}_w}(\eta^w_{e,k})\lesssim k\lesssim1$,
    since $k$ depends only on the fixed $r_0$.
    By \eqref{eq:restriction} and Lemma~\ref{lem:energy-calculus}(iii),
    \[
    \begin{aligned}
        \bigl|\E_{\mathbf{K}_w}(h;\eta^w_{e,k})\bigr|
        &\le \Gamma[h](\mathbf{K}_w)^{(p_c-1)/p_c}
            \E_{\mathbf{K}_w}(\eta^w_{e,k})^{1/p_c}\\
        &\lesssim \Gamma[h]\bigl(B(v_0,3|e|)\bigr)^{(p_c-1)/p_c}.
    \end{aligned}
    \]
\end{proof}

Local energy convergence implies convergence of the flux across each cell side.

\begin{lemma}\label{lem:edge-flux-stability}
    Let $h,h_1,h_2,\ldots\in\F\cap C(\mathbf{K})$ be $p_c$-harmonic
    in a relatively open set $G\subset\mathbf{K}\setminus\partial\mathbf{Q}$.
    Suppose that $\E_{\mathbf{K}_w}(h_j-h)\to0$ for every
    $w\in\mathcal W_*^\circ(G)$. Then, for each such $w$ and every
    oriented side $\vec e$ of $\mathbf{Q}_w$,
    \[
    \lim_{j\to\infty}\mathcal I_{\mathbf{K}_w}(h_j;\vec e)
    =\mathcal I_{\mathbf{K}_w}(h;\vec e).
    \]
\end{lemma}

\begin{proof}
    Fix $w\in\mathcal W_*^\circ(G)$ and an oriented side $\vec e$ of
    $\mathbf{Q}_w$. For each fixed $k\ge1$,
    Definition~\ref{def:energy-variation} and
    Lemma~\ref{lem:energy-calculus}\textup{(v)} give
    \[
    \begin{aligned}
        &\bigl|\E_{\mathbf{K}_w}(h_j;\eta^w_{e,k})
              -\E_{\mathbf{K}_w}(h;\eta^w_{e,k})\bigr|\\
        &\quad\lesssim \E_{\mathbf{K}_w}(h_j-h)^{(p_c-1)/p_c}
              \E_{\mathbf{K}_w}(\eta^w_{e,k})^{1/p_c}
              \xrightarrow[j\to\infty]{}0.
    \end{aligned}
    \]
    By the above estimate and the triangle inequality,
for every $k\ge1$,
\[
\begin{aligned}
&\limsup_{j\to\infty}
\bigl|\mathcal I_{\mathbf K_w}(h_j;\vec e)
     -\mathcal I_{\mathbf K_w}(h;\vec e)\bigr|\\
&\quad\le
2\sup_{f\in\{h,h_1,h_2,\ldots\}}
\left|\mathcal I_{\mathbf K_w}(f;\vec e)
-\operatorname{sgn}(\vec e,\partial\mathbf Q_w)
 \E_{\mathbf K_w}(f;\eta^w_{e,k})\right|.
\end{aligned}
\]
It therefore suffices to show that the right-hand side
tends to zero as $k\to\infty$.

     Choose $k_0\ge1$ so that
    $8r_0\,3^{-k_0}|e|<\operatorname{dist}(e,\mathbf{K}\setminus G)$.
    Since the cell diameters tend to zero, there are
    $w_1,\ldots,w_N\in\mathcal W_*^\circ(G)$ such that
    \[
    \overline{U(\partial e;r_0\,3^{-k_0}|e|)}
    \subset\bigcup_{\ell=1}^{N}\mathbf{K}_{w_\ell}\Subset G.
    \]
    On each of these cells, the energy seminorm gives
    \[
    \sup_{j\ge1}\E_{\mathbf{K}_{w_\ell}}(h_j)^{1/p_c}
    \le \E_{\mathbf{K}_{w_\ell}}(h)^{1/p_c}
       +\sup_{j\ge1}\E_{\mathbf{K}_{w_\ell}}(h_j-h)^{1/p_c}<\infty.
    \]
    Thus \eqref{eq:restriction} gives, uniformly for
    $f\in\{h,h_1,h_2,\ldots\}$,
    \[
    \Gamma[f]\bigl(U(\partial e;r_0\,3^{-k_0}|e|)\bigr)
    \le\sum_{\ell=1}^{N}\E_{\mathbf{K}_{w_\ell}}(f)\lesssim1.
    \]

    For $k\ge k_0$, the telescoping formula after
    Definition~\ref{def:oriented-flux} and
    \eqref{eq:edge-increment-error} at level $k_0$ give
    \[
    \begin{aligned}
        &\bigl|\mathcal I_{\mathbf{K}_w}(f;\vec e)
          -\operatorname{sgn}(\vec e,\partial\mathbf{Q}_w)
            \E_{\mathbf{K}_w}(f;\eta^w_{e,k})\bigr|\\
        &\quad\lesssim
          \Gamma[f]\bigl(U(\partial e;r_0\,3^{-k_0}|e|)\bigr)^{(p_c-1)/p_c}
          \sum_{\ell=k}^{\infty}3^{-(\ell-k_0)(p_c-1)\alpha}\\
        &\quad\lesssim 3^{-(k-k_0)(p_c-1)\alpha}.
    \end{aligned}
    \]
    The constant is independent of $f$ and $k$. Since $(p_c-1)\alpha>0$,
    taking the supremum over $f$ and letting $k\to\infty$ gives the
    required uniform limit.
\end{proof}

Recall from Section~\ref{sec:carpet-geometry} that the holes of
$\mathbf{K}$ are the components $\mathbf{O}_{w'}=F_{w'}(\mathbf{O})$
of $\mathbf{Q}\setminus\mathbf{K}$, $w'\in\mathcal W_*$.

\begin{lemma}\label{lem:edge-flux-compatibility}
    Let $h\in\F\cap C(\mathbf K)$ be $p_c$-harmonic in a relatively
    open set $G\subset\mathbf K\setminus\partial\mathbf Q$.
    Let $w\in\mathcal W_*^\circ(G)$ and let $\vec e$ be an
    orientation of a side $e=[v_0,v_1]$ of $\mathbf Q_w$.
    \begin{enumerate}
        \item[\textup{(i)}]
        If $w'\in\mathcal W_*^\circ(G)$, $|w'|=|w|$ and
        $\mathbf Q_w\cap\mathbf Q_{w'}=e$, then
        \[
        \mathcal I_{\mathbf K_w}(h;\vec e)
        =\mathcal I_{\mathbf K_{w'}}(h;\vec e).
        \]
        \item[\textup{(ii)}]
        If $e\subset\partial\mathbf O_{w'}$ for some
        $w'\in\mathcal W_*$, then
        $\mathcal I_{\mathbf K_w}(h;\vec e)=0$.
    \end{enumerate}
\end{lemma}

\begin{proof}
    Let $(\eta^w_{e,k})_{k\ge1}$ be as in
    Lemma~\ref{lem:edge-cutoff}. In particular,
    $
    \supp\eta^w_{e,k}\cap\partial\mathbf Q_w\subset e^\circ.
    $

    \noindent\textup{(i)}
    The positive orientations of $\partial\mathbf Q_w$ and
    $\partial\mathbf Q_{w'}$ are opposite on $e$. Thus
    \[
    \operatorname{sgn}(\vec e,\partial\mathbf Q_w)
    =-\operatorname{sgn}(\vec e,\partial\mathbf Q_{w'}).
    \]
    By Definition~\ref{def:oriented-flux} and
    Proposition~\ref{lem:edge-flux-well-defined}, it suffices to
    choose cutoffs on $\mathbf K_{w'}$ such that
    \[
    \E_{\mathbf K_w}(h;\eta^w_{e,k})
    +\E_{\mathbf K_{w'}}(h;\eta^{w'}_{e,k})=0
    \qquad\text{for every }k\ge1.
    \]

    Take $i=1$ if $e$ is vertical and $i=2$ otherwise.
    By \eqref{eq:coordinate-reflections},
    \[
    \mathcal R_{i,v_0}|_e=\mathrm{id}_e,\qquad
    F_w^{-1}\circ\mathcal R_{i,v_0}\circ F_{w'}
    =\mathcal R_{i,(1/2,1/2)}.
    \]
    In particular, $\mathcal R_{i,v_0}(\mathbf K_{w'})=\mathbf K_w$.
    Set
    \[
    \eta^{w'}_{e,k}=\eta^w_{e,k}\circ\mathcal R_{i,v_0}.
    \]
    By Definition~\ref{SSE}\textup{(d)} and \eqref{eq:restriction},
    as in the proof of \eqref{eq:edge-cutoff-transport},
    \[
    \Gamma_{\mathbf K_{w'}}[f\circ\mathcal R_{i,v_0}](A)
    =\Gamma_{\mathbf K_w}[f]\bigl(\mathcal R_{i,v_0}(A)\bigr)
    \]
    for every $f\in\F(\mathbf K_w)$ and Borel set
    $A\subset\mathbf K_{w'}$.
    Since $\mathcal R_{i,v_0}$ preserves distances and fixes $e$
    pointwise, $(\eta^{w'}_{e,k})_{k\ge1}$ satisfies
    Lemma~\ref{lem:edge-cutoff} on $\mathbf K_{w'}$ and
    $\eta^{w'}_{e,k}|_e=\eta^w_{e,k}|_e$.

    Define
    \[
    \varphi_k(x)=
    \begin{cases}
        \eta^w_{e,k}(x), & x\in\mathbf K_w,\\
        \eta^{w'}_{e,k}(x), & x\in\mathbf K_{w'},\\
        0, & x\in\mathbf K\setminus
                  (\mathbf K_w\cup\mathbf K_{w'}).
    \end{cases}
    \]
    The two cutoffs agree on $e$ and are zero on the other sides.
    Hence $\varphi_k\in C(\mathbf K)$ and
    $\supp\varphi_k\subset\mathbf K_w\cup\mathbf K_{w'}\Subset G$.
    By Definition~\ref{SSE}\textup{(e)},
    $\varphi_k\in\F\cap C_c(G)\subset\F_0(G)$.
    By \eqref{eq:mixed-restriction} and the $p_c$-harmonicity of $h$,
    \[
    0=\E(h;\varphi_k)
    =\E_{\mathbf K_w}(h;\eta^w_{e,k})
     +\E_{\mathbf K_{w'}}(h;\eta^{w'}_{e,k}).
    \]

    \smallskip
    \noindent\textup{(ii)}
    Since $e\subset\partial\mathbf O_{w'}$, no other level-$|w|$
    cell meets $e^\circ$. Thus
    \[
    \mathbf K_w\cap\overline{\mathbf K\setminus\mathbf K_w}
    \subset\partial\mathbf Q_w\setminus e^\circ,
    \qquad
    \eta^w_{e,k}|_{\partial\mathbf Q_w\setminus e^\circ}=0.
    \]
    Extending $\eta^w_{e,k}$ by zero to $\mathbf K$, we obtain
    $\varphi_k\in\F\cap C_c(G)$ as in \textup{(i)}. Hence
    \[
    \E_{\mathbf K_w}(h;\eta^w_{e,k})=\E(h;\varphi_k)=0.
    \]
    By Definition~\ref{def:oriented-flux},
    $\mathcal I_{\mathbf K_w}(h;\vec e)=0$.
\end{proof}

\begin{lemma}\label{lem:edge-flux-subdivision}
    Let $h\in\F\cap C(\mathbf{K})$ be $p_c$-harmonic in a relatively
    open set $G\subset\mathbf{K}\setminus\partial\mathbf{Q}$.
    Fix $w\in\mathcal W_*^\circ(G)$ and a side $e=[v_0,v_M]$ of
    $\mathbf{Q}_w$. Let $e=\bigcup_{i=1}^M e_i$ be a subdivision
    in order from $v_0$ to $v_M$, where $e_i=[v_{i-1},v_i]$ is a
    side of $\mathbf{Q}_{w_i}\subseteq\mathbf{Q}_w$.
    With $\vec e=\overrightarrow{v_0v_M}$ and
    $\vec e_i=\overrightarrow{v_{i-1}v_i}$, we have
    \begin{equation}\label{eq:eei}
        \mathcal I_{\mathbf{K}_w}(h;\vec e)
        =\sum_{i=1}^M\mathcal I_{\mathbf{K}_{w_i}}(h;\vec e_i).
    \end{equation}
\end{lemma}

\begin{proof}
    Assume \eqref{eq:eei} whenever $|e_1|=\cdots=|e_M|=|e|/M$.
    For an arbitrary subdivision, set $n=\max_{1\le i\le M}|w_i|$.
    By Section~\ref{sec:carpet-geometry}, the level-$n$ subdivision of $e_i$ is
    \[
    e_i=\bigcup_{j=1}^{3^{n-|w_i|}}e_{ij},\qquad
    |e_{ij}|=\frac{3^{-|w_i|}}{3^{n-|w_i|}}=3^{-n},
    \]
    where $e_{ij}$ is a side of $\mathbf{Q}_{w_{ij}}\subseteq\mathbf{Q}_{w_i}$
    and $\vec e_{ij}$ is oriented along $\vec e_i$.
    The equal-length case on $e_i$ gives
    \begin{equation}\label{eq:edge-flux-refined-piece}
        \sum_{j=1}^{3^{n-|w_i|}}
            \mathcal I_{\mathbf{K}_{w_{ij}}}(h;\vec e_{ij})
        =\mathcal I_{\mathbf{K}_{w_i}}(h;\vec e_i),
        \qquad 1\le i\le M.
    \end{equation}
    Applying the same case to $e=\bigcup_{i,j}e_{ij}$ and using
    \eqref{eq:edge-flux-refined-piece} gives
    \[
    \begin{aligned}
        \mathcal I_{\mathbf{K}_w}(h;\vec e)
        =\sum_{i=1}^M\sum_{j=1}^{3^{n-|w_i|}}
            \mathcal I_{\mathbf{K}_{w_{ij}}}(h;\vec e_{ij})
        =
            \sum_{i=1}^M\mathcal I_{\mathbf{K}_{w_i}}(h;\vec e_i).
    \end{aligned}
    \]

    Now assume $|w_i|=n$ for all $i$. Choose the cutoff sequences on
    $e$ and on each $e_i$ as in Lemma~\ref{lem:edge-cutoff}.
    By Proposition~\ref{lem:edge-flux-well-defined}, the flux on each
    oriented edge is independent of this choice. Set
    \begin{align}\label{xi}
    \xi_k(x)=
    \begin{cases}
        \eta^{w_i}_{e_i,k}(x), & x\in\mathbf{K}_{w_i},\quad 1\le i\le M,\\
        0, & x\in\mathbf{K}_w\setminus\bigcup_{i=1}^M\mathbf{K}_{w_i}.
    \end{cases}
    \end{align}
    Since $e_i\subseteq\partial\mathbf{Q}_w$, of the two level-$n$
grid squares with $e_i$ as a side, only $\mathbf{Q}_{w_i}$
is contained in $\mathbf{Q}_w$. Hence, for every
$s\in\mathcal W_n$ with $\mathbf{Q}_s\subseteq\mathbf{Q}_w$
and $s\ne w_i$,
\[
\mathbf{Q}_s\cap e_i^\circ=\varnothing,\qquad
\mathbf{K}_{w_i}\cap\mathbf{K}_s
\subseteq\partial\mathbf{Q}_{w_i}\setminus e_i^\circ.
\]
By Lemma~\ref{lem:edge-cutoff},
\[
\eta^{w_i}_{e_i,k}=0
\qquad\text{on }\mathbf{K}_{w_i}\cap\mathbf{K}_s.
\]
Thus the functions in \eqref{xi} agree on the intersections
of the level-$n$ cells, and $\xi_k\in C(\mathbf{K}_w)$.

For each $s\in\mathcal W_n$ with
$\mathbf{Q}_s\subseteq\mathbf{Q}_w$, we have
\[
\xi_k|_{\mathbf{K}_s}
=
\begin{cases}
    \eta^{w_i}_{e_i,k}, & s=w_i,\quad 1\le i\le M,\\
    0, & s\notin\{w_1,\ldots,w_M\}.
\end{cases}
\]
In either case, $\xi_k|_{\mathbf{K}_s}\in\F(\mathbf{K}_s)$.
Applying Definition~\ref{SSE}\textup{(e)} successively
$n-|w|$ times, we obtain $\xi_k\in\F(\mathbf{K}_w)$. By the same decomposition,
    Lemma~\ref{lem:edge-cutoff}(ii), \eqref{eq:mixed-restriction} and~\eqref{xi}, we have
    \[
    \begin{aligned}
        \E_{\mathbf{K}_w}(\xi_k)
        =\sum_{i=1}^M\E_{\mathbf{K}_{w_i}}(\eta^{w_i}_{e_i,k})
          \lesssim Mk,\
        \E_{\mathbf{K}_w}(h;\xi_k)
        =\sum_{i=1}^M\E_{\mathbf{K}_{w_i}}(h;\eta^{w_i}_{e_i,k}).
    \end{aligned}
    \]

    Each $\vec e_i$ points along $\vec e$, and all the squares lie on
the same side of $e$. Thus the orientation signs agree.
By Definition~\ref{def:oriented-flux}, Lemma~\ref{lem:energy-calculus}(i)
and the preceding identity,
\[
\left|\mathcal I_{\mathbf{K}_w}(h;\vec e)
    -\sum_{i=1}^M\mathcal I_{\mathbf{K}_{w_i}}(h;\vec e_i)\right|
=\lim_{k\to\infty}
    \bigl|\E_{\mathbf{K}_w}(h;\eta^w_{e,k}-\xi_k)\bigr|.
\] It suffices to show that $\bigl|\E_{\mathbf{K}_w}(h;\eta^w_{e,k}-\xi_k)\bigr|\to 0 $ when $ k\to\infty.$

Since $3^{-k}|e_i|\le3^{-k}|e|$, Lemma~\ref{lem:edge-cutoff}
and continuity give
\[
\begin{aligned}
    \eta^w_{e,k}=\xi_k=1
        \text{ on }e\setminus\bigcup_{i=0}^M B(v_i,3^{-k}|e|),\
    \eta^w_{e,k}=\xi_k=0
       \text{ on }\partial\mathbf{Q}_w\setminus e^\circ.
\end{aligned}
\]
Since $0\le\eta^w_{e,k},\xi_k\le1$, we have
$\|\eta^w_{e,k}-\xi_k\|_{C(\mathbf{K}_w)}\le1$. By Definition~\ref{SSE}(b), Lemma~\ref{lem:edge-cutoff}(ii)
and the above estimate for $\E_{\mathbf{K}_w}(\xi_k)$,
\[
\E_{\mathbf{K}_w}(\eta^w_{e,k}-\xi_k)^{1/p_c}
\le \E_{\mathbf{K}_w}(\eta^w_{e,k})^{1/p_c}
   +\E_{\mathbf{K}_w}(\xi_k)^{1/p_c}
\lesssim_M k^{1/p_c}.
\]

Choose $k$ sufficiently large so that
$4\cdot3^{-k}|e|<|e_1|$. Since
\[
|v_i-v_j|=|i-j|\,|e_1|
\ge |e_1|>4\cdot3^{-k}|e|
\qquad\text{for }i\ne j,
\]
the balls $B(v_i,2\cdot3^{-k}|e|)$, $0\le i\le M$,
are pairwise disjoint.
By Lemma~\ref{lem:cutoff}(i), for each $0\le i\le M$,
there exists $\varphi_{v_i,k}\in\F\cap C(\mathbf{K})$
such that
$
0\le\varphi_{v_i,k}\le1,\
\varphi_{v_i,k}|_{\overline{B(v_i,3^{-k}|e|)}}=1,
$ and $$
\supp\varphi_{v_i,k}\subset B(v_i,2\cdot3^{-k}|e|),
\  \E(\varphi_{v_i,k})\lesssim1.
$$
In particular,
\[
0\le\sum_{i=0}^M\varphi_{v_i,k}\le1.
\]
Thus the supports are pairwise disjoint and
$0\le\sum_{i=0}^M\varphi_{v_i,k}\le1$. By \eqref{eq:restriction}
and the energy seminorm in Definition~\ref{SSE}(b),
\[
\E_{\mathbf{K}_w}\!\left(\sum_{i=0}^M\varphi_{v_i,k}\right)^{1/p_c}
\le\sum_{i=0}^M\E(\varphi_{v_i,k})^{1/p_c}\lesssim M+1.
\]

For $x\in\partial\mathbf{Q}_w$, disjointness and the boundary values
of $\eta^w_{e,k}$ and $\xi_k$ above give
$$
\sum_{j=0}^M\varphi_{v_j,k}(x)=\varphi_{v_i,k}(x)=1
   \text{ if }x\in B(v_i,3^{-k}|e|),$$ and $$
\eta^w_{e,k}(x)-\xi_k(x) =0
   \text{ if }x\notin\bigcup_{i=0}^M B(v_i,3^{-k}|e|).
$$
Hence
\[
\left(1-\sum_{i=0}^M\varphi_{v_i,k}\right)(\eta^w_{e,k}-\xi_k)=0
\qquad\text{on }\partial\mathbf{Q}_w.
\]
Extend this product by $0$ on $\mathbf{K}\setminus\mathbf{K}_w$.
Since $\mathbf{K}_w\Subset G$, the extension belongs to $\F_0(G)$,
as in the proof of Proposition~\ref{lem:edge-flux-well-defined}.
Testing the harmonicity of $h$ with this extension gives
\[
\E_{\mathbf{K}_w}(h;\eta^w_{e,k}-\xi_k)
=\E_{\mathbf{K}_w}\!\left(h;
  \left(\sum_{i=0}^M\varphi_{v_i,k}\right)(\eta^w_{e,k}-\xi_k)\right).
\]

Since $\mathbf{K}_w\Subset G$, apply \eqref{eq:crit-local-decay} at
$v_i$ with radii $2\cdot3^{-k}|e|$ and
$\operatorname{dist}(\mathbf{K}_w,\mathbf{K}\setminus G)/8$.
For all sufficiently large $k$,
\[
\Gamma[h]\bigl(B(v_i,2\cdot3^{-k}|e|)\bigr)
\lesssim_{w,G}3^{-kp_c\alpha}\E(h),
\qquad 0\le i\le M.
\]
By harmonicity, Theorem~\ref{thm:energy-properties}(v), and
Lemma~\ref{lem:energy-calculus}(iii), (iv),
\[
\begin{aligned}
    \bigl|\E_{\mathbf{K}_w}(h;\eta^w_{e,k}-\xi_k)\bigr|
    &\quad\lesssim_M k^{1/p_c}
        \left(\sum_{i=0}^M
        \Gamma[h]\bigl(B(v_i,2\cdot3^{-k}|e|)\bigr)
        \right)^{(p_c-1)/p_c}\\
    &\quad\lesssim_{M,w,G} \E(h)^{(p_c-1)/p_c}\,
         k^{1/p_c}3^{-k\alpha(p_c-1)}
      \xrightarrow[k\to\infty]{}0.
\end{aligned}
\]
This proves \eqref{eq:eei}.
\end{proof}

\begin{lemma}\label{lem:edge-flux-conservation}
    Let $h\in\F\cap C(\mathbf{K})$ be $p_c$-harmonic in a relatively
    open set $G\subset\mathbf{K}\setminus\partial\mathbf{Q}$.
    Fix $w\in\mathcal W_*^\circ(G)$. Write
    $\partial\mathbf{Q}_w=\bigcup_{i=1}^4 e_i$ and orient the four
    sides consistently along $\partial\mathbf{Q}_w$. Then
    \[
    \sum_{i=1}^4\mathcal I_{\mathbf{K}_w}(h;\vec e_i)=0.
    \]
\end{lemma}

\begin{proof}
    By Definition~\ref{SSE}(a), $\E_{\mathbf{K}_w}(h;1)=0$.
    Since the four orientation signs agree, Definition~\ref{def:oriented-flux}
    and Lemma~\ref{lem:energy-calculus}(i) give
    \[
    \left|\sum_{i=1}^4\mathcal I_{\mathbf{K}_w}(h;\vec e_i)\right|
    =\lim_{k\to\infty}
      \left|\E_{\mathbf{K}_w}\!\left(h;\sum_{i=1}^4\eta^w_{e_i,k}-1\right)\right|.
    \]

    By Lemma~\ref{lem:edge-cutoff} and continuity, for $1\le i\le4$,
    \begin{align}\label{sum1}
    \sum_{j=1}^4\eta^w_{e_j,k}=\eta^w_{e_i,k}=1
    \quad\text{on } e_i\setminus U(\partial e_i;3^{-k}|e_i|).
    \end{align}
    Since $0\le\eta^w_{e_i,k}\le1$, the energy seminorm and
    Lemma~\ref{lem:edge-cutoff}(ii) give
    $$
        \left\|\sum_{i=1}^4\eta^w_{e_i,k}-1\right\|_{C(\mathbf{K}_w)}
        \le3,$$ and $$
        \E_{\mathbf{K}_w}\!\left(\sum_{i=1}^4\eta^w_{e_i,k}-1\right)^{1/p_c}
        \le\sum_{i=1}^4\E_{\mathbf{K}_w}(\eta^w_{e_i,k})^{1/p_c}
          \lesssim k^{1/p_c}.
    $$

    At the four vertices, choose $\chi_k$ as in the proof of
    Lemma~\ref{lem:edge-flux-subdivision}. Then
   $
        0\le\chi_k\le1,\ \E_{\mathbf{K}_w}(\chi_k)\lesssim1,$ and $
        \chi_k=1\text{ on }\mathbf{K}_w\cap U(V(\mathbf{Q}_w);3^{-k}|e_1|),\
        \supp\chi_k\subseteq
        \mathbf{K}_w\cap U(V(\mathbf{Q}_w);2\cdot3^{-k}|e_1|).
    $
    From this and \eqref{sum1}, we have
    \[
    (1-\chi_k)\left(\sum_{i=1}^4\eta^w_{e_i,k}-1\right)=0
    \quad\text{on }\partial\mathbf{Q}_w.
    \]
    Testing harmonicity with its zero extension in $\F_0(G)$ gives
    \[
    \E_{\mathbf{K}_w}\!\left(h;(1-\chi_k)
        \left(\sum_{i=1}^4\eta^w_{e_i,k}-1\right)\right)=0.
    \]
    By Theorem~\ref{thm:energy-properties}(v),
    \[
    \begin{aligned}
        \E_{\mathbf{K}_w}\!\left(\chi_k
            \left(\sum_{i=1}^4\eta^w_{e_i,k}-1\right)\right)^{1/p_c}\le
            \E_{\mathbf{K}_w}\!\left(\sum_{i=1}^4\eta^w_{e_i,k}-1\right)^{1/p_c}
            +3\,\E_{\mathbf{K}_w}(\chi_k)^{1/p_c}
            \lesssim k^{1/p_c}.
    \end{aligned}
    \]
    By linearity and Lemma~\ref{lem:energy-calculus}(iii), (iv),
    \begin{equation}\label{eq:flux-at-four-vertices}
        \begin{aligned}
            \left|\E_{\mathbf{K}_w}\!\left(h;\sum_{i=1}^4\eta^w_{e_i,k}-1\right)\right|
            &\quad=\left|\E_{\mathbf{K}_w}\!\left(h;\chi_k
                \left(\sum_{i=1}^4\eta^w_{e_i,k}-1\right)\right)\right|\lesssim k^{1/p_c}\,\Gamma[h](\supp\chi_k)^{(p_c-1)/p_c}\\
            &\quad\le k^{1/p_c}
                \left(\sum_{v\in V(\mathbf{Q}_w)}
                \Gamma[h]\bigl(B(v,2\cdot3^{-k}|e_1|)\bigr)\right)^{(p_c-1)/p_c}.
        \end{aligned}
    \end{equation}

    Set
\[
r=\frac18\dist(\mathbf K_w,\mathbf K\setminus G).
\]
Then $B(v,4r)\Subset G$ for every $v\in V(\mathbf Q_w)$.
For all sufficiently large $k$, we have
$2\cdot3^{-k}|e_1|\le r$.
By \eqref{eq:crit-local-decay},
\[
\begin{aligned}
\sum_{v\in V(\mathbf Q_w)}
    \Gamma[h]\bigl(B(v,2\cdot3^{-k}|e_1|)\bigr)
\lesssim
    \left(\frac{2\cdot3^{-k}|e_1|}{r}\right)^{p_c\alpha}
    \sum_{v\in V(\mathbf Q_w)}\Gamma[h](B(v,2r))\lesssim_{w,G}3^{-kp_c\alpha}\E(h).
\end{aligned}
\]
Substituting this into \eqref{eq:flux-at-four-vertices},
we obtain
\[
\left|\E_{\mathbf K_w}\left(h;
    \sum_{i=1}^4\eta^w_{e_i,k}-1\right)\right|
\lesssim_{w,G}
k^{1/p_c}3^{-k\alpha(p_c-1)}
\E(h)^{(p_c-1)/p_c}
\xrightarrow[k\to\infty]{}0.
\]
\end{proof}

\begin{lemma}\label{lem:edge-flux-closed-path}
    Let $G=\mathbf K\setminus\partial\mathbf Q$ and let
    $\gamma=\bigcup_{i=1}^M e_i\subset G$ be a closed grid-path.
    Suppose that each $e_i$ is a side of $\mathbf Q_{w_i}$ with
    $w_i\in\mathcal W_*^\circ(G)$. Orient the sides consistently along $\gamma$.
    Then
    \[
    \sum_{i=1}^M\mathcal I_{\mathbf K_{w_i}}(h;\vec e_i)=0.
    \]
\end{lemma}

\begin{proof}
Set $n=\max_{1\le i\le M}|w_i|$. By \eqref{eq:eei}, subdividing
each $e_i$ into sides of level-$n$ cell squares in $\mathbf Q_{w_i}$
preserves the flux sum. Relabel the resulting sides and cells,
using $M$ for the new number of sides. By the 
Definition~\ref{def:oriented-flux}, we may take $\gamma$ counterclockwise.
Then
$
|e_i|=3^{-n},\
\operatorname{sgn}(\vec e_i,\gamma)=1,\ 1\le i\le M.
$
    Let $D_\gamma$ be as in Section~\ref{sec:carpet-geometry}. Set
    \[
    \mathcal W_n'=\{w\in\mathcal W_n:
        \mathbf Q_w\subseteq\overline{D_\gamma}\}.
    \]
    Since $\overline{D_\gamma}\Subset\mathbf Q^\circ$,
    $\mathcal W_n'\subseteq\mathcal W_*^\circ(G)$.
    For $w\in\mathcal W_n'$, let $\vec e_w$ denote the counterclockwise
    orientation of a side $e$ of $\mathbf Q_w$.
    By Lemma~\ref{lem:edge-flux-conservation},
    \[
    \sum_{e\text{ a side of }\mathbf Q_w}
        \mathcal I_{\mathbf K_w}(h;\vec e_w)=0
    \qquad\text{ for }w\in\mathcal W_n'.
    \]
    It suffices to prove
\[
\sum_{i=1}^M \mathcal I_{\mathbf K_{w_i}}(h;\vec e_i)
=
\sum_{w\in\mathcal W_n'}
\sum_{e\text{ a side of }\mathbf Q_w}
\mathcal I_{\mathbf K_w}(h;\vec e_w).
\]

    Since $\gamma$ lies on the level-$n$ grid and $\gamma\subset\mathbf K$,
    the pieces inside $\gamma$ have disjoint interiors and give
    \[
    \overline{D_\gamma}
    =
    \bigcup_{w\in\mathcal W_n'}\mathbf Q_w
    \;\cup\!
    \bigcup_{\substack{s\in\mathcal W_*,\ |s|<n\\
                       \mathbf O_s\subseteq D_\gamma}}
        \overline{\mathbf O_s}.
    \]

    Let $w\in\mathcal W_n'$ and let $e$ be a side of
$\mathbf Q_w$ with $e^\circ\subset D_\gamma$.
If $e=\mathbf Q_w\cap\mathbf Q_{w'}$ for some
$w'\in\mathcal W_n'$, then $\vec e_{w'}=-\vec e_w$.
By Lemma~\ref{lem:edge-flux-compatibility}\textup{(i)}
and Definition~\ref{def:oriented-flux},
\[
\mathcal I_{\mathbf K_w}(h;\vec e_w)
=\mathcal I_{\mathbf K_{w'}}(h;\vec e_w)
=-\mathcal I_{\mathbf K_{w'}}(h;\vec e_{w'}).
\]
Otherwise, by the above decomposition of $\overline{D_\gamma}$,
$e\subseteq\partial\mathbf O_s$ for some $s\in\mathcal W_*$
with $|s|<n$. Hence Lemma~\ref{lem:edge-flux-compatibility}
\textup{(ii)} gives
$
\mathcal I_{\mathbf K_w}(h;\vec e_w)=0.
$
    Thus the sum over all cell sides reduces to the sides on $\gamma$,
    \[
    \sum_{w\in\mathcal W_n'}\sum_{\substack{e\text{ a side of }\mathbf Q_w\\
                                          e\subseteq\gamma}}
        \mathcal I_{\mathbf K_w}(h;\vec e_w)
    =
    \sum_{w\in\mathcal W_n'}\sum_{e\text{ a side of }\mathbf Q_w}
        \mathcal I_{\mathbf K_w}(h;\vec e_w)=0.
    \]

For each $e_i$, consider the adjacent piece on the $D_\gamma$ side.
    If this piece is a square $\mathbf Q_w$, then $\vec e_w=\vec e_i$.
    By Lemma~\ref{lem:edge-flux-compatibility}\textup{(i)--(ii)},
    \[
    \mathcal I_{\mathbf K_{w_i}}(h;\vec e_i)
    =
    \begin{cases}
    \mathcal I_{\mathbf K_w}(h;\vec e_w),
      & w\in\mathcal W_n',\ e_i\subseteq\partial\mathbf Q_w,\\
    0,
      & \mathbf O_s\subseteq D_\gamma,\ e_i\subseteq\partial\mathbf O_s.
    \end{cases}
    \]
    Each square-side term on $\gamma$ occurs once in the first case.
    Summing over $i$ gives
    \[
    \sum_{i=1}^M\mathcal I_{\mathbf K_{w_i}}(h;\vec e_i)
    =
    \sum_{w\in\mathcal W_n'}\sum_{\substack{e\text{ a side of }\mathbf Q_w\\
                                          e\subseteq\gamma}}
        \mathcal I_{\mathbf K_w}(h;\vec e_w)=0.
    \]
\end{proof}

\newpage

\section{Construction and properties of the conjugate}\label{sec:conjugate-functions}

\subsection{Proof of Theorem~\ref{lem:conjugate-continuity}}\label{sec:conjugate-proof}

We first define $\psi_h$ on the interior grid vertices by summing
fluxes along grid paths. To extend $\psi_h$ by continuity, we estimate
the difference of its values at two nearby vertices.

Let $\widetilde G\subseteq\mathbf Q^\circ$ be open and simply connected,
and suppose that $G=\widetilde G\cap\mathbf K$ is connected.
Let $h\in\F\cap C(\mathbf K)$ be $p_c$-harmonic in $G$.
Recall $\mathcal W_*^\circ(G)$ and $\mathbf V_*^\circ(G)$
from \eqref{eq:interior-words}.

\begin{definition}\label{def:path-flux}\rm
    For distinct $v,v'\in\mathbf V_*^\circ(G)$, use the construction
    in the proof of Lemma~\ref{lem:preliminary-path-existence} to choose
    a grid path $v_0=v,\ldots,v_M=v'$. Each $[v_{i-1},v_i]$ is a side of
    $\mathbf Q_{w_i}\Subset\widetilde G$, so
    $\mathbf K_{w_i}\Subset G$ and $w_i\in\mathcal W_*^\circ(G)$.
    With the oriented flux from Definition~\ref{def:oriented-flux}, set
    \[
    \ell_h(v,v')
    :=
    \sum_{i=1}^M
    \mathcal I_{\mathbf K_{w_i}}(h;\overrightarrow{v_{i-1}v_i}).
    \]
    Set $\ell_h(v,v)=0$ for $v\in\mathbf V_*^\circ(G)$.
\end{definition}

The next lemma shows that $\ell_h(v,v')$ is independent of the
choice of path and incident cells.

\begin{lemma}\label{cor:flux-path-independence}
    Let $\gamma=(v_0,\ldots,v_M)$ and $\xi=(v'_0,\ldots,v'_{M'})$
    be two paths from $v$ to $v'$ as in Definition~\ref{def:path-flux},
    with incident cell squares $\mathbf Q_{w_i}$ and
    $\mathbf Q_{w'_i}$, respectively. Then
    \[
    \sum_{i=1}^{M}
    \mathcal I_{\mathbf K_{w_i}}(h;\overrightarrow{v_{i-1}v_i})
    =
    \sum_{i=1}^{M'}
    \mathcal I_{\mathbf K_{w'_i}}(h;\overrightarrow{v'_{i-1}v'_i}).
    \]
\end{lemma}

\begin{proof}
    Let $\gamma_n$ and $\xi_n$ be the level-$n$ subdivisions of
    $\gamma$ and $\xi$, where
    \[
    n=\max\left\{\max_{1\le i\le M}|w_i|,
                 \max_{1\le i\le M'}|w'_i|\right\}.
    \]
    For level-$n$ squares $\mathbf Q_w,\mathbf Q_{w'}\Subset\widetilde G$
    incident to $e$, Lemma~\ref{lem:edge-flux-compatibility}\textup{(i)}
    and Definition~\ref{def:oriented-flux} give
    \[
    I(\vec e):=\mathcal I_{\mathbf K_w}(h;\vec e)
    =\mathcal I_{\mathbf K_{w'}}(h;\vec e),
    \qquad I(\vec e)+I(-\vec e)=0.
    \]

        Write the subdivided paths as
    \[
    \gamma_n=(v=a_0,\ldots,a_{M_n}=v'),
    \qquad
    \xi_n=(v=b_0,\ldots,b_{M'_n}=v').
    \]
    Set
    \[
    \eta=(a_0,\ldots,a_{M_n},b_{M'_n-1},\ldots,b_0).
    \] Splitting $\eta$ at repeated
    vertices gives simple closed grid-paths $\sigma_1,\ldots,\sigma_N$
    and two-edge pieces $(\vec f_k,-\vec f_k)$, $1\le k\le L$.
    Since $\widetilde G$ is simply connected,
    \[
    \overline{D_{\sigma_j}}\Subset\widetilde G,\qquad
    \mathbf K_w\Subset G
    \quad\text{for }\mathbf Q_w\subseteq\overline{D_{\sigma_j}}.
    \]
    By the proof of Lemma~\ref{lem:edge-flux-closed-path},
    $\sum_{\vec e\in\sigma_j} I(\vec e)=0$ for $1\le j\le N$.
    Thus, by \eqref{eq:eei}, the difference of the two sums in the
    statement is
    \[
    \begin{aligned}
    \sum_{\vec e\in\gamma_n} I(\vec e)
    -\sum_{\vec e\in\xi_n} I(\vec e)
    =\sum_{\vec e\in\eta} I(\vec e)=\sum_{j=1}^{N}\sum_{\vec e\in\sigma_j} I(\vec e)
      +\sum_{k=1}^{L}\bigl(I(\vec f_k)+I(-\vec f_k)\bigr)
    =0,
    \end{aligned}
    \]
    with sums taken over edge traversals.
\end{proof}

\begin{definition}\label{def:vertex-conjugate}\rm
    Fix $v_*\in\mathbf V_*^\circ(G)$ and define
    \[
    \psi_h(v)=\ell_h(v_*,v),
    \qquad v\in\mathbf V_*^\circ(G).
    \]
    In particular, $\psi_h(v_*)=0$.
\end{definition}

\begin{remark}\rm
    For $v,v'\in\mathbf V_*^\circ(G)$, follow paths from $v_*$ to $v$ and
    from $v$ to $v'$, then reverse a path from $v_*$ to $v'$.
    The closed-walk argument in the proof of
    Lemma~\ref{cor:flux-path-independence} gives
    \[
    \psi_h(v')-\psi_h(v)
    =\ell_h(v_*,v')-\ell_h(v_*,v)
    =\ell_h(v,v').
    \]
    For a single oriented side this gives \eqref{eq:current}.
\end{remark}

We now take $\widetilde G=\mathbf Q^\circ$ and
$G=\mathbf Q^\circ\cap\mathbf K$. To allow paths through holes, set
\[
\widetilde\psi_h(v)=\psi_h(v),
\qquad v\in\mathbf V_*^\circ(\mathbf Q^\circ\cap\mathbf K).
\]

For $w\in\mathcal W_*$, join any two subdivision vertices $v,v'$ on
$\partial\mathbf O_w$ by a path $v=v_0,\ldots,v_M=v'$ along that boundary,
with each $[v_{i-1},v_i]$ a side of a common-level cell square
$\mathbf Q_{w_i}\Subset\mathbf Q^\circ$.
By \eqref{eq:current} and Lemma~\ref{lem:edge-flux-compatibility}\textup{(ii)},
\[
\psi_h(v')-\psi_h(v)
=\sum_{i=1}^M\mathcal I_{\mathbf K_{w_i}}(h;\overrightarrow{v_{i-1}v_i})
=0.
\]
Assign this common value to $\widetilde\psi_h$ at the subdivision vertices
in $\overline{\mathbf O_w}$. Then
\begin{equation}\label{eq:hole-vertex-values}
    \widetilde\psi_h(v)=\widetilde\psi_h(v'),
    \qquad v,v'\in\overline{\mathbf O_w}\cap 3^{-m}\mathbb Z^2,\quad m\ge0.
\end{equation}

\begin{lemma}\label{lem:conjugate-vertex-bound}
    There exists $\Lambda>1$ such that, for $z\in \mathbf Q^\circ\cap\mathbf K$ and $r>0$ with
    $B(z,\Lambda r)\Subset \mathbf Q^\circ\cap\mathbf K$,
    \[
    |\psi_h(x)-\psi_h(y)|
    \lesssim\Gamma[h]\bigl(B(z,\Lambda r)\bigr)^{(p_c-1)/p_c},
    \qquad x,y\in\mathbf V_*^\circ(\mathbf Q^\circ\cap\mathbf K)\cap B(z,r).
    \]
\end{lemma}

\begin{proof}
    Fix distinct $x,y\in\mathbf V_*^\circ(\mathbf Q^\circ\cap\mathbf K)\cap B(z,r)$.
    Choose $n\ge1$ such that $3^{-n}\le r<3^{1-n}$ and
$m\ge n$ such that $x,y\in3^{-m}\mathbb Z^2$.

By \eqref{eq:current} and~\eqref{eq:hole-vertex-values},
it suffices to estimate the fluxes along a subdivision
path joining $x$ and $y$ in $\mathbf Q^\circ$.

For $a=(s,t)\in\{x,y\}$ and $n\le\ell\le m$, set
\[
a_\ell=3^{-\ell}
\bigl(\lfloor3^\ell s\rfloor,\lfloor3^\ell t\rfloor\bigr).
\]
In particular, $x_m=x$ and $y_m=y$.
We join the following points in order,
\[
x=x_m,\ldots,x_n,y_n,\ldots,y_m=y.
\]
For $n<\ell\le m$, join $x_\ell$ to $x_{\ell-1}$
and $y_{\ell-1}$ to $y_\ell$ by level-$\ell$ grid edges.
Join $x_n$ to $y_n$ by level-$n$ grid edges.
In each case, move first horizontally and then vertically.

Let $\gamma$ be the resulting path with successive vertices
$v_0=x,\ldots,v_N=y$ and put $e_k=[v_{k-1},v_k]$.
Since
\[
3^\ell(a_\ell-a_{\ell-1})\in\{0,1,2\}^2,
\qquad n<\ell\le m,
\]
at most four level-$\ell$ edges are needed to join
$a_\ell$ and $a_{\ell-1}$.
Moreover,
\[
|x_n-y_n|
\le |x-y|+2\sqrt{2}\,3^{-n}
\le 2r+2\sqrt{2}\,3^{-n}
\lesssim 3^{-n}.
\]
Hence
\[
\#\{k:|e_k|=3^{-\ell}\}\lesssim1
\qquad\text{for every }n\le\ell\le m.
\]
It follows that
    \[
    \sup_{v\in\gamma}|v-z|
    \le |x-z|+\sum_{k=1}^N|e_k|
    \le r+C\sum_{\ell=n}^m3^{-\ell}\lesssim r.
    \]
    Take $\Lambda>C$, where $\sup_{v\in\gamma}|v-z|\le Cr$.
    Since $B(z,\Lambda r)\Subset\mathbf Q^\circ\cap\mathbf K$ and
    $\partial\mathbf Q\subset\mathbf K$,
    \[
    \sup_{v\in\gamma}|v-z|\le Cr<\Lambda r
    \le\operatorname{dist}(z,\partial\mathbf Q),
    \qquad \gamma\subset\mathbf Q^\circ.
    \]

    For $|e_k|=3^{-(n+j)}$, the subdivision in
    Section~\ref{sec:carpet-geometry} gives
    \[
    e_k\text{ is a side of }\mathbf Q_{w_k},\quad w_k\in\mathcal W_{n+j},
    \qquad\text{or}\qquad
    e_k\subseteq\overline{\mathbf O_u},\quad u\in\mathcal W_*.
    \]
    In the second case, \eqref{eq:hole-vertex-values} gives
    $\widetilde\psi_h(v_k)-\widetilde\psi_h(v_{k-1})=0$.

    In the first case, take $\Lambda_0>4+12r_0$, where $r_0$ is from
    Lemma~\ref{lem:edge-cutoff}(i). For sufficiently large $\Lambda$,
    \[
    \mathbf K_{w_k}\subset B(v_{k-1},\Lambda_0|e_k|)
    \subset B(v_{k-1},4\Lambda_0r)
    \subset B(z,\Lambda r)\Subset \mathbf Q^\circ\cap\mathbf K.
    \]
    Thus $\operatorname{dist}(e_k,\partial\mathbf Q)
    \ge(4\Lambda_0-1)|e_k|$.
    By \eqref{eq:current}, Lemma~\ref{lem:edge-flux}, and
    \eqref{eq:crit-local-decay} with reference radius $\Lambda_0r$,
    \[
    \begin{aligned}
        |\widetilde\psi_h(v_k)-\widetilde\psi_h(v_{k-1})|
        &=|\mathcal I_{\mathbf K_{w_k}}(h;\overrightarrow{v_{k-1}v_k})|\\
        &\lesssim
        \Gamma[h]\bigl(B(v_{k-1},\Lambda_0|e_k|)\bigr)^{(p_c-1)/p_c}\\
        &\lesssim
        \left(\frac{|e_k|}{r}\right)^{\alpha(p_c-1)}
        \Gamma[h]\bigl(B(z,\Lambda r)\bigr)^{(p_c-1)/p_c}\\
        &\le
        3^{-j\alpha(p_c-1)}
        \Gamma[h]\bigl(B(z,\Lambda r)\bigr)^{(p_c-1)/p_c}.
    \end{aligned}
    \]
    Summing by side length gives
    \[
    \begin{aligned}
        |\psi_h(x)-\psi_h(y)|
        &\le\sum_{k=1}^N|\widetilde\psi_h(v_k)-\widetilde\psi_h(v_{k-1})|\\
        &\lesssim
        \Gamma[h]\bigl(B(z,\Lambda r)\bigr)^{(p_c-1)/p_c}
        \sum_{j\ge0}3^{-j\alpha(p_c-1)}
        \lesssim
        \Gamma[h]\bigl(B(z,\Lambda r)\bigr)^{(p_c-1)/p_c}.
    \end{aligned}
    \]
\end{proof}

Fix $z\in\mathbf Q^\circ\cap\mathbf K$ and choose $R>0$ with
$B(z,4R)\Subset\mathbf Q^\circ\cap\mathbf K$.
For $0<\Lambda r\le R$, Lemma~\ref{lem:conjugate-vertex-bound}
and \eqref{eq:crit-local-decay} give
\[
\osc_{\mathbf V_*^\circ(G)\cap B(z,r)}\psi_h
\lesssim
\left(\frac{\Lambda r}{R}\right)^{\alpha(p_c-1)}
\Gamma[h]\bigl(B(z,2R)\bigr)^{(p_c-1)/p_c}.
\]
The right-hand side tends to zero with $r$. Thus the values of
$\psi_h$ along any sequence of interior grid vertices tending to
$z$ have a common limit.

\begin{definition}\label{def:conjugate-limit}\rm
    For $z\in G=\mathbf Q^\circ\cap\mathbf K$, set
    \[
    \psi_h(z)=\lim_{\mathbf V_*^\circ(G)\ni v\to z}\psi_h(v).
    \]
\end{definition}

\begin{proof}[Proof of Theorem~\ref{lem:conjugate-continuity}]
    \textup{(i)}
    Definition~\ref{def:conjugate-limit} preserves the vertex values,
    so $\psi_h(v_*)=0$ and \eqref{eq:current} holds.
    For $z\in G$, approximation by vertices in $B(z,r)$
    and the preceding estimate give
    \[
    \sup_{x\in B(z,r)}|\psi_h(x)-\psi_h(z)|
    \le \osc_{\mathbf V_*^\circ(G)\cap B(z,r)}\psi_h
    \longrightarrow0
    \qquad\text{as }r\downarrow0.
    \]
    Thus $\psi_h\in C(G)$. For any conjugate $\psi$ with
    $\psi(v_*)=0$, summing \eqref{eq:current} from $v_*$ to $v$ gives
    \[
    \psi(v)=\ell_h(v_*,v)=\psi_h(v),
    \qquad v\in\mathbf V_*^\circ(G).
    \]
    By density, $\psi=\psi_h$ on $G$.

    \smallskip
    \noindent\textup{(ii)}
    Let $B(z,\Lambda r)\Subset G$.
    By continuity, density and Lemma~\ref{lem:conjugate-vertex-bound},
    \[
    \osc_{B(z,r)}\psi_h
    =\osc_{\mathbf V_*^\circ(G)\cap B(z,r)}\psi_h
    \lesssim
    \Gamma[h]\bigl(B(z,\Lambda r)\bigr)^{(p_c-1)/p_c}.
    \]

    \smallskip
    \noindent\textup{(iii)}
    By continuity, \eqref{eq:hole-vertex-values} and the density
    of the subdivision vertices on each hole boundary,
    \[
    \osc_{\partial\mathbf O_w}\psi_h
    =\osc_{\mathbf V_*^\circ(G)\cap\partial\mathbf O_w}\psi_h
    =0,\qquad w\in\mathcal W_*.
    \]
    Extend $\psi_h$ to each hole by its constant boundary value
    and denote the extension by $\widetilde\psi_h$.

    Fix $z\in G$ and $0<r<\dist(z,\partial\mathbf Q)$.
    For $x\in\widetilde B(z,r)\cap\mathbf O_w$, choose
    $y\in[x,z]\cap\partial\mathbf O_w$.
    Then $|y-z|\le |x-z|<r$ and
    $\widetilde\psi_h(x)=\psi_h(y)$.
    Hence
    \[
    \osc_{\widetilde B(z,r)}\widetilde\psi_h
    =\osc_{B(z,r)}\psi_h\longrightarrow0
    \qquad\text{as }r\downarrow0.
    \]
    Since $\widetilde\psi_h$ is constant in each hole,
    $\widetilde\psi_h\in C(\mathbf Q^\circ)$.
\end{proof}

\subsection{Planar extensions}

For the degree formula in Theorem~\ref{thm:degree-pushforward}
we need a continuous planar map $\widetilde T_{h,f}$.
On each hole we extend $\psi_h$ by its constant boundary value
and $f$ by solving the classical Dirichlet problem.

\begin{definition}\label{def:planar-conjugate}\rm
    We denote by $\widetilde\psi_h$ the continuous extension
    of $\psi_h$ to $\mathbf Q^\circ$ which is constant
    on each hole $\mathbf O_w$.
\end{definition}

\begin{definition}\label{def:harmonic-extension}\rm
    Let $u\in C(\mathbf K)$. The \emph{harmonic extension}
    of $u$ is the unique function $\widetilde u\in C(\mathbf Q)$
    such that
    \[
    \widetilde u|_{\mathbf K}=u,\qquad
    \Delta\widetilde u=0
    \quad\text{in }\mathbf Q\setminus\mathbf K.
    \]
\end{definition}

For each $w\in\mathcal W_*$, let $\widetilde u$ be the
solution of the Dirichlet problem
\[
\begin{cases}
    \Delta\widetilde u=0 & \text{in }\mathbf O_w,\\
    \widetilde u=u & \text{on }\partial\mathbf O_w.
\end{cases}
\] The maximum principle gives uniqueness and,
for $z\in\mathbf K$ and $x\in\mathbf O_w$ with $|x-z|<r$ and
$\diam\mathbf O_w\le r$,
\[
|\widetilde u(x)-u(z)|
\le\max_{y\in\partial\mathbf O_w}|u(y)-u(z)|
\le\sup_{y\in B(z,2r)}|u(y)-u(z)|.
\]
The solutions on the finitely many holes of diameter greater than $r$
extend continuously to their boundaries. Thus, for $z\in\mathbf K$,
\[
\limsup_{\mathbf Q\ni x\to z}|\widetilde u(x)-u(z)|
\le\sup_{y\in B(z,2r)}|u(y)-u(z)|
\longrightarrow0
\qquad r\downarrow0.
\]

\subsection{Homogeneity and stability of conjugates}

Fix $v_*\in\mathbf V_*^\circ(\mathbf Q^\circ\cap\mathbf K)$.
By \eqref{eq:current}, the fluxes and the value at $v_*$ determine
the conjugate. We use this fact to deduce the following two properties
from the corresponding properties of the fluxes.

\begin{lemma}\label{lem:conjugate-homogeneity}
    Let $h\in\F\cap C(\mathbf K)$ be $p_c$-harmonic in
    $\mathbf Q^\circ\cap\mathbf K$ and let $c\ne0$.
    If $\psi_h(v_*)=\psi_{ch}(v_*)=0$, then
    \[
	\psi_{ch}=J_{p_c}(c)\psi_h
	\quad\text{on }\mathbf Q^\circ\cap\mathbf K,
	\qquad
	\widetilde\psi_{ch}=J_{p_c}(c)\widetilde\psi_h
	\quad\text{on }\mathbf Q^\circ.
	\]
\end{lemma}

\begin{proof}
	By Theorem~\ref{lem:conjugate-continuity}\textup{(i) and (iii)},
    it suffices to prove the first identity on the interior grid vertices.

	By Lemma~\ref{lem:energy-calculus}\textup{(i)} and
	Definition~\ref{def:oriented-flux}, for every oriented side
	$\vec e$ of $\mathbf Q_w\Subset\mathbf Q^\circ$,
	\[
	\mathcal I_{\mathbf K_w}(ch;\vec e)
	=J_{p_c}(c)\mathcal I_{\mathbf K_w}(h;\vec e).
	\]
	Thus, for $v\in\mathbf V_*^\circ(\mathbf Q^\circ\cap\mathbf K)$,
	Definitions~\ref{def:path-flux} and~\ref{def:vertex-conjugate} give
	\[
	\psi_{ch}(v)
	=\ell_{ch}(v_*,v)
	=J_{p_c}(c)\ell_h(v_*,v)
	=J_{p_c}(c)\psi_h(v).
	\]
\end{proof}

\begin{lemma}\label{lem:conjugate-stability}
	Let $\{u_j\}_{j\ge1}$ and $u$ satisfy the hypotheses of
	Lemma~\ref{lem:edge-flux-stability} on $\mathbf Q^\circ\cap\mathbf K$.
    If $\psi_{u_j}(v_*)=\psi_u(v_*)=0$ for every $j\ge1$, then
    $\widetilde\psi_{u_j}\to\widetilde\psi_u$ locally uniformly
	on $\mathbf Q^\circ$.
\end{lemma}

\begin{proof}
    For $v\in\mathbf V_*^\circ(\mathbf Q^\circ\cap\mathbf K)$, use a path
    $v_0=v_*,\ldots,v_N=v$ as in Definition~\ref{def:path-flux}.
    By Lemma~\ref{lem:edge-flux-stability},
    \[
    \psi_{u_j}(v)-\psi_u(v)
    =\sum_{k=1}^{N}\bigl[
    \mathcal I_{\mathbf K_{w_k}}(u_j;\overrightarrow{v_{k-1}v_k})
    -\mathcal I_{\mathbf K_{w_k}}(u;\overrightarrow{v_{k-1}v_k})
    \bigr]\longrightarrow0.
    \]

    Fix a compact set $A\subset\mathbf Q^\circ\cap\mathbf K$ and
    choose $r_0>0$ so that $\bigcup_{z\in A}B(z,4r_0)$ is covered
    by finitely many cells $\mathbf K_w\Subset\mathbf Q^\circ\cap\mathbf K$.
    By the energy convergence and \eqref{eq:restriction}, summing
    over these cells gives
    \[
    \sup_{j\ge1}\sup_{z\in A}\Gamma[u_j]\bigl(B(z,2r_0)\bigr)
    \le\sum_w\sup_{j\ge1}\E_{\mathbf K_w}(u_j)<\infty.
    \]
    Thus \eqref{eq:currentbound} and~\eqref{eq:crit-local-decay} give,
    for $0<\Lambda r\le r_0$,
    \[
    \osc_{B(z,r)}\psi_{u_j}
    \lesssim
    \left(\frac{\Lambda r}{r_0}\right)^{\alpha(p_c-1)}
    \Gamma[u_j]\bigl(B(z,2r_0)\bigr)^{(p_c-1)/p_c}
    \lesssim r^{\alpha(p_c-1)}.
    \]
    The same estimate holds for $\psi_u$.
    Given $\varepsilon>0$, choose $r$ so that both oscillations are at
    most $\varepsilon$. Cover $A$ by balls $B(z_m,r)$, $1\le m\le M$,
    centered in $A$, and choose an interior vertex $v_m$ in each.
    Then
   $$
    \|\psi_{u_j}-\psi_u\|_{C(A)}
    \le 2\varepsilon+
    \max_{1\le m\le M}|\psi_{u_j}(v_m)-\psi_u(v_m)|$$ and $$
    \limsup_{j\to\infty}\|\psi_{u_j}-\psi_u\|_{C(A)}
    \le 2\varepsilon\qquad \varepsilon>0.
    $$

    For a compact set $\widetilde D\subset\mathbf Q^\circ$, choose
    a closed square $\widetilde D'\Subset\mathbf Q^\circ$ containing
    $\widetilde D\cup\{v_*\}$. For $x\in\widetilde D$ in a hole,
    the segment $[x,v_*]$ meets its boundary in $\widetilde D'$.
    By Definition~\ref{def:planar-conjugate},
    \[
    \|\widetilde\psi_{u_j}-\widetilde\psi_u\|_{C(\widetilde D)}
    \le \|\psi_{u_j}-\psi_u\|_{C(\widetilde D'\cap\mathbf K)}
    \longrightarrow0.
    \]
\end{proof}

\newpage 

\section{Energy measures and Brouwer degree}\label{sec:jacobian-and-degree}

Let $\widetilde G\subset\mathbf Q^\circ$ be open and set
$G=\widetilde G\cap\mathbf K$.

Let $h\in\F\cap C(\mathbf K)$ be $p_c$-harmonic in $G$
and let $\psi_h\in C(G)$ satisfy \eqref{eq:current} on every
oriented side of each cell square $\mathbf Q_w\Subset\widetilde G$.
Suppose that $\psi_h$ admits a continuous extension
$\widetilde\psi_h$ to $\widetilde G$ such that
\[
\osc_{\widetilde G\cap\mathbf O_w}\widetilde\psi_h=0
\qquad\text{whenever }\widetilde G\cap\mathbf O_w\ne\varnothing.
\]
For $f\in\F\cap C(\mathbf K)$, let $\widetilde f$ be as in
Definition~\ref{def:harmonic-extension}. Set
\[
\widetilde T_{h,f}
=(\widetilde f,\widetilde\psi_h)
\quad\text{on }\widetilde G.
\]

\subsection{Brouwer degree for continuous planar maps}
\label{sec:degree-formula}
For a bounded open set $\widetilde D\subset\R^2$ we use the
Brouwer degree of \cite[Chapter~1]{Deimling1985}. We recall its
winding number representation when the boundary is a simple polygon.
\begin{definition}\rm
    Let $\widetilde D$ be a bounded polygonal domain with
    simple boundary and let
    $T\in C(\overline{\widetilde D},\R^2)$.
    Fix $z\in\R^2\setminus T(\partial\widetilde D)$.
    Let $\gamma:[0,1]\to\partial\widetilde D$ traverse
    $\partial\widetilde D$ once counterclockwise.
    Choose $\vartheta\in C([0,1])$ such that
    \[
    (\cos\vartheta(t),\sin\vartheta(t))
    =\frac{T(\gamma(t))-z}{|T(\gamma(t))-z|},
    \qquad t\in[0,1].
    \]
    The \emph{Brouwer degree} of $T$ at $z$ with respect
    to $\widetilde D$ is defined by
    \begin{equation}\label{eq:degree}
        \deg(T,\widetilde D,z)
        =\operatorname{wind}(T\circ\gamma,z)
        :=\frac{\vartheta(1)-\vartheta(0)}{2\pi}.
    \end{equation}
    Since any two such functions $\vartheta$ differ by
    a constant in $2\pi\mathbb Z$, the definition is
    independent of the choice of $\vartheta$.
\end{definition}

\begin{definition}\label{def:degree-regular-value}\rm
    Let $\widetilde D\subset\R^2$ be bounded and open,
    $T\in C(\overline{\widetilde D},\R^2)\cap C^1(\widetilde D,\R^2)$
    and $z\notin T(\partial\widetilde D)$.
    We call $z$ a
    \emph{regular value} if $\det DT(x)\ne0$ for every
    $x\in\widetilde D$ with $T(x)=z$. At a regular value,
    \cite[Chapter~1, Sections~2 and~6.6]{Deimling1985} gives
    \[
    \deg(T,\widetilde D,z)
    =\sum_{\substack{x\in\widetilde D\\ T(x)=z}}
        \operatorname{sgn}(\det DT(x)).
    \]
    For any continuous $T$, the degree is zero if
    $z\notin T(\overline{\widetilde D})$.
\end{definition}

We use the homotopy invariance of the degree
\cite[Chapter~1, property~(d3), p.~5]{Deimling1985}.

\begin{theorem}\label{thm:degree-homotopy}
    Let $\widetilde D\subset\R^2$ be any bounded open set and let
    $H\in C([0,1]\times\overline{\widetilde D},\R^2)$.
    If $z\notin H(t,\partial\widetilde D)$ for every $t\in[0,1]$, then
    \[
    \deg(H(t,\cdot),\widetilde D,z)
    =\deg(H(0,\cdot),\widetilde D,z),\qquad 0\le t\le1.
    \]
\end{theorem}

Let $T\in C(\overline{\widetilde D},\R^2)$ and
$z\notin T(\partial\widetilde D)$.
Fix $0<\varepsilon<\dist(z,T(\partial\widetilde D))$.
Choose $T_\varepsilon$ smooth near $\overline{\widetilde D}$ with
$
\|T_\varepsilon-T\|_{C(\overline{\widetilde D})}<\varepsilon.
$
By Sard's theorem, we may translate $T_\varepsilon$ so that $z$ is
a regular value and the same bound holds.
For $H(t,x)=(1-t)T(x)+tT_\varepsilon(x)$ and $x\in\partial\widetilde D$,
\[
\begin{aligned}
    |H(t,x)-z|
    &\ge |T(x)-z|-t|T_\varepsilon(x)-T(x)|\\
    &\ge \dist(z,T(\partial\widetilde D))-\varepsilon>0,
    \qquad 0\le t\le1.
\end{aligned}
\]
By Theorem~\ref{thm:degree-homotopy},
\[
\deg(T_\varepsilon,\widetilde D,z)
=\deg(T,\widetilde D,z).
\]

\begin{remark}\rm
    In the plane, \eqref{eq:planar-degree} follows from the area
    formula applied to $(f,\psi_h)$. To prove \eqref{eq:push} on
    the carpet, we apply the same argument to piecewise affine
    maps and show that their Jacobian measures converge to
    $\Gamma(h;f)$.
\end{remark}

\subsection{Approximation by Jacobian measures}
\label{sec:jacobian-convergence}

Split each level-$j$ square along its diagonal into two closed
triangles and denote the collection of these triangles by $\mathcal T_j$.
Set
$
\widetilde G_j
=\bigcup_{\substack{\tau\in\mathcal T_j\\
                    \tau\subset\widetilde G}}\tau.
$
For $f\in\F\cap C(\mathbf K)$, use $\widetilde f$ from Definition~\ref{def:harmonic-extension}. With $f_B=\fint_B f\,dm$,
define $\widetilde T_{j,f}$ on $\widetilde G_j$ by affine interpolation
of the vertex values
\begin{equation}\label{eq:interpolation-vertex-values}
\widetilde T_{j,f}(v)=
\begin{cases}
    (f_{B(v,3^{-j})},\psi_h(v)), & v\in\mathbf K,\\
    (\widetilde f(v),\widetilde\psi_h(v)), & v\notin\mathbf K.
\end{cases}
\end{equation} Write $\widetilde T_{j,f}
=(\widetilde T_{j,f}^{(1)},\widetilde T_{j,f}^{(2)})$.
For every Borel set $A\subset\widetilde G$, set
\[
\nu_j[f](A)
=\sum_{\substack{\tau\in\mathcal T_j\\
                 \tau\subset\widetilde G}}
\int_{A\cap\tau^\circ}\det D\widetilde T_{j,f}\,d\Leb^2.
\]
For general $f\in\F$, keep the vertex values on $\mathbf K$ and
choose the first coordinate arbitrarily at $v\notin\mathbf K$, with
$\widetilde\psi_h(v)$ as the second coordinate. On a triangle $\tau$ contained in a closed hole,
$\widetilde\psi_h$ has the same value at all three vertices.
By affine interpolation,
\[
\osc_\tau \widetilde T_{j,f}^{(2)}=0,
\qquad
\left.\det D\widetilde T_{j,f}\right|_{\tau^\circ}=0.
\]
Every triangle with a vertex outside $\mathbf K$ lies in a closed
hole. Thus $\nu_j[f]$ is independent of the first-coordinate values
assigned at vertices outside $\mathbf K$.

Let $\mu_j$ and $\mu$ be finite signed Borel measures on a locally
compact metric space $X$. Write $\mu_j\rightharpoonup\mu$ if
\begin{equation}\label{weak conv}
    \lim_{j\to\infty}\int_X\varphi\,d\mu_j
    =\int_X\varphi\,d\mu,
    \qquad \varphi\in C_c(X).
\end{equation}

\begin{proposition}\label{prop:averaged-jacobian-convergence}
    Let $f\in\F$ and let $\widetilde D\Subset\widetilde G$ and
    $D=\widetilde D\cap\mathbf K$ be as in
    Theorem~\ref{thm:degree-pushforward}. Then
    \[
    \nu_j[f]|_{\widetilde D}
    \rightharpoonup\Gamma(h;f)|_D
    \quad\text{in }\widetilde G.
    \]
\end{proposition}

Take $f_j\rightharpoonup f$ in $\F$ as in
Lemma~\ref{lem:continuous-energy-approximation}.
For each $\mathbf Q_w\Subset\widetilde G$, we first prove
\[
\begin{aligned}
    \nu_j[f](\mathbf Q_w)-\E_{\mathbf K_w}(h;f_j)\longrightarrow0,\
    \E_{\mathbf K_w}(h;f_j)\longrightarrow\Gamma(h;f)(\mathbf K_w).
\end{aligned}
\]
Together with the estimate for $|\nu_j[f]|$ in
Lemma~\ref{lem:averaged-jacobian}, these two limits imply
Proposition~\ref{prop:averaged-jacobian-convergence}.

To prove the first limit, we need the following estimate.

\begin{lemma}\label{lem:cell-boundary-error}
    Let $f\in\F$ and let $f_j$ be as in
    Lemma~\ref{lem:continuous-energy-approximation}.
    For every $w\in\mathcal W_*$ with
    $\mathbf Q_w\Subset\widetilde G$, we have
    \[
    \begin{aligned}
    &\bigl|\E_{\mathbf K_w}(h;f_j)-\nu_j[f](\mathbf Q_w)\bigr|\\
    &\quad\lesssim
    \Gamma[f]\bigl(U(\partial\mathbf Q_w;8\cdot3^{-j})\bigr)^{1/p_c}
    \Gamma[h]\bigl(U(\partial\mathbf Q_w;8\cdot3^{-j})\bigr)^{(p_c-1)/p_c}
    \end{aligned}
    \]
    for all sufficiently large $j$.
\end{lemma}

\begin{proof}
    Fix $w\in\mathcal W_*$ with
    $\mathbf Q_w\Subset\widetilde G$.
    Let $r=3^{-j}$ and choose $j>|w|$ sufficiently large so that
    \[
    B(x,8r)\Subset G
    \qquad\text{for every }x\in\partial\mathbf Q_w.
    \]
    Divide each side of $\mathbf Q_w$ into segments $e$
    of length $r$ and orient them counterclockwise along
    $\partial\mathbf Q_w$.
    For each $\vec e=\overrightarrow{v_0v_1}$, let
    $v\in\mathcal W_j$ be such that
    $\mathbf Q_v\subseteq\mathbf Q_w$ and
    $e\subseteq\partial\mathbf Q_v$. Set
    \[
    f_e=\frac12\bigl(f_{B(v_0,r)}+f_{B(v_1,r)}\bigr),
    \qquad B_e=B(v_0,8r).
    \]

    By Stokes' formula, summing over all triangles
    $\tau\in\mathcal T_j$ contained in $\mathbf Q_w$
    and cancelling the integrals over the common edges, we obtain
    \[
    \nu_j[f](\mathbf Q_w)
    =\sum_e\int_{\vec e}
        \widetilde T_{j,f}^{(1)}\,d\widetilde T_{j,f}^{(2)}.
    \] 
    On $e$, both components are affine. Thus
    \[
    \begin{aligned}
        \int_{\vec e}\widetilde T_{j,f}^{(1)}\,d\widetilde T_{j,f}^{(2)}
        &=\bigl(\psi_h(v_1)-\psi_h(v_0)\bigr)
          \int_0^1\bigl((1-t)f_{B(v_0,r)}+tf_{B(v_1,r)}\bigr)\,dt\\
        &=f_e\bigl(\psi_h(v_1)-\psi_h(v_0)\bigr).
    \end{aligned}
    \]
    The orientation of $\vec e$ is positive on both $\partial\mathbf Q_w$
    and $\partial\mathbf Q_v$. By \eqref{eq:current} and
    Definition~\ref{def:oriented-flux},
    \[
    \nu_j[f](\mathbf Q_w)
    =\lim_{k\to\infty}\sum_e f_e\,\E_{\mathbf K_v}(h;\eta^v_{e,k}).
    \]

    Extend $\eta^v_{e,k}$ by zero from $\mathbf K_v$ to $\mathbf K_w$,
    as in the proof of Lemma~\ref{lem:edge-flux-subdivision}, and set
    $f_{j,k}=\sum_e f_j\eta^v_{e,k}$.
    By linearity in the second argument and \eqref{eq:mixed-restriction},
    \begin{equation}\label{eq:cell-boundary-error}
    \begin{aligned}
        &\bigl|\E_{\mathbf K_w}(h;f_j)-\nu_j[f](\mathbf Q_w)\bigr|\\
        &\quad\le\limsup_{k\to\infty}\left(
          \bigl|\E_{\mathbf K_w}(h;f_j-f_{j,k})\bigr|
          +\sum_e\bigl|\E_{\mathbf K_v}(h;(f_j-f_e)\eta^v_{e,k})\bigr|
          \right).
    \end{aligned}
    \end{equation}
    It suffices to show that the first term tends to zero for fixed $j$,
    and that each summand in the second term satisfies
    \begin{equation}\label{eq:cell-edge-uniform-error}
        \bigl|\E_{\mathbf K_v}(h;(f_j-f_e)\eta^v_{e,k})\bigr|
        \lesssim\Gamma[f](B_e)^{1/p_c}
                 \Gamma[h](B_e)^{(p_c-1)/p_c}
    \end{equation}
    uniformly in $j$, $e$ and $k$.

    First, fix $j$ and let $V$ be the set of endpoints of these segments.
    By Lemma~\ref{lem:edge-cutoff},
    \[
    f_j-f_{j,k}=0
    \quad\text{on }\partial\mathbf Q_w\setminus U(V;3^{-k}r).
    \]
    Since the sum defining $f_{j,k}$ is finite for fixed $j$, the product
    estimate in Theorem~\ref{thm:energy-properties}(v) and
    Lemma~\ref{lem:edge-cutoff}(ii) give
    \[
    \|f_j-f_{j,k}\|_{C(\mathbf K_w)}\lesssim_{j,f}1,\qquad
    \E_{\mathbf K_w}(f_j-f_{j,k})^{1/p_c}\lesssim_{j,f} k^{1/p_c}.
    \]
    Apply the vertex cutoff argument in the proof of
    Lemma~\ref{lem:edge-flux-subdivision} to $f_j-f_{j,k}$ and $V$.
    Together with the preceding bounds, this gives the first inequality below.
    For the second, apply
    \eqref{eq:crit-local-decay} at each $x\in V$ with reference radius $r$.
    \[
    \begin{aligned}
        \bigl|\E_{\mathbf K_w}(h;f_j-f_{j,k})\bigr|
        &\lesssim_{j,f} k^{1/p_c}
          \left(\sum_{x\in V}\Gamma[h](B(x,2\cdot3^{-k}r))
          \right)^{(p_c-1)/p_c}\\
        &\lesssim_{j,f,h} k^{1/p_c}3^{-k\alpha(p_c-1)}
          \xrightarrow[k\to\infty]{}0.
    \end{aligned}
    \]

    We now prove \eqref{eq:cell-edge-uniform-error}. Since
    $B(v_i,r)\subset B(v_0,2r)$ for $i=0,1$, \eqref{eq:local}
    and $d_f$-regularity give
    \[
    |f_{B(v_0,r)}-f_{B(v_1,r)}|
    \lesssim
    \left(\fint_{B(v_0,2r)}|f-f_{B(v_0,2r)}|^{p_c}\,dm\right)^{1/p_c}
    \lesssim\Gamma[f](B_e)^{1/p_c}.
    \]
    Hence Lemma~\ref{lem:continuous-energy-approximation} at $v_0$ gives
    \[
    \E_{\mathbf K_v}(f_j)^{1/p_c}
    +\|f_j-f_e\|_{C(\mathbf K_v)}
    \lesssim\Gamma[f](B_e)^{1/p_c}.
    \]

    Put $\theta_{e,0}=\eta^v_{e,1}$ and
    $\theta_{e,\ell}=\eta^v_{e,\ell+1}-\eta^v_{e,\ell}$ for $\ell\ge1$.
    By Lemma~\ref{lem:edge-cutoff}\textup{(i), (ii)},
$
\E_{\mathbf K_v}(\theta_{e,\ell})\lesssim1
 \text{ for every }\ell\ge0.
$
Recall that $r_0=2$ in the proof of
Lemma~\ref{lem:edge-cutoff-unit}\textup{(i)}.
Since $\mathbf K_v\subset B(v_0,2r)$, we have
\[
\supp\theta_{e,\ell}
\subset B(v_0,2\cdot3^{-\ell}r)
    \cup B(v_1,2\cdot3^{-\ell}r)
\qquad\text{for every }\ell\ge0.
\]
For $i=0,1$, we have $B(v_i,8r)\Subset G$ and
$B(v_i,4r)\subset B_e$.
By \eqref{eq:crit-local-decay},
\[
\begin{aligned}
\Gamma[h](\supp\theta_{e,\ell})
\le\sum_{i=0}^1
    \Gamma[h](B(v_i,2\cdot3^{-\ell}r))\lesssim 3^{-\ell p_c\alpha}
    \sum_{i=0}^1\Gamma[h](B(v_i,4r))\lesssim 3^{-\ell p_c\alpha}\Gamma[h](B_e).
\end{aligned}
\]

On the other hand, since
$\|\theta_{e,\ell}\|_{C(\mathbf K_v)}\le1$,
by Theorem~\ref{thm:energy-properties}\textup{(v)}
and the above estimate for $f_j-f_e$,
\[
\begin{aligned}
\E_{\mathbf K_v}\bigl((f_j-f_e)\theta_{e,\ell}\bigr)^{1/p_c}
\lesssim \E_{\mathbf K_v}(f_j)^{1/p_c}
    +\|f_j-f_e\|_{C(\mathbf K_v)}\lesssim\Gamma[f](B_e)^{1/p_c}.
\end{aligned}
\]
Hence Lemma~\ref{lem:energy-calculus}\textup{(iii), (iv)}
gives
\[
\begin{aligned}
\bigl|\E_{\mathbf K_v}
    (h;(f_j-f_e)\theta_{e,\ell})\bigr|
&\le
    \Gamma[h](\supp\theta_{e,\ell})^{(p_c-1)/p_c}
    \E_{\mathbf K_v}
    \bigl((f_j-f_e)\theta_{e,\ell}\bigr)^{1/p_c}\\
&\lesssim
    3^{-\ell\alpha(p_c-1)}
    \Gamma[f](B_e)^{1/p_c}
    \Gamma[h](B_e)^{(p_c-1)/p_c}.
\end{aligned}
\]
Since
\[
\eta^v_{e,k}=\sum_{\ell=0}^{k-1}\theta_{e,\ell},
\qquad
\sum_{\ell=0}^{\infty}3^{-\ell\alpha(p_c-1)}<\infty,
\]
summing over $\ell=0,\ldots,k-1$ gives
\eqref{eq:cell-edge-uniform-error}.
    Finally, the balls $B_e$ have bounded overlap and lie in
    $U(\partial\mathbf Q_w;8r)$. H\"older's inequality gives
    \[
    \begin{aligned}
        \sum_e\Gamma[f](B_e)^{1/p_c}\Gamma[h](B_e)^{(p_c-1)/p_c}
        &\le\left(\sum_e\Gamma[f](B_e)\right)^{1/p_c}
             \left(\sum_e\Gamma[h](B_e)\right)^{(p_c-1)/p_c}\\
        &\lesssim\Gamma[f]\bigl(U(\partial\mathbf Q_w;8r)\bigr)^{1/p_c}
             \Gamma[h]\bigl(U(\partial\mathbf Q_w;8r)\bigr)^{(p_c-1)/p_c}.
    \end{aligned}
    \]
    Substitution in \eqref{eq:cell-boundary-error} proves the lemma.
\end{proof}

For $A\subset\R^2$ and $r>0$, set
\[
\widetilde U(A;r)=\{x\in\R^2:\operatorname{dist}(x,A)<r\}.
\]

\begin{lemma}\label{lem:averaged-jacobian}
    Let $\widetilde L\subset\widetilde G$ be compact. For all
    sufficiently large $j$, every $f\in\F$, and every Borel set
    $A\subset\widetilde L$, we have
    \[
    |\nu_j[f]|(A)
    \lesssim
    \Gamma[f](\widetilde U(A;10\cdot3^{-j}))^{1/p_c}
    \Gamma[h](\widetilde U(A;10\cdot3^{-j}))^{(p_c-1)/p_c}.
    \]
    In particular,
    \[
    \limsup_{j\to\infty}|\nu_j[f]|(\widetilde L)
    \lesssim \E(f)^{1/p_c}\E(h)^{(p_c-1)/p_c}.
    \]
\end{lemma}

\begin{proof}
    Let $r_0$ be as in Lemma~\ref{lem:edge-cutoff}\textup{(i)}.
Choose $j$ sufficiently large so that
\[
(12r_0+\sqrt{2})\,3^{-j}
<\dist(\widetilde L,\R^2\setminus\widetilde G).
\]
For $A\subset\widetilde L$, set
\[
\mathcal W_j(A)
=\{v\in\mathcal W_j:\mathbf Q_v\cap A\ne\emptyset\}.
\]
For every $v\in\mathcal W_j(A)$, since
$\diam\mathbf Q_v=\sqrt{2}\,3^{-j}$, we have
\[
\begin{aligned}
\dist(\mathbf Q_v,\R^2\setminus\widetilde G)
\ge\dist(\widetilde L,\R^2\setminus\widetilde G)
    -\sqrt{2}\,3^{-j}>12r_0\,3^{-j}.
\end{aligned}
\]
Hence $\mathbf Q_v\Subset\widetilde G$ and, for every side
$e$ of $\mathbf Q_v$,
\[
3r_0|e|<\frac14\dist(e,\partial G).
\]

Recall that $\det D\widetilde T_{j,f}=0$ in the interior
of each triangle contained in a closed hole.
It follows from the definition of $\nu_j[f]$ that
\[
|\nu_j[f]|(A)
\le\sum_{v\in\mathcal W_j(A)}|\nu_j[f]|(\mathbf Q_v).
\] 
    For each $v\in\mathcal W_j(A)$, fix $v_0\in V(\mathbf Q_v)$ and set
    $B_v=B(v_0,8\cdot3^{-j})$. Since $\diam\mathbf Q_v=\sqrt{2}\,3^{-j}$
    and each level-$j$ vertex is used at most four times,
    \[
    \sum_{v\in\mathcal W_j(A)}\mathbf{1}_{B_v}
    \lesssim \mathbf{1}_{\widetilde U(A;10\cdot3^{-j})}.
    \]
    By H\"older's inequality, it therefore suffices to prove
    \[
    |\nu_j[f]|(\mathbf Q_v)
    \lesssim \Gamma[f](B_v)^{1/p_c}\Gamma[h](B_v)^{(p_c-1)/p_c}
    \qquad \text{ for }v\in\mathcal W_j(A).
    \]

    Fix $v\in\mathcal W_j(A)$. We first estimate the differences between
    the vertex values. By \eqref{eq:local} on $B(v_0,3^{1-j})$, the
    $d_f$-regularity of $m$, and H\"older's inequality,
    \[
    \max_{u\in V(\mathbf Q_v)}
    |f_{B(u,3^{-j})}-f_{B(v_0,3^{-j})}|
    \lesssim \Gamma[f](B_v)^{1/p_c}.
    \]
    Orient the four sides of $\mathbf Q_v$ counterclockwise. For each
    $\vec e=\overrightarrow{u_0u_1}$, we have $B(u_0,3^{1-j})\subseteq B_v$.
    By \eqref{eq:current} and Lemma~\ref{lem:edge-flux},
    \[
    \begin{aligned}
        \max_{u\in V(\mathbf Q_v)}|\psi_h(u)-\psi_h(v_0)|
        \le \sum_{e\text{ a side of }\mathbf Q_v}
            |\mathcal I_{\mathbf K_v}(h;\vec e)|\lesssim \Gamma[h](B_v)^{(p_c-1)/p_c}.
    \end{aligned}
    \]

    We next estimate the determinant on a triangle
    $\tau_j\in\mathcal T_j$ contained in $\mathbf Q_v$.
    If $u_0,u_1,u_2$ are its vertices, affine interpolation gives
    \[
    \begin{aligned}
        \int_{\tau_j^\circ}|\det D\widetilde T_{j,f}|\,d\Leb^2
        &=\frac12\left|\det\left(
          \widetilde T_{j,f}(u_1)-\widetilde T_{j,f}(u_0),
          \widetilde T_{j,f}(u_2)-\widetilde T_{j,f}(u_0)
          \right)\right|\\
        &\lesssim
          \max_{u\in V(\mathbf Q_v)}
          |f_{B(u,3^{-j})}-f_{B(v_0,3^{-j})}|
          \max_{u\in V(\mathbf Q_v)}|\psi_h(u)-\psi_h(v_0)|.
    \end{aligned}
    \]
    Summing over the two triangles and using the vertex estimates gives
    the required bound on $|\nu_j[f]|(\mathbf Q_v)$.
    Taking $A=\widetilde L$, the last assertion follows from
$
\Gamma[f](\mathbf K)=\E(f)$ and $
\Gamma[h](\mathbf K)=\E(h).
$
\end{proof}

\begin{proof}[Proof of Proposition~\ref{prop:averaged-jacobian-convergence}]
    Let $f\in\F$. By Lemma~\ref{lem:continuous-energy-approximation},
    we have $f_j\rightharpoonup f$ in $\F$.

    Fix $w\in\mathcal W_*$ with $\mathbf Q_w\Subset\widetilde G$.
    We first show that
    \[
    \E_{\mathbf K_w}(h;f_j)
    \longrightarrow\Gamma(h;f)(\mathbf K_w).
    \]
    Indeed, by Lemma~\ref{lem:energy-calculus}\textup{(i), (iii)},
    for every $u\in\F$,
    \[
    \begin{aligned}
    |\Gamma(h;u)(\mathbf K_w)|
    \le\Gamma[h](\mathbf K_w)^{(p_c-1)/p_c}
        \Gamma[u](\mathbf K_w)^{1/p_c}\le\E(h)^{(p_c-1)/p_c}\|u\|_\F.
    \end{aligned}
    \]
    Thus $u\mapsto\Gamma(h;u)(\mathbf K_w)$ is a bounded
    linear functional on $\F$. By \eqref{eq:mixed-restriction}
    and the weak convergence of $f_j$,
    \[
    \E_{\mathbf K_w}(h;f_j)
    =\Gamma(h;f_j)(\mathbf K_w)
    \longrightarrow\Gamma(h;f)(\mathbf K_w).
    \] 

	It remains to show that the difference between
	$\E_{\mathbf K_w}(h;f_j)$ and $\nu_j[f](\mathbf Q_w)$ tends to zero.
	Lemma~\ref{lem:cell-boundary-error} gives
	\[
	\begin{aligned}
	|\E_{\mathbf K_w}(h;f_j)-\nu_j[f](\mathbf Q_w)|
	\lesssim
	\ \Gamma[f](U(\partial\mathbf Q_w;C3^{-j}))^{1/p_c}\times
	\Gamma[h](U(\partial\mathbf Q_w;C3^{-j}))^{(p_c-1)/p_c}.
	\end{aligned}
	\]
	Since $\Gamma[h](\mathbf K\cap\partial\mathbf Q_w)=0$ by
	\eqref{eq:restriction}, the right-hand side tends to zero.
	Consequently,
	\[
	\nu_j[f](\mathbf Q_w)
	\longrightarrow\Gamma(h;f)(\mathbf K_w).
	\]

    Fix $\varphi\in C_c(\widetilde G)$. For all sufficiently large $n$,
    let $S_1,\ldots,S_N$ be the level-$n$ grid squares meeting
    $\supp\varphi$. Then $\bigcup_{i=1}^N S_i\Subset\widetilde G$.
    Choose $x_i\in S_i$ and set
    \[
    \varphi_n=\sum_{i=1}^N\varphi(x_i)\,
    \mathbf 1_{S_i\setminus\bigcup_{\ell<i}S_\ell}.
    \]
    Then
\[
\|\varphi-\varphi_n\|_\infty
\le
\sup_{\substack{x,y\in\widetilde G\\
	|x-y|\le\sqrt{2}\,3^{-n}}}
|\varphi(x)-\varphi(y)|
\longrightarrow0.
\]

By absolute continuity, \eqref{eq:restriction}, and H\"older's inequality, we have $|\nu_j[f]|(\partial\mathbf Q_w)=0$ and 
\[
|\Gamma(h;f)|(\partial\mathbf Q_w)
\le
\Gamma[f](\partial\mathbf Q_w)^{1/p_c}
\Gamma[h](\partial\mathbf Q_w)^{(p_c-1)/p_c}
=0.
\]
For every level-$n$ grid square $S$ in a closed hole,
$|\nu_j[f]|(S)=0$ for $j\ge n$, and $|\Gamma(h;f)|(S)=0$.
Thus the cell limits give
\[
\lim_{j\to\infty}\int_{\widetilde G}\varphi_n\,d\nu_j[f]
=\int_{\widetilde G}\varphi_n\,d\Gamma(h;f).
\]
By Lemma~\ref{lem:averaged-jacobian} and H\"older's inequality,
\[
\begin{aligned}
\limsup_{j\to\infty}
\left|
\int_{\widetilde G}\varphi\,d\nu_j[f]
-\int_{\widetilde G}\varphi\,d\Gamma(h;f)
\right|
\lesssim
\|\varphi-\varphi_n\|_\infty
\E(f)^{1/p_c}\E(h)^{(p_c-1)/p_c}\longrightarrow0
\qquad n\to\infty.
\end{aligned}
\]
Hence $\nu_j[f]\rightharpoonup\Gamma(h;f)$ in $\widetilde G$.

    Finally, let $\widetilde D\Subset\widetilde G$ be a grid domain and
	put $D=\widetilde D\cap\mathbf K$. To restrict the weak convergence
	to $\widetilde D$, it suffices to show that the total variations of
	the measures near $\partial\widetilde D$ tend to zero as the
	neighborhood shrinks.

	Since $\partial\widetilde D$ consists of cell sides,
	\eqref{eq:restriction} gives
	\[
	\Gamma[f](\mathbf K\cap\partial\widetilde D)
	=\Gamma[h](\mathbf K\cap\partial\widetilde D)=0.
	\]
	By Lemma~\ref{lem:averaged-jacobian}, as $\delta\downarrow0$,
	\[
	\begin{aligned}
	\limsup_{j\to\infty}
	|\nu_j[f]|(
	\widetilde U(\partial\widetilde D;\delta)\cap\widetilde D)
	\lesssim
	\ \Gamma[f](U(\partial\widetilde D;2\delta))^{1/p_c}\times
	\Gamma[h](U(\partial\widetilde D;2\delta))^{(p_c-1)/p_c}
	\longrightarrow0.
	\end{aligned}
	\]
	The same vanishing holds for $|\Gamma(h;f)|$ by the
	energy-measure H\"older inequality.

	We now apply weak convergence to a continuous cutoff of the
	restricted integral. Fix $\varphi\in C_c(\widetilde G)$ and,
	for $\delta>0$, set
	\[
	\chi_\delta(x)
	=\min\left\{1,
	\frac{\dist(x,\R^2\setminus\widetilde D)}{\delta}
	\right\}.
	\]
	Then $\chi_\delta\in C_c(\widetilde G)$,
	$0\le\chi_\delta\le1$, and $\chi_\delta=1$ on
	$\widetilde D\setminus
	\widetilde U(\partial\widetilde D;\delta)$.
	Since $\nu_j[f]\rightharpoonup\Gamma(h;f)$ in $\widetilde G$,
	\[
	\lim_{j\to\infty}
	\int_{\widetilde D}\varphi\chi_\delta\,d\nu_j[f]
	=\int_D\varphi\chi_\delta\,d\Gamma(h;f).
	\]

	 By the preceding boundary estimates,
	\[
	\resizebox{0.99\linewidth}{!}{$\displaystyle
	\begin{aligned}
	&\limsup_{j\to\infty}
	\left|
	\int_{\widetilde D}\varphi\,d\nu_j[f]
	-\int_D\varphi\,d\Gamma(h;f)
	\right|
	\le
	\limsup_{j\to\infty}
	\left|\int_{\widetilde D}
	\varphi(1-\chi_\delta)\,d\nu_j[f]\right|
	+\left|\int_D
	\varphi(1-\chi_\delta)\,d\Gamma(h;f)\right|\\
	&\qquad\le
	\|\varphi\|_\infty
	\left(
	\limsup_{j\to\infty}
	|\nu_j[f]|(\widetilde U(\partial\widetilde D;\delta)
	\cap\widetilde D)
	+|\Gamma(h;f)|(\widetilde U(\partial\widetilde D;\delta)
	\cap D)
	\right)
	\longrightarrow0,\ \delta\to 0.
	\end{aligned}
	$}
	\]
	Hence
	\[
	\nu_j[f]|_{\widetilde D}
	\rightharpoonup\Gamma(h;f)|_D
	\quad\text{in }\widetilde G.
	\]
\end{proof}

\subsection{Proof of Theorem~\ref{thm:degree-pushforward}}
\label{sec:degree-pushforward-proof}

\begin{proof}[Proof of Theorem~\ref{thm:degree-pushforward}]
    Let $\widetilde D\Subset\widetilde G$ be a grid domain and set
    $D=\widetilde D\cap\mathbf K$. Fix $f\in\F\cap C(\mathbf K)$ and
    write $\widetilde T=\widetilde T_{h,f}$.
    By \eqref{pushforward}, to prove \eqref{eq:push} it suffices to show
    \begin{equation}\label{eq:degree-pushforward-test}
        \int_D\phi(f,\psi_h)\,d\Gamma(h;f)
        =\int_{\supp\phi}\phi(y)\deg(\widetilde T,\widetilde D,y)\,d\Leb^2(y)
    \end{equation}
    for every $\phi\in C_c(\R^2\setminus\widetilde T(\partial\widetilde D))$,
    extended by zero to $\R^2$.

    By Proposition~\ref{prop:averaged-jacobian-convergence},
    $\nu_j[f]|_{\widetilde D}\rightharpoonup\Gamma(h;f)|_D$.
    Since $\phi\circ\widetilde T=0$ on $\partial\widetilde D$,
    its zero extension from $\widetilde D$ belongs to $C_c(\widetilde G)$.
    Testing this convergence and using $\widetilde T|_D=(f,\psi_h)|_D$ gives
    \[
    \int_D\phi(f,\psi_h)\,d\Gamma(h;f)
    =\lim_{j\to\infty}\int_{\widetilde D}\phi(\widetilde T)\,d\nu_j[f].
    \]

We next show that
\[
\widetilde T_{j,f}\longrightarrow\widetilde T
\quad\text{uniformly on }\overline{\widetilde D}.
\]
Fix $\varepsilon>0$. For all sufficiently large $j$,
$\overline{\widetilde D}$ is a union of triangles in
$\mathcal T_j$. Let $\tau$ be one of these triangles
with vertices $v_1,v_2,v_3$.

By \eqref{eq:interpolation-vertex-values},
$\widetilde T_{j,f}(v_i)=\widetilde T(v_i)$ if
$v_i\notin\mathbf K$. For $v_i\in\mathbf K$,
\[
\begin{aligned}
|\widetilde T_{j,f}(v_i)-\widetilde T(v_i)|
=|f_{B(v_i,3^{-j})}-f(v_i)|\le\sup_{u\in B(v_i,3^{-j})}|f(u)-f(v_i)|
<\varepsilon
\end{aligned}
\]
for all sufficiently large $j$, by uniform continuity of $f$.

Since $\diam\tau=\sqrt2\,3^{-j}$, by uniform continuity
of $\widetilde T$ on $\overline{\widetilde D}$,
\[
|\widetilde T(v_i)-\widetilde T(x)|<\varepsilon
\qquad x\in\tau,\quad i=1,2,3,
\]
provided $j$ is sufficiently large.
By affine interpolation, for every $x\in\tau$,
\[
\begin{aligned}
|\widetilde T_{j,f}(x)-\widetilde T(x)|
\le\max_{1\le i\le3}
    |\widetilde T_{j,f}(v_i)-\widetilde T(x)|\le2\varepsilon.
\end{aligned}
\]
Hence
$
\|\widetilde T_{j,f}-\widetilde T\|_{C(\overline{\widetilde D})}
\longrightarrow0.
$

By Lemma~\ref{lem:averaged-jacobian},
$\limsup_{j\to\infty}|\nu_j[f]|(\widetilde D)<\infty$. Hence
\[
\begin{aligned}
\left|\int_{\widetilde D}
  \bigl(\phi(\widetilde T_{j,f})-\phi(\widetilde T)\bigr)\,d\nu_j[f]\right|\le
  \|\phi\circ\widetilde T_{j,f}-\phi\circ\widetilde T\|_{C(\overline{\widetilde D})}
  |\nu_j[f]|(\widetilde D)
  \xrightarrow[j\to\infty]{}0.
\end{aligned}
\]
    Thus, to obtain \eqref{eq:degree-pushforward-test}, it suffices to prove
    that for all sufficiently large $j$,
    \begin{equation}\label{eq:degree-pushforward-affine}
        \int_{\widetilde D}\phi(\widetilde T_{j,f})\,d\nu_j[f]
        =\int_{\supp\phi}\phi(y)\deg(\widetilde T,\widetilde D,y)\,d\Leb^2(y).
    \end{equation}

    First, we compute the integral on the left. For large $j$,
    $\overline{\widetilde D}$ is a union of triangles in $\mathcal T_j$.
    On each such triangle $\tau$ with
    $\det D(\widetilde T_{j,f}|_{\tau^\circ})\ne0$, affine change of variables gives
    \[
    \int_{\tau^\circ}\phi(\widetilde T_{j,f})\det D\widetilde T_{j,f}\,d\Leb^2
    =\operatorname{sgn}\!\bigl(\det D(\widetilde T_{j,f}|_{\tau^\circ})\bigr)
      \int_{\widetilde T_{j,f}(\tau^\circ)}\phi(y)\,d\Leb^2(y).
    \]
    If $\det D(\widetilde T_{j,f}|_{\tau^\circ})=0$, the left-hand side is zero and
    $\Leb^2(\widetilde T_{j,f}(\tau))=0$.
    The images of the triangle edges also have zero area.
    Outside these images and the images of the degenerate triangles,
    additivity of the degree gives
    \[
    \deg(\widetilde T_{j,f},\widetilde D,y)
    =\sum_{\substack{\tau\in\mathcal T_j,\ \tau\subseteq\overline{\widetilde D}\\
                      y\in\widetilde T_{j,f}(\tau^\circ)}}
      \operatorname{sgn}\!\bigl(\det D(\widetilde T_{j,f}|_{\tau^\circ})\bigr).
    \]
    Summing the triangle integrals and using
    $d\nu_j[f]=\det D\widetilde T_{j,f}\,d\Leb^2$ therefore gives
    \[
    \int_{\widetilde D}\phi(\widetilde T_{j,f})\,d\nu_j[f]
    =\int_{\supp\phi}\phi(y)\deg(\widetilde T_{j,f},\widetilde D,y)\,d\Leb^2(y).
    \]

    Finally, we identify the degree on $\supp\phi$.
    For all sufficiently large $j$,
    \[
    \|\widetilde T_{j,f}-\widetilde T\|_{C(\partial\widetilde D)}
    <\dist\bigl(\supp\phi,\widetilde T(\partial\widetilde D)\bigr).
    \]
    For $x\in\partial\widetilde D$, $y\in\supp\phi$ and $0\le t\le1$,
    \[
    |(1-t)\widetilde T(x)+t\widetilde T_{j,f}(x)-y|
    \ge\dist\bigl(\supp\phi,\widetilde T(\partial\widetilde D)\bigr)
       -\|\widetilde T_{j,f}-\widetilde T\|_{C(\partial\widetilde D)}>0.
    \]
    Theorem~\ref{thm:degree-homotopy} now gives
    \[
    \deg(\widetilde T_{j,f},\widetilde D,y)
    =\deg(\widetilde T,\widetilde D,y)
    \qquad \text{ for }y\in\supp\phi.
    \]
    This proves \eqref{eq:degree-pushforward-affine}, hence
    \eqref{eq:degree-pushforward-test} and~\eqref{eq:push}.
    Taking $f=h$ and using $\Gamma(h;h)=\Gamma[h]$ gives the energy
    measure identity.
\end{proof}

\newpage

\section{Maximum principle for conjugate differences}\label{sec:contact}

Let $\widetilde G\subset\mathbf Q^\circ$ be open and set
$G=\widetilde G\cap\mathbf K$. For $i=1,2$, let
$h_i\in\F\cap C(\mathbf K)$ be $p_c$-harmonic in $G$, and let
$\psi_{h_i}\in C(G)$ satisfy \eqref{eq:current} on every oriented
side of each cell square $\mathbf Q_w\Subset\widetilde G$.
As in Section~\ref{sec:jacobian-and-degree}, assume that
$\psi_{h_i}$ has a continuous extension $\widetilde\psi_{h_i}$ to
$\widetilde G$ that is constant on each nonempty
$\widetilde G\cap\mathbf O_w$, $w\in\mathcal W_*$.

For a planar domain $\widetilde D\subset\widetilde G$, we use the same notation
for the continuous extension of $\widetilde\psi_{h_2}-\widetilde\psi_{h_1}$
from $\widetilde D$ to $\overline{\widetilde D}$ whenever it exists.

Let $\widetilde h_i$ be the harmonic extension of $h_i$ from
Definition~\ref{def:harmonic-extension}. With the maps of
Section~\ref{sec:jacobian-and-degree}, set
\[
T=\widetilde T_{h_2,h_2}-\widetilde T_{h_1,h_1}
 =(\widetilde h_2-\widetilde h_1,\,
   \widetilde\psi_{h_2}-\widetilde\psi_{h_1})
 \quad\text{on }\widetilde G.
\]
Whenever the conjugate difference extends continuously to $\overline{\widetilde D}$,
write $\widetilde T$ for the continuous extension of $T|_{\widetilde D}$ to $\overline{\widetilde D}$.

\begin{figure}[htbp]
	\centering
	\begin{minipage}[b]{.48\linewidth}
		\centering
		\begin{tikzpicture}[x=1cm,y=1cm,font=\scriptsize]
			\draw (0,0) rectangle (4.65,1.6);
			\node[above] at (2.33,1.6) {$M=\max_{\partial \widetilde D}(\widetilde\psi_{h_2}-\widetilde\psi_{h_1})$};
			\node[below] at (2.33,0) {$m=\min_{\partial \widetilde D}(\widetilde\psi_{h_2}-\widetilde\psi_{h_1})$};
			\node at (.3,1.32) {$\widetilde D$};
			\fill (.58,.42) circle (1.4pt) node[left] {$x$};
			\node at (2.45,.87) {$m\le(\widetilde\psi_{h_2}-\widetilde\psi_{h_1})(x)\le M$};
		\end{tikzpicture}
		
		{\small (a) Theorem~\ref{lem:conjugate-maximum-principle}\textup{(i)}}
	\end{minipage}\hfill
	\begin{minipage}[b]{.50\linewidth}
		\centering
		\begin{tikzpicture}[x=.9cm,y=.9cm,font=\small,baseline=(panelcaption.base)]
			\definecolor{contactRegion}{RGB}{211,209,255}
			\definecolor{contactInk}{RGB}{0,0,153}
			\draw[fill=black!3,draw=black!65,line width=.45pt]
			(0,0) rectangle (4.25,2.18);
			\node at (.39,1.86) {$\widetilde D$};
			
			\coordinate (w) at (3.56,2.18);
			\coordinate (z) at (1.76,1.04);
			\fill[contactRegion]
			(w) .. controls (3.12,1.65) and (2.81,1.41) .. (2.20,1.42)
			.. controls (1.61,1.42) and (1.02,1.17) .. (1.03,.92)
			.. controls (1.04,.69) and (1.54,.55) .. (2.10,.61)
			.. controls (2.72,.68) and (3.05,.81) .. (3.29,1.11)
			.. controls (3.49,1.35) and (3.59,1.72) .. (w) -- cycle;
			\fill[contactInk] (z) circle[radius=.06] (w) circle[radius=.06];
			\node at (1.76,.80) {$z$};
			\node at (3.56,2.56) {$w\in\partial \widetilde D$};
			
			\draw[->,contactInk,line width=.45pt] (3.17,1.18) -- (5.88,1.18);
			\node at (4.99,1.56) {$\widetilde T$};
			\fill[contactInk] (6.11,1.18) circle[radius=.06];
			\node at (6.11,1.65) {$\widetilde T(z)$};
			\node at (6.11,.73) {$\bigl(h_2(z)-h_1(z),0\bigr)$};
			\node (panelcaption) at (3.56,-.99) {\small (b) Theorem~\ref{lem:escape}\textup{(ii)}};
		\end{tikzpicture}
	\end{minipage}
	\caption{In (a), the boundary extrema bound the conjugate difference in $\widetilde D$.
		In (b), the blue connected set contains $z$ and $w\in\partial \widetilde D$.
		Its image under $\widetilde T$ is the single point $\widetilde T(z)$.}
	\label{fig:conjugate-differences}
\end{figure}
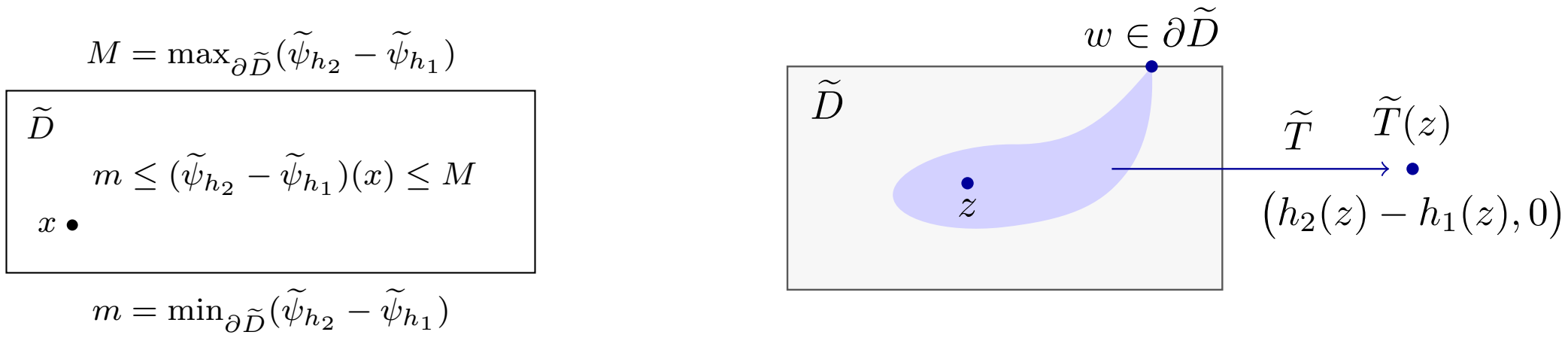

Figure~\ref{fig:conjugate-differences} illustrates the two parts of Theorem~\ref{lem:conjugate-maximum-principle}.

\subsection{Degree of the difference map}

Set
\[
\sigma=\Gamma(h_2;h_2-h_1)-\Gamma(h_1;h_2-h_1).
\]
By Lemma~\ref{lem:energy-measure-monotonicity},
$\sigma\ge0$ and $\Gamma[h_2-h_1]\ll\sigma$.

\begin{lemma}\label{lem:comparison-degree}
    Let $\Omega\Subset\widetilde G$ be the interior of a finite union
    of closed grid squares of the same level. Then
    \begin{equation}\label{eq:comparison-degree}
        T_*(\sigma|_{\Omega\cap\mathbf K})
        =\deg(T,\Omega,\cdot)\,\Leb^2
        \quad\text{on }\R^2\setminus T(\partial\Omega).
    \end{equation}
\end{lemma}

\begin{proof}
    For $i=1,2$, take $(h_{i,j},\psi_{h_i,j})$ from
    \eqref{eq:interpolation-vertex-values} with $f=h=h_i$.
    By Section~\ref{sec:degree-pushforward-proof},
    \[
    T_j=(h_{2,j}-h_{1,j},\,\psi_{h_2,j}-\psi_{h_1,j})
    \longrightarrow T \quad\text{in }C(\overline\Omega).
    \]

    By \eqref{eq:interpolation-vertex-values} and linearity of ball
    averages and harmonic extension, $h_{2,j}-h_{1,j}$ is the
    first coordinate of the interpolant for $f=h_2-h_1$.

    On each triangle interior, the two coordinates of $T_j$ give
    \[
    DT_j=
    \begin{pmatrix}
    \partial_1(h_{2,j}-h_{1,j}) & \partial_2(h_{2,j}-h_{1,j})\\
    \partial_1\psi_{h_2,j}-\partial_1\psi_{h_1,j} &
    \partial_2\psi_{h_2,j}-\partial_2\psi_{h_1,j}
    \end{pmatrix}.
    \]
    Keeping the first row fixed and using linearity in the second row,
    we obtain
    \[
    \begin{aligned}
    \det DT_j
    =\det D(h_{2,j}-h_{1,j},\psi_{h_2,j})-\det D(h_{2,j}-h_{1,j},\psi_{h_1,j}).
    \end{aligned}
    \]
    By the proof of Proposition~\ref{prop:averaged-jacobian-convergence} with
    $f=h_2-h_1$ and $h=h_i$,
    \[
    \det D(h_{2,j}-h_{1,j},\psi_{h_i,j})\,d\Leb^2
    \rightharpoonup\Gamma(h_i;h_2-h_1)
    \quad\text{in }\widetilde G,\qquad i=1,2.
    \]
    Subtracting and using Lemma~\ref{lem:averaged-jacobian}, we obtain
    \[
    \det DT_j\,d\Leb^2\rightharpoonup\sigma,\qquad
    \limsup_{j\to\infty}\int_\Omega|\det DT_j|\,d\Leb^2<\infty.
    \]

    Fix $\phi\in C_c(\R^2\setminus T(\partial\Omega))$, extended by zero.
    Since $\mathbf 1_\Omega(\phi\circ T)\in C_c(\widetilde G)$,
    \[
    \int_\Omega\phi(T)\det DT_j\,d\Leb^2
    \longrightarrow\int_{\Omega\cap\mathbf K}\phi(T)\,d\sigma.
    \]
    Moreover,
    \[
    \begin{aligned}
    \left|\int_\Omega
       \bigl(\phi(T_j)-\phi(T)\bigr)\det DT_j\,d\Leb^2\right|\le
    \|\phi\circ T_j-\phi\circ T\|_{C(\overline\Omega)}
    \int_\Omega|\det DT_j|\,d\Leb^2
    \longrightarrow0.
    \end{aligned}
    \]
    Hence
    \begin{align}\label{intlim}
    \int_{\Omega\cap\mathbf K}\phi(T)\,d\sigma
    =\lim_{j\to\infty}\int_\Omega\phi(T_j)\det DT_j\,d\Leb^2.
    \end{align}

    For all sufficiently large $j$ and $0\le t\le1$,
    \[
    \begin{aligned}
    \dist\bigl(\supp\phi,((1-t)T+tT_j)(\partial\Omega)\bigr)\ge \dist(\supp\phi,T(\partial\Omega))
          -t\|T_j-T\|_{C(\partial\Omega)}>0.
    \end{aligned}
    \]
    By Theorem~\ref{thm:degree-homotopy},
    \[
    \deg(T_j,\Omega,y)=\deg(T,\Omega,y)
    \qquad\text{ for }y\in\supp\phi.
    \]
    The change of variables in the proof of
    \eqref{eq:degree-pushforward-affine} now gives
    \[
    \begin{aligned}
    \int_\Omega\phi(T_j)\det DT_j\,d\Leb^2
    &=\int_{\supp\phi}\phi(y)\deg(T_j,\Omega,y)\,d\Leb^2(y)\\
    &=\int_{\supp\phi}\phi(y)\deg(T,\Omega,y)\,d\Leb^2(y).
    \end{aligned}
    \]
    From this and \eqref{intlim}, we get \eqref{eq:comparison-degree}.
\end{proof}

\begin{lemma}\label{lem:degree-zero-constancy}
    Let $\Omega$ be as in Lemma~\ref{lem:comparison-degree}, and let
    $V\subset\R^2\setminus T(\partial\Omega)$ be open with
    $\deg(T,\Omega,y)=0$ for every $y\in V$. Set $O=\Omega\cap T^{-1}(V)$.
    For every $z\in O$, there exists an open set $U$ with $z\in U\subset O$
    such that $\osc_U(\widetilde\psi_{h_2}-\widetilde\psi_{h_1})=0$.
    If $z\in\mathbf K$, then also $\osc_{U\cap\mathbf K}(h_2-h_1)=0$.
\end{lemma}

\begin{figure}[htbp]
	\centering
	\begin{tikzpicture}[x=1cm,y=1cm,font=\normalsize]
		\definecolor{fiberInk}{RGB}{0,0,139}
		\definecolor{fiberFill}{RGB}{230,230,253}
		
		\draw[draw=black!65,fill=black!3,line width=.5pt]
		(0,0) -- (5.06,0) -- (5.06,1.52) -- (4.56,1.52)
		-- (4.56,2.53) -- (0,2.53) -- cycle;
		\node at (.36,2.22) {$\Omega$};
		\draw[draw=fiberInk,fill=fiberFill,line width=.55pt]
		(2.59,1.25) ellipse [x radius=1.57,y radius=.90];
		\node at (1.47,1.64) {$O$};
		\draw[fiberInk,line width=.90pt]
		(2.87,1.19) ellipse [x radius=.72,y radius=.47];
		\node at (3.20,1.36) {$U$};
		\fill[fiberInk] (2.69,1.22) circle[radius=.06];
		\node at (2.69,.99) {$z$};
		\node at (2.53,-.49) {$O=\Omega\cap T^{-1}(V)$};
		
		\draw[->,line width=.55pt] (5.35,1.25) -- (8.00,1.25);
		\node at (6.67,1.57) {$T$};
		\node at (6.67,.85) {$T(O)\subset V$};
		
		\draw[draw=fiberInk,fill=fiberFill,line width=.55pt]
		(9.47,1.20) ellipse [x radius=1.165,y radius=.81];
		\node at (8.92,1.60) {$V$};
		\fill[fiberInk] (9.63,1.18) circle[radius=.06];
		\node at (9.61,.84) {$T(z)$};
		\draw[black!65,line width=.5pt]
		(12.03,1.66) ellipse [x radius=1.115,y radius=.61];
		\node at (12.03,2.72) {$T(\partial\Omega)$};
		\node at (9.47,-.49) {$\deg(T,\Omega,y)=0\quad\text{for }y\in V$};
	\end{tikzpicture}
	\caption{For $z\in O$, the difference $\widetilde\psi_{h_2}-\widetilde\psi_{h_1}$ is constant on the neighborhood
		$U\subset O$. If $z\in \mathbf K$, then $h_2-h_1$ is constant on $U\cap \mathbf K$.}
	\label{fig:degree-zero-constancy}
\end{figure}
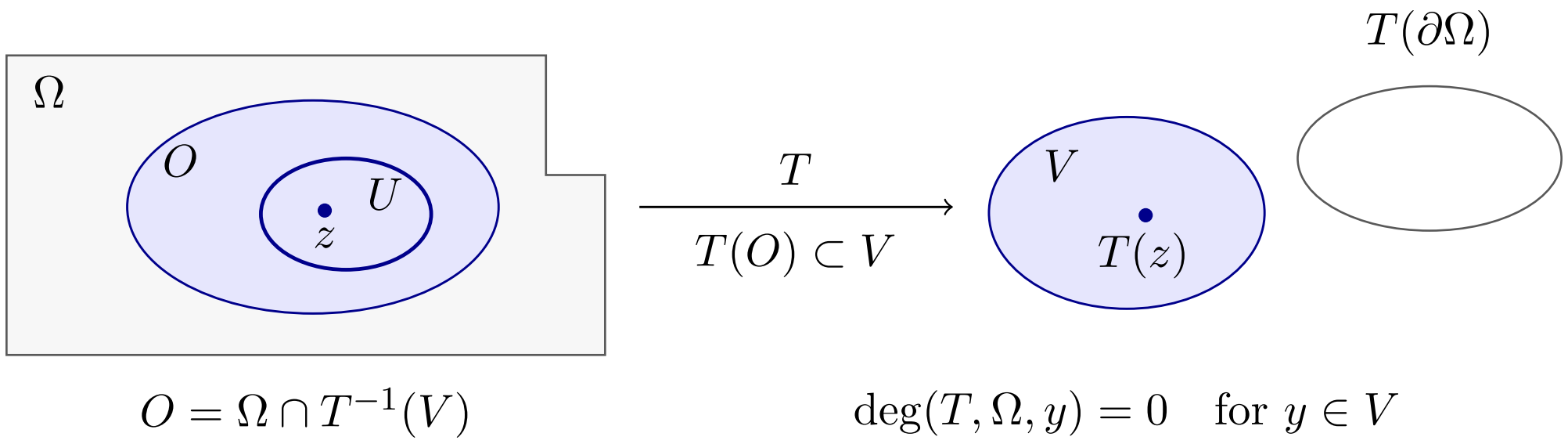

Figure~\ref{fig:degree-zero-constancy} shows the neighborhood $U$ for a point $z\in O$.

\begin{proof}[Proof of Lemma~\ref{lem:degree-zero-constancy}]
    By \eqref{eq:comparison-degree} and $\Gamma[h_2-h_1]\ll\sigma$,
    \[
    \sigma(O\cap\mathbf K)
       =\int_V\deg(T,\Omega,y)\,d\Leb^2(y)=0,
    \qquad \Gamma[h_2-h_1](O\cap\mathbf K)=0.
    \]
    If $z\in O\setminus\mathbf K$, choose $r>0$ such that
    $U=\widetilde B(z,r)\subset O\setminus\mathbf K$.
    Since $U$ is connected, it lies in the hole containing $z$.
    Both conjugates are constant on $U$, so
    $\osc_U(\widetilde\psi_{h_2}-\widetilde\psi_{h_1})=0$.

    Now let $z\in O\cap\mathbf K$ and choose $r>0$ with
    $\widetilde B(z,2r)\subset O$. By \eqref{eq:local},
    \[
    \fint_{B(z,r)}
       |(h_2-h_1)-(h_2-h_1)_{B(z,r)}|^{p_c}\,dm
    \lesssim \Gamma[h_2-h_1](B(z,2r))=0.
    \]
    Since $h_2-h_1\in C(\mathbf K)$ and $\supp m=\mathbf K$,
    \[
    (h_2-h_1)(x)=(h_2-h_1)(z)\qquad\text{ for }x\in B(z,r).
    \]

    Choose $n$ with $\sqrt 2\,3^{-n}<r$. The closed grid squares of
    level $n$ containing $z$ form the rectangle
    \[
    R=\bigcup_{\substack{S\text{ a level-}n\text{ grid square}\\z\in S}}S,
    \qquad z\in R^\circ\subset R\subset\widetilde B(z,r).
    \]
    It remains to prove $\osc_R(\widetilde\psi_{h_2}-\widetilde\psi_{h_1})=0$.

    For every cell square $\mathbf Q_w\subset R$,
    $(h_2-h_1)\circ F_w=(h_2-h_1)(z)$ on $\mathbf K$.
    By Definition~\ref{def:energy-variation} and
    Lemma~\ref{lem:energy-calculus}\textup{(iv)}, for each side $e$ of
    $\mathbf Q_w$,
    \[
    \E_{\mathbf K_w}(h_2;\eta^w_{e,k})
    =\E_{\mathbf K_w}(h_1;\eta^w_{e,k})\qquad k\ge1.
    \]
    For $\vec e=\overrightarrow{v_0v_1}$, by
Definition~\ref{def:oriented-flux},
\[
\mathcal I_{\mathbf K_w}(h_2;\vec e)
=\mathcal I_{\mathbf K_w}(h_1;\vec e).
\]
It follows from \eqref{eq:current} that
\[
\widetilde\psi_{h_2}(v_1)-\widetilde\psi_{h_2}(v_0)
=\widetilde\psi_{h_1}(v_1)-\widetilde\psi_{h_1}(v_0).
\]
If $[v_0,v_1]\subset R\cap\overline{\mathbf O_{w'}}$ for some
$w'\in\mathcal W_*$, then both endpoints lie in $\widetilde G$.
Since $\widetilde G$ is open, each endpoint is a limit of points
in $\widetilde G\cap\mathbf O_{w'}$. By continuity and constancy
on this intersection,
\[
\widetilde\psi_{h_i}(v_1)=\widetilde\psi_{h_i}(v_0),
\qquad i=1,2.
\]

Thus, for every $j\ge n$ and every level-$j$ grid edge
$[v_0,v_1]\subset R$,
\[
(\widetilde\psi_{h_2}-\widetilde\psi_{h_1})(v_1)
=(\widetilde\psi_{h_2}-\widetilde\psi_{h_1})(v_0).
\]
Any two vertices in $R\cap3^{-j}\mathbb Z^2$ can be joined
by successive horizontal and vertical level-$j$ grid edges in $R$.
Hence
\[
\osc_{R\cap3^{-j}\mathbb Z^2}
    (\widetilde\psi_{h_2}-\widetilde\psi_{h_1})=0
\qquad\text{for every }j\ge n.
\]
Since $3^{-j}\mathbb Z^2\subset3^{-(j+1)}\mathbb Z^2$ and
\[
R=\overline{\bigcup_{j\ge n}(R\cap3^{-j}\mathbb Z^2)},
\]
by continuity,
\[
\osc_R(\widetilde\psi_{h_2}-\widetilde\psi_{h_1})=0.
\]
Taking $U=R^\circ$ completes the proof.
\end{proof}

\subsection{Proof of Theorem~\ref{lem:conjugate-maximum-principle}}

\begin{proof}[Proof of Theorem~\ref{lem:conjugate-maximum-principle}\textup{(i)}]
    We first prove the upper bound for $\Omega\Subset\widetilde D$
    as in Lemma~\ref{lem:comparison-degree}.
    Set
    \[
    M=\max_{\partial\Omega}
        (\widetilde\psi_{h_2}-\widetilde\psi_{h_1}),
    \qquad V=\R\times(M,\infty).
    \]
    Since the second coordinate of $T$ is
    $\widetilde\psi_{h_2}-\widetilde\psi_{h_1}$, we have
    $
    T(\partial\Omega)\cap V=\varnothing.
    $
    It suffices to show that $\Omega\cap T^{-1}(V)=\varnothing$.

    Since $T(\overline\Omega)$ is compact, choose
    $y_0\in V\setminus T(\overline\Omega)$.
    For every $y\in V$,
    \[
    [y_0,y]\subset V\subset\R^2\setminus T(\partial\Omega).
    \]
    By Theorem~\ref{thm:degree-homotopy},
    \[
    \deg(T,\Omega,y)=\deg(T,\Omega,y_0)=0.
    \]

    Suppose otherwise that for some $x_0\in\Omega$,
    \[
    c:=(\widetilde\psi_{h_2}-\widetilde\psi_{h_1})(x_0)>M.
    \]
    Set
    \[
    A=\{x\in\overline\Omega:
        (\widetilde\psi_{h_2}-\widetilde\psi_{h_1})(x)=c\}.
    \]
    By continuity, $A$ is compact.
    Since $c>M$, we have
    \[
    x_0\in A\subset\Omega\cap T^{-1}(V).
    \]
    For every $x\in A$, Lemma~\ref{lem:degree-zero-constancy}
    gives an open neighborhood $U$ of $x$ such that
    \[
    (\widetilde\psi_{h_2}-\widetilde\psi_{h_1})(y)=c
    \qquad\text{for every }y\in U.
    \]
    Thus $U\subset A$ and $A$ is open in $\R^2$.
    This contradicts the fact that $A$ is nonempty and compact.
    Hence
    \[
    \max_{\overline\Omega}
        (\widetilde\psi_{h_2}-\widetilde\psi_{h_1})
    =\max_{\partial\Omega}
        (\widetilde\psi_{h_2}-\widetilde\psi_{h_1}).
    \]

    We now prove the upper bound for $\widetilde D$.
    For $n\ge1$, let
    \[
    \Omega_n=\operatorname{int}
    \bigcup_{\substack{S\text{ a closed level-}n\text{ grid square}\\
                       S\subset\widetilde D}}S.
    \]
    If $y\in\widetilde D$ and
    $\dist(y,\partial\widetilde D)>\sqrt2\,3^{-n}$,
    every closed level-$n$ grid square containing $y$
    lies in $\widetilde D$.
    Since their union contains a neighborhood of $y$,
    \[
    \{y\in\widetilde D:
        \dist(y,\partial\widetilde D)>\sqrt2\,3^{-n}\}
    \subset\Omega_n\Subset\widetilde D.
    \]
    In particular,
    \[
    \dist(y,\partial\widetilde D)\le\sqrt2\,3^{-n}
    \qquad\text{for every }y\in\partial\Omega_n.
    \]

    Fix $x\in\widetilde D$.
    For all sufficiently large $n$, $x\in\Omega_n$.
    By the upper bound just proved, there exists
    $y_n\in\partial\Omega_n$ such that
    \[
    \begin{aligned}
    (\widetilde\psi_{h_2}-\widetilde\psi_{h_1})(x)
    \le\max_{\partial\Omega_n}
        (\widetilde\psi_{h_2}-\widetilde\psi_{h_1})=(\widetilde\psi_{h_2}-\widetilde\psi_{h_1})(y_n).
    \end{aligned}
    \]
    By compactness of $\overline{\widetilde D}$, passing to
    a subsequence, we may assume that $y_n\to y$.
    Since
    \[
    \dist(y_n,\partial\widetilde D)
    \le\sqrt2\,3^{-n}\longrightarrow0,
    \]
    we have $y\in\partial\widetilde D$.
    Letting $n\to\infty$ and using continuity, we obtain
    \[
    \begin{aligned}
    (\widetilde\psi_{h_2}-\widetilde\psi_{h_1})(x)
    \le(\widetilde\psi_{h_2}-\widetilde\psi_{h_1})(y)\le\max_{\partial\widetilde D}
        (\widetilde\psi_{h_2}-\widetilde\psi_{h_1}).
    \end{aligned}
    \]
    Interchanging $h_1$ and $h_2$ gives the lower bound.
    Both inequalities hold on $\overline{\widetilde D}$
    by continuity.
\end{proof}

\begin{proof}[Proof of Theorem~\ref{lem:conjugate-maximum-principle}\textup{(ii)}]
    Fix $z\in\widetilde D\cap\mathbf K$ with $\psi_{h_2}(z)=\psi_{h_1}(z)$.
    Let $\mathcal C$ be the connected component containing $z$ of the compact set
    \[
    F=\{x\in\overline{\widetilde D}:\widetilde T(x)=\widetilde T(z)\}.
    \]
    Then $\mathcal C$ is compact and connected, and
    \[
    z\in\mathcal C,\qquad
    \widetilde T(\mathcal C)=\{\widetilde T(z)\}
      =\bigl\{\bigl((h_2-h_1)(z),0\bigr)\bigr\}.
    \]
    It remains to prove $\mathcal C\cap\partial\widetilde D\ne\varnothing$.
    Suppose instead that $\mathcal C\subset\widetilde D$.

    In the compact metric space $F$,
    \[
    \mathcal C
    =\bigcap\{A\subseteq F:z\in A,\ A\text{ is open and closed in }F\}.
    \]
    By compactness of $F\setminus\widetilde D$, finitely many such sets
    $A_1,\ldots,A_m$ satisfy
    $
    F\setminus\widetilde D\subseteq\bigcup_{i=1}^m(F\setminus A_i).
    $
    Set $E=\bigcap_{i=1}^m A_i$, taking $E=F$ if
    $F\setminus\widetilde D=\varnothing$. Then
    \[
    z\in\mathcal C\subseteq E\subseteq F\cap\widetilde D,
    \qquad E\text{ is open and closed in }F.
    \]
    Since $E$ is compact, $E\cap\mathbf K$ is closed in $\mathbf K$.
Moreover, $E\subset\widetilde D$ gives
\[
z\in E\cap\mathbf K,\qquad
\varnothing\ne\mathbf K\setminus\widetilde D
\subseteq\mathbf K\setminus E.
\]
Thus both $E\cap\mathbf K$ and its complement in $\mathbf K$ are
nonempty, and the complement is open in $\mathbf K$.
If $E\cap\mathbf K$ is also open in $\mathbf K$, then
$
\mathbf K=(E\cap\mathbf K)\,\cup\,(\mathbf K\setminus E)
$
is a union of two disjoint nonempty relatively open sets,
contradicting the connectedness of $\mathbf K$.
It remains to prove that $E\cap\mathbf K$ is open in $\mathbf K$.

    Choose $n$ so that
    \[
    \sqrt2\,3^{-n}<\dist\bigl(E,\partial\widetilde D\cup(F\setminus E)\bigr).
    \]
    Set
    \[
    \Omega=\operatorname{int}
       \bigcup_{\substack{S\text{ a closed level-}n\text{ grid square}\\
                         S\cap E\ne\varnothing}} S .
    \]
    Every $x\in E$ lies in the interior of the union of the squares
    containing $x$. Each square meeting $E$ has diameter $\sqrt2\,3^{-n}$.
    Hence
    \[
    E\subset\Omega\Subset\widetilde D,\qquad
    \overline\Omega\cap F=E,\qquad
    \partial\Omega\cap F=\varnothing.
    \]

    Since $T=\widetilde T$ on $\overline\Omega$, we have
    $T(z)\notin T(\partial\Omega)$. Choose an open ball $V$ centered
    at $T(z)$ with $V\cap T(\partial\Omega)=\varnothing$.
    By the hypotheses of part \textup{(ii)},
    \[
    T(z)=\bigl((h_2-h_1)(z),0\bigr),\qquad
    T(\overline\Omega)\subset\R\times[0,\infty).
    \]
    Choose $y_0\in V\cap(\R\times(-\infty,0))$. Then
    $y_0\notin T(\overline\Omega)$, and $[y_0,y]\subset V$ for every $y\in V$.
    By Theorem~\ref{thm:degree-homotopy},
    $\deg(T,\Omega,y)=\deg(T,\Omega,y_0)=0$ for every $y\in V$.

    Fix $x\in E\cap\mathbf K$. Since $x\in\Omega$ and $T(x)=T(z)\in V$,
    Lemma~\ref{lem:degree-zero-constancy} gives an open neighborhood
    $U\subset\Omega\cap T^{-1}(V)$ of $x$ such that
    \[
    (h_2-h_1)(y)=(h_2-h_1)(z)\quad\text{ for }y\in U\cap\mathbf K,
    \qquad
    (\widetilde\psi_{h_2}-\widetilde\psi_{h_1})|_U=0.
    \]
    As $\widetilde h_i|_{\mathbf K}=h_i$, we obtain
    \[
    x\in U\cap\mathbf K
    \subseteq\Omega\cap F\cap\mathbf K=E\cap\mathbf K.
    \]
    Thus $E\cap\mathbf K$ is open in $\mathbf K$. 
    Therefore $\mathcal C\cap\partial\widetilde D\ne\varnothing$.
\end{proof}

\newpage

	\section{The equilibrium potential and its conjugate}
\label{sec:equilibrium-proof}

We use $\mathbf K_L$, $\mathbf K_R$, $\mathcal A_0$ and $\mathcal A$
from Theorem~\ref{thm:equilibrium}.
By Definition~\ref{SSE}\textup{(c)}, choose $f\in\F\cap C(\mathbf K)$
with $\sup_{(x,y)\in\mathbf K}|f(x,y)-x|<1/4$. Then
$
\sup_{\mathbf K_L} f<\tfrac14$ and $ \inf_{\mathbf K_R} f>\tfrac34.
$
By Theorem~\ref{thm:energy-properties}\textup{(i)},
$((2f-\tfrac12)\vee0)\wedge1\in\F\cap C(\mathbf K)$.
Its values on $\mathbf K_L$ and $\mathbf K_R$ are $0$ and $1$, respectively.
Thus $\varnothing\ne\mathcal A_0\subseteq\mathcal A$.

For every $\varphi\in\F\cap C(\mathbf K)$ with $\varphi|_{\mathbf K_L\cup \mathbf K_R}=0$,
we have $H+t\varphi\in\mathcal A_0$ for all $t\in\R$.
Hence \eqref{eq:equilibrium} and Definition~\ref{def:energy-variation} give
\begin{equation}\label{eq:equilibrium-variation}
    \E(H;\varphi)
    =\frac{1}{p_c}\left.\frac{d}{dt}\E(H+t\varphi)\right|_{t=0}=0.
\end{equation}

\begin{lemma}\label{lem:equilibrium-side-measures}
    There exists a finite nonnegative Borel measure $\sigma$ on $\mathbf K_L\cup \mathbf K_R$
    such that, with $\sigma_L=\sigma|_{\mathbf K_L}$ and $\sigma_R=\sigma|_{\mathbf K_R}$,
    the following hold.
    \begin{enumerate}
        \item[\textup{(i)}] For every $\varphi\in\F\cap C(\mathbf K)$,
        \[
        \E(H;\varphi)=\int_{\mathbf K_R}\varphi\,d\sigma_R-\int_{\mathbf K_L}\varphi\,d\sigma_L.
        \]
        Moreover, $\sigma_L(\mathbf K_L)=\sigma_R(\mathbf K_R)=\E(H)$.
        \item[\textup{(ii)}] $\sigma_L(\{x\})=\sigma_R(\{y\})=0$
        for every $x\in \mathbf K_L$ and $y\in \mathbf K_R$.
    \end{enumerate}
\end{lemma}

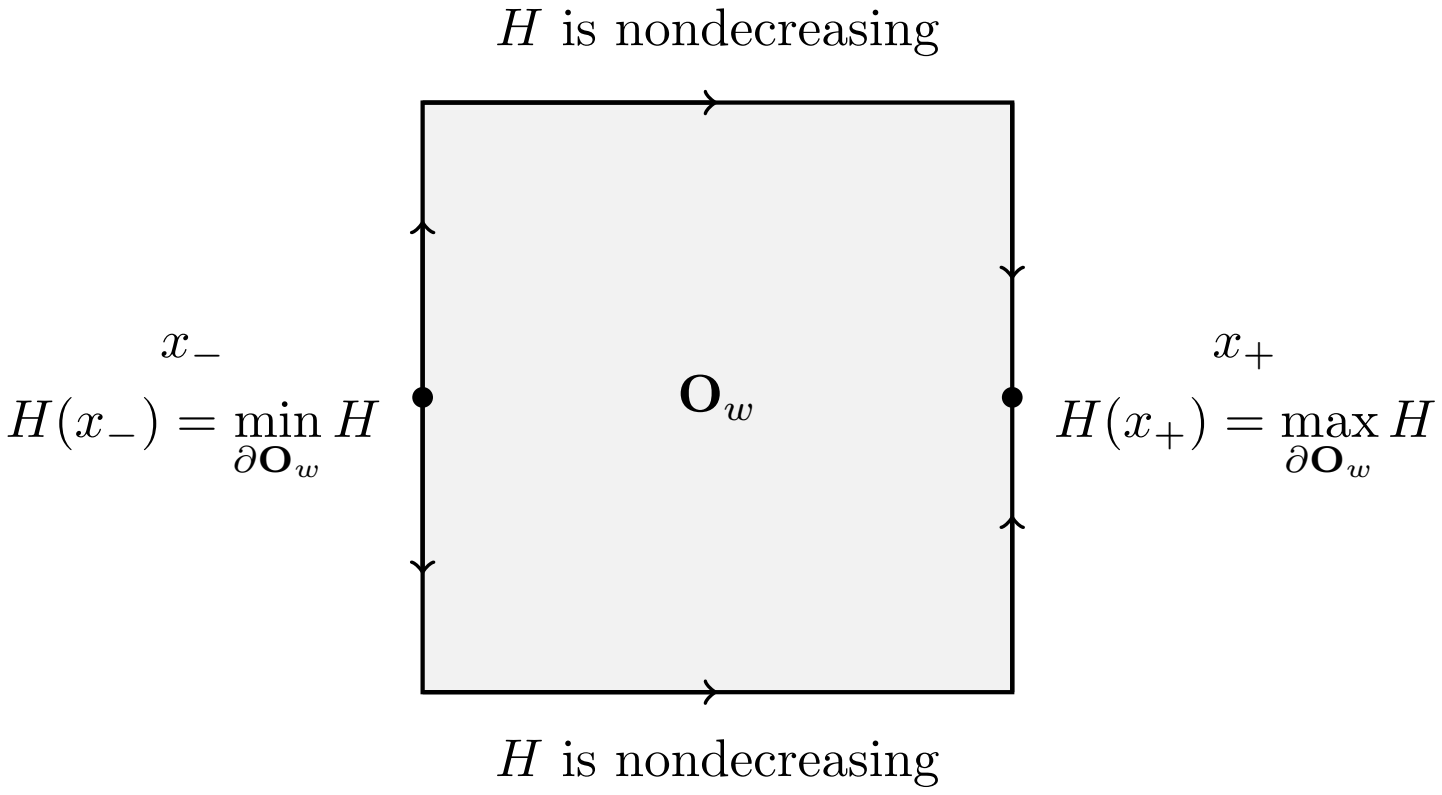
\begin{figure}[htbp]
		\centering
		\begin{tikzpicture}[scale=1.3,
			every node/.style={font=\small}]
			
			\fill[black!5] (0,0) rectangle (3,3);
			\draw[thick] (0,0) rectangle (3,3);
			\node at (1.5,1.5) {$\mathbf O_w$};
			
			\fill (0,1.5) circle (1.5pt);
			\fill (3,1.5) circle (1.5pt);
			\node[left=4pt] at (0,1.5)
			{$\begin{gathered}
					x_-\\
					H(x_-)=\min_{\partial\mathbf O_w}H
				\end{gathered}$};
			\node[right=4pt] at (3,1.5)
			{$\begin{gathered}
					x_+\\
					H(x_+)=\max_{\partial\mathbf O_w}H
				\end{gathered}$};
			
			\draw[thick,->] (0,1.5)--(0,2.4);
			\draw[thick,->] (0,3)--(1.5,3);
			\draw[thick,->] (3,3)--(3,2.1);
			
			\draw[thick,->] (0,1.5)--(0,0.6);
			\draw[thick,->] (0,0)--(1.5,0);
			\draw[thick,->] (3,0)--(3,0.9);
			
			\node[above=5pt] at (1.5,3)
			{$H$ is nondecreasing};
			\node[below=5pt] at (1.5,0)
			{$H$ is nondecreasing};
			
		\end{tikzpicture}
		\caption{Monotonicity of $H$ along both boundary arcs
			of $\mathbf O_w$ from $x_-$ to $x_+$.}
		\label{fig:boundary-monotonicity}
	\end{figure}

Figure~\ref{fig:boundary-monotonicity} shows the two arcs in Theorem~\ref{thm:equilibrium}\textup{(ii)}.

	\subsection{Proof of Theorem~\ref{thm:equilibrium}\textup{(i)}}\label{sec:equilibrium-existence}

To study $h$ near $\mathbf K_L$ and $\mathbf K_R$, place a copy of
$-h$ in the bottom middle cell $\mathbf K_{(1,0)}$. The map
$F_{(1,0)}(s,t)=((1+s)/3,t/3)$ sends the two sides to the interfaces
$x=1/3$ and $x=2/3$, respectively.

Let $\mathcal R_i=\mathcal R_{i,v}$, $i=1,2$, with
$v=(1/2,1/2)$, as in \eqref{eq:coordinate-reflections}.
For $h\in\mathcal A$ and $(i,k)\in\mathcal S$, define
\begin{equation}\label{eq:cell-fj}
    \widehat h\circ F_{(i,k)}
    =
    \begin{cases}
        h\circ\mathcal R_1, & i=0,\quad k=0,2,\\
        -h, & i=1,\quad k=0,2,\\
        h\circ\mathcal R_1-2, & i=2,\quad k=0,2,\\
        \widehat h\circ F_{(i,0)}\circ\mathcal R_2,
            & i=0,2,\quad k=1.
    \end{cases}
\end{equation}
For $h\in\mathcal A_0$, the left and middle copies agree on their
common side since $h(0,t)=-h(0,t)=0$. On the right interface,
the shift by $-2$ gives $h(1,t)-2=-h(1,t)=-1$.
For $h\in\mathcal A$, the equalities in \eqref{eq:cell-fj}
are understood $m$-a.e.
For a similar construction in the linear case, see
\cite[Lemma~3.1(2)]{CaoQiuWang}.

\begin{lemma}\label{lem:reflected-extension}
    For every $h\in\mathcal A$, the function $\widehat h$
    defined by \eqref{eq:cell-fj} belongs to $\F$ and
    \[
    \E(\widehat h)=8\E(h).
    \]
\end{lemma}

\begin{proof}
    Since $\mathcal A=\overline{\mathcal A_0}^{\,\F}$,
    choose $f_j\in\mathcal A_0$ such that $f_j\to h$ in $\F$.
    Let $\widehat f_j$ be given by \eqref{eq:cell-fj}.
    As observed above, $\widehat f_j\in C(\mathbf K)$.
    By \eqref{eq:cell-fj} and
    Definition~\ref{SSE}\textup{(a), (d)},
    \[
    \widehat f_j\circ F_w\in\F,\qquad
    \E(\widehat f_j\circ F_w)=\E(f_j)
    \qquad\text{for every }w\in\mathcal W_1.
    \]
    Hence, by Definition~\ref{SSE}\textup{(e)},
    $\widehat f_j\in\F$ and
    \[
    \E(\widehat f_j)
    =\sum_{w\in\mathcal W_1}\E(\widehat f_j\circ F_w)
    =8\E(f_j).
    \]
    Similarly,
    \[
    \E(\widehat f_j-\widehat f_\ell)
    =8\E(f_j-f_\ell).
    \]

    Since $\mathcal R_1$ and $\mathcal R_2$ preserve $m$,
    by \eqref{eq:cell-fj} and the self-similarity of $m$,
    \[
    \begin{aligned}
    \|\widehat f_j-\widehat h\|_{L^{p_c}(m)}^{p_c}
    &=\frac18\sum_{w\in\mathcal W_1}
       \|(\widehat f_j-\widehat h)\circ F_w\|_{L^{p_c}(m)}^{p_c}\\
    &=\|f_j-h\|_{L^{p_c}(m)}^{p_c}\longrightarrow0.
    \end{aligned}
    \]
    Thus $(\widehat f_j)$ is Cauchy in $\F$ and converges
    to $\widehat h$ in $L^{p_c}(m)$.
    By completeness of $\F$, we have $\widehat h\in\F$ and
    $\widehat f_j\to\widehat h$ in $\F$.
    Consequently,
    \[
    \E(\widehat h)
    =\lim_{j\to\infty}\E(\widehat f_j)
    =8\lim_{j\to\infty}\E(f_j)
    =8\E(h).
    \]
\end{proof}

\begin{lemma}\label{lem:folded-variation}
    Let $h\in\mathcal A$ and let $\widehat h$ be given by
    \eqref{eq:cell-fj}. Fix $i\in\{0,2\}$ and a relative open ball
    $B\subset\mathbf K_{(i,0)}\cup\mathbf K_{(1,0)}$.
    For $\phi\in\F\cap C_c(B)$, set
    \[
    \phi_{i;\mathrm{fold}}
    =\phi\circ F_{(i,0)}\circ\mathcal R_1
     -\phi\circ F_{(1,0)}.
    \]
    \begin{enumerate}
        \setlength{\itemsep}{0pt}
        \item[\textup{(i)}]
        We have $\phi_{i;\mathrm{fold}}\in\F\cap C(\mathbf K)$
        and
        \begin{equation}\label{eq:folded-variation-0}
            \E(\widehat h;\phi)=\E(h;\phi_{i;\mathrm{fold}}).
        \end{equation}

        \item[\textup{(ii)}]
        Suppose that $B\cap(\mathbf K_L\cup\mathbf K_R)=\varnothing$.
        Then $\phi_{i;\mathrm{fold}}|_{\mathbf K_L\cup\mathbf K_R}=0$.
        If, in addition, $h$ is $p_c$-harmonic in
        $\mathbf K\setminus(\mathbf K_L\cup\mathbf K_R)$,
        then $\widehat h$ is $p_c$-harmonic in $B$.
    \end{enumerate}
\end{lemma}

   \begin{proof}
    \textup{(i)}
    By Definition~\ref{SSE}\textup{(d)--(e)}, both terms in
    the definition of $\phi_{i;\mathrm{fold}}$ belong to
    $\F\cap C(\mathbf K)$, and so does their difference.

    Since $\supp\phi\subset B$, we have $\phi=0$ outside
    $\mathbf K_{(i,0)}\cup\mathbf K_{(1,0)}$.
    For every other first-level cell $\mathbf K_w$, the points
    outside this union are dense in $\mathbf K_w$.
    Thus $\phi\circ F_w=0$ by continuity.
    By \eqref{eq:mixed-restriction}, only two cells contribute to
    $\E(\widehat h;\phi)$.

    By \eqref{eq:cell-fj}, for $i\in\{0,2\}$,
    \[
    \widehat h\circ F_{(i,0)}=h\circ\mathcal R_1-i,
    \qquad
    \widehat h\circ F_{(1,0)}=-h
    \qquad m\text{-a.e.}
    \]
    Since $\mathcal R_1^2=\mathrm{id}$,
    by Definition~\ref{SSE}\textup{(a), (d)}, we get
    $$
        \E(\widehat h\circ F_{(i,0)}+t\,\phi\circ F_{(i,0)})
        =\E(h+t\,\phi\circ F_{(i,0)}\circ\mathcal R_1)$$ and $$
        \E(\widehat h\circ F_{(1,0)}+t\,\phi\circ F_{(1,0)})
        =\E(h-t\,\phi\circ F_{(1,0)}).
    $$
    Taking the first variation at $t=0$ in each identity and
    adding the two contributions, we obtain
    \[
    \begin{aligned}
        \E(\widehat h;\phi)
        =\E(h;\phi\circ F_{(i,0)}\circ\mathcal R_1)
          -\E(h;\phi\circ F_{(1,0)})=\E(h;\phi_{i;\mathrm{fold}}),
    \end{aligned}
    \]
    where the last equality follows from
    Lemma~\ref{lem:energy-calculus}\textup{(i)}.

    \smallskip
    \noindent\textup{(ii)}
    Suppose that $B\cap(\mathbf K_L\cup\mathbf K_R)=\varnothing$.
    For $(s,t)\in\mathbf K$,
    \[
    \phi_{i;\mathrm{fold}}(s,t)
    =\phi\!\left(\frac{i+1-s}{3},\frac t3\right)
     -\phi\!\left(\frac{1+s}{3},\frac t3\right).
    \]
    The two arguments coincide at $s=0$ if $i=0$ and at $s=1$
    if $i=2$. On the opposite side, the first argument lies in
    $\mathbf K_L\cup\mathbf K_R$ and the second in
    $\mathbf K_{(2-i,0)}$. The first term is therefore zero
    by the support condition and the second by the argument
    in \textup{(i)}.
    Hence $\phi_{i;\mathrm{fold}}|_{\mathbf K_L\cup\mathbf K_R}=0$.

    To use $\phi_{i;\mathrm{fold}}$ as a test function for $h$,
    we need to show that it belongs to
    $\F_0(\mathbf K\setminus(\mathbf K_L\cup\mathbf K_R))$.
    For $n\ge1$, put
    \[
    \phi_n=(\phi_{i;\mathrm{fold}}-1/n)_+
          -(-\phi_{i;\mathrm{fold}}-1/n)_+.
    \]
    By continuity and the boundary values just proved,
    \[
    \supp\phi_n\subseteq\{|\phi_{i;\mathrm{fold}}|\ge1/n\}
    \Subset\mathbf K\setminus(\mathbf K_L\cup\mathbf K_R).
    \]
    The truncation is $1$-Lipschitz and fixes zero.
    By Theorem~\ref{thm:energy-properties}\textup{(i)},
    \[
    \|\phi_n\|_{\F}\le\|\phi_{i;\mathrm{fold}}\|_{\F},
    \qquad
    \|\phi_n-\phi_{i;\mathrm{fold}}\|_{C(\mathbf K)}\le 1/n.
    \]
    By reflexivity, a subsequence converges weakly in $\F$.
    Uniform convergence identifies its limit as
    $\phi_{i;\mathrm{fold}}$. Since each $\phi_n$ belongs to the
    weakly closed subspace
    $\F_0(\mathbf K\setminus(\mathbf K_L\cup\mathbf K_R))$,
    so does $\phi_{i;\mathrm{fold}}$.

    If $h$ is $p_c$-harmonic in
    $\mathbf K\setminus(\mathbf K_L\cup\mathbf K_R)$,
    then \eqref{eq:folded-variation-0} gives
    \[
    \E(\widehat h;\phi)=\E(h;\phi_{i;\mathrm{fold}})=0
    \qquad\text{for every }\phi\in\F\cap C_c(B).
    \]
    By convexity, $\E(\widehat h)\le\E(\widehat h+\phi)$
    for every such $\phi$. By density and continuity of $\E$,
    this inequality holds for all $\phi\in\F_0(B)$.
    Thus $\widehat h$ is $p_c$-harmonic in $B$ by
    Definition~\ref{def:harmonicity}.
\end{proof}

\begin{lemma}\label{lem:equilibrium-boundary}
    Let $h\in\mathcal A\cap L^\infty(\mathbf K,m)$ be $p_c$-harmonic in
    $\mathbf K\setminus(\mathbf K_L\cup\mathbf K_R)$.
    Then $h$ has a representative $\widetilde h\in\mathcal A_0$.
\end{lemma}

\begin{proof}
    By Theorem~\ref{thm:local-estimates}, $h$ has a locally
    H\"older continuous representative on
    $\mathbf K\setminus(\mathbf K_L\cup\mathbf K_R)$.
    It remains to extend this representative continuously to the two sides
    with values $0$ and $1$, respectively.

    Let $\widehat h\in\F$ be given by Lemma~\ref{lem:reflected-extension}.
    Fix $x=(s,t)\in\mathbf K_L\cup\mathbf K_R$, so $s\in\{0,1\}$.
    Take $i=2s$, and take $k=0$ if $t<1$ and $k=2$ if $t=1$.
    Choose a relative open ball $B$ such that
    \[
    F_{(1,k)}(x)=F_{(i,k)}(\mathcal R_1 x)\in B
    \subset(\mathbf K_{(1,k)}\cup\mathbf K_{(i,k)})
              \setminus(\mathbf K_L\cup\mathbf K_R).
    \]
    By Lemma~\ref{lem:folded-variation}, $\widehat h$ is $p_c$-harmonic
    in $B$. For $k=2$, the same proof applies by \eqref{eq:cell-fj}.
    Take the continuous representative of $\widehat h$ on $B$ given by
    Theorem~\ref{thm:local-estimates}. Near $x$, set
    \[
    \widetilde h=-\widehat h\circ F_{(1,k)}.
    \]
    By \eqref{eq:cell-fj}, $\widetilde h=h$ $m$-a.e. there.
    These continuous representatives agree on overlaps since $\supp m=\mathbf K$.

    By \eqref{eq:cell-fj}, continuity, and full support of $m$, the two
    cell formulas agree pointwise at their common boundary point. For $s=0$,
    \[
    -\widetilde h(0,t)
    =\widehat h(F_{(1,k)}(0,t))
    =\widehat h(F_{(0,k)}(1,t))
    =\widetilde h(0,t).
    \]
    For $s=1$,
    \[
    -\widetilde h(1,t)
    =\widehat h(F_{(1,k)}(1,t))
    =\widehat h(F_{(2,k)}(0,t))
    =\widetilde h(1,t)-2.
    \]
    Thus $\widetilde h|_{\mathbf K_L}=0$ and $\widetilde h|_{\mathbf K_R}=1$.
    Since $\widetilde h\in C(\mathbf K)$ and $\widetilde h=h$ $m$-a.e.,
    we have $\widetilde h\in\mathcal A_0$.
\end{proof}

\begin{proof}[Proof of Theorem~\ref{thm:equilibrium}\textup{(i)}]
    Since $\mathcal A_0$ is dense in $\mathcal A$ and $\E$ is continuous
    on $\F$, the infima of $\E$ over $\mathcal A_0$ and $\mathcal A$
    agree. To prove \eqref{eq:equilibrium}, it suffices to find
    $H\in\mathcal A_0$ attaining this common infimum.

    Choose $f_j\in\mathcal A_0$ with
    $\E(f_j)\to\inf_{f\in\mathcal A_0}\E(f)$.
    By Theorem~\ref{thm:energy-properties}\textup{(i)},
    \[
    (f_j\vee0)\wedge1\in\mathcal A_0,\qquad
    \E((f_j\vee0)\wedge1)\le\E(f_j).
    \]
    We may thus assume $0\le f_j\le1$. Since $m(\mathbf K)=1$,
    \[
    \sup_j\|f_j\|_{\F}^{p_c}\le 1+\sup_j\E(f_j)<\infty.
    \]
    By Definition~\ref{SSE}\textup{(b)}, $\F$ is reflexive.
    Passing to a subsequence, we have $f_j\rightharpoonup H$ in $\F$.
    Since $\mathcal A$ is closed and convex, it is weakly closed.
    Thus $H\in\mathcal A$, and weak lower semicontinuity gives
    \[
    \inf_{f\in\mathcal A}\E(f)
    \le \E(H)
    \le \liminf_{j\to\infty}\E(f_j)
    =\inf_{f\in\mathcal A}\E(f).
    \]
    Also, $f_j\rightharpoonup H$ in $L^{p_c}(\mathbf K,m)$.
    Since $\{u\in L^{p_c}(\mathbf K,m):0\le u\le1\ \text{$m$-a.e.}\}$
    is closed and convex, $0\le H\le1$ $m$-a.e.

    To apply Lemma~\ref{lem:equilibrium-boundary}, it remains to prove
    that $H$ is $p_c$-harmonic in
    $\mathbf K\setminus(\mathbf K_L\cup\mathbf K_R)$.
    For every $\phi\in\F\cap C_c(\mathbf K\setminus(\mathbf K_L\cup\mathbf K_R))$,
    \[
    f_j+\phi\in\mathcal A_0,\qquad
    f_j+\phi\rightharpoonup H+\phi\quad\text{in }\F.
    \]
    Hence $H+\phi\in\mathcal A$, so $\E(H)\le\E(H+\phi)$.
    By density and continuity of $\E$, this inequality holds for every
    $\phi\in\F_0(\mathbf K\setminus(\mathbf K_L\cup\mathbf K_R))$.
    This proves the required harmonicity by Definition~\ref{def:harmonicity}.

    By Lemma~\ref{lem:equilibrium-boundary}, $H$ has a continuous
representative in $\mathcal A_0$, still denoted by $H$.
Since $0\le H\le1$ $m$-a.e.\ and $\supp m=\mathbf K$,
by continuity,
\[
0\le H(x)\le1\qquad\text{for every }x\in\mathbf K.
\]

To prove uniqueness, let $H_1,H_2\in\mathcal A_0$ satisfy
\eqref{eq:equilibrium}.
Since $(H_1+H_2)/2\in\mathcal A_0$, by the minimality of
$H_1$ and the convexity of $\E$,
\[
\E(H_1)
\le\E\left(\frac{H_1+H_2}{2}\right)
\le\frac{\E(H_1)+\E(H_2)}{2}
=\E(H_1).
\]
    Applying Theorem~\ref{thm:energy-properties}\textup{(iv)} to
    $(H_1+H_2)/2$ and $(H_1-H_2)/2$, we obtain
    \[
    \begin{aligned}
    0
    \le \E\!\left(\frac{H_1-H_2}{2}\right)^{1/(p_c-1)}\le \left(\frac{\E(H_1)+\E(H_2)}2\right)^{1/(p_c-1)}
       -\E\!\left(\frac{H_1+H_2}{2}\right)^{1/(p_c-1)}
    =0.
    \end{aligned}
    \]
    Hence $\E(H_1-H_2)=0$. By Definition~\ref{SSE}\textup{(a)},
    $H_1-H_2$ is constant $m$-a.e., and thus everywhere by continuity
    and $\supp m=\mathbf K$. Since $H_1=H_2=0$ on $\mathbf K_L$,
    we obtain $H_1=H_2$.

    To prove the strict bounds, first note that for every
    $\phi\in\F_0(\mathbf K\setminus(\mathbf K_L\cup\mathbf K_R))$,
    the harmonicity of $H$ and Definition~\ref{SSE}\textup{(a)} give
    \[
    \E(1-H)=\E(H)\le\E(H-\phi)=\E(1-H+\phi).
    \]
    Thus $H$ and $1-H$ are both nonnegative and $p_c$-harmonic in
    $\mathbf K\setminus(\mathbf K_L\cup\mathbf K_R)$.

    Fix $u\in\{H,1-H\}$ and set
    \[
    Z=\{x\in\mathbf K\setminus(\mathbf K_L\cup\mathbf K_R):u(x)=0\}.
    \]
    For $z\in Z$, choose $r>0$ such that
    $B(z,2r)\subset\mathbf K\setminus(\mathbf K_L\cup\mathbf K_R)$.
    By \eqref{eq:harnack},
    \[
    0\le\sup_{B(z,r)}u
    \lesssim\inf_{B(z,r)}u
    \le u(z)=0.
    \]
    Hence $B(z,r)\subset Z$. Thus $Z$ is relatively open in
    $\mathbf K\setminus(\mathbf K_L\cup\mathbf K_R)$ and, by continuity
    of $u$, relatively closed there. This space is path connected.
    Indeed, the segment joining any two of its points lies in
    $(0,1)\times[0,1]$. Replacing the portions inside the holes by
    the shorter boundary arcs, as in the proof of
    Lemma~\ref{lem:local-poincare}, gives a path in
    $\mathbf K\setminus(\mathbf K_L\cup\mathbf K_R)$. Hence
    \[
    Z=\varnothing
    \quad\text{or}\quad
    Z=\mathbf K\setminus(\mathbf K_L\cup\mathbf K_R).
    \]
    In the second case, continuity gives $u=0$ on
    $\overline{\mathbf K\setminus(\mathbf K_L\cup\mathbf K_R)}=\mathbf K$.
    This contradicts $H(1,0)=1$ if $u=H$, and $1-H(0,0)=1$ if $u=1-H$.
    Hence $Z=\varnothing$ in both cases. Therefore
    \[
    0<H(x)<1
    \qquad\text{for every }x\in\mathbf K\setminus(\mathbf K_L\cup\mathbf K_R).
    \]

    Finally, $H\in\F$ gives $\E(H)<\infty$. If $\E(H)=0$, then
    Definition~\ref{SSE}\textup{(a)}, continuity, and $\supp m=\mathbf K$
    give that $H$ is constant on $\mathbf K$. Since $H(0,0)=0$ and
    $H(1,0)=1$, we conclude that $0<\E(H)<\infty$.
\end{proof}

\subsection{Proof of Lemma~\ref{lem:equilibrium-side-measures} and Theorem~\ref{thm:equilibrium}\textup{(ii)}}
\label{sec:equilibrium-boundary-properties}

Let $H$ be the equilibrium function in Theorem~\ref{thm:equilibrium}.

\begin{proof}[Proof of Lemma~\ref{lem:equilibrium-side-measures}]
    \noindent\textup{(i)}
    To obtain $\sigma$ by the Riesz representation theorem, it suffices
    to extend the map
    \[
    \varphi|_{\mathbf K_L\cup\mathbf K_R}
    \longmapsto \E(H;(2H-1)\varphi)
    \]
    to a positive continuous linear functional on
    $C(\mathbf K_L\cup\mathbf K_R)$.

    By Theorem~\ref{thm:energy-properties}\textup{(v)},
    $(2H-1)\varphi\in\F\cap C(\mathbf K)$ for every
    $\varphi\in\F\cap C(\mathbf K)$. If $\varphi_1=\varphi_2$ on
    $\mathbf K_L\cup\mathbf K_R$, then
    $(2H-1)(\varphi_1-\varphi_2)=0$ there. Hence
    \eqref{eq:equilibrium-variation} gives
    \[
    \E(H;(2H-1)(\varphi_1-\varphi_2))=0.
    \]
    Thus the map is well defined and is linear by
    Lemma~\ref{lem:energy-calculus}\textup{(i)}.

    To prove positivity, suppose that $\varphi\ge0$ on
    $\mathbf K_L\cup\mathbf K_R$. For $t>0$, set
    $f_t=H+t(2H-1)\varphi$. Then
    \[
    f_t|_{\mathbf K_L}=-t\varphi|_{\mathbf K_L}\le0,\qquad
    f_t|_{\mathbf K_R}=1+t\varphi|_{\mathbf K_R}\ge1.
    \]
    Thus $(f_t\vee0)\wedge1\in\mathcal A_0$. By
    \eqref{eq:equilibrium} and
    Theorem~\ref{thm:energy-properties}\textup{(i)},
    \[
    \E(H)\le\E((f_t\vee0)\wedge1)\le\E(f_t).
    \]
    By Definition~\ref{def:energy-variation},
\[
\E(H;(2H-1)\varphi)
=\frac1{p_c}\lim_{t\downarrow0}
    \frac{\E(f_t)-\E(H)}{t}\ge0.
\]

Now let $\varphi\in\F\cap C(\mathbf K)$. Since
\[
\|\varphi\|_{C(\mathbf K_L\cup\mathbf K_R)}
\pm\varphi\ge0
\qquad\text{on }\mathbf K_L\cup\mathbf K_R,
\]
by linearity and the above inequality,
\[
|\E(H;(2H-1)\varphi)|
\le \E(H;2H-1)\|\varphi\|_{C(\mathbf K_L\cup\mathbf K_R)}.
\]
By the Tietze extension theorem and
Definition~\ref{SSE}\textup{(c)},
\[
\{\varphi|_{\mathbf K_L\cup\mathbf K_R}:
    \varphi\in\F\cap C(\mathbf K)\}
\]
is dense in $C(\mathbf K_L\cup\mathbf K_R)$.
Thus the linear functional defined above extends continuously
to $C(\mathbf K_L\cup\mathbf K_R)$.
For $g\ge0$ in $C(\mathbf K_L\cup\mathbf K_R)$, choose
$\varphi_j\in\F\cap C(\mathbf K)$ such that
\[
\|(\varphi_j)_+-g\|_{C(\mathbf K_L\cup\mathbf K_R)}
\le\|\varphi_j-g\|_{C(\mathbf K_L\cup\mathbf K_R)}
\longrightarrow0.
\]
Since $(\varphi_j)_+\in\F\cap C(\mathbf K)$, the extension
is positive.

By the Riesz representation theorem, there exists a finite
nonnegative Borel measure $\sigma$ on $\mathbf K_L\cup\mathbf K_R$
such that
\[
\E(H;(2H-1)\varphi)
=\int_{\mathbf K_L\cup\mathbf K_R}\varphi\,d\sigma
\qquad\text{for every }\varphi\in\F\cap C(\mathbf K).
\]
Since
\[
\bigl((2H-1)^2-1\bigr)\varphi=0
\qquad\text{on }\mathbf K_L\cup\mathbf K_R,
\]
by \eqref{eq:equilibrium-variation},
\[
\E(H;\varphi)=\E(H;(2H-1)^2\varphi).
\]
Replacing $\varphi$ by $(2H-1)\varphi$ in the integral
representation, we obtain
\[
\begin{aligned}
\E(H;\varphi)
=\int_{\mathbf K_L\cup\mathbf K_R}(2H-1)\varphi\,d\sigma=\int_{\mathbf K_R}\varphi\,d\sigma_R
  -\int_{\mathbf K_L}\varphi\,d\sigma_L.
\end{aligned}
\]
Taking $\varphi=H$ and $\varphi=H-1$, respectively, gives
\[
\sigma_R(\mathbf K_R)=\E(H;H)=\E(H),\qquad
\sigma_L(\mathbf K_L)=\E(H;H-1)=\E(H).
\]

\medskip
\noindent\textup{(ii)}
Let $z\in\mathbf K_L\cup\mathbf K_R$ and $0<r<1/2$.
By Lemma~\ref{lem:cutoff}\textup{(i)}, there exists an
$(\overline{B(z,r)},B(z,2r))$-cutoff function
$\eta_r\in\F\cap C(\mathbf K)$ with $\E(\eta_r)\lesssim1$.

Since $2r<\dist(\mathbf K_L,\mathbf K_R)$, the ball
$B(z,2r)$ meets only one of $\mathbf K_L$ and $\mathbf K_R$.
By \textup{(i)},
\[
\sigma(\{z\})
\le\int_{\mathbf K_L\cup\mathbf K_R}\eta_r\,d\sigma
=|\E(H;\eta_r)|.
\]
On the other hand, $\eta_r=0$ on $\mathbf K\setminus B(z,2r)$.
By Lemma~\ref{lem:energy-calculus}\textup{(iii)--(iv)},
\[
\begin{aligned}
|\E(H;\eta_r)|
&=|\Gamma(H;\eta_r)(B(z,2r))|\\
&\le\Gamma[H](B(z,2r))^{(p_c-1)/p_c}
    \E(\eta_r)^{1/p_c}\\
&\lesssim\Gamma[H](B(z,2r))^{(p_c-1)/p_c}.
\end{aligned}
\]
By \eqref{eq:restriction},
\[
\Gamma[H](\{z\})
\le\Gamma[H](\mathbf K\cap\partial\mathbf Q)=0.
\]
Letting $r\downarrow0$, we obtain $\sigma(\{z\})=0$.
\end{proof}

\begin{proof}[Proof of Theorem~\ref{thm:equilibrium}\textup{(ii)}]
    To prove the monotonicity of $H$ along the two arcs
    of $\partial\mathbf O_w$, it suffices to show that
    both $\{H<s\}$ and $\{H>s\}$ are path connected
    for every $0<s<1$. Indeed, suppose that
    $x_-,y,z,x_+$ occur in this order along one of the two arcs
    and that $H(y)>H(z)$. Choose $s$ such that
    \[
    H(x_-)\le H(z)<s<H(y)\le H(x_+).
    \]
    Join $x_-$ to $z$ by a path in $\{H<s\}$ and $y$ to $x_+$
    by a path in $\{H>s\}$. Both paths lie in the closed disk
    $(\R^2\cup\{\infty\})\setminus\mathbf O_w$. Their endpoints
    alternate on $\partial\mathbf O_w$, so the paths intersect
    by the Jordan curve theorem. This contradicts
    $\{H<s\}\cap\{H>s\}=\varnothing$.

    Fix $0<t<1$. Since $H=1$ on $\mathbf K_R$, the whole side
$\mathbf K_R$ lies in one component of $\{H>t\}$. It suffices
to show that every component of $\{H>t\}$ meets $\mathbf K_R$.

Suppose that a component $A$ does not meet $\mathbf K_R$.
Since $H=0$ on $\mathbf K_L$ and $H>t$ on $A$, we have
\[
A\subseteq\mathbf K\setminus(\mathbf K_L\cup\mathbf K_R).
\]
By local path connectedness of $\mathbf K$, $A$ is open in
$\mathbf K$, see Section~\ref{sec:carpet-geometry}.
As a component of $\{H>t\}$, it is closed relative to $\{H>t\}$.
Thus
\[
\overline A\cap\{H>t\}=A.
\]

Choose $x\in\overline A$ with $H(x)=\max_{\overline A}H$.
Since $H>t$ on $A$, we have $H(x)>t$. The preceding identity
therefore gives $x\in A$. Thus $H$ attains its maximum in $A$.

By Theorem~\ref{thm:equilibrium}\textup{(i)}, $H$ is $p_c$-harmonic in $A$.
The function $H(x)-H$ is nonnegative and $p_c$-harmonic in $A$
and vanishes at $x$. By \eqref{eq:harnack} and connectedness of
$A$, it vanishes throughout $A$, as in the proof of
Theorem~\ref{thm:equilibrium}\textup{(i)}. By continuity,
\[
H=H(x)>t\quad\text{on }\overline A.
\]
Hence $\overline A\subseteq\{H>t\}$, and consequently
$\overline A=\overline A\cap\{H>t\}=A$.
Thus $A$ is both open and closed in $\mathbf K$.
Since $\mathbf K$ is connected and $A$ is nonempty, $A=\mathbf K$,
contrary to $A\cap\mathbf K_R=\varnothing$.

It follows that $\{H>t\}$ has only one component and is therefore
path connected by local path connectedness of $\mathbf K$.
Applying the same argument to $1-H$, whose value on $\mathbf K_L$
is $1$, gives path connectedness of $\{1-H>1-t\}=\{H<t\}$.
\end{proof}

\subsection{Proof of Theorem~\ref{thm:equilibrium}\textup{(iii)}}

Let $H$ be the equilibrium function in Theorem~\ref{thm:equilibrium}.
Let $\psi_H$ be its conjugate on $\mathbf Q^\circ\cap\mathbf K$ and
let $\widetilde\psi_H$ be its extension to $\mathbf Q^\circ$ from
Definition~\ref{def:planar-conjugate}.

Once the extension is constructed, we also write $\psi_H$ for its restriction to $\mathbf K$.

\begin{lemma}\label{lem:local-conjugate}
    Let $P$ be a closed square formed by level-$m$ cell squares, and let
    $\E_P$ be given by \eqref{eq:cell-union-energy}. Suppose that
    $u\in\F(P\cap\mathbf K)\cap C(P\cap\mathbf K)$ satisfies
    \[
    \E_P(u)\le\E_P(u+g|_{P\cap\mathbf K})
    \qquad\text{for every }g\in\F_0(P^\circ\cap\mathbf K).
    \]
    For each $z_0\in P^\circ\cap\mathbf K$, there exists a unique
    $\psi_u\in C(P^\circ\cap\mathbf K)$ such that $\psi_u(z_0)=0$ and
    \[
    \psi_u(y)-\psi_u(x)
    =\mathcal I_{\mathbf K_w}(u;\overrightarrow{xy})
    \]
    for every oriented side $\overrightarrow{xy}$ of every cell square
    $\mathbf Q_w\Subset P^\circ$.
\end{lemma}

\begin{proof}
    Set
    \[
    \mathbf V_P=\bigcup_{\mathbf Q_w\Subset P^\circ}V(\mathbf Q_w)
    \]
    and fix $v_0\in\mathbf V_P$. Since $P$ is a union of level-$m$
    cell squares, $\mathbf O_w\cap P^\circ\ne\varnothing$ implies
    $\overline{\mathbf O_w}\subset P^\circ$. For $x,y\in P^\circ\cap\mathbf K$,
    replacing each chord of a hole in $[x,y]$ by the shorter boundary arc
    gives a path in $P^\circ\cap\mathbf K$, as in the proof of
    Lemma~\ref{lem:local-poincare}. Thus $P^\circ\cap\mathbf K$ is
    path connected. By the grid construction in
    Lemma~\ref{lem:preliminary-path-existence}, any two vertices in
    $\mathbf V_P$ can be joined by a grid path whose incident cell
    squares are compactly contained in $P^\circ$.

    As in Section~\ref{sec:conjugate-proof},
    it suffices to show that
    the flux sum $\ell_u(v_0,v)$ is independent of the path and that
    \[
    \lim_{r\downarrow0}
    \osc_{\mathbf V_P\cap B(z,r)}\ell_u(v_0,\cdot)=0
    \qquad\text{for every }z\in P^\circ\cap\mathbf K.
    \]

    First, we identify the cell fluxes of $u$ locally. Let
    $G\Subset P^\circ\cap\mathbf K$ be relatively open. By
    Lemmas~\ref{lem:cutoff}\textup{(i)} and~\ref{lem:energy-max},
    choose an $(\overline G,P^\circ\cap\mathbf K)$-cutoff $\eta$. Set
    \[
    u_G(x)=
    \begin{cases}
        \eta(x)u(x),&x\in P\cap\mathbf K,\\
        0,&x\in\mathbf K\setminus P.
    \end{cases}
    \]
    By Theorem~\ref{thm:energy-properties}\textup{(v)} and
    Definition~\ref{SSE}\textup{(e)}, $u_G\in\F\cap C(\mathbf K)$
    and $u_G|_G=u|_G$. For every $g\in\F\cap C_c(G)$, the assumed
    minimality gives
    \[
    \E_P(u)\le\E_P(u+t\,g|_{P\cap\mathbf K})
    \qquad\text{for every }t\in\R.
    \]
    Hence, by locality and \eqref{eq:cell-union-energy},
    \[
    \E(u_G;g)
    =\frac1{p_c}\left.\frac{d}{dt}
      \E_P(u+t\,g|_{P\cap\mathbf K})\right|_{t=0}
    =0.
    \]
    By density and Lemma~\ref{lem:energy-calculus}\textup{(iii)},
    $u_G$ is $p_c$-harmonic in $G$. For $\mathbf Q_w\Subset P^\circ$,
    choose $G$ as above with $\mathbf K_w\Subset G$. For each
    oriented side $\vec e$ of $\mathbf Q_w$, set
    \[
    \mathcal I_{\mathbf K_w}(u;\vec e)
    :=\mathcal I_{\mathbf K_w}(u_G;\vec e).
    \]
    The limit on the right exists by
    Proposition~\ref{lem:edge-flux-well-defined}. Since $u_G=u$
    on $\mathbf K_w$, every term in the limit in
    Definition~\ref{def:oriented-flux} is independent of $G$ and
    $\eta$. In particular, if $e$ lies on the boundary of a hole,
    Lemma~\ref{lem:edge-flux-compatibility}\textup{(ii)} applied
    to $u_G$ gives $\mathcal I_{\mathbf K_w}(u;\vec e)=0$.

    Next, let $\gamma$ and $\xi$ be two grid paths from $v$ to $v'$,
    with incident squares $\mathbf Q_{w_i}$ and $\mathbf Q_{w'_i}$,
    respectively. Choose a closed square $P'\Subset P^\circ$ whose
    interior contains all these squares, and take
    $G=(P')^\circ\cap\mathbf K$. Since $(P')^\circ$ is simply connected and $u_G$ is
$p_c$-harmonic in $G$, the proof of
Lemma~\ref{cor:flux-path-independence} gives
\[
\sum_{\vec e_i\in\gamma}
    \mathcal I_{\mathbf K_{w_i}}(u_G;\vec e_i)
=
\sum_{\vec e'_i\in\xi}
    \mathcal I_{\mathbf K_{w'_i}}(u_G;\vec e'_i).
\]
By the preceding identity, the same equality holds with $u_G$
replaced by $u$. Hence $\ell_u(v,v')$ is independent of the
choice of the path and the incident cells.

For every oriented side $\overrightarrow{xy}$ of
$\mathbf Q_w\Subset P^\circ$, taking a path from $v_0$ to $x$
and then following $\overrightarrow{xy}$, we obtain
\[
\ell_u(v_0,y)-\ell_u(v_0,x)
=\mathcal I_{\mathbf K_w}(u;\overrightarrow{xy}).
\]
In particular, by
Lemma~\ref{lem:edge-flux-compatibility}\textup{(ii)},
\[
\ell_u(v_0,y)=\ell_u(v_0,x)
\qquad\text{if }[x,y]\subseteq\partial\mathbf O_{w'}
\quad\text{for some }w'\in\mathcal W_*.
\]
As in \eqref{eq:hole-vertex-values}, $\ell_u(v_0,\cdot)$
takes the same value at all subdivision vertices on the
boundary of each hole contained in $P^\circ$.

Fix $z\in P^\circ\cap\mathbf K$ and choose a relatively open
set $G$ such that
$
z\in G\Subset P^\circ\cap\mathbf K.
$
For sufficiently small $r>0$, all the cells in the proof of
Lemma~\ref{lem:conjugate-vertex-bound} lie in $G$.
Since $u=u_G$ on $G$, the same proof gives
\[
\osc_{\mathbf V_P\cap B(z,r)}\ell_u(v_0,\cdot)
\lesssim
\Gamma[u_G]\bigl(B(z,\Lambda r)\bigr)^{(p_c-1)/p_c}.
\]
By \eqref{eq:crit-local-decay},
\[
\lim_{r\downarrow0}
\osc_{\mathbf V_P\cap B(z,r)}\ell_u(v_0,\cdot)=0.
\]
Since $\mathbf V_P$ is dense in $P^\circ\cap\mathbf K$,
$\ell_u(v_0,\cdot)$ extends continuously to
$P^\circ\cap\mathbf K$. We still denote this extension by
$\ell_u(v_0,\cdot)$ and set
\[
\psi_u(z)=\ell_u(v_0,z)-\ell_u(v_0,z_0),
\qquad z\in P^\circ\cap\mathbf K.
\]
    Then $\psi_u(z_0)=0$, and on every oriented cell side in the
    statement,
    \[
    \psi_u(y)-\psi_u(x)
    =\ell_u(v_0,y)-\ell_u(v_0,x)
    =\mathcal I_{\mathbf K_w}(u;\overrightarrow{xy}).
    \]

    Finally, if $\psi$ also satisfies the conclusion, summing its
    increments along a path from $v_0$ to $v$ gives
    \[
    \psi(v)-\psi(v_0)=\ell_u(v_0,v)=\psi_u(v)-\psi_u(v_0)
    \qquad\text{for every }v\in\mathbf V_P.
    \]
    By density and continuity, $\psi-\psi_u$ is constant on
    $P^\circ\cap\mathbf K$. Since $\psi(z_0)=\psi_u(z_0)=0$,
    we have $\psi=\psi_u$.
\end{proof}

Fix $v\in V(\mathbf Q)$ and set $P_v=v+[-1,1]^2$. With the
reflections from \eqref{eq:coordinate-reflections}, put
\[
\widehat{\mathbf K}_v
=\mathbf K\cup\mathcal R_{2,v}(\mathbf K)
 \cup\mathcal R_{1,v}(\mathbf K)
 \cup(\mathcal R_{1,v}\circ\mathcal R_{2,v})(\mathbf K).
\]
For every $x\in\mathbf K$, prescribe
\[
\begin{aligned}
\widehat H_v(x)
  =\widehat H_v(\mathcal R_{2,v}x)=H(x),\
\widehat H_v(\mathcal R_{1,v}x)
  =\widehat H_v(\mathcal R_{1,v}\mathcal R_{2,v}x)=2H(v)-H(x).
\end{aligned}
\]

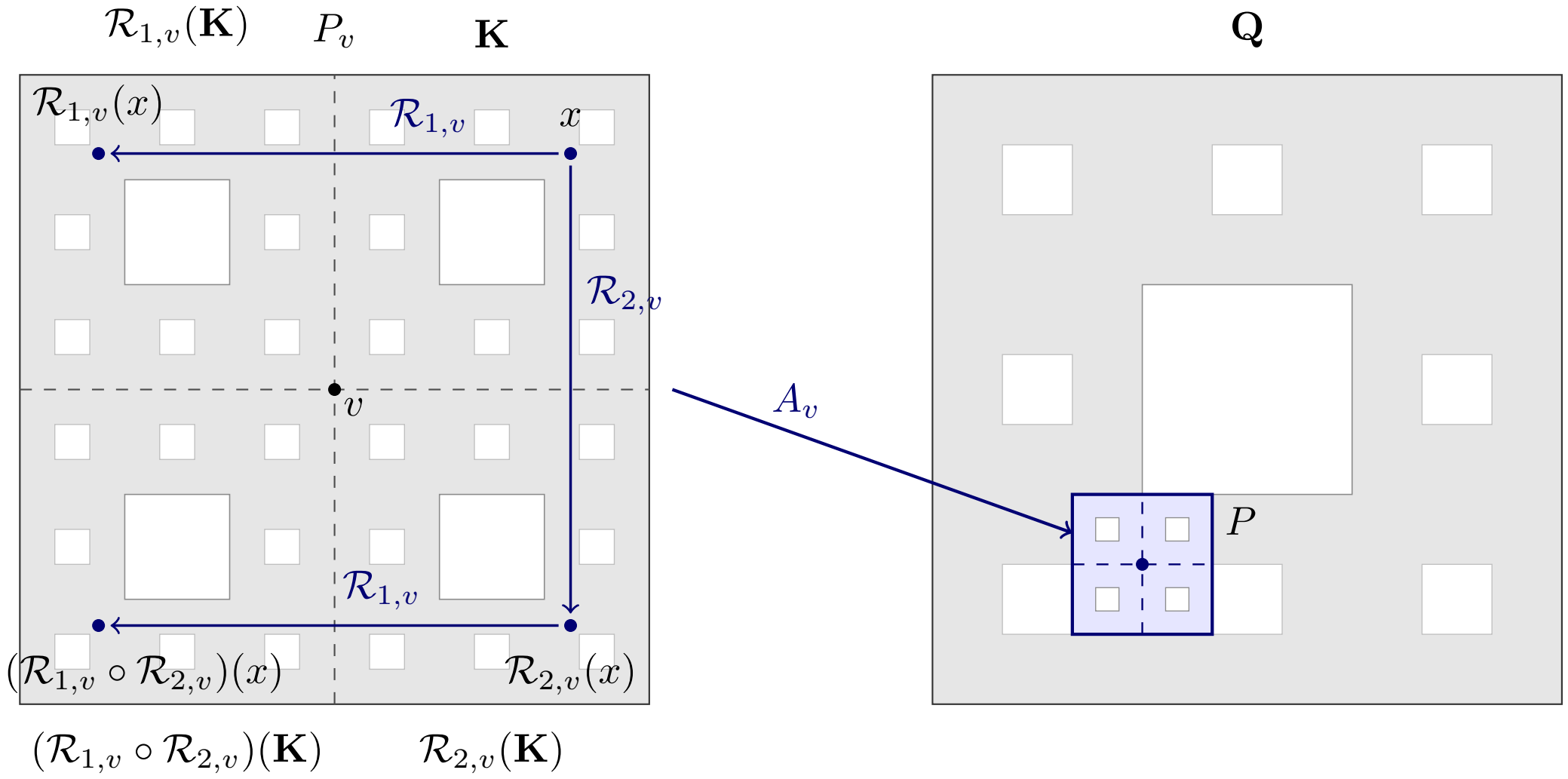
\begin{figure}[htbp]
	\centering
	\begin{tikzpicture}[
		x=0.92cm,y=0.92cm,
		every node/.style={font=\small},
		reflection/.style={->,blue!45!black,line width=0.65pt,
			shorten <=3pt,shorten >=3pt},
		image outline/.style={blue!45!black,line width=0.8pt},
		cell division/.style={blue!45!black,dashed,line width=0.45pt}
		]
		\foreach \sx in {-1,1} {
			\foreach \sy in {-1,1} {
				\begin{scope}[xscale=\sx,yscale=\sy]
					\fill[black!10] (0,0) rectangle (3,3);
					\filldraw[fill=white,draw=black!45,line width=0.3pt]
					(1,1) rectangle (2,2);
					\foreach \ix/\iy in {0/0,1/0,2/0,0/1,2/1,0/2,1/2,2/2} {
						\filldraw[fill=white,draw=black!25,line width=0.25pt]
						({\ix+1/3},{\iy+1/3})
						rectangle ({\ix+2/3},{\iy+2/3});
					}
				\end{scope}
			}
		}
		\draw[black!80] (-3,-3) rectangle (3,3);
		\draw[black!70,dashed] (0,-3)--(0,3) (-3,0)--(3,0);
		\node[above=3pt] at (0,3) {$P_v$};
		\node[above=3pt] at (1.5,3) {$\mathbf K$};
		\node[above=3pt] at (-1.5,3) {$\mathcal R_{1,v}(\mathbf K)$};
		\node[below=3pt] at (1.5,-3) {$\mathcal R_{2,v}(\mathbf K)$};
		\node[below=3pt] at (-1.5,-3)
		{$(\mathcal R_{1,v}\circ\mathcal R_{2,v})(\mathbf K)$};
		
		\coordinate (original) at (2.25,2.25);
		\coordinate (acrossVertical) at (-2.25,2.25);
		\coordinate (acrossHorizontal) at (2.25,-2.25);
		\coordinate (acrossBoth) at (-2.25,-2.25);
		\draw[reflection] (original) -- node[above,pos=0.30] {$\mathcal R_{1,v}$}
		(acrossVertical);
		\draw[reflection] (original) -- node[right,pos=0.30] {$\mathcal R_{2,v}$}
		(acrossHorizontal);
		\draw[reflection] (acrossHorizontal) --
		node[above,pos=0.40] {$\mathcal R_{1,v}$} (acrossBoth);
		\foreach \point in {original,acrossVertical,acrossHorizontal,acrossBoth} {
			\fill[blue!45!black] (\point) circle (1.6pt);
		}
		\node[above=3pt] at (original) {$x$};
		\node[above=3pt] at (acrossVertical) {$\mathcal R_{1,v}(x)$};
		\node[below=3pt] at (acrossHorizontal) {$\mathcal R_{2,v}(x)$};
		\node[below=3pt,xshift=4mm] at (acrossBoth)
		{$(\mathcal R_{1,v}\circ\mathcal R_{2,v})(x)$};
		\fill (0,0) circle (1.6pt);
		\node[below right,inner sep=2pt] at (0,0) {$v$};
		
		\begin{scope}[shift={(5.7,-3)},scale=2/3]
			\fill[black!10] (0,0) rectangle (9,9);
			\filldraw[fill=white,draw=black!45,line width=0.3pt]
			(3,3) rectangle (6,6);
			\foreach \column/\row in {0/0,3/0,6/0,0/3,6/3,0/6,3/6,6/6} {
				\filldraw[fill=white,draw=black!25,line width=0.25pt]
				({\column+1},{\row+1}) rectangle ({\column+2},{\row+2});
			}
			\draw[black!80] (0,0) rectangle (9,9);
			\node[above=3pt] at (4.5,9) {$\mathbf Q$};
			
			\fill[blue!10] (2,1) rectangle (4,3);
			\foreach \column in {2,3} {
				\foreach \row in {1,2} {
					\filldraw[fill=white,draw=black!45,line width=0.25pt]
					({\column+1/3},{\row+1/3})
					rectangle ({\column+2/3},{\row+2/3});
				}
			}
			\draw[cell division] (3,1)--(3,3) (2,2)--(4,2);
			\draw[image outline] (2,1) rectangle (4,3);
			\coordinate (imageCenter) at (3,2);
			\coordinate (imageSide) at (2,2.45);
			\node[anchor=north west,inner sep=3pt] at (4,3) {$P$};
		\end{scope}
		\fill[blue!45!black] (imageCenter) circle (1.6pt);
		\draw[image outline,->] (3.22,0) --
		node[above,pos=0.31] {$A_v$} (imageSide);
	\end{tikzpicture}
	\caption{Here $v=(0,0)$. The map $A_v$ sends $P_v$ to the blue
		square $P$ in $\mathbf Q$. The dot in $P$ is $A_v(v)=(1/3,2/9)$.}
	\label{fig:equilibrium-reflections}
\end{figure}

Set $P=[2/9,4/9]\times[1/9,3/9]$ and
$A_v(x)=3^{-2}(x-v)+(1/3,2/9)$. Then $A_v(P_v)=P$.
The four copies of $\mathbf Q$ in $P_v$ map onto the four level-$2$
cell squares in $P$, see Figure~\ref{fig:equilibrium-reflections}.
On each copy, the map from $\mathbf Q$ to its image has the form
$F_w\circ T$, where $T$ is a symmetry of $\mathbf Q$.
Since $T(\mathbf K)=\mathbf K$, we have
\[
A_v(\widehat{\mathbf K}_v)=P\cap\mathbf K.
\]
Define $H_v=\widehat H_v\circ A_v^{-1}$ on $P\cap\mathbf K$.

\begin{lemma}\label{lem:equilibrium-reflection}
    The function $\widehat H_v$ is well defined on
    $\widehat{\mathbf K}_v$ and $H_v$ satisfies the hypotheses
    of Lemma~\ref{lem:local-conjugate}.
    Let $w_0\in\mathcal W_2$ be such that
    $\mathbf Q_{w_0}=A_v(\mathbf Q)$.
    Then $A_v=F_{w_0}$ and
    \begin{equation}\label{eq:reflected-cell-variation}
        \E_{\mathbf K_{w_0w}}(H_v;g\circ A_v^{-1})
        =\E_{\mathbf K_w}(H;g)
    \end{equation}
    for every $w\in\mathcal W_*$ and
    $g\in\F(\mathbf K_w)\cap C(\mathbf K_w)$.
\end{lemma}

\begin{proof}
    Write $v=(v_1,v_2)$. For $x=(x_1,x_2)\in\mathbf K$
    with $x_1=v_1$, by Theorem~\ref{thm:equilibrium}\textup{(i)},
    \[
    H(x)=H(v)=2H(v)-H(x).
    \]
    If $x_2=v_2$, then $\mathcal R_{2,v}x=x$ and
    $\mathcal R_{1,v}\mathcal R_{2,v}x=\mathcal R_{1,v}x$.
    Hence the four functions defining $\widehat H_v$ agree
    on their common sides. By Definition~\ref{SSE}\textup{(d)--(e)},
    \[
    H_v\in\F(P\cap\mathbf K)\cap C(P\cap\mathbf K).
    \]

    To apply Lemma~\ref{lem:local-conjugate}, it remains to show that
    \[
    \E_P(H_v)\le\E_P\bigl(H_v+f|_{P\cap\mathbf K}\bigr)
    \qquad\text{for every }f\in\F_0(P^\circ\cap\mathbf K).
    \]
    By density and continuity of $\E_P$, we may assume that
    $f\in\F\cap C_c(P^\circ\cap\mathbf K)$.

    Set
    \[
    \begin{aligned}
    \varphi={}f\circ A_v-f\circ A_v\circ\mathcal R_{1,v}+f\circ A_v\circ\mathcal R_{2,v}
        -f\circ A_v\circ\mathcal R_{1,v}\circ\mathcal R_{2,v}.
    \end{aligned}
    \]
    By Definition~\ref{SSE}\textup{(d)--(e)},
    $\varphi\in\F\cap C(\mathbf K)$.
    For $x_1=v_1$, we have
    \[
    \mathcal R_{1,v}x=x,\qquad
    \mathcal R_{1,v}\mathcal R_{2,v}x=\mathcal R_{2,v}x,
    \]
    so that $\varphi(x)=0$.
    For $x_1=1-v_1$, the four points
    \[
    A_v(x),\quad A_v(\mathcal R_{1,v}x),\quad
    A_v(\mathcal R_{2,v}x),\quad
    A_v(\mathcal R_{1,v}\mathcal R_{2,v}x)
    \]
    belong to $\partial P\cap\mathbf K$.
    Since $f|_{\partial P\cap\mathbf K}=0$, we also have
    $\varphi(x)=0$. Hence
    $
    \varphi|_{\mathbf K_L\cup\mathbf K_R}=0.
    $
    By \eqref{eq:equilibrium-variation}, $\E(H;\varphi)=0$.

    Recall that, for every $g\in\F$,
    \[
    \E(2H(v)-H;g)=-\E(H;g).
    \]
    By \eqref{eq:cell-union-energy}, as in the proof of
    \eqref{eq:folded-variation-0}, we obtain
    \[
    \begin{aligned}
    &\frac1{p_c}\left.\frac{d}{d\tau}
        \E_P\bigl(H_v+\tau f|_{P\cap\mathbf K}\bigr)
        \right|_{\tau=0}\\
    &\quad=\E(H;f\circ A_v)
        -\E(H;f\circ A_v\circ\mathcal R_{1,v})\\
    &\qquad+\E(H;f\circ A_v\circ\mathcal R_{2,v})
        -\E(H;f\circ A_v\circ\mathcal R_{1,v}
                    \circ\mathcal R_{2,v})\\
    &\quad=\E(H;\varphi)=0.
    \end{aligned}
    \]
    The desired inequality follows from the convexity of $\E_P$.

    Finally, since $A_v$ and $F_{w_0}$ have the same linear
    part $3^{-2}\mathrm{id}$ and
    $A_v(\mathbf Q)=F_{w_0}(\mathbf Q)$, we have
    \[
    A_v=F_{w_0},\qquad F_{w_0w}=A_v\circ F_w.
    \]
    By the definition of $H_v$,
    \[
    H_v\circ F_{w_0w}=H\circ F_w,\qquad
    g\circ A_v^{-1}\circ F_{w_0w}=g\circ F_w.
    \]
    Thus Definition~\ref{def:energy-variation} gives
    \[
    \begin{aligned}
    \E_{\mathbf K_{w_0w}}(H_v;g\circ A_v^{-1})
    =\E(H\circ F_w;g\circ F_w)=\E_{\mathbf K_w}(H;g),
    \end{aligned}
    \]
    proving \eqref{eq:reflected-cell-variation}.
\end{proof}

\begin{proof}[Proof of Theorem~\ref{thm:equilibrium}\textup{(iii)}]
    Since $\mathbf Q^\circ\subset P_v^\circ$ for every $v\in V(\mathbf Q)$
    and
    \[
    \mathbf Q=\bigcup_{v\in V(\mathbf Q)}(\mathbf Q\cap P_v^\circ),
    \]
    it suffices to extend $\widetilde\psi_H$ continuously to each
    $\mathbf Q\cap P_v^\circ$ and to show that these extensions agree
    on overlaps.

    Fix $v\in V(\mathbf Q)$. By Lemma~\ref{lem:equilibrium-reflection},
    we may apply Lemma~\ref{lem:local-conjugate} with $u=H_v$ and
    $z_0=A_v(v_*)$. This gives $\psi_{H_v}\in C(P^\circ\cap\mathbf K)$
    with $\psi_{H_v}(A_v(v_*))=0$ and
    \[
    \psi_{H_v}(y)-\psi_{H_v}(x)
    =\mathcal I_{\mathbf K_w}(H_v;\overrightarrow{xy})
    \]
    for every oriented side $\overrightarrow{xy}$ of
    $\mathbf Q_w\Subset P^\circ$.

    Fix $w'\in\mathcal W_*$ with $\overline{\mathbf O_{w'}}\subset P^\circ$.
    For each such side $[x,y]\subset\partial\mathbf O_{w'}$,
    Lemma~\ref{lem:edge-flux-compatibility}\textup{(ii)} gives
    \[
    \psi_{H_v}(y)-\psi_{H_v}(x)
    =\mathcal I_{\mathbf K_w}(H_v;\overrightarrow{xy})=0.
    \]
    Summing along $\partial\mathbf O_{w'}$ and using continuity gives
    $\osc_{\partial\mathbf O_{w'}}\psi_{H_v}=0$.
    As in Definition~\ref{def:planar-conjugate}, the constant extension
    \[
    \widetilde\psi_{H_v}(x)=
    \begin{cases}
        \psi_{H_v}(x), & x\in P^\circ\cap\mathbf K,\\
        \psi_{H_v}(y), & x\in\mathbf O_{w'},\quad
                         y\in\partial\mathbf O_{w'}
    \end{cases}
    \]
    belongs to $C(P^\circ)$. Since $A_v(P_v^\circ)=P^\circ$, we have
$\widetilde\psi_{H_v}\circ A_v\in C(P_v^\circ)$.

We claim that
\[
\widetilde\psi_{H_v}\circ A_v=\widetilde\psi_H
\qquad\text{on }\mathbf Q^\circ.
\]
Indeed, let $e=[x,y]$ be a side of
$\mathbf Q_w\Subset\mathbf Q^\circ$.
By Lemma~\ref{lem:equilibrium-reflection},
\[
A_v=F_{w_0},\qquad
A_v(\mathbf Q_w)=\mathbf Q_{w_0w}\Subset P^\circ.
\]
By the construction in Lemma~\ref{lem:edge-cutoff}, we may take
\[
\eta^{w_0w}_{A_v(e),k}
=\eta^w_{e,k}\circ A_v^{-1}.
\]
Since $A_v$ preserves orientation, by
\eqref{eq:reflected-cell-variation} and
Definition~\ref{def:oriented-flux},
\[
\begin{aligned}
\psi_{H_v}(A_v(y))-\psi_{H_v}(A_v(x))
=\mathcal I_{\mathbf K_{w_0w}}
    \bigl(H_v;\overrightarrow{A_v(x)A_v(y)}\bigr)=\mathcal I_{\mathbf K_w}(H;\overrightarrow{xy}).
\end{aligned}
\]
Moreover, $\psi_{H_v}(A_v(v_*))=0$.
By uniqueness in Theorem~\ref{lem:conjugate-continuity}\textup{(i)},
\[
\psi_{H_v}\circ A_v=\psi_H
\qquad\text{on }\mathbf Q^\circ\cap\mathbf K.
\]
For every $w'\in\mathcal W_*$, we have
$A_v(\mathbf O_{w'})=\mathbf O_{w_0w'}$.
Since both functions are extended by their constant values
on the corresponding hole boundaries, the claim follows.

For $v,v'\in V(\mathbf Q)$, we have
\[
\widetilde\psi_{H_v}\circ A_v
=\widetilde\psi_H
=\widetilde\psi_{H_{v'}}\circ A_{v'}
\qquad\text{on }\mathbf Q^\circ.
\]
By continuity,
\[
\widetilde\psi_{H_v}\circ A_v
=\widetilde\psi_{H_{v'}}\circ A_{v'}
\qquad\text{on }\mathbf Q\cap P_v^\circ\cap P_{v'}^\circ.
\]
Thus $\widetilde\psi_H$ extends continuously to $\mathbf Q$,
and for every $v\in V(\mathbf Q)$,
\begin{equation}\label{eq:reflected-conjugate-agreement}
    \widetilde\psi_{H_v}\circ A_v=\widetilde\psi_H
    \qquad\text{on }\mathbf Q\cap P_v^\circ.
\end{equation}
\end{proof}

\subsection{Proof of Theorem~\ref{thm:equilibrium}\textup{(iv)}}

To compute the degree of $\widetilde T_{H,H}$, we first determine the
values of $\psi_H$ on $\partial\mathbf Q$.

\begin{lemma}\label{lem:equilibrium-conjugate-boundary-values}
    Let $\sigma_L$ and $\sigma_R$ be as in
    Lemma~\ref{lem:equilibrium-side-measures}. For every $s\in[0,1]$,
    \[
    \psi_H(s,0)=\psi_H(0,0),\qquad \psi_H(s,1)=\psi_H(0,1)
    \]
    and
    \begin{equation}\label{eq:boundary-values}
        \begin{aligned}
        \psi_H(0,s)-\psi_H(0,0)&=\sigma_L(\{0\}\times[0,s]),\quad 
        \psi_H(1,s)-\psi_H(1,0)&=\sigma_R(\{1\}\times[0,s]).
        \end{aligned}
    \end{equation}
\end{lemma}

\begin{proof}
    By Theorem~\ref{thm:equilibrium}\textup{(iii)} and
    Lemma~\ref{lem:equilibrium-side-measures}\textup{(ii)}, both sides
    of each identity are continuous in $s$. Thus it suffices to prove
    the identities for $s\in(0,1]\cap 3^{-n}\mathbb Z$, $n\ge1$.

    Fix $n\ge1$ and $w\in\mathcal W_n$. Let $e=[x,y]\subset\partial\mathbf Q$
    be a side of $\mathbf Q_w$ with
    $\operatorname{sgn}(\overrightarrow{xy},\partial\mathbf Q_w)=1$.
    Since $e\subset\partial\mathbf Q$, we cannot apply \eqref{eq:current}
directly to $e$. To use the flux identity in
Lemma~\ref{lem:local-conjugate} on $A_v(e)$, it suffices to choose
$v\in V(\mathbf Q)$ such that $A_v(\mathbf Q_w)\Subset P^\circ$.
    Since $3^{-n}<1$, $\mathbf Q_w$ meets only one side of $\mathbf Q$
    or two adjacent sides. Choose $v$ to be an endpoint of that side
    or the common vertex of the two sides, respectively. Then
    $\mathbf Q_w\Subset v+(-1,1)^2=P_v^\circ$.
    For $w_0\in\mathcal W_2$ as in Lemma~\ref{lem:equilibrium-reflection},
    we have $F_{w_0}=A_v$. Hence
    \[
    F_{w_0w}=A_v\circ F_w,\qquad
    \mathbf Q_{w_0w}=A_v(\mathbf Q_w)\Subset A_v(P_v^\circ)=P^\circ.
    \]
    Since $F_{w_0w}^{-1}(A_v(e))=F_w^{-1}(e)$, we may use the same
    cutoff on $\mathbf K$ for both sides in the proof of
    Lemma~\ref{lem:edge-cutoff}. Thus
    \[
    \eta^{w_0w}_{A_v(e),k}=\eta^w_{e,k}\circ A_v^{-1}
    \qquad\text{on }\mathbf K_{w_0w}.
    \]
    Since $A_v$ preserves orientation, \eqref{eq:reflected-conjugate-agreement},
    Lemma~\ref{lem:local-conjugate} and Definition~\ref{def:oriented-flux} give
    \[
    \begin{aligned}
    \psi_H(y)-\psi_H(x)
    &=\psi_{H_v}(A_v(y))-\psi_{H_v}(A_v(x))=\mathcal I_{\mathbf K_{w_0w}}
       \bigl(H_v;\overrightarrow{A_v(x)A_v(y)}\bigr)\\
    &=\lim_{k\to\infty}\E_{\mathbf K_{w_0w}}
       (H_v;\eta^w_{e,k}\circ A_v^{-1})=\lim_{k\to\infty}\E_{\mathbf K_w}(H;\eta^w_{e,k}),
    \end{aligned}
    \]
    where the last equality follows from \eqref{eq:reflected-cell-variation}.

    Since $e\subset\partial\mathbf Q$, every other level-$n$ cell can
    meet $e$ only at $x$ or $y$. Thus, for every
    $w'\in\mathcal W_n\setminus\{w\}$,
    \[
    \mathbf K_w\cap\mathbf K_{w'}
        \subseteq\partial\mathbf Q_w\setminus e^\circ,\qquad
    \eta^w_{e,k}|_{\mathbf K_w\cap\mathbf K_{w'}}=0
    \]
    by Lemma~\ref{lem:edge-cutoff}. Hence
    \[
    \varphi_k(z)=
    \begin{cases}
        \eta^w_{e,k}(z), & z\in\mathbf K_w,\\
        0, & z\in\mathbf K\setminus\mathbf K_w
    \end{cases}
    \]
    is continuous on $\mathbf K$. Since $\eta^w_{e,k}\in\F(\mathbf K_w)$
    and $\varphi_k|_{\mathbf K_{w'}}=0$ for every $w'\ne w$ in $\mathcal W_n$,
    iterating Definition~\ref{SSE}\textup{(e)} gives $\varphi_k\in\F$,
    as in the proof of Lemma~\ref{lem:edge-flux-compatibility}\textup{(ii)}.
    By \eqref{eq:mixed-restriction} and
    Lemma~\ref{lem:equilibrium-side-measures}\textup{(i)},
    \[
    \begin{aligned}
    \E_{\mathbf K_w}(H;\eta^w_{e,k})
    =\sum_{w'\in\mathcal W_n}\E_{\mathbf K_{w'}}(H;\varphi_k)
      =\E(H;\varphi_k)=\int_{\mathbf K_R}\varphi_k\,d\sigma_R
      -\int_{\mathbf K_L}\varphi_k\,d\sigma_L.
    \end{aligned}
    \]
    By Lemmas~\ref{lem:edge-cutoff} and~\ref{lem:equilibrium-side-measures}\textup{(ii)},
    \[
    0\le\varphi_k\le1,\qquad
    \varphi_k\longrightarrow\mathbf 1_{e^\circ}\quad\text{on }\partial\mathbf Q,
    \qquad \sigma\bigl(\partial e\cap(\mathbf K_L\cup\mathbf K_R)\bigr)=0.
    \]
    By dominated convergence,
    \[
    \psi_H(y)-\psi_H(x)=
    \begin{cases}
        0, & e\subset[0,1]\times\{0,1\},\\
        -\sigma_L(e), & e\subset\mathbf K_L,\\
        \sigma_R(e), & e\subset\mathbf K_R.
    \end{cases}
    \]
    Fix $s\in(0,1]\cap 3^{-n}\mathbb Z$. Summing along the bottom
    and top sides gives $\psi_H(s,0)=\psi_H(0,0)$ and
    $\psi_H(s,1)=\psi_H(0,1)$.

    By Lemma~\ref{lem:equilibrium-side-measures}\textup{(ii)}, the common
endpoints of adjacent edges on $\mathbf K_L\cup\mathbf K_R$ have
zero $\sigma$-measure. We sum over the level-$n$ edges in the
counterclockwise direction, from $(0,s)$ to $(0,0)$ on $\mathbf K_L$
and from $(1,0)$ to $(1,s)$ on $\mathbf K_R$. This gives
$$
\psi_H(0,0)-\psi_H(0,s)
=-\sum_{e\subseteq\{0\}\times[0,s]}\sigma_L(e)
  =-\sigma_L(\{0\}\times[0,s])$$ and $$
\psi_H(1,s)-\psi_H(1,0)
=\sum_{e\subseteq\{1\}\times[0,s]}\sigma_R(e)
  =\sigma_R(\{1\}\times[0,s]).
$$
Multiplying the first equality by $-1$ gives \eqref{eq:boundary-values}.
\end{proof}

\begin{proof}[Proof of Theorem~\ref{thm:equilibrium}\textup{(iv)}]
    Taking $s=1$ in \eqref{eq:boundary-values} and applying
    Lemma~\ref{lem:equilibrium-side-measures}\textup{(i)}, we obtain
    \[
    \psi_H(0,1)-\psi_H(0,0)=\sigma_L(\mathbf K_L)=\E(H).
    \]
    Set $U=(0,1)\times(\psi_H(0,0),\psi_H(0,1))$.
    By Theorem~\ref{thm:equilibrium}\textup{(iii)} and
    Definition~\ref{def:harmonic-extension},
    \[
    \widetilde T=\widetilde T_{H,H}
    =(\widetilde H,\widetilde\psi_H)\in C(\mathbf Q,\R^2),
    \qquad
    \widetilde T|_{\mathbf K}=(H,\psi_H).
    \]
    Since $\Gamma[H](\mathbf K)=\E(H)=\Leb^2(U)$ and
    $\Leb^2(\partial U)=0$, it suffices to prove that
    \[
    \bigl((H,\psi_H)_*\Gamma[H]\bigr)(A)=\Leb^2(A)
    \qquad\text{for every Borel set }A\subseteq U.
    \]

    We first consider a Borel set $A\Subset U$. For $n\ge1$, set
    $\widetilde D_n=(3^{-n},1-3^{-n})^2$. Each side of
    $\widetilde D_n$ is a union of sides of level-$n$ cell squares
    adjacent to $\partial\mathbf Q$. Thus
    $\widetilde D_n\Subset\mathbf Q^\circ$ is a grid domain.
    By Theorem~\ref{thm:equilibrium}\textup{(i)}, $H$ is
    $p_c$-harmonic in $\mathbf Q^\circ\cap\mathbf K$.
    If $\widetilde T^{-1}(A)\subset\widetilde D_n$, then
    $A\cap\widetilde T(\partial\widetilde D_n)=\varnothing$.
    Applying \eqref{eq:push} with $h=f=H$ and using
    $\Gamma(H;H)=\Gamma[H]$, we obtain
    \[
    \begin{aligned}
    \bigl((H,\psi_H)_*\Gamma[H]\bigr)(A)
    &=\Gamma[H]\bigl(\mathbf K\cap\widetilde T^{-1}(A)\bigr)\\
    &=\Gamma[H]\bigl(\mathbf K\cap\widetilde D_n
                   \cap\widetilde T^{-1}(A)\bigr)\\
    &=\int_A\deg(\widetilde T,\widetilde D_n,y)\,d\Leb^2(y).
    \end{aligned}
    \]
    Thus it suffices to find $n$ such that
    \[
    \widetilde T^{-1}(A)\subset\widetilde D_n,\qquad
    \deg(\widetilde T,\widetilde D_n,y)=1
    \quad\text{for every }y\in A.
    \]

    We compare $\widetilde T$ with the affine map
    \[
    T_0(x_1,x_2)=\bigl(x_1,\psi_H(0,0)+x_2\E(H)\bigr).
    \]
    Since $\sigma_L$ and $\sigma_R$ are nonnegative,
    for every $s\in[0,1]$, by Lemma~\ref{lem:equilibrium-conjugate-boundary-values}, we get 
    $
    \psi_H(s,0)=\psi_H(0,0)$, $
    \psi_H(s,1)=\psi_H(0,1)$, $$
    \psi_H(0,0)\le\psi_H(0,s)\le\psi_H(0,1)$$ and $$
    \psi_H(0,0)\le\psi_H(1,s)\le\psi_H(0,1).
    $$
    By Theorem~\ref{thm:equilibrium}\textup{(i)}, $0\le H\le1$
    on $\mathbf K$, $H|_{\mathbf K_L}=0$ and $H|_{\mathbf K_R}=1$.
    Hence $\widetilde T(e)\subseteq T_0(e)$ for every side $e$
    of $\mathbf Q$. Since $T_0(e)$ is a line segment,
    \[
    \bigl((1-t)\widetilde T+tT_0\bigr)(e)
    \subseteq T_0(e)\subset\partial U
    \qquad\text{for every }t\in[0,1].
    \]

    By continuity, the set
    \[
    \bigl\{(t,x)\in[0,1]\times\mathbf Q:
       (1-t)\widetilde T(x)+tT_0(x)\in\overline A\bigr\}
    \]
    is compact. Since $\overline A\subset U$, the preceding
    inclusion shows that this set is contained in
    $[0,1]\times\mathbf Q^\circ$. As
    $\widetilde D_n\uparrow\mathbf Q^\circ$, it is contained in
    $[0,1]\times\widetilde D_n$ for some $n$. Thus, for this $n$,
    \[
    \bigl((1-t)\widetilde T+tT_0\bigr)^{-1}(A)
    \subset\widetilde D_n
    \qquad\text{for every }t\in[0,1].
    \]
    Taking $t=0$ gives
    $\widetilde T^{-1}(A)\subset\widetilde D_n$.
    Taking $t=1$ and using $T_0(\mathbf Q^\circ)=U$ gives
    $A\subset T_0(\widetilde D_n)$. Moreover,
    \[
    A\cap\bigl((1-t)\widetilde T+tT_0\bigr)
    (\partial\widetilde D_n)=\varnothing
    \qquad\text{for every }t\in[0,1].
    \]
    Since $T_0$ is injective and $\det DT_0=\E(H)>0$,
    Theorem~\ref{thm:degree-homotopy} and
    Definition~\ref{def:degree-regular-value} give
    \[
    \deg(\widetilde T,\widetilde D_n,y)
    =\deg(T_0,\widetilde D_n,y)=1
    \qquad\text{for every }y\in A.
    \]
    Hence, for every Borel set $A\Subset U$,
    \[
    \bigl((H,\psi_H)_*\Gamma[H]\bigr)(A)
    =\int_A 1\,d\Leb^2=\Leb^2(A).
    \]

    Now let $A\subseteq U$ be Borel and set
    $A_j=\{y\in A:\dist(y,\partial U)\ge1/j\}$.
    Since $A_j\Subset U$ and $A_j\uparrow A$,
    continuity from below gives
    \[
    \bigl((H,\psi_H)_*\Gamma[H]\bigr)(A)
    =\lim_{j\to\infty}\bigl((H,\psi_H)_*\Gamma[H]\bigr)(A_j)
    =\lim_{j\to\infty}\Leb^2(A_j)=\Leb^2(A).
    \]
    In particular, taking $A=U$ gives
    \[
    \bigl((H,\psi_H)_*\Gamma[H]\bigr)(\R^2\setminus U)
    =\Gamma[H](\mathbf K)-\Leb^2(U)=0.
    \]
    Since $\Leb^2(\partial U)=0$, we conclude that
    \[
    (H,\psi_H)_*\Gamma[H]
    =\Leb^2\big|_{[0,1]\times[\psi_H(0,0),\,\psi_H(0,1)]}.
    \qedhere
    \]
\end{proof}

\newpage
\section{Proof of Theorem~\ref{thm:equilibrium-fibers}}\label{sec:fibers}

We use the notation of Theorem~\ref{thm:equilibrium-fibers} and
normalize $\psi_H(0,0)=0$. By Theorem~\ref{thm:equilibrium}\textup{(iv)}, we have $\psi_H(0,1)=\E(H)$ and
\[
\Gamma[H](\Phi^{-1}(V))=\Leb^2(V\cap\mathbf R)
\quad\text{for every Borel set }V\subseteq\R^2.
\]
To prove \textup{(i)}, we show that if a fiber splits into two
disjoint nonempty compact sets, then for some open ball
$V\subseteq\mathbf R^\circ$ we would have
$\Gamma[H](\Phi^{-1}(V))\ge 2\Leb^2(V)$.
The following lemma gives the local degree needed for this estimate.

\begin{lemma}\label{lem:fiber-local-degree}
    Let $\Omega\Subset\mathbf Q^\circ$ be the interior of a finite
    union of $n$-squares for some $n\ge1$. For every
    $y\in\widetilde\Phi(\Omega)\setminus
    \widetilde\Phi(\partial\Omega)$,
    we have $y\in\mathbf R^\circ$ and
    $\deg(\widetilde\Phi,\Omega,y)=1$.
\end{lemma}

\begin{proof}
    Take $0<r<\dist(y,\widetilde\Phi(\partial\Omega))$
    and set $V=\widetilde B(y,r)$.
    By Theorem~\ref{thm:degree-homotopy},
    \[
    \deg(\widetilde\Phi,\Omega,z)
    =\deg(\widetilde\Phi,\Omega,y)
    \qquad\text{for every }z\in V.
    \]
    Taking $h_1=0$, $\psi_{h_1}=0$ and $h_2=H$ in
    \eqref{eq:comparison-degree}, we have
    $T=\widetilde\Phi$ and $\sigma=\Gamma[H]$.
    Thus \eqref{eq:comparison-degree} and
    Theorem~\ref{thm:equilibrium}\textup{(iv)} give
    \[
    \begin{aligned}
        \deg(\widetilde\Phi,\Omega,y)\,\Leb^2(V)
        =\Gamma[H](\Omega\cap\Phi^{-1}(V))\le\Gamma[H](\Phi^{-1}(V))
        =\Leb^2(V\cap\mathbf R).
    \end{aligned}
    \]
    Since $\Gamma[H]\ge0$ and the degree is an integer,
    \[
    \deg(\widetilde\Phi,\Omega,y)\in\{0,1\}.
    \]
    If $\deg(\widetilde\Phi,\Omega,y)=1$, then
    $\Leb^2(V\setminus\mathbf R)=0$.
    Since $V\setminus\mathbf R$ is open, it is empty.
    Hence $y\in V\subseteq\mathbf R^\circ$.
    It remains to prove that
    $\deg(\widetilde\Phi,\Omega,y)>0$.

    Suppose to the contrary that
    $\deg(\widetilde\Phi,\Omega,y)=0$.
    Since $y\in\widetilde\Phi(\Omega)\setminus
    \widetilde\Phi(\partial\Omega)$, the set
    \[
    E:=\Omega\cap\widetilde\Phi^{-1}(y)
    =\overline\Omega\cap\widetilde\Phi^{-1}(y)
    \]
    is nonempty and compact.

    Since $E$ is compact and $E\subseteq\Omega\Subset\mathbf Q^\circ$,
    $E\cap\mathbf K$ is closed in $\mathbf K$ and
    $\partial\mathbf Q\subseteq\mathbf K\setminus E$.
    To contradict the connectedness of $\mathbf K$, it therefore
    suffices to prove that
    \[
    E\cap\mathbf K\ne\varnothing
    \qquad\text{and}\qquad
    E\cap\mathbf K\text{ is relatively open in }\mathbf K.
    \]

    \smallskip
    \noindent\emph{Step 1. We prove that
    $E\cap\mathbf K\ne\varnothing$.}

    Suppose that $E\cap\mathbf K=\varnothing$.
    Since
    $\mathbf Q\setminus\mathbf K
    =\bigcup_{w\in\mathcal W_*}\mathbf O_w$,
    there exists $w\in\mathcal W_*$ such that
    $E\cap\mathbf O_w\ne\varnothing$.
    As $\partial\mathbf O_w\subseteq\mathbf K$, we have
    \[
    E\cap\mathbf O_w=E\cap\overline{\mathbf O_w}.
    \]
    Hence $E\cap\mathbf O_w$ is compact.

    Write $y=(y_1,y_2)$. By
    Theorem~\ref{lem:conjugate-continuity}\textup{(iii)},
    $\widetilde\psi_H$ is constant on $\overline{\mathbf O_w}$.
    Since $E\cap\mathbf O_w\ne\varnothing$, this constant is $y_2$.
    Consequently,
    \[
    E\cap\mathbf O_w
    =\{x\in\Omega\cap\mathbf O_w:\widetilde H(x)=y_1\}.
    \]
    If $\widetilde H$ were constant in $\mathbf O_w$, then
    $E\cap\mathbf O_w=\Omega\cap\mathbf O_w$ would be
    a nonempty open subset of $\R^2$, contradicting compactness.

    By Definition~\ref{def:harmonic-extension},
    $\widetilde H$ is harmonic in $\mathbf O_w$.
    Let $v$ be a harmonic conjugate of $\widetilde H$.
    Then $g=\widetilde H+\mathrm i v$ is a nonconstant
    analytic function in $\mathbf O_w$.

    By compactness, choose $x_0\in E\cap\mathbf O_w$ such that
    $
    v(x_0)=\max_{E\cap\mathbf O_w}v.
    $
    By the open mapping theorem,
    $g(\Omega\cap\mathbf O_w)$ is an open neighborhood of $g(x_0)$.
    Hence there exist $x\in\Omega\cap\mathbf O_w$ and $t>0$
    such that
    \[
    g(x)=g(x_0)+\mathrm i t.
    \]
    It follows that
    \[
    \widetilde H(x)=\widetilde H(x_0)=y_1,\qquad
    v(x)=v(x_0)+t>v(x_0).
    \]
    Thus $x\in E\cap\mathbf O_w$, contradicting the maximality
    of $v(x_0)$. This proves that $E\cap\mathbf K\ne\varnothing$.

    \smallskip
    \noindent\emph{Step 2. We prove that $E\cap\mathbf K$
    is relatively open in $\mathbf K$.}

    Since $\deg(\widetilde\Phi,\Omega,y)=0$ and the degree
    is constant on $V$, we have
    $
    \deg(\widetilde\Phi,\Omega,z)=0
    \text{ for every }z\in V.
    $
    Fix $x\in E\cap\mathbf K$. Since
    $x\in\Omega\cap\widetilde\Phi^{-1}(V)$,
    Lemma~\ref{lem:degree-zero-constancy} gives an open
    neighborhood $U$ of $x$ such that
    $
    U\subseteq\Omega\cap\widetilde\Phi^{-1}(V),\ 
    \osc_{U\cap\mathbf K}H=0,\ 
    \osc_U\widetilde\psi_H=0.
    $
    Hence
    $
    \Phi(z)=\Phi(x)=y
     \text{ for every }z\in U\cap\mathbf K.
    $
    By the definition of $E$,
    \[
    x\in U\cap\mathbf K\subseteq E\cap\mathbf K.
    \]
    Thus $E\cap\mathbf K$ is relatively open in $\mathbf K$.

    This gives the desired contradiction.
    Therefore $\deg(\widetilde\Phi,\Omega,y)=1$ and
    $y\in\mathbf R^\circ$.
\end{proof}

\begin{proof}[Proof of Theorem~\ref{thm:equilibrium-fibers}]
    By Theorem~\ref{thm:equilibrium}\textup{(i)} and the maximum
    principle in each hole, $0\le\widetilde H\le1$ on $\mathbf Q$.
    Lemma~\ref{lem:equilibrium-conjugate-boundary-values} gives
    $0\le\psi_H\le\E(H)$ on $\partial\mathbf Q$.
    Applying Theorem~\ref{lem:conjugate-maximum-principle}\textup{(i)}
    to $0$ and $H$ gives the same bounds for $\widetilde\psi_H$
    on $\mathbf Q$. Since $\Phi(\mathbf K)$ is compact,
    Theorem~\ref{thm:equilibrium}\textup{(iv)} gives
    \[
    \mathbf R=\supp(\Phi_*\Gamma[H])
    \subseteq\Phi(\mathbf K)\subseteq\widetilde\Phi(\mathbf Q)
    \subseteq\mathbf R.
    \]

    \smallskip
    \noindent\textup{(i)}
    Fix $y\in\mathbf R$. Suppose that there are nonempty compact
    sets $E_1,E_2$ such that
    \[
    \widetilde\Phi^{-1}(y)=E_1\cup E_2,\qquad E_1\cap E_2=\varnothing.
    \]
    We first show that at most one of $E_1,E_2$ meets $\partial\mathbf Q$.
    By Lemma~\ref{lem:equilibrium-side-measures}\textup{(i)}
    and \eqref{eq:boundary-values}, $t\mapsto\psi_H(s,t)$ is
    nondecreasing for $s=0,1$. We claim that $s\mapsto H(s,t)$
    is nondecreasing for $t=0,1$. Otherwise, for some $0<s<s'<1$
    and $0<a<1$,
    \[
    H(0,t)=0\le H(s',t)<a<H(s,t)\le H(1,t)=1.
    \]
    By the proof of Theorem~\ref{thm:equilibrium}\textup{(ii)},
    we can join $(0,t)$ to $(s',t)$ in $\{H<a\}$ and
    $(s,t)$ to $(1,t)$ in $\{H>a\}$. The endpoints alternate
    on $\partial\mathbf Q$, so the two paths must intersect
    by the Jordan curve theorem. This contradicts
    $\{H<a\}\cap\{H>a\}=\varnothing$.

    Since $H|_{\mathbf K_L}=0$, $H|_{\mathbf K_R}=1$ and
    $\psi_H(s,0)=0$, $\psi_H(s,1)=\E(H)$ for $0\le s\le1$,
    each side maps monotonically onto the corresponding side of
    $\mathbf R$. In particular, $\Phi(\partial\mathbf Q)=\partial\mathbf R$.
    If $y\in\mathbf R^\circ$, then
    $\widetilde\Phi^{-1}(y)\cap\partial\mathbf Q=\varnothing$.
    If $y\in\partial\mathbf R$, then
    $\Phi^{-1}(y)\cap\partial\mathbf Q$ is an interval or the union
    of two intervals with a common endpoint. This set is connected
    and hence lies in one of $E_1,E_2$. In either case, at least
    one of $E_1,E_2$ is disjoint from $\partial\mathbf Q$.

    Choose $n$ so large that $2\sqrt2\,3^{-n}<\dist(E_1,E_2)$ and
    \[
    \sqrt2\,3^{-n}<\dist(E_i,\partial\mathbf Q)
    \quad\text{whenever }E_i\cap\partial\mathbf Q=\varnothing.
    \]
    For each such $i$, set
\[
\Omega_i=\operatorname{int}
\bigcup_{\substack{S\text{ an }n\text{-square}\\
                   S\cap E_i\ne\varnothing}}S.
\]
For every $x\in E_i$,
\[
x\in\operatorname{int}
\bigcup_{\substack{S\text{ an }n\text{-square}\\
                   x\in S}}S
\subseteq\Omega_i.
\]
Since $\diam S=\sqrt2\,3^{-n}$, we have
\[
E_i\subseteq\Omega_i\subseteq\overline\Omega_i
\subseteq\{x\in\mathbf Q:\dist(x,E_i)\le\sqrt2\,3^{-n}\}.
\]
By the choice of $n$,
$
\overline\Omega_i\subseteq\mathbf Q^\circ$ and $
\overline\Omega_i\cap\widetilde\Phi^{-1}(y)=E_i.
$
Hence
$
y\in\widetilde\Phi(\Omega_i)
\setminus\widetilde\Phi(\partial\Omega_i).
$

Since $E_i\cap\partial\mathbf Q=\varnothing$ for at least
one $i\in\{1,2\}$, Lemma~\ref{lem:fiber-local-degree}
gives $y\in\mathbf R^\circ$.
As $\widetilde\Phi(\partial\mathbf Q)=\partial\mathbf R$,
\[
E_1\cup E_2=\widetilde\Phi^{-1}(y)
\subseteq\mathbf Q^\circ.
\]
Thus the above construction applies to both $E_1$ and $E_2$.
By the choice of $n$,
\[
\dist(\overline\Omega_1,\overline\Omega_2)
\ge\dist(E_1,E_2)-2\sqrt2\,3^{-n}>0.
\]
Applying Lemma~\ref{lem:fiber-local-degree} to
$\Omega_1$ and $\Omega_2$, we obtain
\[
\deg(\widetilde\Phi,\Omega_1,y)
=\deg(\widetilde\Phi,\Omega_2,y)=1.
\]

    Choose an open ball $V\subseteq\mathbf R^\circ$ centered at $y$
    disjoint from $\widetilde\Phi(\partial\Omega_1)\cup
    \widetilde\Phi(\partial\Omega_2)$. By Theorem~\ref{thm:degree-homotopy},
    both degrees are one throughout $V$. Thus \eqref{eq:comparison-degree} and
    Theorem~\ref{thm:equilibrium}\textup{(iv)} give
    \[
    2\Leb^2(V)
    =\sum_{i=1}^2\Gamma[H](\Omega_i\cap\Phi^{-1}(V))
    \le\Gamma[H](\Phi^{-1}(V))=\Leb^2(V),
    \]
    a contradiction.

    \smallskip
    \noindent\textup{(ii)}
    We first prove that $\Leb^2(\mathcal N)=0$.
    Since $\Phi(\partial\mathbf Q)=\partial\mathbf R$ and
    $\mathcal W_*$ is countable, it suffices to prove that
    \[
    \Leb^2\bigl(\Phi(\partial\mathbf Q_w\cap\mathbf Q^\circ)\bigr)=0
    \qquad\text{for every }w\in\mathcal W_*.
    \]
    Fix $w$ and a compact set $L\subseteq\partial\mathbf Q_w\cap\mathbf Q^\circ$.
    Put $C=\max\{8,2\Lambda\}$ and take
    $0<Cr<\dist(L,\partial\mathbf Q)$.
    For each $z\in L$, \eqref{eq:crit-local} and
    \eqref{eq:currentbound} at radius $2r$ give
    \[
    \begin{aligned}
    \Leb^2\bigl(\Phi(\overline{B(z,r)})\bigr)
    &\le\osc_{B(z,2r)}H\,\osc_{B(z,2r)}\psi_H\\
    &\lesssim\Gamma[H](B(z,Cr))^{1/p_c}
              \Gamma[H](B(z,Cr))^{(p_c-1)/p_c}
     =\Gamma[H](B(z,Cr)).
    \end{aligned}
    \]
    Let $z_1,\ldots,z_m$ be a maximal $r$-separated family in $L$.
    By maximality, the closed $r$-balls cover $L$.
    The Euclidean $r/2$-balls are disjoint, so the $Cr$-balls
    have bounded overlap.
    Hence
    \[
    \Leb^2(\Phi(L))
    \lesssim\sum_{k=1}^m\Gamma[H](B(z_k,Cr))
    \lesssim\Gamma[H](U(L;Cr)).
    \]
    Since $L$ is compact, $U(L;Cr)\downarrow L$ as $r\downarrow0$.
    By \eqref{eq:restriction}, $\Gamma[H](L)=0$, so
    $\Leb^2(\Phi(L))=0$.
    Taking a compact exhaustion of
    $\partial\mathbf Q_w\cap\mathbf Q^\circ$ proves the claim.

    Next fix $y\in\mathbf R\setminus\mathcal N$.
    On each hole $\mathbf O_w$, the maximum principle and the
    connectedness of $\partial\mathbf O_w$ give
    $\widetilde H(\overline{\mathbf O_w})=H(\partial\mathbf O_w)$.
    By Theorem~\ref{lem:conjugate-continuity}\textup{(iii)},
    $\widetilde\psi_H$ is constant on $\overline{\mathbf O_w}$.
    Since each side of the hole is a cell side,
    \[
    \widetilde\Phi(\overline{\mathbf O_w})
    =\Phi(\partial\mathbf O_w)\subseteq\mathcal N.
    \]
    Thus $\widetilde\Phi^{-1}(y)=\Phi^{-1}(y)$ and, for every $n$,
    \[
    \Phi^{-1}(y)\subseteq
    \bigcup_{w\in\mathcal W_n}\mathbf Q_w^\circ.
    \]
    The open squares in this union are pairwise disjoint.
    By \textup{(i)}, the fiber is connected, so it lies in one
    of them. Hence $\diam\Phi^{-1}(y)\le\sqrt2\,3^{-n}$ for
    every $n$, and $\Phi^{-1}(y)$ consists of a single point.

    Finally, let $y_j\to y$ in $\mathbf R\setminus\mathcal N$ and
    write $\Phi^{-1}(y_j)=\{x_j\}$ and $\Phi^{-1}(y)=\{x\}$.
    By continuity of $\Phi$, every limit point of $(x_j)$ belongs
    to $\Phi^{-1}(y)=\{x\}$. Compactness of $\mathbf K$ gives
    $x_j\to x$. This proves continuity of the inverse.

    \smallskip
    \noindent\textup{(iii)}
    Let $A\subseteq\mathbf K$ be Borel.
    Since $\mathcal N$ is a countable union of compact sets,
    $\mathbf R\setminus\mathcal N$ is Borel. By the homeomorphism
    in \textup{(ii)}, the set
    \[
    \Phi(A)\setminus\mathcal N
    =\Phi\bigl(A\setminus\Phi^{-1}(\mathcal N)\bigr)
    \]
    is Borel. Since $\Leb^2(\mathcal N)=0$, the set $\Phi(A)$
    is Lebesgue measurable.

    By Theorem~\ref{thm:equilibrium}\textup{(iv)},
    $\Gamma[H](\Phi^{-1}(\mathcal N))=\Leb^2(\mathcal N)=0$.
    The injectivity in \textup{(ii)} gives
    \[
    \Phi^{-1}\bigl(\Phi(A)\setminus\mathcal N\bigr)
    =A\setminus\Phi^{-1}(\mathcal N).
    \]
    Applying Theorem~\ref{thm:equilibrium}\textup{(iv)} to the
    Borel set $\Phi(A)\setminus\mathcal N$, we obtain
    \begin{align*}
    \Leb^2(\Phi(A))
    =\Leb^2(\Phi(A)\setminus\mathcal N)=\Gamma[H]\bigl(A\setminus\Phi^{-1}(\mathcal N)\bigr)
     =\Gamma[H](A).
    \end{align*}
    This completes the proof.
\end{proof}

\medskip
\noindent\textbf{Declaration of AI use.}
We began by studying the theory of self-similar energies and
energy measures on the Sierpi\'nski carpet developed by Murugan
and Shimizu~\cite{MS}. Many of our main ideas came from the
classical theory of harmonic conjugates and from the work of
Aronsson and Lindqvist~\cite{AronssonLindqvist1988} on planar
$p$-harmonic functions and their stream functions.
Discussions with ChatGPT led us to see the need for a systematic
theory of conjugates of $p_c$-harmonic functions on the carpet.
We considered this question important in its own right and set
out to develop this theory.

Suggestions from ChatGPT helped us formulate some of our results,
refine our arguments and complete several proofs. For example,
we specified the boundary values, support conditions and energy
bounds required of the cutoffs used to define the flux across
a cell side. ChatGPT proposed a construction that led to
Lemmas~\ref{lem:edge-cutoff-unit} and~\ref{lem:edge-cutoff}.
The piecewise affine approximation in
Section~\ref{sec:jacobian-convergence}, used to prove the degree
formula in Theorem~\ref{thm:degree-pushforward}, also grew out
of these discussions.

We also used ChatGPT to improve the English and the presentation
of the proofs. We independently examined the mathematical ideas
suggested by ChatGPT and verified the arguments and proofs.
We take full responsibility for the contents of this paper.

\clearpage
\appendix
\refstepcounter{section}
\section*{Appendix}\label{app:planar}
\addcontentsline{toc}{section}{Appendix}

Let $U\subseteq\R^2$ be a simply connected domain. If $h$ is
harmonic in $U$, then $h$ and its harmonic conjugate $\psi_h$ are
the real and imaginary parts of an analytic function.
Let $\gamma$ be a polygonal path from $x$ to $y$ in $U$, with
unit tangent $\tau=(\tau_1,\tau_2)$ and normal $\nu=(\tau_2,-\tau_1)$.
By the Cauchy--Riemann equations,
\[
\psi_h(y)-\psi_h(x)
=\int_\gamma(-h_{x_2}\,dx_1+h_{x_1}\,dx_2)
=\int_\gamma\nabla h\cdot\nu\,ds.
\]

Let $1<p<\infty$, $q=p/(p-1)$ and let $h$ be $p$-harmonic in $U$.
Put $X=|\nabla h|^{p-2}\nabla h$, with $X=0$ where $\nabla h=0$.
By Aronsson and Lindqvist~\cite[Theorem~4]{AronssonLindqvist1988},
$\nabla h$ is continuous. Since $\operatorname{div}X=0$ in the
sense of distributions, Green's formula gives
\begin{equation}\label{eq:planar-green}
    \frac1p\left.\frac{d}{dt}\int_D|\nabla(h+tf)|^p\,dx\right|_{t=0}
    =\int_D X\cdot\nabla f\,dx
    =\int_{\partial D}fX\cdot\nu\,ds
\end{equation}
for every polygonal Jordan domain $D\Subset U$ and $f\in C^1(U)$.
Here $\partial D$ is oriented counterclockwise, so $\nu$ points
outwards. To justify \eqref{eq:planar-green}, apply Green's formula
to the mollifications of $X$. For small radii they have zero divergence
near $\overline D$ and converge uniformly there to $X$.

\begin{definition}\label{def:planar-conjugate-flux}\rm
    We call $\psi_h\in C(U)$ a \emph{conjugate} of $h$ if
    \begin{equation}\label{eq:planar-increment}
        \psi_h(y)-\psi_h(x)=\int_\gamma X\cdot\nu\,ds
    \end{equation}
    for every polygonal path $\gamma$ from $x$ to $y$ in $U$.
\end{definition}

\begin{theorem}\label{thm:planar-conjugate-existence}
    Fix $x_*\in U$. There is a unique conjugate $\psi_h$ of $h$
    with $\psi_h(x_*)=0$. Moreover, $\psi_h$ is $q$-harmonic in $U$ and
    \[
    \nabla\psi_h=(-X_2,X_1),\qquad
    |\nabla\psi_h|^{q-2}\nabla\psi_h=(-h_{x_2},h_{x_1}).
    \]
\end{theorem}

\begin{proof}
    Taking $f=1$ in \eqref{eq:planar-green} gives
    $\int_{\partial D}X\cdot\nu\,ds=0$. Every closed polygonal path
    splits into simple loops and retraced edges. Since $U$ is simply
    connected, each loop bounds a domain in $U$. Hence the integral in
    \eqref{eq:planar-increment} depends only on $x$ and $y$.
    Taking $x=x_*$ determines $\psi_h(y)$ uniquely.
    Integrating along horizontal and vertical segments gives
    $\nabla\psi_h=(-X_2,X_1)$ by continuity of $X$.
    Since $(p-1)(q-1)=1$, the second identity follows, with the
    left-hand side set to zero where $\nabla\psi_h=0$.
    Since $\operatorname{div}(-h_{x_2},h_{x_1})=0$ in distributions,
    $\psi_h$ is $q$-harmonic.
\end{proof}

To compare \eqref{eq:planar-increment} with \eqref{eq:current},
let $e=[v_0,v_1]$ be a side of $D$ oriented along $\partial D$.
Choose $\eta_k\in C^1(U)$ with $0\le\eta_k\le1$, $\eta_k=0$ on
the other sides and $\eta_k\to1$ on $e^\circ$. By
\eqref{eq:planar-green} and dominated convergence,
\[
\psi_h(v_1)-\psi_h(v_0)=\int_e X\cdot\nu\,ds
=\lim_{k\to\infty}\frac1p\left.\frac{d}{dt}
   \int_D|\nabla(h+t\eta_k)|^p\,dx\right|_{t=0}.
\]
On $\mathbf K$, Definition~\ref{def:oriented-flux} uses the limit of
the first variations to define the flux. Theorem~\ref{lem:conjugate-continuity}\textup{(i)}
then gives the normalized conjugate.

\newpage
We next give the planar version of Theorem~\ref{thm:degree-pushforward}.
For $f=h$, the Jacobian identity below is due to Aronsson and
Lindqvist~\cite[(3.5)]{AronssonLindqvist1988}.

\begin{proposition}\label{prop:planar-degree}
    Let $f\in C^1(U)$ and $T=(f,\psi_h)$. Then
    \[
    \det DT=X\cdot\nabla f
    =\frac1p\left.\frac{d}{dt}|\nabla(h+tf)|^p\right|_{t=0}.
    \]
    In particular,
    \begin{equation}\label{eq:planar-jacobian}
        \det D(h,\psi_h)=|\nabla h|^p=|\nabla\psi_h|^q.
    \end{equation}
    For every domain $D\Subset U$ and every Borel set
    $E\subseteq\R^2\setminus T(\partial D)$,
    \begin{equation}\label{eq:planar-degree}
        \int_{D\cap T^{-1}(E)}X\cdot\nabla f\,dx
        =\int_E\deg(T,D,y)\,d\Leb^2(y).
    \end{equation}
\end{proposition}

\begin{proof}
    By Theorem~\ref{thm:planar-conjugate-existence},
    \[
    \det DT=f_{x_1}(\psi_h)_{x_2}-f_{x_2}(\psi_h)_{x_1}
    =f_{x_1}X_1+f_{x_2}X_2.
    \]
    Differentiating $|\nabla(h+tf)|^p$ at $t=0$ gives the first
    identity. Taking $f=h$ and using $|\nabla\psi_h|=|\nabla h|^{p-1}$
    gives \eqref{eq:planar-jacobian}.

    By Sard's theorem and Definition~\ref{def:degree-regular-value},
    for almost every $y\in E$,
    \[
    \deg(T,D,y)=\sum_{x\in D\cap T^{-1}(y)}
        \operatorname{sgn}(\det DT(x)).
    \]
    Integrate over $E$ and apply the area formula on
    $\{\det DT>0\}$ and $\{\det DT<0\}$ separately.
    Subtracting the two integrals gives \eqref{eq:planar-degree}.
\end{proof}

For a polygonal Jordan domain $D\Subset U$, \eqref{eq:planar-green}
and \eqref{eq:planar-increment} give Stokes' formula
\[
\int_{\partial D}f\,d\psi_h=\int_D\det D(f,\psi_h)\,dx.
\]
In Theorem~\ref{thm:degree-pushforward}, the signed measure
$\Gamma(h;f)$ takes the place of $\det D(f,\psi_h)\,dx$.

\begin{proposition}\label{prop:planar-comparison}
    Let $h_1,h_2$ be $p$-harmonic in $U$ and let $D\Subset U$
    be a domain. For every $x\in\overline D$,
    \[
    \min_{\partial D}(\psi_{h_2}-\psi_{h_1})
    \le(\psi_{h_2}-\psi_{h_1})(x)
    \le\max_{\partial D}(\psi_{h_2}-\psi_{h_1}).
    \]
\end{proposition}

\begin{proof}
    Put $M=\max_{\partial D}(\psi_{h_2}-\psi_{h_1})$. By
    Theorem~\ref{thm:planar-conjugate-existence}, both conjugates are
    $q$-harmonic. For $\epsilon>0$, the function
    $\varphi=(\psi_{h_2}-\psi_{h_1}-M-\epsilon)_+$ has compact support
    in $D$. Testing both equations with $\varphi$ and subtracting gives
    \[
    \int_D\bigl(|\nabla\psi_{h_2}|^{q-2}\nabla\psi_{h_2}
               -|\nabla\psi_{h_1}|^{q-2}\nabla\psi_{h_1}\bigr)
               \cdot\nabla\varphi\,dx=0.
    \]
    By strict monotonicity of $\xi\mapsto|\xi|^{q-2}\xi$,
    $\nabla\varphi=0$ a.e.\ in $D$. Thus $\varphi=0$.
    Letting $\epsilon\downarrow0$ gives the upper bound.
    Interchanging $h_1$ and $h_2$ gives the lower bound.
\end{proof}

On the carpet, we prove Theorem~\ref{lem:conjugate-maximum-principle}\textup{(i)}
for rectangles by applying Lemma~\ref{lem:comparison-degree} to
$(h_2-h_1,\psi_{h_2}-\psi_{h_1})$. This argument does not require
a $q$-harmonic equation for the conjugates.

\newpage
The degree formula counts preimages with signs. Even when $f=h$,
a point may have more than one preimage. For example, for $p=2$
and $h+\mathrm i\psi_h=z^2$ on the unit disk, every nonzero point
of the disk has two preimages. For the equilibrium potential of a
rectangle, the map is one-to-one.

Let $Q=[0,a]\times[0,b]$ with $a,b>0$. For $f\in W^{1,p}(Q^\circ)$,
write
\[
\E_p(f)=\int_{Q^\circ}|\nabla f|^p\,dx.
\]

\begin{proposition}\label{prop:planar-rectangle}
    Consider the minimum of $\E_p$ over $W^{1,p}(Q^\circ)$
    with traces $0$ on $\{0\}\times[0,b]$ and $1$ on $\{a\}\times[0,b]$.
    \begin{enumerate}
    \setlength{\itemsep}{0pt}
    \item[\textup{(i)}]
    There is a unique minimizer $u$. Its conjugate $v$ extends
    continuously to $Q$. With $v(0,0)=0$, we have
    \[
    u(x_1,x_2)=x_1/a,\qquad v(x_1,x_2)=a^{1-p}x_2.
    \]
    Thus $F=(u,v)$ maps $Q$ homeomorphically onto $[0,1]\times[0,\E_p(u)]$.

    \item[\textup{(ii)}]
    We have $v(0,b)-v(0,0)=\E_p(u)$ and
    \[
    F_*\bigl(|\nabla u|^p\,dx\big|_Q\bigr)
    =\Leb^2\big|_{[0,1]\times[0,\E_p(u)]}.
    \]

    \item[\textup{(iii)}]
    For every Borel set $A\subseteq Q$,
    \[
    \Leb^2(F(A))=\int_A|\nabla u|^p\,dx.
    \]
    \end{enumerate}
\end{proposition}

\begin{proof}
    \textup{(i)}
    Let $f$ have the prescribed traces. For almost every $x_2\in(0,b)$,
    H\"older's inequality gives
    \[
    1=\int_0^a f_{x_1}(x_1,x_2)\,dx_1
    \le a^{1-1/p}
    \left(\int_0^a|f_{x_1}(x_1,x_2)|^p\,dx_1\right)^{1/p}.
    \]
    Raising both sides to the power $p$ and integrating in $x_2$ gives
    $\E_p(f)\ge ba^{1-p}$. Equality holds for $u(x_1,x_2)=x_1/a$.
    Strict convexity and the prescribed traces give uniqueness.
    Since $\nabla u=(1/a,0)$, Theorem~\ref{thm:planar-conjugate-existence}
    gives $\nabla v=(0,a^{1-p})$ in $Q^\circ$. Thus $v-a^{1-p}x_2$
    is constant, and $v$ extends continuously to $Q$.
    Taking $v(0,0)=0$ gives the formula in \textup{(i)}.

    \smallskip
    \noindent\textup{(ii)}
    By \textup{(i)}, $v(0,b)-v(0,0)=ba^{1-p}=\E_p(u)$.
    Since $\det DF=a^{-p}=|\nabla u|^p$, for each Borel set
    $B\subseteq[0,1]\times[0,\E_p(u)]$ a change of variables gives
    \[
    \int_{F^{-1}(B)}|\nabla u|^p\,dx=\Leb^2(B).
    \]

    \noindent\textup{(iii)}
    By \textup{(i)}, $F(A)$ is Borel and $F^{-1}(F(A))=A$.
    Taking $B=F(A)$ in \textup{(ii)} gives the assertion.
\end{proof}

Part~\textup{(ii)} corresponds to Theorem~\ref{thm:equilibrium}\textup{(iv)}.
On the carpet, $\Phi$ maps each hole boundary onto a horizontal
segment or a point. Thus $\Phi^{-1}(\Phi(A))$ may strictly contain $A$.
For every Borel set $A\subseteq\mathbf K$,
Theorems~\ref{thm:equilibrium-fibers}\textup{(ii)} and
\ref{thm:equilibrium}\textup{(iv)} give
\[
\Phi^{-1}\bigl(\Phi(A)\setminus\mathcal N\bigr)
=A\setminus\Phi^{-1}(\mathcal N),\qquad
\Gamma[H](\Phi^{-1}(\mathcal N))=\Leb^2(\mathcal N)=0.
\]
These two identities replace $F^{-1}(F(A))=A$ in the proof of
Theorem~\ref{thm:equilibrium-fibers}\textup{(iii)}.


\newpage
\begin{thebibliography}{99}
	\addcontentsline{toc}{section}{\refname}
	\addtolength{\itemsep}{-0.15cm}
	\raggedright

\bibitem{AronssonLindqvist1988}
    G.~Aronsson and P.~Lindqvist,
    \textit{On $p$-harmonic functions in the plane and their stream functions},
    J. Differential Equations \textbf{74} (1988), 157--178,
    \href{https://doi.org/10.1016/0022-0396(88)90022-8}{doi:10.1016/0022-0396(88)90022-8}.

\bibitem{BourdonKleiner2013}
	M.~Bourdon and B.~Kleiner,
	\textit{Combinatorial modulus, the combinatorial Loewner property,
		and Coxeter groups},
	Groups Geom. Dyn. \textbf{7} (2013), 39--107,
	\href{https://doi.org/10.4171/GGD/177}{doi:10.4171/GGD/177}.

\bibitem{CaoQiuWang}
	S.~Cao, H.~Qiu and B.~Wang,
	\emph{A non-canonical diffusion on the Sierpi\'nski carpet},
	preprint, 2025, \href{https://arxiv.org/abs/2511.22156}{arXiv:2511.22156}.

 

\bibitem{Deimling1985}
	K.~Deimling,
	\textit{Nonlinear Functional Analysis},
	Springer-Verlag, Berlin, 1985.

\bibitem{Heinonen2001}
	J.~Heinonen,
	\textit{Lectures on Analysis on Metric Spaces},
	Universitext, Springer, New York, 2001,
	\href{https://doi.org/10.1007/978-1-4613-0131-8}{doi:10.1007/978-1-4613-0131-8}.

\bibitem{KS}
	N.~Kajino and R.~Shimizu,
	\textit{Contraction properties and differentiability of $p$-energy forms
    with applications to nonlinear potential theory on self-similar sets},
	preprint, version 5, 2026, \href{https://arxiv.org/abs/2404.13668v5}{arXiv:2404.13668v5}.

\bibitem{KeithLaakso2004}
	S.~Keith and T.~Laakso,
	\textit{Conformal Assouad dimension and modulus},
	Geom. Funct. Anal. \textbf{14} (2004), 1278--1321.

\bibitem{Kwapisz2020}
    J.~Kwapisz,
    \textit{Conformal dimension via $p$-resistance: Sierpi\'nski carpet},
    Ann. Acad. Sci. Fenn. Math. \textbf{45} (2020), 3--51,
    \href{https://doi.org/10.5186/aasfm.2020.4515}{doi:10.5186/aasfm.2020.4515}.

\bibitem{MS}
	M.~Murugan and R.~Shimizu,
	\textit{First-order Sobolev spaces, self-similar energies and energy measures on the Sierpi\'nski carpet},
	Comm. Pure Appl. Math. \textbf{78} (2025), 1523--1608,
	\href{https://doi.org/10.1002/cpa.22247}{doi:10.1002/cpa.22247}.

\bibitem{Ntalampekos2020}
    D.~Ntalampekos,
    \textit{Potential Theory on Sierpi\'nski Carpets with Applications to Uniformization},
    Lecture Notes in Mathematics \textbf{2268}, Springer, Cham, 2020,
    \href{https://doi.org/10.1007/978-3-030-50805-0}{doi:10.1007/978-3-030-50805-0}.

\bibitem{Shimizu2024}
    R.~Shimizu,
    \textit{Construction of $p$-energy and associated energy measures on Sierpi\'nski carpets},
    Trans. Amer. Math. Soc. \textbf{377} (2024), 951--1032,
    \href{https://doi.org/10.1090/tran/9036}{doi:10.1090/tran/9036}.

\bibitem{Tyson2000}
	J.~T.~Tyson,
	\textit{Sets of minimal Hausdorff dimension for quasiconformal maps},
	Proc. Amer. Math. Soc. \textbf{128} (2000), 3361--3367.

\bibitem{Y1}
	M.~Yang,
	\textit{Energy inequalities for cutoff functions of $p$-energies on metric measure spaces},
	preprint, version 5, 2026, \href{https://arxiv.org/abs/2507.08577v5}{arXiv:2507.08577v5}.

\bibitem{Yang2026}
	M.~Yang,
    \textit{On the uniqueness of $p$-energy on the Sierpi\'nski carpet},
    preprint, 2026, \href{https://arxiv.org/abs/2610.26720}{arXiv:2610.26720}.

\end{thebibliography}
\end{document}